\documentclass[twoside,reqno,12pt]{amsart}
\usepackage{amsfonts}
\usepackage{amssymb}
\usepackage{a4}
\usepackage{color}
\usepackage{xcolor}
\usepackage{amscd,amssymb,amsfonts,mathrsfs}
\usepackage{enumerate}
\usepackage{picture,xcolor}
\usepackage{todonotes}
\usepackage{etoolbox}

\usepackage{tikz}
\usepackage{mathtools}
\usepackage{comment}

\usepackage[colorlinks=true]{hyperref}
\hypersetup{
    colorlinks   = true,
    linkcolor    = blue,  % TOC, equations, figures …
    urlcolor     = blue,
    citecolor    = blue
}

\newtheorem{thm}{Theorem}[section]
\newtheorem{cor}[thm]{Corollary}
\newtheorem{lem}[thm]{Lemma}
\newtheorem{prop}[thm]{Proposition}

\newtheorem{remark}[thm]{Remark}

\numberwithin{equation}{section}

\theoremstyle{definition}
\newtheorem{definition}[thm]{Definition}

\newif\ifshowDquote
\showDquotefalse     % hide all Dquote blocks

\ifshowDquote
  \newenvironment{Dquote}
    {\begin{quote}\color{blue}}
    {\end{quote}}
\else
  \excludecomment{Dquote}
\fi
\renewcommand{\Re}{\hbox{Re}\,}

\newcommand{\C}{\mathbb{C}}

\renewcommand{\div}{\operatorname{div}}

\newcommand{\N}{\mathbb{N}}

\newcommand{\R}{\mathbb{R}}

\newcommand{\supp}{\operatorname{supp}}

\newcommand{\Z}{\mathbb{Z}}

\newcommand{\pM}{{\partial M}}

\def\hat{\widehat}
\def\tilde{\widetilde}
\def \bfo {\begin {eqnarray*} }
\def \efo {\end {eqnarray*} }
\def \ba {\begin {eqnarray*} }
\def \ea {\end {eqnarray*} }
\def \beq {\begin {eqnarray}}
\def \eeq {\end {eqnarray}}
\def \supp {\hbox{supp }}

\def \det {\hbox{det}}

\def\hat{\widehat}
\def\tilde{\widetilde}
\def \bfo {\begin {eqnarray*} }
\def \efo {\end {eqnarray*} }
\def \ba {\begin {eqnarray*} }
\def \ea {\end {eqnarray*} }
\def \beq {\begin {eqnarray}}
\def \eeq {\end {eqnarray}}
\def \supp {\hbox{supp }}

\def \det {\hbox{det}}

\newcommand{\teal}{\color{teal}}
\newcommand{\blue}{\color{blue}}
\newcommand{\mR}{\mathbb{R}}

\newcommand{\Em}{{E^m}}
\newcommand{\Emzero}{{E^m_0}}
\newcommand{\Emm}{{E^{m-1}}}

\newcommand{\tw}{\tilde{w}}

\newcommand*\diff{\mathop{}\!\mathrm{d}}
\newcommand*\dif{\mathrm{d}}

\newcommand{\zetai}{\zeta^i}

\newcommand{\zetak}{\zeta^k}

\newcommand{\zetaone}{\zeta^1}
\newcommand{\zetatwo}{\zeta^2}
\newcommand{\zetathree}{\zeta^3}
\newcommand{\zetafour}{\zeta^4}
\newcommand{\Uthree}{\mathcal{U}_{3}}
\newcommand{\Uthreezero}{\mathcal{U}_{3,0}}
\newcommand{\Uthreeone}{\mathcal{U}_{3,1}}

\newcommand{\UN}{\mathcal{U}_{2N+1}}
\newcommand{\UNone}{\mathcal{U}_{2N+1,1}}
\newcommand{\UNzero}{\mathcal{U}_{2N+1,0}}

\newcommand{\ep}{\epsilon}
\newcommand{\lE}{\mathcal{E}}
\newcommand{\lF}{\mathcal{F}}
\newcommand{\mC}{\mathbb{C}}

\newcommand{\Iphg}{\mathcal{I}_{\mathrm{phg}}}

\newcommand{\Scl}{S_{\mathrm{cl}}}

\newcommand{\Icl}{\mathcal{I}_{\mathrm{cl}}}
\newcommand{\Ical}{\mathcal{I}}

\newcommand{\gfour}{|g|^{\frac{1}{4}}}

\newcommand{\sfv}{\mathsf{v}}
\newcommand{\sigmp}{\sigma_p}
\newcommand{\sff}{\mathsf{f}}
\newcommand{\subsymb}{\sigma_\mathrm{sub}}
\newcommand{\Qg}{Q_{g,A_0,h_0}}
\newcommand{\mQ}{\mathcal{Q}}

\newcommand{\TpN}{(0, T)\times \partial X}
\newcommand{\tN}{X_{\text{e}}}

\newcommand{\Qah}{Q_{g,A_0,h_0}}
\newcommand{\invboxb}{{\square^{\mathrm{bvp},-1}_{g, A_0, h_0}}}

\newcommand{\intM}{M^{{o}}}
\newcommand{\tM}{{M_{\text{e}}}}

\newcommand{\TMpm}{T_{\partial M, \pm} M}

\newcommand{\LcMpm}{L^{*}_{\partial M, \pm}M}
\newcommand{\LcMpo}{L^{*}_{\partial M, +}M}

\newcommand{\cjv}{\bar{v}}

\newcommand{\Uthinc}{\mathcal{U}^{\mathrm{inc}}_3}
\newcommand{\Uthreek}{\mathcal{U}_3^{(k)}}
\newcommand{\Uthinczero}{\mathcal{U}^{\mathrm{inc}}_{3,0}}
\newcommand{\Uthincone}{\mathcal{U}^{\mathrm{inc}}_{3,1}}
\newcommand{\Uthref}{\mathcal{U}^{\mathrm{ref}}_3}

\newcommand{\yb}{y_|}
\newcommand{\etab}{\eta_|}
\newcommand{\sq}{\square_{g, A_0, h_0}}
\newcommand{\nxxi}{{\mathcal{N}(\vec{x}, \vec{\xi})}}

\newcommand{\invbox}{\square_{g, A_0, h_0}^{-1}}

\newcommand{\ahom}{a^\mathrm{hom}}
\newcommand{\bhom}{b^\mathrm{hom}}
\newcommand{\chom}{c^\mathrm{hom}}

\newcommand{\indexN}{N}

\newcommand{\invFourier}{{\mathscr{F}^{-1}_{x'\mapsto \xi'}}}
\newcommand{\Fourier}{{\mathscr{F}_{x'\mapsto\xi'}}}

\newcommand{\opF}[2]{\mathcal{F}_{#1}\,[#2]}
\newcommand{\opFx}[2]{\mathcal{F}_{#1}\,[#2]}
\begin{document}

\title[Inverse problems for nonlinear Klein--Gordon equations]{Inverse problems for nonlinear Klein--Gordon equations with electromagnetic interaction on Lorentzian manifolds}

%%%%%%%%%%%%%%%%%%%%%
\author[Hintz]{Peter Hintz}
\address
        {P. Hintz, Department of Mathematics\\
         Penn State University\\
         54 McAllister St\\
         State College, PA 16801, USA}

\email{phintz@psu.edu}
%%%%%%%%%%%%%%%%%%%%%
\author[Uhlmann]{Gunther Uhlmann}
\address
       {G. Uhlmann, Department of Mathematics\\
       University of Washington\\
       Seattle, WA  98195-4350,
       USA}
\email{gunther@math.washington.edu}
%%%%%%%%%%%%%%%%%%%%%
\author[Zhang]{Yang Zhang}
\address
        {Y. Zhang, Institute of Natural Sciences and School of Mathematical Sciences\\
         Shanghai Jiao Tong University\\
         Shanghai, China}

\email{yangzh42@sjtu.edu.cn}
%%%%%%%%%%%%%%%%%%%%%
\maketitle
\begin{center}
\dedicatory{Version \today}
\end{center}

%%%%%%%%% -change- %%%%%%%%%
\iffalse
\begin{abstract}
    We study inverse problems for a nonlinear Klein-Gordon equation with  electromagnetic interaction in a {(1+3)-dimensional} globally hyperbolic Lorentzian manifold with or without a boundary.
    The goal is to recover the unknown nonlinear coefficients appearing in the equation from observed data.
    Under suitable assumptions, we prove the recovery of nonlinear coefficients using the source-to-solution map or the Dirichlet-to-Neumann map.
    The proof is based on higher-order linearization and microlocal analysis of the interaction of waves generated by suitable nonlinear sources. In particular, to recover the higher-order coefficients, we analyze products of classical conormal distributions as polyhomogeneous conormal distributions. Although the strongest singularities of the relevant higher-order products do not directly isolate the desired nonlinear interactions, suitable homogeneous terms in the full symbol expansion determine the nonlinear coefficients.
\end{abstract}
\fi
%%%%%%%%% -change- %%%%%%%%%
\begin{abstract}

    We study inverse problems for a nonlinear Klein--Gordon equation with  electromagnetic interaction in a {(1+3)-dimensional} globally hyperbolic Lorentzian manifold with or without boundary.
    The equation involves an electromagnetic potential and a scalar potential that depend nonlinearly on the squared modulus of the field.
    Assuming that the Lorentzian metric and the background linear potentials are known, we prove that all Taylor coefficients of the nonlinear electromagnetic and scalar potentials can be uniquely determined from local source-to-solution measurements. We establish an analogous uniqueness result from the Dirichlet-to-Neumann map on manifolds with timelike null-convex boundary.

    Our approach is based on higher-order linearization and the microlocal analysis of nonlinear wave interactions. A key difficulty is that, in products involving repeated factors of classical conormal waves, the interaction of their leading singular parts need not determine the principal symbol of the product. To overcome this difficulty, we present a calculus for products of classical conormal distributions using polyhomogeneous symbol expansions. By choosing nonresonant conormal orders, we isolate the homogeneous components corresponding to the interaction of the leading singular parts of all factors. This enables us to recover nonlinear Taylor coefficients of arbitrary order.
\end{abstract}

%%%%%%%%%%%%%%%%%%%%%%%%%%%%%%%%%%%%%%%%%%%%%%%%%%%%
\tableofcontents
%%%%%%%%%%%%%%%%%%%%%%%%%%%%%%%%%%%%%%%%%%%%%%%%%%%%
%%%%%%%%%%%%%%%%%%%%%%%%%%%%%%%%%%%%%%%%%%%%%%%%%%%%
%%%%%%%%%%%%%%%%%%%%%%%%%%%%%%%%%%%%%%%%%%%%%%%%%%%%
%%%%%%%%%%%%%%%%%%%%%%%%%%%%%%%%%%%%%%%%%%%%%%%%%%%%
\section{Introduction}\label{sec_intro}

\iffalse
\begin{Dquote}
\textcolor{red}{We need to work with a manifold of dimension $1+3$? One sentence why? Lauri not?}

\textcolor{teal}{
In Lauri's paper, the proof seems not written in a fully dimension-uniform way. 
It is written partly in general $1+n$, and partly in $1+3$.   
For example, in page 2, when they introduce local coordinates on $(M,g)$, they wrote in $1+3$. 
I think we can also work with manifolds of dimension $1+n$ for at least $n\geq 3$. We only need the interaction of three waves to produce a new wave that encodes the information about the nonlinearity, but some arguments need to be modified (for example, the nonlinear interaction construction should be written in $1+n$ form and so does the recovery of $A_N$). 
Could we just say for convenience, we work with $1+3$-dimensional manifolds?}

\textcolor{red}{For the well-posedness, do we need $k$ is even?} 

\textcolor{teal}{This assumption comes from previous papers, and for our analysis, we do not need $k$ to be even.}

\textcolor{red}{Add the new paper by Lauri} 
\textcolor{teal}{Added it and other new references.}
\end{Dquote}
\fi

The Klein--Gordon equation is a prototypical relativistic wave equation for a massive scalar field.
It is heuristically obtained by quantizing the relativistic energy--momentum relation.
In physics, it describes relativistic massive spin-zero fields.
%%%%%%%%% -change- %%%%%%%%%
\iffalse
In physics, it describes a relativistic massive scalar field, for example a meson field; 
in particle physics the $\pi$-meson is a spinless particle governed by the Klein--Gordon equation, see \cite{BD65}.
\fi
In particle physics, a standard example is the pion field, where the pion is a spin-zero pseudoscalar meson, see \cite{GSS07}.
%%%%%%%%% -change- %%%%%%%%%
In many models, interactions are introduced. For instance, a charged scalar field may be coupled to an external electromagnetic potential, as well as to self-interaction terms such as nonlinearities, and one may also study these equations in curved spacetimes.
Various forms of nonlinear perturbations of the Klein--Gordon equation have been considered, with applications arising in particle physics, dislocations in crystals, and relativistic superfluidity, see
\cite{doi:10.1063/1.529620,PERRING1962550,10.1115/1.3157653,PhysRevD.90.125019}.
There is also a substantial body of mathematical work on related models, for example
\cite{scott1969nonlinear,maslov1991inverse,simon1993cauchy,weder2002multidimensional,ginibre1985scattering,kapitanski1994global,machihara2002nonrelativistic,KU23,LZ23,GO26,YY25}.

In the present paper, we address inverse problems for recovering unknown nonlinear interaction coefficients in an electromagnetically coupled Klein--Gordon equation on a globally hyperbolic Lorentzian manifold, possibly with boundary.
Although nonlinear wave equations are generally more complex, wave interactions induced by the nonlinearity can carry additional information about the underlying medium.
In \cite{Kurylev_Lassas_Uhlmann_2018} it was first shown that such nonlinear interactions can indeed be exploited to extract information about the geometry.
The key idea is to use multi-fold linearization to capture the nonlinear interaction of waves, from which new waves are produced that encode information about the metric and the nonlinearity.

Starting with \cite{Kurylev2014a,Kurylev_Lassas_Uhlmann_2018}, there have been many works studying inverse problems for nonlinear hyperbolic equations, see
\cite{Barreto2021,SaBUhlWan,Chen2019,Chen2020,Hoop2019,Hoop2019a,Uhlig2020,Feizmohammadi2019,Hintz_Uhlmann_Zhai_2022,Balehowsky2020,Lai2021,Lassas2017,Tzou2021,hu2025deconvolutional,Uhlmann2020,yi2024bounded,CLZ25,ES24,ES25,OZ25,UYZ26,CLZ2026,NOT25,SS24}.
For an overview of recent progress, see \cite{lassas2018inverse,Uhlmann2021}.
The inverse problem of recovering the metric from boundary light observation sets is studied in \cite{Hintz2017}.
The inverse problem of recovering the metric from a source-to-solution map with different sources and receivers is studied in \cite{feizmohammadi2021inverse}.
Inverse boundary value problems for recovering the metric or the nonlinearity are considered for semilinear or quasilinear wave equations in
\cite{Hoop2019,Uhlmann2019,Hintz_Uhlmann_Zhai_2022,hintz2022dirichlet,Uhlmann2021a,acosta2022nonlinear,UZ_acoustic,zhang2023nonlinear}.
Inverse scattering problems for recovering the metric or the nonlinearity are considered in
\cite{SaBUhlWan,hu2025deconvolutional,alexakis2024inverse,hintz2024inverse}.

Let $(M,g)$ be a smooth Lorentzian manifold of dimension $1+3$, possibly with boundary, whose metric $g$ has signature $(-,+,+,+)$.
Let $P \to M$ be a principal $U(1)$-bundle, and denote by $E \to M$ the associated complex line bundle.
The structure group $U(1)=\{z\in\mathbb{C} : |z|=1\}$ acts on $\mathbb{C}$ by complex multiplication, which endows $E$ with a natural Hermitian fiber metric $\langle\cdot,\cdot\rangle_E$ (in a local trivialization, $\langle z,w\rangle_E = z\,\overline{w}$ for $z,w\in E_x$, $x\in M$).
We assume that $P$ is equipped with a connection, and hence that $E$ carries a corresponding unitary (Hermitian) connection
\[
    \nabla^E \colon C^\infty(M;E) \to C^\infty(M; T^*M \otimes E).
\]
The associated (connection) wave, or Klein--Gordon, operator is defined by
\begin{equation}
    \label{eq_int_2}
    (\nabla^E)^* \nabla^E \in \mathrm{Diff}^2(M;E),
\end{equation}
where $(\nabla^E)^* \colon C^\infty(M; T^*M \otimes E) \to C^\infty(M;E)$ denotes the formal adjoint of $\nabla^E$ with respect to the{$L^2$-pairings} on $E$ and on $T^*M \otimes E$ induced by $g$ and the Hermitian structure.

In this paper, we assume that $P$ is trivial and fix a global trivialization $P \cong M \times U(1)$.
Correspondingly, we obtain a global trivialization $E \cong M \times \mathbb{C}$.
In this setting, the connection $\nabla^E$ takes the form
\begin{equation}
\label{eq_int_3}
    \nabla^E = \diff_{A_0} := \diff - \iota A_0,
\end{equation}
where $A_0 \in C^\infty(M; T^*M)$ is a real-valued $1$-form, $\diff \colon C^\infty(M) \to C^\infty(M; T^*M)$ is the de Rham differential, and $\iota^2=-1$.
If a mass term $m^2$ were included, one would obtain the massive Klein--Gordon operator $(\nabla^E)^* \nabla^E + m^2$.
%{Since such a term plays no role in our analysis, we take $m=0$ throughout.}
{A constant mass term \(m^2\) can be absorbed into the background scalar potential \(h_0\), see \eqref{eq_int_6} below, so we do not write it separately.}

We next introduce nonlinear perturbations of the Klein--Gordon operator
\[
\Box_{g,A_0} := (\diff - \iota A_0)^*(\diff - \iota A_0).
\]
To that end, let $\tilde A \colon M \times \mathbb{R} \to T^*M$ be such that the map
\[
\mathbb{R} \ni \tau \mapsto \tilde A(\cdot,\tau) \in C^\infty(M;T^*M)
\]
is $C^\infty$, and assume that for each $\tau \in \mathbb{R}$, $\tilde A(\cdot,\tau)$ is a real-valued $1$-form on $M$.
Moreover, we assume that $\tilde A(x,0)=0$, so that $\tilde A$ represents the nonlinear part of the magnetic potential and admits the Taylor expansion at $\tau=0$ given by 
\begin{equation}
    \label{eq_int_4_add}
    \tilde A(x,\tau) \sim \sum_{m=1}^\infty A_m(x)\,\tau^m, \qquad
    A_m(x):=\frac{1}{m!}\partial_\tau^m \tilde A(x,0),
\end{equation}
with coefficients $A_m\in C^\infty(M;T^*M)$ that are real-valued $1$-forms on $M$.
We define
\[
A(x,\tau):=A_0(x)+\tilde A(x,\tau),
\]
and for $u\in C^\infty(M;\mathbb{C})$ we use the shorthand notation
\[
\tilde A(x,u):=\tilde A(x,|u(x)|^2), \qquad
A(x,u):=A(x,|u(x)|^2),
\]
so that
\begin{equation}
    \label{eq_int_4}
    A(x,u)=A_0(x)+\tilde A(x,u).
\end{equation}

Similarly, let $\tilde h \colon M \times \mathbb{R} \to \mathbb{C}$ be smooth, and assume that $\tilde h(x,0)=0$.
Then $\tilde h$ represents the nonlinear part of the electric potential and admits the Taylor expansion at $\tau=0$ given by 
\begin{equation}
    \label{eq_int_6_add}
    \tilde h(x,\tau) \sim \sum_{m=1}^\infty h_m(x)\,\tau^m, \qquad
    h_m(x):=\frac{1}{m!}\partial_\tau^m \tilde h(x,0),
\end{equation}
with coefficients $h_m\in C^\infty(M;\mathbb{C})$.
Let $h_0\in C^\infty(M;\mathbb{C})$ and define
\[
h(x,\tau):=h_0(x)+\tilde h(x,\tau).
\]
Again for $u\in C^\infty(M;\mathbb{C})$ we use the shorthand notation
\[
\tilde h(x,u):=\tilde h(x,|u(x)|^2), \qquad
h(x,u):=h(x,|u(x)|^2),
\]
so that
\begin{equation}
    \label{eq_int_6}
    h(x,u)=h_0(x)+\tilde h(x,u).
\end{equation}
We refer to $\tilde A$ and $\tilde h$ as the \emph{nonlinear magnetic} and \emph{electric potentials}, respectively, while
$A_0$ and $h_0$ denote the corresponding \emph{background (linear) magnetic} and \emph{electric potentials}.

In this paper we consider the nonlinear Klein--Gordon equation with electromagnetic interaction given by
\begin{equation}
    \label{eq_int_7}
    (\Box_{g,A(\cdot,u)} + h(\cdot,u))\,u
    = \diff_{A(\cdot,u)}^* \diff_{A(\cdot,u)} u + h(\cdot,u)\,u,
\end{equation}
where $\diff_{A(\cdot,u)}$ is defined in~\eqref{eq_int_3} 
{with $A$ and $h$ defined as above}.
We now proceed to introduce the inverse problems for the nonlinear operators~\eqref{eq_int_7} that are the focus of this paper, and state our main results.
We begin with the case of a Lorentzian manifold $(M,g)$ without boundary.
{Throughout, we assume that $(M,g)$ is a smooth, connected, oriented, globally hyperbolic Lorentzian manifold of dimension $1+3$, for definitions see \cite[Definition 3.1]{Beem2017} and \cite[Definition 3.15]{Beem2017}.}
{By the smooth splitting theorem, for example, see \cite{Bernal_Sanchez_2005}, every globally hyperbolic Lorentzian manifold is diffeomorphic to a product manifold $\mathbb{R}\times X$,
where each slice $\{t\}\times X$ is a smooth spacelike Cauchy hypersurface.
We henceforth identify $M$ with $\mathbb{R}\times X$ and use local coordinates $x=(t,x')$ for the splitting such that the metric takes the form
\begin{equation}\label{def_g_product}
g = -\beta(t,x')\,dt^2 + \kappa(t,x'),
\end{equation}
where $\beta \colon \mathbb{R}\times X \to (0,\infty)$ is smooth and $\kappa(t,\cdot)$ is a smooth one-parameter family of Riemannian metrics on $X$.
%For simplicity, we furthermore assume in this work that \(X\) is compact. This assumption is used only in the local well-posedness of the nonlinear problem for convenience. The inverse
% problem itself is local in nature and does not require compactness of \(X\).} 
%Indeed, in the noncompact case one may use an exhaustion of \(X\)
%by relatively compact domains and apply the finite speed of propagation.}
For simplicity, we further assume in this work that \(X\) is compact. This assumption is used only for convenience in the local well-posedness theory for the nonlinear problem.}

We recall some standard notions of causality (see, e.g., \cite{Neill1983}).  For $p, q \in M$, we write $p \ll q$ if $p \neq q$ and there exists a future-pointing timelike curve from $p$ to $q$;
we write $p < q$ if $p \neq q$ and there exists a future-pointing causal curve from $p$ to $q$;
and we write $p \le q$ if $p = q$ or $p < q$.
The chronological future and past of a point $p \in M$ are defined by
\[
    I^+(p) = \{ q \in M : p \ll q \}, \qquad
    I^-(p) = \{ q \in M : q \ll p \},
\]
respectively. The sets $I^\pm(p)$ are always open.
The causal future and past of $p$ are defined by
\[
    J^+(p) = \{ q \in M : p \le q \}, \qquad
    J^-(p) = \{ q \in M : q \le p \},
\]
respectively.
For a subset $W \subseteq M$, the chronological and causal futures (pasts) are defined as
\[
    I^\pm(W) = \bigcup_{p \in W} I^\pm(p), \qquad
    J^\pm(W) = \bigcup_{p \in W} J^\pm(p),
\]
respectively.
Finally, we introduce the diamond set
\[
    I(p,q) = I^+(p) \cap I^-(q).
\]

\subsection{Formulation of the inverse problems and main results}
    Following \cite{Kurylev_Lassas_Uhlmann_2018},
    we let $\mu: [-1,1]\allowbreak \to M$ be a smooth future pointing time-like curve, and let $p_\pm = \mu(s_\pm)$, $-1 < s_- < s_+ <1$, be two points on $\mu$. Let $V\subset M$ be an open connected neighborhood of $\mu([s_-,s_+])$. One can regard $\mu(t)$ as the world line of an observer and $V$ as the observation set.
{After identifying $M$ with $\mathbb{R} \times X$, we can choose $T_1 < T_2$ such that
$
V \subset [T_1, T_2] \times X.
$
By shifting the time coordinate if necessary, we may assume without loss of
generality that
\[
V \subset [0,T] \times X, \quad \text{for some } T > 0.
\]}

In the first part of the paper,
    we consider the following nonlinear equation
    \begin{equation}
        \label{eq_source-problem}
        \begin{aligned}
            (\square_{g,A(x,u)} + h(x,u))  u &= f, & \  & \mbox{in } (0, T)\times X,\\
            u = \partial_t u &= 0, & \ &\mbox{for } t = 0,\\
        \end{aligned}
    \end{equation}
    with the source term $f \in \mathcal{H}^k(V,r)$, where for sufficiently small $r > 0$ and an integer $k \geq 4$, we define
    \begin{equation}\label{def_Hv}
        \mathcal{H}^k(V, r) = \{f \in C_0^k(V): \| f\|_{C^k({V})} \leq r\}.
    \end{equation}
    The local well-posedness of this source problem with small data is discussed in Appendix \ref{sec_well_source}.
    Roughly speaking, there exists small $r>0$ such that for every $f \in \mathcal{H}^k(V, r)$, the nonlinear equation (\ref{eq_source-problem}) has a unique solution $u \in E^k([0,T]\times X) \subseteq C^{k-3}([0,T]\times X)$,
    where the energy space $E^k([0,T]\times X)$ is defined in (\ref{def_Ek}).

Then we define the source-to-solution map
\[
L_{A, h}(f) = u|_V,
\]
where $u$ is the solution to \eqref{eq_source-problem} with the source $f \in \mathcal{H}^k(V, r)$ for small $r >0$ and an integer $k \geq 4$.

The inverse problem that we are interested in is whether the knowledge of the metric $g$, the observation set $V$,  and the source-to-solution map $L_{A,h}$, determine the nonlinear potentials $A$ and $h$ in the diamond set $I(p^-,p^+)$ uniquely.
Note that $I(p^-,p^+)$ is the set where waves can propagate from $\mu((s_-, s_+))$, interact at some point, and then return back to $\mu((s_-, s_+))$.

We prove that the Taylor coefficients of the nonlinear potentials $A$ and $h$ can be uniquely determined from the source-to-solution map $L_{A,h}$, provided that the background potentials $A_0$ and $h_0$ are known.
%%%%%%%%%%%%%%% assumption A %%%%%%%%%%%%%%%%%%%%
\iffalse
To state our result, we shall assume that the nonlinear potentials $A$ and $h$ satisfy the following assumption,

\begin{itemize}
\item[(A)]
For each $x \in I(p^-, p^+)$, there exists $m \ge 1$ such that $A_m(x) \neq 0$ or $h_m(x) \neq 0$.
\end{itemize}
This assumption ensures that the nonlinearity is nowhere flat in $I(p^-,p^+)$ and that nonlinear wave interactions are present at every point of the region.
Our first main result is as follows. 
\fi

\begin{thm}
    \label{thm_main_1}
    Let $(M,g)$ be a globally hyperbolic Lorentzian manifold of dimension $1+3$ {defined as above}. Let $\mu: [-1,1]\to M$ be a smooth future pointing time-like {curve}, and let $p_\pm = \mu(s_\pm)$, $-1 < s_- < s_+ <1$, be two points on $\mu$. Let $V\subset M$ be an open connected neighborhood of $\mu([s_-,s_+])$.
    Suppose $A^{(1)},A^{(2)}$ and $h^{(1)},h^{(2)}$ satisfy the assumptions \eqref{eq_int_4_add} - \eqref{eq_int_6}.
    %, and the nonvanishing assumption \emph{(A)}.
    Assume furthermore that   $A_0^{(1)}(x) = A_0^{(2)}(x)$ and $h_0^{(1)}(x) = h_0^{(2)}(x)$
    for $x \in I(p^-, p^+)$.
    If one has
    \[
    L_{A^{(1)}, h^{(1)}}(f) = L_{A^{(2)}, h^{(2)}}(f)
    \]
   for all $f$ in a small neighborhood of the zero function in $C_0^6(V)$, then
    \[
    A_m^{(1)}(x) = A_m^{(2)}(x), \quad h_m^{(1)}(x) = h_m^{(2)}(x),
    \]
    for all $ m \geq 1$ and $x \in I(p^-, p^+)$.
\end{thm}
This theorem shows that the nonlinear coefficients $A_m(x)$ and $h_m(x)$, $m \geq 1$, can be recovered from the knowledge of the source-to-solution map, provided the background magnetic potential $A_0$ and electric potential $h_0$ are known.
To prove this theorem, we first derive an asymptotic expansion of the solution $u$ with respect to small parameters, see Section \ref{sub_asymp}.
This allows us to consider the third-order linearization $\Uthree$ of the solution, see \eqref{def_uthree}, whose restriction to $V$ is determined by the source-to-solution map.
Note that $\Uthree$ is obtained by applying the causal inverse of the 
wave operator to products of solutions of linear wave equation $(\square_{g, A_0} + h_0) v = f$.
To extract information about $A_1$ and $h_1$, we construct distorted plane waves as linear solutions and analyze new singularities of $\Uthree$ using the calculus of conormal distributions, see Section \ref{sec_three}.
The nonlinear coefficients $A_1$ and $h_1$ are encoded in the principal symbol of these new singularities.
In particular, to simplify the analysis, we construct conormal sources that are singular near one fixed direction and smooth near the opposite direction.
Then, in Section \ref{subsec_A1h1}, we construct suitable null geodesics to recover $A_1$ and subsequently $h_1$ from the new singularities.

Next, to recover $A_m$ and $h_m$ for $m \geq 2$, we derive higher order asymptotic expansion in Section \ref{subsec_higherlin} and use the higher order linearization of the source-to-solution map.
Although one could use the interaction of three waves as above, we instead work with a four-wave interaction.
In both cases, the main difficulty to recover these higher order nonlinearities is the following:  the four distorted plane waves $v_j$, $j = 1,2,3,4$, that we consider here are conormal distributions with negative orders, and hence
their higher order product 
\[
v_1^mv_2v_3v_4, \quad \text{for } m \geq 2,
\]
is not necessarily more singular than
$v_1v_2v_3v_4$ in the microlocal region under consideration, for more details see Remark \ref{rem_product}.
Thus, the strongest new singularities alone do not allow one to obtain the nonlinear interaction of their most singular parts, and therefore do not directly determine the nonlinear coefficients.
To overcome this difficulty, we consider classical conormal distributions and their products as polyhomogeneous conormal distributions.
In Section \ref{sec_classical} we show that the strongest nonlinear interaction of classical conormal distributions can be detected by considering the component of the full symbol 
expansion of the higher-order product that is homogeneous of the desired degree. 
By analyzing this homogeneous term, we extract information about $A_m$ and 
$h_m$ for $m \geq 2$. For further details, see Section \ref{sec_higher_nonlinear}.

We remark that, {if $A_0$ is unknown, one can expect to first recover it up to gauge by adapting the argument of \cite{OZ25}, and then consider the recovery of these nonlinear coefficients modulo the corresponding gauge invariance.
In addition, if $h_0$ is unknown, one could still recover the nonlinear magnetic coefficients $A_m$, $m \geq 1$, without prior knowledge of $h_0$.}
Indeed, the recovery is achieved by  constructing distorted plane waves for the linear problem $(\square_{g, A_0} + h_0) v = f$ and by analyzing their nonlinear interaction.
Since $h_0$ is a lower-order term, it does not affect the recovery of $A_m$ when one only uses the leading-order singularities. 
For $A_1$, this is clear from the argument in \ref{subsec_A1h1}.
For $A_m$, $m \geq 2$, one can show from the $(2m+1)$th order linearization, see \eqref{eq_uNN}, that the homogeneous component of the desired degree comes from $\UN$ instead of $\mathcal{P}_N$, see \eqref{eq_u_higher}, since $\UN$ is microlocally more singular than $\mathcal{P}_N$.
{We will address the simultaneous recovery of the metric $g$, the background potential $A_0$ and $h_0$, and the nonlinear coefficients in future work.}

By continuity, the recovery of \(A_m\) and \(h_m\) in \(I(p^-,p^+)\) extends to the closed causal diamond \(J^+(p^-)\cap J^-(p^+)\). More generally, Theorem \ref{thm_main_1} can be applied to other timelike curve segments contained in \(V\), provided that the assumptions of the theorem hold in the corresponding chronological diamonds.

%%%%%%%%%%%%%
%\begin{remark}
%    Theorem \ref{thm_main_1} shows that $A_m(x), h_m(x)$ can be recovered for $m \geq 1$, even though $h_0$ is unknown. The recovery is based on constructing distorted plane waves for the linear problem $(\square_{g, A_0} + h_0) v = f$. We emphasize that $h_0$ does not affect the principal symbol and the sub-principal symbol of the operator $(\square_{g, A_0} + h_0)$.
%    Therefore, with the metric and background magnetic field known, the bicharacteristics are known and the analysis is not affected by $h_0(x)$.
%    {\color{brown}
%        Next, with the nonlinearity known, by using Gaussian beams, we might be able to recover $h_0(x)$ following the ideas in \cite{Feizmohammad_Oksanen_2022}.
%        Furthermore, we will investigate the recovery of $A_0(x)$ using Gaussian beams as well.
%       The construction of $A_0$ is more challenging.}
%\end{remark}
%%%%%%%%%%%%%

In the second part of this paper, we consider the recovery from boundary measurements.
Now let $(M,g)$ be a connected globally hyperbolic Lorentzian manifold of dimension $1+3$ with timelike boundary $\partial M$.
Suppose $g$ has the signature $(-, +, +, +)$.
{By the smooth splitting theorem of globally hyperbolic Lorentzian manifolds with timelike boundaries, see \cite{AFS21},
 $(M,g)$ is diffeomorphic to a product manifold $\mR\times X$, where each slice $\{t\} \times X$ is a smooth spacelike Cauchy hypersurface with boundary $\partial X$, 
equipped with the product metric in \eqref{def_g_product} in local coordinates $x = (t, x')$.}
In addition, we assume $\partial M$ is null-convex, i.e., for any lightlike vector $v \in T_p \partial M$, one has
{\begin{eqnarray}\label{def_nconvex}
    \textrm{I}\!\textrm{I}(v,v) = g (\nabla_{v} \nu, v) \geq 0,
\end{eqnarray}
where 
$\textrm{I}\!\textrm{I}$ is the second fundamental form and 
we denote by $\nu$ the outward-pointing unit normal vector field on $\partial M$, see \cite[Definition 1.1]{Hintz2017}.}
We consider the following boundary value problem
\begin{equation}\label{eq_bvp}
    \begin{aligned}
        (\square_{g,A(x,u)} + h(x,u))  u &= 0, & \  & \mbox{in } (0,T) \times X  ,\\
        u &= f, & \ &\mbox{on } [0,T] \times \partial X,\\
        u = \partial_t u &= 0, & \ &\mbox{for } t = 0,
    \end{aligned}
\end{equation}
    with the Dirichlet data $f \in \mathcal{H}^{k}(\pM, r)$, 
    {where for sufficiently small $r > 0$ and an integer $k \geq 4$, we define
    \begin{align}\label{def_H_partial}
        \mathcal{H}^k(\pM, r)  = \{f \in C^{k+1}([0, T] \times \partial X):\  \partial^j_t f(0, \cdot) =0, &\ j = 0, \ldots, k,\nonumber \\
        & \|f\|_{C^{k+1}([0, T] \times \partial X)} \leq r\}.
    \end{align}
    The local well-posedness of this boundary value problem with small data is established in Appendix \ref{sec_well_bvp}.
    Roughly speaking,
    there exists small $r>0$ such that for every $f \in \mathcal{H}^k(\pM, r)$, the nonlinear equation (\ref{eq_bvp}) has unique solution $u \in E^{k}([0,T]\times X) \subset  C^{k-3}([0,T]\times X)$.}

Then we define the Dirichlet-to-Neumann (DN) map
\[
\Lambda_{A, h}(f) = \langle \nu, (\diff - \iota A)u \rangle_g|_{\TpN},
\]
where $u$ is the solution to (\ref{eq_bvp}) with the Dirichlet data $f \in \mathcal{H}^k(\partial M, r)$  for small $r >0$ and an integer {$k \geq 4$}.

The inverse problem that we are interested in is whether the knowledge of the metric $g$ and the DN map $\Lambda_{A, h}$ determine the nonlinear potentials $A$ and $h$ in
the union
\begin{equation}\label{def_W}
    \mathbb{W} = \bigcup_{y^-, y^+ \in \TpN} I(y^-, y^+) \cap \intM,
\end{equation}
where we denote by $\intM$ the interior of $M$.
Our second result is as follows.
\begin{thm}
    \label{thm_main_2}
    Let $(M,g)$ be a connected globally hyperbolic Lorentzian manifold of dimension $1+3$ with timelike and null-convex boundary $\pM$ {defined as above}.
    Suppose $A^{(1)},A^{(2)}$ and $h^{(1)},h^{(2)}$ satisfy the assumptions \eqref{eq_int_4_add} - \eqref{eq_int_6}.
    %, and the nonvanishing assumption \emph{(A)}.
    Assume furthermore that $A_0^{(1)}(x) = A_0^{(2)}(x)$ and $h_0^{(1)}(x) = h_0^{(2)}(x)$ for $x \in \mathbb{W}$.
    If one has
    \[
    \Lambda_{A^{(1)}, h^{(1)}}(f) = \Lambda_{A^{(2)}, h^{(2)}}(f)
    \]
    for all $f$ in a small neighborhood of the zero function in $C^6_0([0,T] \times \partial X)$, then
    \[
    A_m^{(1)}(x) = A_m^{(2)}(x), \quad h_m^{(1)}(x) = h_m^{(2)}(x)
    \]
    for all $ m \geq 1$ and $x \in \mathbb{W}$.
%  {\teal
%    \[
%    A_m^{(1)}(x) = A_m^{(2)}(x), \quad \text{ for all $ m \geq 1$ and $x \in \mathbb{W}$}.
%    \]
%    Moreover, assuming $h_0^{(1)}(x) = h_0^{(2)}(x)$ in $\mathbb{W}$, one has
%    \[
%    \quad h_m^{(1)}(x) = h_m^{(2)}(x), \quad \text{ for all $ m \geq 1$ and $x \in \mathbb{W}$}.
%    \]}
\end{thm}

{We explain the additional ingredients needed in the boundary measurement setting briefly as below, for more details see Section \ref{sec_DN}. 
First, we extend \(M=\mathbb{R}\times X\) smoothly to a slightly larger boundaryless Lorentzian manifold \(\tM=\mathbb{R}\times \tN\).
Then we construct distorted plane waves from point sources in the exterior region \(V=(0,T)\times (\tN\setminus X)\), and use their restrictions on \(\partial M\) as Dirichlet data for the original problem. 
Before the first reflection at the boundary, the corresponding solutions in 
\(M\) agree microlocally with the restrictions of the exterior waves, so the same interaction analysis as in the source-to-solution setting applies in the interior. 
Next, we relate the new singularities generated by nonlinear interactions to the DN map. 
After an interaction singularity propagates to \(\partial M\), the solution splits microlocally into an incident wave and a reflected wave satisfying the Dirichlet condition. 
The normal derivatives of these two waves contribute to the same principal symbol, up to a nonvanishing factor, see \eqref{eq_U3neumann}. Hence the DN map determines the principal symbol of normal derivative of the incident interaction wave at the boundary, see \eqref{eq_LambdaU3}, and therefore determines the same interior principal symbols used in the source-to-solution argument. With this replacement, the recovery of \(A_1,h_1\) from the third-order linearization and the inductive recovery of \(A_N,h_N\), for \(N\geq 2\), from the \((2N+1)\)-th order linearizations proceed as in the boundaryless case.}

\subsection{Organization of the paper}
The structure of the paper is as follows.
Section \ref{sec_intro} introduces the problem and states the main results.
It begins with an overview of the mains theorems, followed by a discussion of related work in the literature.
Section \ref{sec_Lf} is dedicated to the proof of Theorem \ref{thm_main_1}, beginning with background on Lorentzian geometry and Lagrangian distributions.
In particular, we consider classical conormal distributions, as a special type of polyhomogeneous conormal distributions, and develop the calculus of their products.
Then we presents the asymptotic analysis for the multi-fold linearization.
Section \ref{sec_three} through \ref{sec_AN} contains the core analysis, including the construction of distorted plane waves, analysis of nonlinear wave interactions, and recovery of the nonlinear coefficients.
Section \ref{sec_DN} discusses the inverse boundary value problem using the DN map, emphasizing how boundary measurements can be used to reconstruct the interior coefficients.
Section \ref{sec_well} discusses the direct problem, explaining both the source problem and the boundary value problem.

\subsection*{Acknowledgments}
The authors gratefully acknowledge the contributions of a collaborator to an earlier version of this manuscript. 
The research of GU and YZ was partly supported by NSF.

\section{Preliminaries}
\label{sec_Lf}

\subsection{Nonlinear Klein--Gordon operator with electromagnetic interaction}

In this subsection, we rewrite the nonlinear Klein--Gordon operator with electromagnetic interaction, given in \eqref{eq_int_7}, in a more convenient form. This operator will be the main object of study in the present paper. Let $(M,g)$ be a Lorentzian manifold of dimension $1+3$, possibly with boundary, whose metric $g$ has signature $(-,+,+,+)$. Throughout, we work in a fixed global trivialization $E \cong M \times \mathbb{C}$, so that the connection on $E$ takes the form
\[
\diff_A = \diff - \iota A : {C^\infty(M; \mathbb{C}) \to C^\infty(M; T^*M\otimes \mathbb{C})}, \qquad \iota^2 = -1,
\]
where $A \in C^\infty(M; T^*M)$ is a real-valued $1$-form. 
%%%%%%%%% change %%%%%%%%%
Recall the $L^2$-pairings between compactly supported functions and those between compactly supported one-forms on $M$, for more details see Appendix \ref{app_conventions}.
\iffalse
{For compactly supported} $u,v \in C^\infty(M)$, {the $L^2$-pairing on $M$} is defined by
\[
(u,v)_{L^2(M)} = \int_M u\,\overline{v}\,\mathrm{dV}_g,
\]
where $\mathrm{dV}_g$ denotes the Lorentzian volume density associated with the metric $g$.
In local coordinates $x = (x^0, x^1, x^2, x^3) = (t, x')$, it is given by  $\mathrm{dV}_g = |\det(g_{jk})|^{1/2}\,\mathrm{d}x^0 \mathrm{d}x^1 \mathrm{d}x^2 \mathrm{d}x^3$. 
Similarly, {for compactly supported} $\alpha, \beta \in C^\infty(M; T^*M)$, we define {the $L^2$ pairing by
\[
(\alpha,\beta)_{L^2(M;T^*M)} = \int_M \langle \alpha, \overline{\beta} \rangle_g\, \mathrm{dV}_g,
\]
where $\langle \cdot, \cdot \rangle_g$ denotes the $\mathbb{C}$-bilinear extension of the pointwise pairing on one-forms induced by the metric $g$.}
In local coordinates $x = (x^0, x^1, x^2, x^3) = (t, x')$, this pairing is given by
\[
\langle \alpha, \beta \rangle_g = \sum_{j,k=0}^3 g^{jk}\, \alpha_j\,{\beta_k},
\]
where the one-forms $\alpha$ and $\beta$ are written as $\alpha = \sum_{j=0}^3 \alpha_j\, \mathrm{d}x^j$ and $\beta = \sum_{j=0}^3 \beta_j\, \mathrm{d}x^j$, respectively, and $(g^{jk})$ is the inverse matrix of $(g_{jk})$.
\fi
%%%%%%%%% change %%%%%%%%%
Then the formal adjoint $\diff_A^*$ of $\diff_A$ with respect to {the $L^2$-pairings} defined above is the differential operator
\[
\diff_A^* : {C^\infty(M; T^*M\otimes \mathbb{C}) \to  C^\infty(M; \mathbb{C})},
\]
characterized by the relation
\[
(\diff_A u, v)_{L^2(M; T^*M)} = (u, \diff_A^* v)_{L^2(M)},
\]
for all $u \in C_0^\infty(M^{\mathrm{int}}; \mathbb{C})$ and $v \in C_0^\infty(M^{\mathrm{int}}; T^*M)$, if $M$ has a boundary,
and for all $u \in C_0^\infty(M)$ and $v \in C_0^\infty(M; T^*M)$ otherwise.
Here $M^{\mathrm{int}} = M \setminus \partial M$ denotes the interior of $M$.

Hence, we have
\begin{equation}
    \label{eq_formula_d_adj_A}
    \diff^*_{A} = \diff^* + \iota\,\langle A, \cdot \rangle_g.
\end{equation}
In local coordinates $x = (x^0, x^1, x^2, x^3) = (t, x')$, we also have
\[
\diff^*\alpha
   = -\sum_{j,k=0}^3 |\det(g_{jk})|^{-\frac{1}{2}} \partial_{x^j}\big(|\det(g_{jk})|^{\frac{1}{2}} g^{jk} \alpha_k\big),
\]
where $\alpha$ is a $1$-form as above.
In particular, for any $1$-form $A \in C^\infty(M; T^*M)$ and any function $v \in C^\infty(M)$, we have
\begin{equation}
    \label{eq_formula_d}
    \diff^*(A v) = (\diff^*A)\,v - \langle A, \diff v \rangle_g.
\end{equation}

We denote by
\[
\Box_g := \diff^* \diff
\]
the (scalar) wave operator associated with the Lorentzian metric~$g$.
In local coordinates, the operator $\Box_g$ takes the form
\[
\Box_g u = -\sum_{j,k=0}^3 |\det(g_{jk})|^{-\frac{1}{2}}\, \partial_{x^j}\!\left(|\det(g_{jk})|^{\frac{1}{2}} g^{jk} \partial_{x^k} u\right).
\]

Using \eqref{eq_formula_d_adj_A} and \eqref{eq_formula_d}, we obtain that the nonlinear operator appearing in \eqref{eq_int_7} can be written as
\begin{equation}
    \label{eq_sq_old}
    \begin{aligned}
        &(\Box_{g,A(\cdot,u)}+ h(\cdot,u))  u \\
        =&\Box_{g}u - \iota \diff^*(A(\cdot, u)u) + \iota\langle A(\cdot, u), \diff u\rangle_g+\langle A(\cdot, u), A(\cdot, u)\rangle_g u+h(\cdot, u)u\\
        =&\Box_{g}u- \iota \diff^*(A(\cdot, u))u + 2\iota\langle A(\cdot, u), \diff u\rangle_g+\langle A(\cdot, u), A(\cdot, u)\rangle_g u+h(\cdot, u)u.
    \end{aligned}
\end{equation}
{Here $\diff^*(A(\cdot, u))$ means $\diff^*$ applied to the one-form $x \mapsto A(x, u(x))$.}
Letting
\begin{equation}\label{def_box0}
\Box_{g,A_0}:=\diff^*_{A_0}\diff_{A_0},
\qquad
\Box_{g, A_0, h_0}:=\Box_{g,A_0}+h_0,
\end{equation}
and using \eqref{eq_int_4} and \eqref{eq_int_6}, we rewrite \eqref{eq_sq_old} as
\begin{equation}
    \label{eq_sq}
    \begin{aligned}
        (\Box_{g,A(\cdot,u)} + h(\cdot,u))\,u
        &= \Box_{g, A_0, h_0}\,u
           - \iota \diff^*(\tilde A(\cdot, u))\,u
           + 2\iota\,\langle \tilde A(\cdot, u), \diff u\rangle_g \\
        & + \langle \tilde A(\cdot, u), \tilde A(\cdot, u)\rangle_g\,u
           + 2\langle A_0(\cdot), \tilde A(\cdot, u)\rangle_g\,u
           + \tilde h(\cdot, u)\,u.
    \end{aligned}
\end{equation}

%\begin{Dquote}
%    \textcolor{red}{Move to a better place}
%\end{Dquote}

%%%%%%% change %%%%%%%
\iffalse
Throughout the paper, we use the following convention for the Fourier transform on $\mathbb{R}^n$.
For {$u \in \mathcal{S}(\mathbb{R}^n)$}, we define
\[
\mathscr{F}u(\xi)=\widehat u(\xi):=\int_{\mathbb{R}^n} e^{-\iota x\cdot \xi}\,u(x)\,dx,
\qquad \xi\in\mathbb{R}^n,
\]
and the inversion formula
\[
u(x)=(2\pi)^{-n}\int_{\mathbb{R}^n} e^{\iota x\cdot \xi}\,\widehat u(\xi)\,d\xi,
\qquad x\in\mathbb{R}^n.
\]
The Fourier transform extends to $L^2(\mathbb{R}^n)$ by density and Plancherel, and to tempered distributions $\mathcal{S}'(\mathbb{R}^n)$ by duality.
\fi
%%%%%%% change %%%%%%%

\subsection{Lorentzian geometry}

Throughout this section, let $(M,g)$ denote a  globally hyperbolic Lorentzian manifold of dimension $n$
%\textcolor{red}{$n\ge 4$},
without boundary, with signature $(-, +, \ldots, +)$.
We recall some notation and basic facts from Lorentzian geometry, following~\cite{Kurylev_Lassas_Uhlmann_2018},
which will be used in the proof of Theorem~\ref{thm_main_1}.

Let $p \in M$. For a covector $\eta \in T_p^*M$, the corresponding vector is denoted by $\eta^\sharp$ and is given by
$\eta^\sharp =  g^{jk}\eta_j\,\partial_{x^k} \in T_p M$.
For a vector $w \in T_p M$, the corresponding covector is denoted by $w^\flat$ and is given by
$w^\flat =  g_{jk}w^j\,\mathrm{d}x^k \in T_p^* M$.
Here and throughout the paper we use the Einstein summation convention over repeated upper and lower indices.
We denote by
\[
L_p M = \{\, w \in T_p M \setminus 0: g(w, w) = 0 \,\}
\]
the set of lightlike vectors at $p \in M$, and similarly by $L_p^* M$ the set of lightlike covectors.
We set
\[
L M = \bigcup_{p\in M} L_p M,
\qquad
L^* M = \bigcup_{p\in M} L_p^* M.
\]
The sets of future (respectively, past) lightlike vectors are denoted by $L_p^+ M$ (respectively, $L_p^- M$), and the corresponding sets of future (respectively, past) lightlike covectors are denoted by $L_p^{*,+} M$ (respectively, $L_p^{*,-} M$). 
We then define
\[
L^+ M = \bigcup_{p\in M} L_p^+ M,
\qquad
L^{*,+} M = \bigcup_{p\in M} L_p^{*,+} M,
\]
to be the bundles of future-pointing lightlike vectors and covectors, respectively.
Similarly, we define the bundles of past-pointing lightlike vectors $L^- M$ and covectors $L^{*,-} M$.

Let $x, y \in M$. If $x \leq y$, we define the \emph{time separation function} $\tau(x,y) \in [0, \infty)$ to be the supremum of the lengths
\[
L(\alpha) = \int_0^1 \sqrt{-g(\dot{\alpha}(s), \dot{\alpha}(s))}\,\mathrm{d}s
\]
of all piecewise smooth causal paths $\alpha: [0,1] \to M$ from $x$ to $y$.
Otherwise, we set $\tau(x,y) = 0$.
The function $\tau(x,y)$ satisfies the reverse triangle inequality
\[
\tau(x,y) + \tau(y,z) \leq \tau(x,z), \qquad \text{for } x \leq y \leq z.
\]

For $(x,v) \in L^+ M$, recall the \emph{cut locus function}
\[
\rho(x,v) = \sup \{\, s \in [0, \mathcal{T}(x,v)) : \tau(x, \gamma_{x,v}(s)) = 0 \,\},
\]
where $\gamma_{x,v}(s)$ is the unique null geodesic starting from $x$ in the direction $v$, and $\mathcal{T}(x,v) \in [0, +\infty]$ is supreme of the parameter value for which $\gamma_{x,v}(s) \in M$ is defined. The cut locus function for a past-pointing lightlike vector $(x,w) \in L^-M$
is defined analogously, with opposite time orientation, as
\[
\rho(x,w) = \sup \{\, s \in [0, \mathcal{T}(x,w)) : \tau(\gamma_{x,w}(s), x) = 0 \,\}.
\]
For convenience, we use the notation $\rho(x,\zeta)$ to denote $\rho(x,\zeta^\sharp)$
also when $\zeta \in L^{*,\pm}M$.
When $\rho(x,v) < \mathcal{T}(x,v)$, we use the notation $\gamma_{x,v}(\rho(x,v))$ to denote the first cut point of $x$ along the null geodesic  $\gamma_{x,v}$.
We refer to this point as the \emph{first null cut point} of $x$ in the direction $v$.
Since we are only concerned about null cut points, we will often simply call it the first cut point.

By~\cite[Theorem~9.15]{Beem2017},  the first null cut point $\gamma_{x,v}(\rho(x,v))$ is either the first conjugate point to $x$ along $\gamma_{x,v}$, or the first point on $\gamma_{x,v}$ at which there exists another distinct null geodesic  from $x$ to $\gamma_{x,v}(\rho(x,v))$.

Moreover, we recall the following lemmas about null cut points.  Here, a \emph{null pregeodesic} is a smooth null curve whose image is a null geodesic, possibly with a non-affine parameterization.

\begin{lem}[{\cite[Proposition~10.46]{Neill1983}}]\label{lm_shortcut}
If there is a future-directed causal curve from $q$ to $y$ that is not a null pregeodesic, then there exists a timelike curve from $q$ to $y$ arbitrarily close to this curve, and hence $q \ll y$ (equivalently, $\tau(q,y)>0$).
\end{lem}

\begin{lem}[{\cite[Lemma~9.13]{Beem2017}}]\label{lm_cutunique}
In a causal spacetime, if there are two future-directed null geodesic segments from $q$ to $y$, then $y$ lies on or after the null cut point of $q$ along each of the two segments.
\end{lem}
In other words, if $y$ lies before the first null cut point along a null geodesic segment from $q$ to $y$, then this null geodesic segment is the unique null pregeodesic from $q$ to $y$.

\subsection{Lagrangian distributions}
In this section, let $(M,g)$ be a smooth Lorentzian manifold of dimension $n$
%\textcolor{red}{$n\ge 4$},
without boundary.
We review the theory of Lagrangian distributions following \cite{Hormander_book_IV, hormander1971fourier, Duistermaat2010}.

Let $\mathcal{D}'(M)$ denote the space of scalar distributions on $M$; see~\cite[Definition~6.3.3]{Hormander_book_I}.  It is important to note that with our convention, $\mathcal{D}'(M)$ is not defined as the space of continuous linear functionals on $C_0^\infty(M)$.
The dual space $(C_0^\infty(M))'$ instead corresponds to \emph{density-valued distributions}, that is, elements of $\mathcal{D}'(M;\Omega_M)$,
where $\Omega_M$ denotes the \emph{density bundle} of $M$.  For convenience, we work with the set of \emph{half-density–valued distributions}, denoted by $\mathcal{D}'(M;\Omega_M^{1/2})$,  which is the continuous dual of $C_0^\infty(M;\Omega_M^{1/2})$.

Now let $\Lambda$ be a smooth, closed, conic Lagrangian submanifold of $T^*M \setminus 0$, where $0$ denotes the zero section, and let $\mu\in \R$.
We denote by $\mathcal{I}^\mu(M,\Lambda)$ the set of Lagrangian distributions on $M$ associated with $\Lambda$ of order $\mu$; see \cite[Definition 25.1.1]{Hormander_book_IV}.
When no confusion can arise, we omit the subscript $M$ and simply write $\mathcal{I}^\mu(\Lambda)$.
In local coordinates, a Lagrangian distribution $v$ can be written as an oscillatory integral
\[
v(x) = (2\pi)^{-(n+2N)/4} \int e^{\iota \phi(x, \theta)} a(x, \theta)\, \diff\theta,
\]
where  $\phi(x,\theta) \in C^\infty(\mathbb{R}^n \times \mathbb{R}^N)$ for $N\in \N$ is a real-valued nondegenerate phase function locally parameterizing $\Lambda$ and $a \in S^{\mu + (n-2N)/4}(\mathbb{R}^n; \mathbb{R}^N)$ is the amplitude of order $\mu + (n-2N)/4$; see \cite[Prop.~25.1.5]{Hormander_book_IV}.

%%%%%%%%%%%%
%\textcolor{red}{Here and in what follows, for $\mu \in \mathbb{R}$, we denote by  $S^{\mu}(\mathbb{R}^n; \mathbb{R}^N)$ the space of all functions
%$a \in C^{\infty}(\mathbb{R}^n_x \times \mathbb{R}^N_\xi)$ such that for every pair of multi-indices $\alpha, \beta$ there exists a constant  $C_{\alpha\beta} > 0$ with
%\[
%|\partial_x^\alpha \partial_\xi^\beta a(x,\xi)|
%\le C_{\alpha\beta}\,\langle \xi \rangle^{\mu - |\beta|},
%\qquad
%(x,\xi) \in \mathbb{R}^n \times \mathbb{R}^N,
%\]
%where $\langle\xi\rangle = (1 + |\xi|^2)^{1/2}$; see \cite[Definition 18.1.1]{Hormander_book_III}.}
%%%%%%%%%

Here and throughout this work, for $m \in \mathbb{R}$, we use the symbol class $S^{m}(\mathbb{R}^{n-k};\mathbb{R}^{k})$, which consists of all functions $a \in C^\infty(\mathbb{R}^{n-k}\times \mathbb{R}^k)$ such that for every compact set $K \subset \mathbb{R}^{n-k}$ and every pair of multi-indices $\alpha,\beta$, there exists a constant $C_{\alpha,\beta,K} > 0$ such that
\begin{equation}
\label{eq_symbol_bounds}
\bigl|D_{x''}^{\alpha} D_{\xi'}^{\beta} a(x'',\xi')\bigr|
\le C_{\alpha,\beta,K}\,(1+|\xi'|)^{\,m-|\beta|}
\qquad \text{for all } x'' \in K,\ \xi' \in \mathbb{R}^k,
\end{equation}
see \cite[Definition~1.1.1]{hormander1971fourier}.

Following \cite{hormander1971fourier, FIO2}, the principal symbol of a Lagrangian distribution is invariantly defined as a half-density on the corresponding Lagrangian submanifold.
To define the principal symbol, we consider $\mathcal{I}^\mu(M, \Lambda; \Omega^{1/2})$,
the space of half-density valued Lagrangian distributions. Given a strictly positive smooth half-density $\omega$ on $M$, the map
\[
v \mapsto v\,\omega
\]
identifies scalar distributions with half-density valued distributions.
In particular, we may choose the smooth positive half-density $|g|^{1/4}$, where
\[
|g|^{1/4} = |\det(g_{jk}(x))|^{1/4}\,|dx|^{1/2},
\]
with $x$ denoting local coordinates on $M$.

The following discussion follows \cite[Section 2]{Yuchao}; see also \cite[Appendix A]{Chen2019} for the framework of half-density-valued distributions.
For $v \in \mathcal{I}^\mu(M,\Lambda)$, we can convert it to a half-density valued distribution by setting
\[
\sfv = v\,|g|^{1/4}.
\]
In local coordinates, we have
\[
\sfv= \Big( (2\pi)^{-(n+2N)/4} \int e^{\iota\phi(x, \theta)} |\det(g_{jk}(x))|^{1/4} a(x, \theta)\, d\theta \Big) |dx|^{1/2}.
\]
For convenience, we may omit the $(2\pi)$-factor in what follows.

Now let $C_\phi = \{(x, \theta)\in U \times (\mR^N \setminus 0): \partial_\theta \phi(x, \theta) = 0\}$ be the critical (or characteristic) manifold and let $\lambda = (\lambda_1, \ldots, \lambda_n)$ be its local coordinates, which extends smoothly to a small neighborhood.
Let $F$ be the local diffeomorphism onto its image defined by
\[
F : C_\phi \to \Lambda, \quad \text{ with } F(x, \theta) = (x, \partial_x \phi(x, \theta)).
\]
Let $L$ denote the Maslov bundle on $\Lambda$.
If we denote $(x, \partial_x \phi) \in \Lambda$ by $(x, \xi)$, then the principal symbol of the half-density $\sfv$ is given by
\[
\begin{aligned}
\sigmp(\sfv)(x, \xi)
= (2\pi)^{-(n+2N)/4} (F^{-1})^* &\Big(
e^{\iota\pi N_\phi/4}\, |\det(g_{jk}(x))|^{1/4} a(x, \theta) \\
&\hspace{4em}
\times \Big|\frac{D(\lambda, \partial_\theta \phi)}{D(x, \theta)}\Big|^{-1/2}
|\diff\lambda|^{1/2}
\Big),
\end{aligned}
\]
where $a$ is understood modulo $S^{\mu + (n-2N)/4-1}(\mathbb{R}^n; \mathbb{R}^N)$. 
Here ${D(\lambda, \partial_\theta \phi)}/{D(x,\theta)}$ denotes the Jacobian determinant of the change of variables $(x,\theta) \mapsto (\lambda, \partial_\theta \phi)$,
where recall $\lambda$ are local coordinates on $C_\phi$.
The integer $N_\phi$ is given by the signature of the Hessian of the phase function $\phi$ with respect to its all variables $(x, \theta)$, at the critical manifold.
%This factor ensures that the symbol transforms as a half-density on~$\Lambda$.

We emphasize that $\sigmp(\sfv)$ is invariantly defined on $\Lambda$ with values in
$\Omega_\Lambda^{1/2} \otimes L$,
i.e., its definition is independent of the choice of local coordinates and of the non-degenerate phase function parameterizing $\Lambda$; see \cite[Section 25.1]{Hormander_book_IV}.
Moreover, if $a \in S^{\mu + (n-2N)/4}(\mathbb{R}^n; \mathbb{R}^N)$, then
\[
\sigmp(\sfv) \in S^{\mu + n/4}(\Lambda; \Omega_\Lambda^{1/2} \otimes L)
\]
is invariantly defined up to terms of lower order.

For convenience, for $v$ itself, we introduce the following notation:
\begin{align}\label{def_psv}
    \sigmp(v)(x, \xi)
    ={(2\pi)^{-(n+2N)/4}}(F^{-1})^*
    \Big(
        e^{i\pi N_\phi/4}\,
        a(x, \theta)
        \Big|\frac{D(\lambda, \partial_\theta\phi)}{D(x,\theta)}\Big|^{-1/2}
        |\diff\lambda|^{1/2}
    \Big),
\end{align}
and we shall abuse the notation to call this coordinate-dependent object the principal symbol of $v$, when no confusion can arise.
We emphasize that $ \sigmp(v)$ is not invariantly defined, but it can be identified with the invariantly defined principal symbol $\sigmp(\sfv)$ of the corresponding half-density $\sfv = v\,|g|^{1/4}$ via
\[
\sigmp(v) |\det(g_{jk}(x))|^{1/4}= \sigmp(\sfv),
\]
see also \cite[Section~2]{Yuchao} for more details.

Moreover, one has $\Ical^{\mu}(M, \Lambda) \subset H^s_{loc}(M)$ if and only if $\mu + n/4 + s < 0$, see \cite[Theorem 5.4.1]{FIO2}.
%Here we assume $\mu$ is fixed and negative enough such that $f_j \in \mathcal{I}^{\mu +\frac{3}{2}} (\Sigma_j) \subseteq C_0^4(M)$, for example, see \cite[Proposition 25.1.3]{Hormander_book_IV}.}
%\textcolor{blue}{Note that $v_j \in \mathcal{I}^{\mu }(\Lambda_j)$ away from the set $\{x_j\}$ for $j = 1, \ldots, J$}.
If $\Lambda$ is the conormal bundle of a submanifold $K \subset M$, i.e. $\Lambda = N^*K$, then such distributions are also called \emph{conormal distributions}. For more details on classical conormal distributions, see Section~\ref{sec_classical}.

The space of distributions on $M$ associated with two cleanly intersecting conic Lagrangian manifolds
$\Lambda_0, \Lambda_1 \subset T^*M \setminus 0$ is denoted by $\mathcal{I}^{p,l}(\Lambda_0, \Lambda_1)$,
for some $p, l \in \mathbb{R}$,
which was introduced in \cite{Melrose_Uhlmann_1979}.
Here by clean intersection, we mean
\[
T_\lambda \Lambda_0 \cap T_\lambda \Lambda_1 = T_\lambda(\Lambda_0 \cap \Lambda_1)
\]
for any $\lambda \in \Lambda_0 \cap \Lambda_1$, see \cite[Definition C.3.2]{Hormander_book_III}.
If $u \in \mathcal{I}^{p,l}(\Lambda_0, \Lambda_1)$, then one has $\mathrm{WF}(u) \subset \Lambda_0 \cup \Lambda_1$, and microlocally away from the intersection $\Lambda_0 \cap \Lambda_1$, we have
\[
u \in \mathcal{I}^{p+l}(M, \Lambda_0 \setminus \Lambda_1),
\qquad
u \in \mathcal{I}^{p}(M, \Lambda_1 \setminus \Lambda_0),
\]
for more details see \cite{de_Hoop_Uhlmann_Vasy_2015}.
The principal symbols of $u$ on $\Lambda_0 \setminus \Lambda_1$ and $\Lambda_1 \setminus \Lambda_0$ can be defined accordingly, and extend
to paired symbols satisfying compatibility conditions along $\Lambda_0 \cap \Lambda_1$; see \cite[Section 4]{Melrose_Uhlmann_1979} and also \cite[Appendix A]{Chen2019}.

For a more detailed introduction to Lagrangian and paired Lagrangian distributions,
see \cite[Section~3.2]{Kurylev_Lassas_Uhlmann_2018}, \cite[Appendix A]{Chen2019}, and  \cite[Section~2.2]{Lassas_Uhlmann_Wang_2018}.
The main references are \cite{Hormander_book_III, Hormander_book_IV} for conormal and Lagrangian distributions,
and \cite{de_Hoop_Uhlmann_Vasy_2015, Greenleaf_Uhlmann_1990, Greenleaf_Uhlmann_1993, Melrose_Uhlmann_1979}
for paired Lagrangian distributions.

% \textcolor{red}{Should we define "paired Lagrangian distributions"?}

\subsection{The causal inverse}\label{subsec_causal}
%\textcolor{red}{Throughout, we use the Einstein summation convention over repeated upper and lower indices.}
In this section, let $(M,g)$ be a smooth, connected, globally hyperbolic Lorentzian manifold of dimension {\blue $n \ge 2$}
without boundary.
Recall $A_0 \in C^\infty(M; T^*M)$ is a real-valued 1-form and $h_0 \in C^\infty(M; \mathbb{C})$.
We consider the linear wave equation
\begin{align}\label{eq_linear}
    \Box_{g,A_0,h_0} v &= f, \quad \text{in } M,\\
    v &= 0, \quad \text{on } M \setminus J^+(\supp(f)), \nonumber
\end{align}
where $f \in \mathcal{E}'(M)$ is compactly supported in $t > 0$ for {some fixed global time function $t$}.
Here the associated wave operator $\Box_{g,A_0,h_0}$, defined in \eqref{def_box0},  is normally hyperbolic (see \cite[Section~1.5]{Bar_Ginoux_Pfaffle_book_2007}).
According to \cite[Theorem~3.3.1]{Bar_Ginoux_Pfaffle_book_2007},
it admits a unique causal inverse, denoted collectively by $\Box_{g,A_0,h_0}^{-1}$.
Then by \cite[Proposition~6.6]{Melrose_Uhlmann_1979}, one can microlocally
construct a parametrix $\Qg$, which is the solution operator to the wave equation above
in the microlocal sense.  It follows that $\Qg$ agrees with the causal inverse  $\Box_{g,A_0,h_0}^{-1}$ modulo a smoothing operator.
If we denote by $K_{g,A_0,h_0}(x,\tilde{x})$ the Schwartz kernel of $\Qg$, then it is a paired Lagrangian distribution
\[
K_{g,A_0,h_0} \in \mathcal{I}^{-\frac{3}{2}, -\frac{1}{2}}
(N^*\mathrm{Diag}, \Lambda^g),
\]
where $\mathrm{Diag}$ denotes the diagonal in $M \times M$,  $N^*\mathrm{Diag}$ its conormal bundle,  and $\Lambda^g$ the flowout of $N^*\mathrm{Diag} \cap \mathrm{Char}(\Box_{g,A_0,h_0})$ under the Hamilton vector field (see~\eqref{eq_Hp} below).
Recall the characteristic set of $\Box_{g,A_0,h_0}$ is given by
\[
\mathrm{Char}(\Box_{g,A_0,h_0})
= \{ (x,\xi) \in T^*M \setminus 0:  g^{jk}\xi_j\xi_k = 0 \},
\]
which is the light cone in $T^*M \setminus 0$ associated with the metric $g$.

Thus, we have the following proposition according to \cite[Proposition 2.1]{Greenleaf_Uhlmann_1993}, see also \cite[Proposition 2.1]{Lassas_Uhlmann_Wang_2018}.
\begin{prop}
    \label{pp_Qah}
    Let $\Lambda_0$ be a conic Lagrangian submanifold in $T^*M \setminus 0$ intersecting $\mathrm{Char}(\Box_{g,A_0,h_0})$ transversally. Suppose that each bicharacteristic of $\Box_{g,A_0,h_0}$ intersects $\Lambda_0$ at most once.
    Then for $\mu\in \R$, we have
    \[
    \Qg: \mathcal{I}^\mu(M, \Lambda_0) \rightarrow \mathcal{I}^{\mu-\frac{3}{2},-\frac{1}{2}}(\Lambda_0, \Lambda_1),
    \]
    where $\Lambda_1$ is the forward flowout of $\Lambda_0 \cap \mathrm{Char}(P)$ under the Hamilton vector field.
\end{prop}

%%%%%%%%%%%%%%%%%
%%%%%%%%%%%%%%%%%
%{\teal Later we move the following to classical conormal distributions to explain that $\Qg$ maps a classical conormal distribution $f$ to a paired Lagrangian distribution $v$, which is a classical conormal distribution on the flowout before cut points.}
Alternatively, one can construct microlocally the solution $v$ to the linear problem \eqref{eq_linear} using \cite{FIO2} and \cite[Proposition~6.6]{Melrose_Uhlmann_1979};
see also \cite[Theorem~3]{Chen2019}. For completeness, we briefly recall the construction following \cite[Theorem~3 and Appendix~A]{Chen2019}.
To work on half-densities, we pass from functions to half-densities by the standard identification
$\sfv = |g|^{1/4} v$, and consider the corresponding operator
\[
P \sfv \coloneqq |g|^{1/4}\,\Box_{g,A_0,h_0}\big(|g|^{-1/4}\sfv\big)
\]
acting on half-densities. Then
\[
 p(x, \xi) \coloneqq \sigmp(P)(x, \xi) =g^{ij}(x)\,\xi_i \xi_j, \qquad \subsymb(P)(x, \xi) = - 2\,\iota\, g^{ij}(x)\,A_{0,i}(x)\,\xi_j.
\]
Note that $p(x,\xi)$ coincides with the principal symbol of $\Box_{g,A_0,h_0}$.
Hence,
\[
\mathrm{Char}(P)=\{(x,\xi)\in T^*M\setminus 0:\,p(x,\xi)=0\}
\]
is the light cone in $T^*M \setminus 0$.
The Hamilton vector field of $p$ is
\begin{equation}\label{eq_Hp}
H_p = (\partial_{\xi_j} p)\partial_{x^j} - (\partial_{x^j} p)\partial_{\xi_j}
= 2\,g^{j k} \xi_k\partial_{x^j}
- \partial_{x^j} g^{k l}\xi_k \xi_l\partial_{\xi_j}.
\end{equation}

Let $\Theta_s : T^*M\setminus 0 \to T^*M\setminus 0$ denote the Hamiltonian flow of $p$,
defined on its maximal interval of existence. The integral curves of $H_p$ in $\mathrm{Char}(P)$ are the null bicharacteristics,  and their projections to $M$ are null geodesics.
Thus, $\Theta_s(x,\xi)$ represents the null bicharacteristic of $P$  passing through $(x,\xi) \in L^*M$ at $s = 0$, where $s$ denotes the parameter along the bicharacteristic.

%\textcolor{red}{If $(y,\eta)=\Theta_s(x,\xi)$ with $y>x$, we choose the parameterization so that increasing $s$ corresponds to motion toward the future. Then the curve $s\mapsto\Theta_s(x,\xi)$ is future-directed for $s>0$. We call this the forward null bicharacteristic and denote it by $\Theta_s^{+}(x,\xi)$
%(so $(y,\eta)=\Theta_s^{+}(x,\xi)$ for $s>0$). For more details, see \cite[Section~2.3]{Yuchao}.}
%%%%%%%%%%%%%%%%%%
%Then a covector $(y, \eta) = \Theta_s(x,\xi)$ if and only if there is a null geodesic $\gamma_{x,\xi}$ such that
%\[
%(y, \eta) = (\gamma_{x_0, \xi^0}(s), \frac{1}{2}(\dot{\gamma}_{x_0, \xi^0}(s))^\flat),
%\]
%where $\gamma_{x,\xi}$ is the unique null geodesic starting from $x$ in the direction of $2 \xi^\sharp$.
%%%%%%%%%%%%%%%%%%%
Along the integral curve $\Theta_s({x, \xi})$, the base point may move to the causal future of $x$, either as the parameter $s$ increases or decreases, depending on whether $\xi$ is future-pointing or past-pointing.
Recall that we say a covector is future-pointing if its metric dual is future-pointing.
Whenever the parameter is chosen so that $(y, \eta) = \Theta_s({x, \xi})$ lies in the causal future of $x$, we shall call it a forward null bicharacteristic, denoted by $(y, \eta) = \Theta_s^+({x, \xi})$. 
{More explicitly, if we write $\Theta_\varsigma(x,\xi) = (x(\varsigma),\xi(\varsigma))$, with initial data  $x(0)=x$ and $\xi(0)=\xi$, then \((x(\varsigma),\xi(\varsigma))\) solves the Hamiltonian system
\[
\frac{\diff x^j}{\diff \varsigma}
= 2g^{jk}\xi_k(s), \qquad
\frac{\diff \xi_j}{\diff \varsigma}
= -\partial_{x^j} g^{kl}\xi_k(\varsigma)\xi_l(\varsigma).
\]
These equations imply that the base projection $x(\varsigma)$ is a null geodesic. 
In particular, when $\xi$ is future-pointing, one has $(y, \eta) = \Theta_s^+({x, \xi})$ exactly when $s > 0$.}
See also the analyssi in \cite[Section 2.3]{Yuchao}.

Let $\Lambda_0$ be a smooth closed conic Lagrangian submanifold of $T^*M \setminus 0$ and $f \in \Ical^\mu(M,\Lambda_0)$ for some $\mu\in \mR$.
Suppose the Hamilton vector field $H_p$ is nowhere tangent to $\Lambda_0$.
Let $\Lambda_1$ be the forward flowout of $\Lambda_0 \cap \mathrm{Char}(P)$ under $H_p$.
Writing $\sfv = v \gfour$ and $\sff = f \gfour$, we symbolically construct the solution to
\begin{align*}
    P \sfv &= \sff, \quad \text{ in } M,\\
    \sfv & = 0, \quad \text{ on } M \setminus J^+(\supp(\sff)),
\end{align*}
up to smooth errors.
Using \cite[Theorem 3]{Chen2019}, the principal symbol of $\sfv$ satisfies
\begin{align}
    (\mathcal{L}_{H_p} + \iota \subsymb(P))\sigmp(\sfv)  &= 0
    &&\quad \text{on } \Lambda_1 \setminus \Lambda_0, \label{eq_transp}\\
    \sigmp(\sfv)  &=
    \mathcal{R}((p^{-1} \sigmp(\sff)) &&\quad \text{on } {\Lambda_0 \cap \mathrm{Char}(P)},  \nonumber %\label{eq_Lambda0}
\end{align}
where $\mathcal{L}_{H_p}$ is the Lie derivative with respect to $H_p$ and $\mathcal{R}$ is the operator mapping a half-density symbol on $\Lambda_0 \setminus \partial \Lambda_1$ to a half-density symbol on $\Lambda_1$.
{Roughly speaking, $\mathcal{R}$ acts as a multiplication of the restricted symbol $\sigma(\sff)$ by a nonvainishing scalar,} see \cite[Section 4 and 6]{Melrose_Uhlmann_1979} and \cite[Appendix A]{Chen2019}.
%By \cite[page 497]{melrose_lagrangian_1979}, the transport equation  (\ref{eq_transp}) with it initial condition  admits a unique homogeneous solution, provided $f$ a classical sy

To solve the transport equation, let $(x, \xi) \in \Lambda_0 \cap \mathrm{Char}(P)$ and $(y, \eta) \in \Lambda_1$ be lightlike covectors.
Suppose there is a {forward} null bicharacteristic  from $(x, \xi)$ to $(y, \eta)$, i.e., $(y, \eta) = \Theta^+_s (x, \xi)$, of which the base projection is a null geodesic $\gamma(\varsigma)=x(\varsigma)$.
We can solve the transport equation (\ref{eq_transp}) to have
\begin{align*}
    \sigmp(\sfv)(y, \eta) &= \exp{\big(\iota \int_0^s \langle A_0(\gamma(\varsigma)), \dot{\gamma}^\flat(\varsigma) \rangle_g \diff\varsigma\big)} (\Theta_s^{-1})^* (\sigmp(\sfv)(x, \xi)),
\end{align*}
where for convenience we write $\Theta_s$ instead of $\Theta_s^+$.
This implies
\begin{align}\label{def_ps_Q}
    &\sigmp(\Qg(\sff))(y, \eta)  \nonumber \\
    =&\exp{\big(\iota \int_0^s \langle A_0(\gamma(\varsigma)), \dot{\gamma}^\flat(\varsigma) \rangle_g \diff\varsigma\big)} (\Theta_s^{-1})^* \big(\mathcal{R}(p^{-1} \sigmp(\sff))(x,\xi)\big),
\end{align}
see also \cite[Section 3]{Yuchao} for the complete construction of lower order terms in the case of boundary value problems.
Recall that $\mathcal{R}$ acts as a scalar multiplication and recall the notation introduced for a distribution $v$ in (\ref{def_psv}).
\iffalse
For simplification, we would like to rewrite (\ref{def_ps_Q}) as
\begin{align*}%\label{eq_psQ}
    \sigmp(\Qg(f))(y, \eta)   =  \mathcal{Q}(y,\eta, x,\xi)(\Theta_s^{-1})^* \big(\sigmp(f)(x,\xi)\big),
\end{align*}
where $\mQ(y,\eta, x,\xi)$ is a nonvanishing scalar valued function depending on $(x, \xi)$ and $(y, \eta)$.
In some cases, we may ignore the pullback $(\Theta_s^{-1})^*$ if there is no confusion.
\fi
{For convenience, we write the following proposition.}

%Thus, we have the following proposition according to \cite[Proposition 2.1]{Greenleaf_Uhlmann_1993}, see also \cite[Proposition 2.1]{Lassas_Uhlmann_Wang_2018}.
\begin{prop}\label{pp_Qah_ps}
    %\label{pp_Qah}
    %Let $\Lambda_0$ be a conic Lagrangian submanifold in $T^*M \setminus 0$ intersecting $\mathrm{Char}(\Box_{g,A_0,h_0})$ transversally. Suppose that each bicharacteristic of $\Qg$ intersects $\Lambda_0$ at most once.
    %Then \textcolor{blue}{for $\mu\in \R$,} we have
    %\[
    %\Qg: \mathcal{I}^\mu(M, \Lambda_0) \rightarrow \mathcal{I}^{\mu-\frac{3}{2},-\frac{1}{2}}(\Lambda_0, \Lambda_1),
    %\]
    %where $\Lambda_1$ is the {\blue forward} flowout of $\Lambda_0 \cap \mathrm{Char}(P)$ under the Hamilton vector field.
    Assume everything as in Proposition \ref{pp_Qah}.
    For $(y, \eta) \in \Lambda_1 \setminus \Lambda_0$, the principal symbol of $\Qg (f)$ for $f \in \mathcal{I}^\mu(M, \Lambda_0)$,  is given by
    \begin{align}\label{eq_psQ}
        \sigmp(\Qg(f))(y, \eta)  
        = \mathcal{Q}(y,\eta, x,\xi)(\Theta_s^{-1})^* \big(\sigmp(f)(x,\xi)\big),
        %=& exp{\big(\iota \int_0^s \langle A_0(\gamma(\varsigma)), \dot{\gamma}^\flat(\varsigma) \rangle_g \diff\varsigma\big)} (\Theta_s^{-1})^* \big(\mathcal{R}(p^{-1} \sigmp(f))(x,\xi)\big),
    \end{align}
    where $(x, \xi) \in \Lambda_0 \cap \mathrm{Char}(P)$ together with
    $(y, \eta) = \Theta_s^+ (x, \xi)$, and $\mQ(y,\eta, x,\xi)$ is a nonvanishing scalar valued function depending on $(x, \xi)$ and $(y, \eta)$.
\end{prop}
In some cases, we may ignore the pullback $(\Theta_s^{-1})^*$ in \eqref{eq_psQ} if there is no confusion.
%%%%%%%%%%%%%%%%%
%%%%%%%%%%%%%%%%
%%%%%%%%%%%%%%%%
%%%%%%%%%%%%%%%%

\section{The product of classical conormal distributions}
\label{sec_product_classical_conormal}
To analyze the nonlinear interaction of conormal waves, we consider products of classical conormal distributions.
More generally, one may consider products of polyhomogeneous conormal distributions.
Then the classical conormal distributions can be regarded as one-step-polyhomogeneous conormal distributions.
For simplicity, we do not allow for logarithmic orders and define the following index set, see \cite{Gri01} for more general definitions and polyhomogeneous conormal functions.
\subsection{Polyhomogeneous symbols}\label{sec_classical}
In this subsection, we discuss polyhomogeneous symbols and their convolutions.
\begin{definition}
    We say that a discrete subset $\mathcal{E} \subset \mathbb{C}$ is an \emph{index set} if
    \begin{enumerate}
        \item whenever $z \in \mathcal{E}$, we also have $z - 1 \in \mathcal{E}$;
        \item if $z_j \in \mathcal{E}$ and $|z_j| \to \infty$, then $\Re z_j \to -\infty$.
    \end{enumerate}
    Equivalently, condition (2) means that for every $C \in \mathbb{R}$, there are only finitely many $z \in \mathcal{E}$ with $\Re z \ge -C$.
\end{definition}
Throughout Section \ref{sec_product_classical_conormal} we fix integers $n\ge 2$ and $1\le k\le n-1$.
We write $(x',x'')\in\R^k\times\R^{\,n-k}$ for coordinates on $\R^n$,
and $(\xi',\xi'')\in\R^k\times\R^{\,n-k}$ for the corresponding dual (cotangent) variables.
We now define the class of polyhomogeneous symbols with index set $\mathcal{E}$.
\begin{definition}
\label{def_polyh_symbol_100}
    Let $\mathcal{E} \subset \mathbb{C}$ be an index set.
    We say that $a \in C^\infty(\mathbb{R}^{n-k} \times \mathbb{R}^k)$ is a \emph{polyhomogeneous symbol with index set} $\mathcal{E}$ if
    \begin{equation}
        \label{eq_10_1}
        a(x'', \xi') \sim \sum_{z \in \mathcal{E}} a_z(x'', \xi'),
    \end{equation}
    where each $a_z(x'', \xi') \in S^{\mathrm{Re}\, z}(\mathbb{R}^{n-k}; \mathbb{R}^k)$
    is positively homogeneous of degree $z$ in the variable $\xi'$ for $|\xi'|\ge 1$,
    %$ \in \mathbb{R}^k$ for $|\xi'|\ge 1$,
    i.e.,
    \begin{align}\label{def_positivelyhomog}
    a_z(x'', \lambda \xi') = \lambda^{\,z} a_z(x'', \xi')
    \quad \text{ for }\ \lambda \ge 1,
    \end{align}
    for all $x'' \in \mathbb{R}^{n-k}$ and $\xi' \in \mathbb{R}^k$ such that $|\xi'| \ge 1$. Here $\lambda^{z} := e^{\, z \log \lambda}$.
    
    We denote by $S_{\mathrm{phg}}^{\mathcal{E}}(\mathbb{R}^{n-k}; \mathbb{R}^k)$
    the class of all such polyhomogeneous symbols.
\end{definition}
The asymptotic expansion \eqref{eq_10_1} means that, for every $C \in \mathbb{R}$, one has
\begin{align}\label{eq_asymp_sum}
a(x'', \xi') - \sum_{\substack{z \in \mathcal{E} \\ \mathrm{Re}\, z > -C}} a_z(x'', \xi')
\in S^{-C}(\mathbb{R}^{n-k}; \mathbb{R}^k).
\end{align}

Let $\mu\in\mathbb{R}$ (or even $\mu\in\mathbb{C}$). We call a symbol
$a(x'',\xi')$ \emph{classical of order $\mu$} if it is polyhomogeneous with
index set
\[
\mathcal{E} = \{\mu - j : j=0,1,2,\dots\}.
\]
In this case, the corresponding polyhomogeneous symbol class
$S_{\mathrm{phg}}^{\mathcal{E}}(\mathbb{R}^{n-k};\mathbb{R}^k)$ is the
\emph{classical symbol class} of order $\mu$, which we denote by
$S_{\mathrm{cl}}^{\mu}(\mathbb{R}^{n-k};\mathbb{R}^k)$.

Note that if $a_z(x'',\xi')$ is a smooth function that is positively homogeneous of
degree $z\in\mathbb{C}$ in $\xi'$ for $|\xi'|\ge 1$, then
$a_z\in S^{\mathrm{Re} z}(\mathbb{R}^{n-k};\mathbb{R}^k)$. In particular, if
$a\in S_{\mathrm{cl}}^{\mu}(\mathbb{R}^{n-k};\mathbb{R}^k)$ is a classical
symbol of order $\mu\in\mathbb{C}$, then $a\in S^{\mathrm{Re}\mu}
(\mathbb{R}^{n-k};\mathbb{R}^k)$.

In addition, a smooth function $a_z(x'',\xi')$ is positively homogeneous of
degree $z$ in $\xi'$ for $|\xi'|\ge 1$ if and only if it satisfies the Euler
equation
\begin{equation}\label{eq_Euler}
    (\xi'\cdot \partial_{\xi'} - z)\,a_z(x'',\xi') = 0,
    \qquad |\xi'|\ge 1.
\end{equation}
One has the following lemma.

\begin{lem}\cite[Proposition 2.1]{Joshi1997intrinsic}
    \label{lm_Euler}
    For $z \in \mathbb{C}$, a symbol $a(x'', \xi') \in S^{\mathrm{Re} z}(\mathbb{R}^{n-k};\mathbb{R}^{k})$ is classical of order $z$ if and only if for all $N\in \N$, it satisfies
    \[
    \prod_{j=0}^{N-1} \left( \xi' \cdot \frac{\partial}{\partial \xi'} - (z - j) \right) a(x'', \xi')
    \in S^{\mathrm{Re} z - N}(\mathbb{R}^{n-k};\mathbb{R}^{k}).
    \]
\end{lem}

\begin{remark}\label{rm_poly_order}
Let $k\in\mathbb{R}$ and let $\mathcal{E}\subset\mathbb{C}$ be an index set such that
\[
\Re z<-k, \qquad \forall\,z\in\mathcal{E}.
\]
Let $a\in S_{\mathrm{phg}}^{\mathcal{E}}(\mathbb{R}^{n-k}; \mathbb{R}^k)$ be a polyhomogeneous symbol with index set $\mathcal{E}$.
Taking $C=k$ in \eqref{eq_asymp_sum} yields
\[
a\in S^{-k}(\mathbb{R}^{n-k};\mathbb{R}^k).
\]
We now show that there exists $\varepsilon>0$ such that
\[
\Re z\le -k-\varepsilon, \qquad \forall\,z\in\mathcal{E},
\]
and consequently
\[
a\in S^{-k-\varepsilon}(\mathbb{R}^{n-k};\mathbb{R}^k).
\]
If this were false, we could choose a sequence $z_j\in\mathcal{E}$ with $\Re z_j\to -k$.
Since $\Re z_j<-k$, the interval $[-k-1,-k)$ would contain infinitely many such $z_j$.
However, by the definition of an index set, there are only finitely many
$z\in\mathcal{E}$ with $\Re z\ge -(k+1)$, which is a contradiction.
\end{remark}

In order to consider the convolution of polyhomogeneous symbols, we need the following result.
\begin{lem}\label{lm_remaindercontrol}
Let $\mu, C > 0$ be such that $\mu + C > k$.
Suppose $a \in S^{-\mu}(\mathbb{R}^{\,n-k}; \mathbb{R}^{\,k})$
and $b \in S^{-C}(\mathbb{R}^{\,n-k}; \mathbb{R}^{\,k})$.
Then the convolution $a * b$ is well defined and satisfies
\[
a * b \in S^{-\mu'}(\mathbb{R}^{\,n-k}; \mathbb{R}^{\,k})
\]
for any $\mu'$ such that
\begin{equation}
\label{eq_mu_prime}
0 < \mu' < \mu + C - k
\quad\text{and}\quad
\mu' \le \min(\mu, C).
\end{equation}
\end{lem}

\begin{proof}
Using the symbol bounds in \eqref{eq_symbol_bounds} and the assumption $\mu + C > k$, the integral
\[
(a * b)(x'', \xi') = \int_{\mathbb{R}^k} a(x'', \eta')\, b(x'', \xi' - \eta') \, d\eta'
\]
converges absolutely, locally uniformly for $x''$ in compact subsets of
$\mathbb{R}^{\,n-k}$ and for all $\xi' \in \mathbb{R}^k$. Hence the convolution
$c := a * b$ is well defined.

In what follows, we will occasionally write $S^{\mu}$ in place of
$S^{\mu}(\mathbb{R}^{\,n-k}; \mathbb{R}^{\,k})$.
We will now show that $c \in S^{-\mu'}$ for any $\mu'$ satisfying \eqref{eq_mu_prime}.
Indeed, using \eqref{eq_symbol_bounds} together with the triangle inequality, we obtain for every such $\mu'$
\begin{equation}
\label{eq_202_symbol_xi}
\begin{aligned}
        \langle \xi' \rangle^{\mu'} &|c(x'',\xi')|
        \lesssim \int_{\mathbb{R}^k} \frac{\langle \xi' \rangle^{\mu'}}{\langle \eta' \rangle^{\mu}\,\langle \xi' - \eta' \rangle^{C}} \, \diff\eta' \\
        &\lesssim \int_{\mathbb{R}^k}
        \bigg(\frac{1}{\langle \eta' \rangle^{\mu - \mu'}\,\langle \xi' - \eta' \rangle^{C}}
        + \frac{1}{\langle \eta' \rangle^{\mu}\,\langle \xi' - \eta' \rangle^{C - \mu'}} \,\bigg) \diff\eta' \\
        &\lesssim \int_{\{|\eta'|\le |\xi' - \eta'|\}}
        \frac{2}{\langle \eta' \rangle^{\mu + C - \mu'}} \, \diff\eta'
        + \int_{\{|\xi' - \eta'| < |\eta'|\}}
        \frac{2}{\langle \xi' - \eta' \rangle^{\mu + C - \mu'}} \, \diff\eta'
        < \infty,
    \end{aligned}
\end{equation}
  locally uniformly for $x''$ in compact subsets of $\mathbb{R}^{\,n-k}$ and for all $\xi' \in \mathbb{R}^k$. Here and in what follows we write $A \lesssim B$ to mean that there exists
a constant $\widetilde{C}>0$ such that $A \le \widetilde{C} B$, where
$\widetilde{C}$ may depend on $\mu$, $\mu'$, $C$, and on the choice of a compact
subset in $x''$ (and, when derivatives are taken, on the corresponding
multiindices), but is independent of $x''$ in that compact set, and
$\xi', \eta' \in \mathbb{R}^{k}$.

The bound \eqref{eq_202_symbol_xi} gives the zeroth-order estimate for $c$.

To complete the proof that $c \in S^{-\mu'}$, we now treat the
$\xi'$–derivatives.
Fix a multiindex $\beta$ with $|\beta|\ge 1$.
Differentiating under the integral sign yields
\[
\partial_{\xi'}^\beta c(x'',\xi')
    = \int_{\mathbb{R}^k}
      a(x'',\eta')\,
      \partial_{\xi'}^\beta b(x'',\xi'-\eta')\, d\eta',
\]
which is justified since the assumption $\mu + C > k$ guarantees integrability of the integrand.

Now observe that it suffices to consider the region $|\xi'|\ge 1$, since for
$|\xi'|\le 1$ the desired estimate is trivial.

    Fix $\chi_0 \in C_0^\infty(\mathbb{R}^k)$ with $\chi_0(\zeta')=1$ for $|\zeta'|\le \tfrac14$
    and $\chi_0(\zeta')=0$ for $|\zeta'|\ge \tfrac12$. For $\xi'\in\mathbb{R}^k$ with $|\xi'|\ge 1$, set
    \[
    \chi_{\xi'}(\eta') := \chi_0\!\left(\frac{\eta'}{|\xi'|}\right),
    \]
    so that $\operatorname{supp}\chi_{\xi'} \subset \{|\eta'|\le \tfrac12 |\xi'|\}$. Moreover, on $\operatorname{supp}\chi_{\xi'}$ we have
    \begin{equation}\label{eq_cutoff_xi}
        |\partial_{\eta'}^\gamma \chi_{\xi'}(\eta')|
        \;\lesssim\; \langle\xi'\rangle^{-|\gamma|}
        \;\lesssim\; \langle\eta'\rangle^{-|\gamma|},
    \end{equation}
    for all multi-indices $\gamma$.

    For $|\xi'|\ge 1$, we write
    \[
    \langle \xi' \rangle^{\mu'+|\beta|}\, |\partial_{\xi'}^\beta c(x'',\xi')|
    \le I_1 + I_2,
    \]
    where
    \begin{align*}
        I_1 &= \langle \xi' \rangle^{\mu'+|\beta|}
        \left|\int_{\mathbb{R}^k} \chi_{\xi'}(\eta')\, a(x'',\eta')\, \partial_{\xi'}^\beta b(x'',\xi'-\eta')\, \diff\eta'\right|, \\
        I_2 &= \langle \xi' \rangle^{\mu'+|\beta|}
        \left|\int_{\mathbb{R}^k} \big(1-\chi_{\xi'}(\eta')\big)\, a(x'',\eta')\, \partial_{\xi'}^\beta b(x'',\xi'-\eta')\, \diff\eta'\right|.
    \end{align*}

    Note that $I_1$ is taken over the region $|\eta'|\le \tfrac12|\xi'|$, where
    \[
    |\xi'-\eta'| \ge |\xi'|-|\eta'| \ge \tfrac12|\xi'|
    \qquad\Rightarrow\qquad
    \langle\xi'-\eta'\rangle \gtrsim \langle\xi'\rangle .
    \]
    Thus,
    \[
    I_1 \;\lesssim\; \int_{\{|\eta'|\le \tfrac12|\xi'|\}}
    \frac{\langle\xi'-\eta'\rangle^{\mu'+|\beta|}}
    {\langle\eta'\rangle^{\mu}\,\langle\xi'-\eta'\rangle^{C+|\beta|}}
    \, \diff\eta'
    \;\lesssim\;
    \int_{\{|\eta'|\le \tfrac12|\xi'|\}}
    \frac{1}{\langle\eta'\rangle^{\mu}\,\langle\xi'-\eta'\rangle^{C-\mu'}}
    \, \diff\eta' .
    \]
    The same argument as above implies that $I_1$ is bounded by a constant
    independent of $\xi'$, for all $|\xi'|\ge 1$.

For $I_2$, using $\partial_{\xi'}^\beta b(x'',\xi'-\eta')
= (-1)^{|\beta|}\partial_{\eta'}^\beta b(x'',\xi'-\eta')$ and integrating
by parts in $\eta'$, we obtain
\[
I_2
= \langle\xi'\rangle^{\mu'+|\beta|}
\left|\int_{\mathbb{R}^k}
\partial_{\eta'}^\beta\big((1-\chi_{\xi'}(\eta'))\,a(x'',\eta')\big)\,
b(x'',\xi'-\eta')\, d\eta'\right|.
\]
There are no boundary terms, since we integrate over $\mathbb{R}^k$ and the
assumption $\mu+C>k$ guarantees that the contribution at infinity vanishes.

By the Leibniz rule, one has
    \begin{equation}
    \label{eq_symbol_201}
    \begin{aligned}
        \bigl|\partial_{\eta'}^\beta\!\bigl((1-\chi_{\xi'}(\eta'))& \,a(x'',\eta')\bigr)\bigr|
        \lesssim |(1-\chi_{\xi'}(\eta'))\,\partial_{\eta'}^\beta a(x'',\eta')| \\
        &\quad+\sum_{\substack{\beta_1+\beta_2=\beta\\ |\beta_1|\ge1}}
        \bigl|\partial_{\eta'}^{\beta_1}(1-\chi_{\xi'}(\eta'))\bigr|\,
        \bigl|\partial_{\eta'}^{\beta_2}a(x'',\eta')\bigr| \\
        &\lesssim \langle \eta' \rangle^{-\mu-|\beta|}
        \;+\;\sum_{\substack{\beta_1+\beta_2=\beta\\ |\beta_1|\ge1}}
        \langle \eta' \rangle^{-|\beta_1|}\,\langle \eta' \rangle^{-\mu-|\beta_2|} \lesssim \langle \eta' \rangle^{-\mu-|\beta|},
    \end{aligned}
    \end{equation}
    where we used that $a\in S^{-\mu}$ and \eqref{eq_cutoff_xi}.

Since $(1-\chi_{\xi'}(\eta'))$ is supported in $\{\,|\eta'|\ge \tfrac14|\xi'|\,\}$,
the integral in $I_2$ is taken over this region. Using \eqref{eq_symbol_201}, we obtain
\[
I_2 \;\lesssim\;
\int_{\{|\eta'| \ge \tfrac14|\xi'|\}}
\frac{\langle \xi' \rangle^{\mu' + |\beta|}}
     {\langle \eta' \rangle^{\mu + |\beta|}\,
      \langle \xi' - \eta' \rangle^{C}}
\, d\eta'
\;\lesssim\;
\int_{\{|\eta'| \ge \tfrac14|\xi'|\}}
\frac{1}
     {\langle \eta' \rangle^{\mu - \mu'}\,
      \langle \xi' - \eta' \rangle^{C}}
\, d\eta'.
\]
This integral is bounded independently of $\xi'$ for all $|\xi'| \ge 1$,
by the same argument as above.  This proves $c \in S^{-\mu'}$.
\end{proof}
In particular, if $a, b \in S^{-C}$ with $C > k$, then $a*b \in S^{-C}$.

Next, we study the convolution of a positively homogeneous symbol with a symbol of sufficiently negative order.

\begin{lem}\label{lm_homog_remainder}
Let $C_0>k$ and $z\in\mathbb{C}$ with $\mathrm{Re}\,z<0$.
Suppose $a(x'',\xi')\in S^{\mathrm{Re}\,z}(\mathbb{R}^{n-k};\mathbb{R}^k)$
is positively homogeneous of degree $z$ in $\xi'$ for $|\xi'|\ge1$, see~\eqref{def_positivelyhomog}.
Assume
\begin{equation}
\label{eq_301_order_C}
C > \max\{\mathrm{Re}\,z + 2C_0 + 1,\;  -\mathrm{Re}\,z\}.
\end{equation}
Then for any $b(x'',\xi')\in S^{-C}(\mathbb{R}^{n-k};\mathbb{R}^k)$ one has
\[
a*b = c_z + c_r,
\]
where $c_z\in S_{\mathrm{cl}}^{z}(\mathbb{R}^{n-k};\mathbb{R}^k)$ and
$c_r\in S^{-C_0}(\mathbb{R}^{n-k};\mathbb{R}^k)$.
\end{lem}

\begin{proof}
First, we claim that $c := a*b \in S^{\mathrm{Re}\,z}$.  
Thanks to \eqref{eq_301_order_C}, by Lemma~\ref{lm_remaindercontrol}
(with $\mu := -\mathrm{Re}\,z$), the convolution $c$ is well defined and satisfies
$c \in S^{-\mu'}$ for every $\mu'>0$ such that
\[
0< \mu' < -\mathrm{Re}\,z + C - k
\quad\text{and}\quad
\mu' \le \min\{-\mathrm{Re}\,z,\,C\}.
\]
Our choice of $C$ in \eqref{eq_301_order_C} implies $C>k$ and $C>-\mathrm{Re}\,z$, so
$\mu' = -\mathrm{Re}\,z$ is admissible. Hence $c\in S^{\mathrm{Re}\,z}$, as claimed. 

If $C\le C_0+1$, then \eqref{eq_301_order_C} implies
$\mathrm{Re}\,z < -C_0$. Since we already know $c \in S^{\mathrm{Re}\,z}$,
we have $c \in S^{\mathrm{Re}\,z} \subset S^{-C_0}$. Thus, the conclusion
of the lemma holds.

Assume from now on that $C> C_0+1$. Now with $c = a*b \in S^{\mathrm{Re}\,z}$, in the same spirit as Lemma~\ref{lm_Euler}, we compute
\begin{align*}
    (\xi' \cdot\partial_{\xi'} - z)c(x'', \xi')
    &= \int_{\mathbb{R}^k} a(x'', \eta')(-\xi' \cdot\partial_{\eta'} - z)\big(b(x'', \xi' - \eta')\big) \, d\eta'\\
    &= \int_{\mathbb{R}^k} \big((\eta' \cdot\partial_{\eta'} - z)a(x'', \eta')\big)b(x'', \xi' - \eta') \, d\eta'\\
    &\quad + \int_{\mathbb{R}^k} (\partial_{\eta'} a(x'', \eta')) \cdot (\xi' - \eta') \, b(x'', \xi' - \eta') \, d\eta'\\
    &=: c_{1,1}+c_{1,2}.
\end{align*}
All computations above are justified since $C-\mathrm{Re}\,z>k$.
As $a$ is positively homogeneous of degree $z$, the first term $c_{1,1}$ is the
convolution of an $S^{-\infty}$-symbol with $S^{-C}$ and therefore 
$c_{1,1}\in S^{-C}$. The second term can be written in the form
\[
c_{1,2}=a_{z-1}*b_1,
\]
where $a_{z-1}\in S^{\mathrm{Re}z-1}$ is positively homogeneous of degree $z-1$
for $|\xi'|\ge1$, and $b_1\in S^{-C+1}$. 
Applying Lemma~\ref{lm_remaindercontrol} with $\mu = 1-\mathrm{Re}\,z$ and $C$ replaced by $C-1$
(which is permitted since our choice of $C$ in \eqref{eq_301_order_C} gives
$1-\mathrm{Re}\,z>0$, $C-1>0$, and $C-\mathrm{Re}\,z>k$), we obtain
$c_{1,2}\in S^{-\mu'}$ for any 
\[
0<\mu'<-\mathrm{Re}\, z+C-k, \quad \mu'\le \min\{-\mathrm{Re}\,z+1,\; C-1\}.
\]
Thus we may fix $\varepsilon\in(0,1)$ with
\[
0<-\mathrm{Re}\, z + C - k - \varepsilon
\]
and then choose
\[
\mu'=\min\{-\mathrm{Re}\, z+C-k-\varepsilon,\; -\mathrm{Re}\,z+1,\; C-1\}.
\]
With this choice,
\[
c_{1,2}\in S^{\max\{\mathrm{Re} z - 1,\,-C + 1,\,\mathrm{Re} z - C + k + \varepsilon\}}.
\]
Since $c_{1,1}\in S^{-C}$, it follows that
\[
(\xi' \cdot\partial_{\xi'} - z)c(x'', \xi')
\in S^{\max\{\mathrm{Re} z - 1,\,-C + 1,\,\mathrm{Re} z - C + k + \varepsilon\}}.
\]

Next we claim that one can choose an integer $N \ge 1$ such that
\begin{equation}
\label{eq_301_choice_N}
N \in [\,\Re z + C_0,\; C - C_0\,].
\end{equation}
If $\Re z + C_0 \le 1$, then $1$ lies in this interval because 
$C - C_0 > 1$.  If $\Re z + C_0 > 1$, the interval is contained in 
$(1,\infty)$ and has length greater than $1$ (since 
$C - \Re z - 2C_0 > 1$), and therefore it contains some integer 
$N \ge 2$.  In either case \eqref{eq_301_choice_N} holds.

With this choice of $N$ and $\varepsilon\in(0,1)$ as above, we claim that
\begin{equation}
\label{eq_EulerN}
\prod_{i=0}^{N-1} \bigl(\xi'\cdot\partial_{\xi'} - (z-i)\bigr)c(x'',\xi')
\in S^{\max\{\mathrm{Re}\,z-N,\,-C+N,\,\mathrm{Re}\,z-C+k+\varepsilon\}}.
\end{equation}
Before establishing the claim \eqref{eq_EulerN}, we note that 
\eqref{eq_301_choice_N} implies
\[
\mathrm{Re}\,z - N \le -C_0
\quad\text{and}\quad
-C + N \le -C_0.
\]
Moreover, our assumption \eqref{eq_301_order_C} and $C_0>k$ give
\[
C>\mathrm{Re}\,z + 2C_0 + 1 > \mathrm{Re}\,z + C_0 + k + \varepsilon,
\]
and therefore
\[
\mathrm{Re}\,z - C + k + \varepsilon < -C_0.
\]
Hence
\[
S^{\max\{\mathrm{Re}\,z-N,\,-C+N,\,\mathrm{Re}\,z-C+k+\varepsilon\}}
\subset S^{-C_0}.
\]

To prove \eqref{eq_EulerN}, it suffices to establish that
\begin{equation}
\label{eq_EulerN_stronger}
\prod_{i=0}^{N-1} \bigl(\xi'\cdot\partial_{\xi'} - (z-i)\bigr)c(x'',\xi')
= c_{N,1} + c_{N,2},
\end{equation}
where $c_{N,1}\in S^{-C+N-1}$ and 
\[
c_{N,2}=a_{z-N}*b_{N},
\]
with $a_{z-N}\in S^{\mathrm{Re}\,z-N}$ positively homogeneous of degree $z-N$
in $\xi'$ for $|\xi'|\ge 1$, and $b_N\in S^{-C+N}$.

Assuming \eqref{eq_EulerN_stronger} for the moment, we apply Lemma~\ref{lm_remaindercontrol} to $c_{N,2}$ with
\[
\mu := N - \mathrm{Re}\,z, \qquad C' := C - N.
\]
By \eqref{eq_301_choice_N} we have $N \ge \mathrm{Re}\,z + C_0$ and 
$N \le C - C_0$, so $\mu = N - \mathrm{Re}\,z>0$ and $C' = C-N>0$. 
Moreover, our assumption \eqref{eq_301_order_C} gives
\[
\mu + C' = (N-\mathrm{Re}\,z) + (C-N) = C - \mathrm{Re}\,z > k.
\]
Thus the hypotheses of Lemma~\ref{lm_remaindercontrol} are satisfied, and we obtain
\[
c_{N,2}\in S^{\max\{\mathrm{Re}\,z-N,\,-C+N,\,\mathrm{Re}\,z-C+k+\varepsilon\}}.
\]
Since $c_{N,1}\in S^{-C+N-1}\subset S^{-C+N}$, it follows that
\[
c_{N,1}+c_{N,2}
\in S^{\max\{\mathrm{Re}\,z-N,\,-C+N,\,\mathrm{Re}\,z-C+k+\varepsilon\}},
\]
which is precisely \eqref{eq_EulerN}. 

It therefore remains to establish \eqref{eq_EulerN_stronger}, which we now prove by induction on $j$. The case $j=1$ follows from the computation of 
$(\xi'\cdot\partial_{\xi'} - z)c = c_{1,1}+c_{1,2}$ above. Assume that for some $1\le j\le N-1$ one has
\begin{equation}
\label{eq_Euler_induction}
\prod_{i=0}^{j-1} \bigl(\xi'\cdot\partial_{\xi'} - (z-i)\bigr)c(x'',\xi')
= c_{j,1} + c_{j,2},
\end{equation}
where $c_{j,1}\in S^{-C+j-1}$ and 
\[
c_{j,2}=a_{z-j}*b_{j},
\]
with $a_{z-j}\in S^{\mathrm{Re}\,z-j}$ positively homogeneous of degree $z-j$
in $\xi'$ for $|\xi'|\ge 1$, and $b_j\in S^{-C+j}$. 

We shall show that the same type of decomposition holds for $j+1$.
Indeed, applying $\xi'\!\cdot\!\partial_{\xi'}-(z-j)$ to \eqref{eq_Euler_induction} yields
\[
\prod_{i=0}^{j} (\xi'\!\cdot\!\partial_{\xi'}-(z-i))c
= \tilde c_{j+1,1}+ \tilde c_{j+1,2},
\]
where 
\[
\tilde c_{j+1,1}:= (\xi'\!\cdot\!\partial_{\xi'}-(z-j))c_{j,1}, \quad  \tilde c_{j+1,2}:=(\xi'\!\cdot\!\partial_{\xi'}-(z-j))c_{j,2}.
\]

Since $c_{j,1}\in S^{-C+j-1}$ and the Euler operator does not change order,
\[
\tilde c_{j+1,1}\in S^{-C+j-1}.
\]

For $\tilde c_{j+1,2}$, we use $c_{j,2}=a_{z-j}*b_j$, where
$a_{z-j}$ is positively homogeneous of degree $z-j$ and $b_j\in S^{-C+j}$.  
Repeating the computation from the case $j=1$ gives
\begin{align*}
\tilde c_{j+1,2}
&=\int_{\mathbb{R}^k}\bigl((\eta'\!\cdot\!\partial_{\eta'}-(z-j))a_{z-j}\bigr)(x'',\eta')\,b_j(x'',\xi'-\eta')\,d\eta' \\
&\qquad + \int_{\mathbb{R}^k} (\partial_{\eta'}a_{z-j})(x'',\eta')\!\cdot\!(\xi'-\eta')\,b_j(x'',\xi'-\eta')\,d\eta' \\
&=: \tilde{\tilde c}_{j+1,1}+c_{j+1,2},
\end{align*}
where $\tilde{\tilde c}_{j+1,1}\in S^{-C+j}$ and 
\[
c_{j+1,2}=a_{z-(j+1)}*b_{j+1},
\]
with $a_{z-(j+1)}\in S^{\mathrm{Re}\, z-(j+1)}$ positively homogeneous of degree
$z-(j+1)$ in $\xi'$ for $|\xi'|\ge 1$, and $b_{j+1}\in S^{-C+(j+1)}$.
Defining
\[
c_{j+1,1}:=\tilde c_{j+1,1}+\tilde{\tilde c}_{j+1,1}\in S^{-C+j},
\]
we obtain the decomposition 
\[
\prod_{i=0}^{j} \bigl(\xi'\cdot\partial_{\xi'} - (z-i)\bigr)c(x'',\xi')
= c_{j+1,1} + c_{j+1,2}. 
\]
This completes the induction and proves
\eqref{eq_EulerN_stronger}, and therefore \eqref{eq_EulerN}.

Summing up, we get 
\begin{equation}
\label{eq_EulerN_3}
\prod_{i=0}^{N-1} \bigl(\xi'\cdot\partial_{\xi'} - (z-i)\bigr)c(x'',\xi')
\in S^{-C_0}.
\end{equation}

By a successive integration of the vector fields $(\xi'\cdot\partial_{\xi'} - (z-i))$ 
for $i = N-1,\ldots,0$, we conclude that the full symbol $c(x'',\xi')$ is a sum 
of a classical symbol of order $z$ and plus a remainder term of order $\le -C_0$, i.e.
\[
c \in S_{\mathrm{cl}}^{z} + S^{-C_0},
\]
for fixed $C_0>k$. Indeed, writing $\xi' = rw$ with $r>0$, $w\in\mathbb{S}^{k-1}$,
these Euler vector fields become $r\partial_r - (z-i)$. This allows us to solve 
for $c(x'',\xi')$ from the ODE given by \eqref{eq_EulerN_3}; the homogeneous solutions 
are classical symbols in $S_{\mathrm{cl}}^{z}$, and the particular solution obtained 
by integrating the right-hand side in $S^{-C_0}$ remains in $S^{-C_0}$. Thus $c$ admits 
the desired decomposition.
\end{proof}

Let $z \in \mathcal{E}$ and let $a_z\in C^\infty(\R^{n-k}\times\R^k)$ be positively
homogeneous of degree $z$ for $|\xi'|\ge 1$ in the sense of
\eqref{def_positivelyhomog}.  Its restriction to the sphere
$|\xi'|=1$ therefore determines a unique positively homogeneous
function on $\mathbb{R}^k \setminus \{0\}$, namely the homogeneous
extension
\begin{equation}\label{def_ahomh}
    a_{z}^{\mathrm{hom}}(x'',\xi')
    := |\xi'|^{\,z}\,
       a_z\!\left( x'', \frac{\xi'}{|\xi'|} \right),
    \qquad \xi' \neq 0.
\end{equation}
By construction,
\[
    a_{z}^{\mathrm{hom}}(x'',\lambda \xi')
    = \lambda^{\,z} a_{z}^{\mathrm{hom}}(x'',\xi'),
    \qquad \lambda>0,\ \xi'\neq 0,
\]
and $a_{z}^{\mathrm{hom}}$ coincides with $a_z$ on $\{|\xi'|\ge 1\}$.
Hence, for each fixed $x''$, the function
$a_{z}^{\mathrm{hom}}(x'',\cdot)$ is a homogeneous distribution of
degree $z$ on $\mathbb{R}^k \setminus \{0\}$ in the sense of
\cite[Definition~3.2.2]{Hormander_book_I}, depending smoothly on $x''$.

Now recall the following lemmas in \cite{Hormander_book_I}.
\begin{lem}{\cite[Theorem 3.2.3]{Hormander_book_I}}
\label{lm_Fourier_homog_0}
    If $u \in \mathcal{D}'(\mathbb{R}^k \setminus 0)$ is homogeneous of degree $z\in \mathbb{C}$,
    where $z$ is not an integer $\leq -k$, then $u$ has a unique extension
    $\tilde{u} \in \mathcal{D}'(\mathbb{R}^k)$ which is homogeneous of degree $z$.
\end{lem}
Recall the conventions of Fourier transform and its inverse in Appendix \ref{app_conventions}.
\begin{lem}{\cite[Theorem 7.1.16]{Hormander_book_I}}\label{lm_Fourier_homog}
    If $u \in \mathcal{S}'(\mathbb{R}^k)$ is a homogeneous distribution of degree $z \in \mathbb{C}$,
    then its Fourier transform $\mathscr{F}u$ is homogeneous of degree $-z-k$.
\end{lem}
\begin{lem}{\cite[Theorem 7.1.18]{Hormander_book_I}}\label{lm_Fourier_homog_smooth}
    If $u \in \mathcal{D}'(\mathbb{R}^k)$ and the restriction of $u$ to
    $\mathbb{R}^k \setminus 0$ is homogeneous of degree $z$,
    then $u \in \mathcal{S}'(\mathbb{R}^k)$.
    If in addition $u \in C^\infty(\mathbb{R}^k \setminus 0)$,
    then its Fourier transform $\mathscr{F}u \in C^\infty(\mathbb{R}^k \setminus0)$.
\end{lem}
%using \cite[Theorem 3.2.3]{Hormander_book_I}, \cite[Theorem 7.1.16]{Hormander_book_I},  and \cite[Theorem 7.1.18]{Hormander_book_I},

In what follows, we write
\[
(\Fourier u)(\xi') = \int_{\R^k} e^{-ix'\cdot\xi'}u(x')\,dx',
\,\,
(\invFourier v)(x') = (2\pi)^{-k}\int_{\R^k} e^{ix'\cdot\xi'}v(\xi')\,d\xi',
\]
for $u,v\in\mathcal{S}(\R^k)$.  With this normalization,
one has $\invFourier \circ \Fourier =\mathrm{Id}$ on $\mathcal{S}(\R^k)$.

By regarding $x''\in\R^{n-k}$ as a smooth parameter and 
$a_z^{\mathrm{hom}}(x'',\xi')$ as a distribution in $\xi'\in\R^k$
smoothly depending on $x''$, and using Lemmas~\ref{lm_Fourier_homog_0}, \ref{lm_Fourier_homog}, and~\ref{lm_Fourier_homog_smooth}, we obtain the following lemma.

% \textcolor{red}{Let $z\in\C$ satisfy $\Re z < -k$ and $z\notin\Z$.?}

\begin{lem}\label{lm_homogeneous}
Let $z \in \C \setminus \Z$ be such that $\Re z < -k$.
Let $a_z(x'',\xi')$ be smooth in $(x'',\xi')$ and positively
homogeneous of degree $z$ in $\xi'$ for $|\xi'|\ge1$, see
\eqref{def_positivelyhomog}. Then there exists a unique distribution
\[
\ahom_z \in C^\infty(\R^{n-k}; \mathcal{S}'(\R^k))
\]
such that
\begin{equation}\label{def_ahomh}
  \ahom_z(x'',\xi') 
  = |\xi'|^{\,z}\,a_z\!\left(x'',\frac{\xi'}{|\xi'|}\right),
  \qquad \xi'\neq 0,
\end{equation}
and, for each fixed $x''\in\R^{n-k}$, the distribution
$\ahom_z(x'',\cdot)$ is homogeneous of degree $z$ in the sense that
\begin{equation}\label{def_homogeneousdist}
  (\ahom_z(x'',\cdot),\phi)
  = \lambda^{z} (\ahom_z(x'',\cdot),\phi_\lambda),
  \qquad \forall\,\phi\in C_0^\infty(\R^k),\ \lambda>0,
\end{equation}
where $(\cdot,\cdot)$ denotes the canonical pairing between
distributions and test functions, and
$\phi_\lambda(\xi') := \lambda^k \phi(\lambda\xi')$. Moreover, the inverse Fourier transform
$(\invFourier\ahom_z)(x'',x')$
is homogeneous of degree $-z-k$ in the variable $x'$ and satisfies
$\invFourier \ahom_z
\in C^\infty(\R^{n-k}\times(\R^k\setminus\{0\}))$.
\end{lem}

With such $\ahom_z$, we can always write
\begin{equation}\label{eq_az}
    a_z(x'',\xi')
    = \bigl(1-\chi(\xi')\bigr)\,\ahom_z(x'',\xi')
    \mod S^{-\infty}(\R^{n-k};\R^k),
\end{equation}
where $\chi\in C_0^\infty(\R^k)$ is a smooth cutoff satisfying
\[
\chi(\xi') = 1 \quad\text{for } |\xi'|\le \tfrac12,
\qquad
\chi(\xi') = 0 \quad\text{for } |\xi'|\ge 1.
\]
Indeed, the difference
\[
r(x'',\xi') := a_z(x'',\xi') - \bigl(1-\chi(\xi')\bigr)\,\ahom_z(x'',\xi')
\]
is smooth and compactly supported in $\xi'$, and therefore
$r \in S^{-\infty}(\R^{n-k};\R^k)$.

%%%%%%%%%%%%%%%%

We now focus on the homogeneous distributions associated with the positively homogeneous symbols $a_z$ and $b_w$.  For a symbol
$a_z \in S^{\textrm{Re}\, z}(\R^{n-k};\R^k)$ that is positively homogeneous of
degree $z$ in $\xi'$ for $|\xi'|\ge1$, let $\ahom_z$ denote the
associated homogeneous tempered distribution given by
Lemma~\ref{lm_homogeneous}.  Likewise, for a positively homogeneous
symbol $b_w \in S^{\textrm{Re}\, w}(\R^{n-k};\R^k)$ we write $\bhom_w$ for its
associated homogeneous distribution.

Our next goal is to show that the fiberwise convolution
$\ahom_z * \bhom_w$ is well defined as a tempered distribution and
that it is again a homogeneous distribution (of degree $z+w+k$ in
$\xi'$).

% \textcolor{red}{Let $z,w\in\C$ satisfy $\Re z,\Re w < -k$ and 
% $z,w \notin \Z_{\le -k}$?}

\begin{lem}\label{lm_conv_homog}
Let $z, w\in \mathbb{C}\setminus \mathbb{Z}$ with $\Re z, \Re w < -k$.
Let $a_z(x'', \xi')$, $b_w(x'', \xi')$ be smooth in $(x'',\xi')$ and  positively homogeneous of degrees
$z$ and $w$, respectively, in the variable $\xi'$ for $|\xi'|\ge 1$.
Let $\ahom_z, \bhom_w \in C^\infty(\mathbb{R}^{n-k}; \mathcal{S}'(\mathbb{R}^k))$
be the associated homogeneous tempered distributions as in
Lemma \ref{lm_homogeneous}. Then the fiberwise convolution
$\ahom_z * \bhom_w$ is well defined as an element of
$C^\infty(\mathbb{R}^{n-k}; \mathcal{S}'(\mathbb{R}^k))$, and
\[
\invFourier(\ahom_z * \bhom_w)
= (2\pi)^k\, \invFourier \ahom_z \cdot \invFourier\bhom_w.
\]
\end{lem}

\begin{proof}
We treat $x''$ as a parameter and work in the $\xi'$–variable.
Choose $\chi\in C_0^\infty(\R^k)$ with 
\[
\chi(\xi')=1 \text{ for } |\xi'|\le \tfrac12,
\qquad
\chi(\xi')=0 \text{ for } |\xi'|\ge 1,
\]

and write
\[
\ahom_z = \chi\ahom_z + (1-\chi)\ahom_z,
\qquad
\bhom_w = \chi\bhom_w + (1-\chi)\bhom_w.
\]
Since $\Re z, \Re w < -k$, the homogeneous decay of $\ahom_z$ and $\bhom_w$
implies that $(1-\chi)\ahom_z$ and $(1-\chi)\bhom_w$ belong to $L^1(\mathbb{R}^k)$
(with $L^1$–bounds locally uniform in $x''$), while $\chi\ahom_z$ and $\chi\bhom_w$
have compact support in $\xi'$ and hence lie in $\mathcal{E}'(\mathbb{R}^k)$.
We therefore \emph{define} the convolution by
\begin{equation}\label{eq_210_convol}
\begin{aligned}
\ahom_z * \bhom_w
&:= (\chi\ahom_z)*(\chi\bhom_w)
 + (\chi\ahom_z)*((1-\chi)\bhom_w)\\
 &\quad+ ((1-\chi)\ahom_z)*(\chi\bhom_w)
 + ((1-\chi)\ahom_z)*((1-\chi)\bhom_w),
\end{aligned}
\end{equation}
where each term is a well–defined convolution:
the last term is $L^1 * L^1$, and the other three are convolutions of an element
of $\mathcal{E}'$ with a tempered distribution; see
\cite[Theorem~7.1.15]{Hormander_book_I}. Hence each summand lies in
$\mathcal{S}'(\mathbb{R}^k)$.
Smooth dependence on $x''$ follows from the corresponding smoothness of $\ahom_z$
and $\bhom_w$, together with the local uniformity of all symbol bounds,
so $\ahom_z * \bhom_w \in C^\infty(\mathbb{R}^{n-k};\mathcal{S}'(\mathbb{R}^k))$.

For each of the four convolution terms above, the Fourier inversion identity holds:
if $u,v$ are either $L^1$–functions, or if $u\in\mathcal{E}'$ and $v\in\mathcal{S}'$, then
\[
\invFourier(u*v)
= (2\pi)^k\,\invFourier u\cdot\invFourier v,
\]
(see \cite[Theorem~7.1.15]{Hormander_book_I}).
 Applying this to each summand
in \eqref{eq_210_convol} gives
\begin{align*}
\invFourier(\ahom_z * \bhom_w)
&= (2\pi)^k
\big(\invFourier(\chi\ahom_z)
   +\invFourier((1-\chi)\ahom_z)\big)\\[-1mm]
&\quad\cdot
\big(\invFourier(\chi\bhom_w)
    +\invFourier((1-\chi)\bhom_w)\big)\\[1mm]
&= (2\pi)^k\,\invFourier\ahom_z
               \cdot
               \invFourier\bhom_w,
\end{align*}
since $\chi+(1-\chi)=1$.

Finally, the right–hand side contains no $\chi$, so the definition
\eqref{eq_210_convol} of $\ahom_z * \bhom_w$ is independent of the choice
of cutoff, since the Fourier transform is a bijection on $\mathcal{S}'(\mathbb{R}^k)$.
This proves that $\ahom_z * \bhom_w$ is well defined and satisfies the claimed
identity.
\end{proof}

% \textcolor{red}{In Lemma \ref{lm_conv_homog_smooth}, we say “positively homogeneous of degree $z+w+k$’’ for 
% $\ahom_z * \bhom_w$ as a distribution. Since for distributions one has
% homogeneity for all $\lambda>0$ (and not only for $\lambda\ge 1$),
% it is better to simply write “homogeneous of degree $z+w+k$’’.
% }

Furthermore, we prove the following lemma.
\begin{lem}\label{lm_conv_homog_smooth}
Let $z, w, a_z, b_w, \ahom_z, \bhom_w$ be defined as in
Lemma~\ref{lm_conv_homog}. Then
\[
\ahom_z * \bhom_w \in
C^\infty(\mathbb{R}^{n-k} \times (\mathbb{R}^k \setminus \{0\}))
\]
and it is homogeneous of degree $z + w + k$ in the variable $\xi'$.
\end{lem}

\begin{proof}
By Lemma~\ref{lm_conv_homog}, the convolution $\ahom_z * \bhom_w$ is a
tempered distribution in the $\xi'$–variable, smoothly depending on $x''$, and
its inverse Fourier transform in $x'$ is given by
\[
\mathscr{F}_{x'\to \xi'}^{-1}(\ahom_z * \bhom_w)(x'',x')
= (2\pi)^k\,(\mathscr{F}_{x'\to \xi'}^{-1}\ahom_z)(x'',x')\,
          (\mathscr{F}_{x'\to \xi'}^{-1}\bhom_w)(x'',x').
\]
By Lemmas~\ref{lm_Fourier_homog} and \ref{lm_Fourier_homog_smooth}, the
distributions $\mathscr{F}_{x'\to \xi'}^{-1}\ahom_z$ and $\mathscr{F}_{x'\to \xi'}^{-1}\bhom_w$ are
homogeneous of degrees $-z-k$ and $-w-k$, respectively, in the variable $x'$,
and are smooth for $x' \neq 0$.

Since $-\Re z - k > 0$ and $-\Re w - k > 0$, each of
$\mathscr{F}_{x'\to \xi'}^{-1}\ahom_z$ and $\mathscr{F}_{x'\to \xi'}^{-1}\bhom_w$ is a smooth
homogeneous function of positive degree in $x'$, and therefore vanishes at
$x'=0$. Hence their product
\[
(\mathscr{F}_{x'\to \xi'}^{-1}\ahom_z)(x'',x')\,(\mathscr{F}_{x'\to \xi'}^{-1}\bhom_w)(x'',x')
\]
is a smooth homogeneous function on $\mathbb{R}^k$ (in $x'$) with at most
polynomial growth, and thus defines a tempered distribution. Its homogeneity degree in $x'$ is $-z - w - 2k$.

Taking the Fourier transform in $x'$ of both sides and using
Lemmas~\ref{lm_Fourier_homog} and \ref{lm_Fourier_homog_smooth} again, we
conclude that $\ahom_z * \bhom_w$ is a homogeneous tempered distribution of
degree $z + w + k$ in $\xi'$, and is smooth when $\xi' \neq 0$. Hence
\[
\ahom_z * \bhom_w \in
C^\infty(\mathbb{R}^{n-k} \times (\mathbb{R}^k \setminus \{0\})),
\]
and it is homogeneous of degree $z + w + k$ in the variable $\xi'$.
\end{proof}

\subsection{Polyhomogeneous conormal distributions}
We now define the following polyhomogeneous conormal distributions.
\begin{definition}\label{def_Iphg}
    Let $M$ be a smooth $n$-dimensional manifold and let $K\subset M$ be a smooth submanifold of codimension $k$.
    For an index set $\mathcal{E}\subset\mathbb{C}$, we define
    \[
    \mathcal{I}_{\mathrm{phg}}^{\,\mathcal{E} - \frac{n}{4} + \frac{k}{2}}(M,K)
    := \mathcal{I}_{\mathrm{phg}}^{\,\mathcal{E} - \frac{n}{4} + \frac{k}{2}}(M,N^*K)
    \]
    as follows: a distribution $u$ belongs to this class if, in local coordinates $(x',x'')\in\mathbb{R}^{k}\times\mathbb{R}^{n-k}$ with $K=\{x'=0\}$, it can be written as
    \[
    u(x',x'') \;=\; (2\pi)^{-\frac{n+2k}{4}}
    \int_{\mathbb{R}^k} e^{\,\iota\, x'\!\cdot\, \xi'}\, a(x'',\xi') \, d\xi'
    \]
    in the sense of oscillatory integrals, where the amplitude
    $a(x'',\xi') \in S_{\mathrm{phg}}^{\mathcal{E}}(\mathbb{R}^{\,n-k};\mathbb{R}^k)$, as defined in Definition \ref{def_polyh_symbol_100}. 
Here we use the shorthand
    \[
    \mathcal{E} - \frac{n}{4} + \frac{k}{2}
    := \bigl\{\, z - \tfrac{n}{4} + \tfrac{k}{2} : z\in\mathcal{E}\,\bigr\}.
    \]
\end{definition}
Here we shift the order of distributions by $-\frac{n}{4}+\frac{k}{2}$ so that our definition of the distributions class agrees with \cite{Hormander_book_IV}; see, for example, \cite[Proposition~25.1.5]{Hormander_book_IV}.
In particular, we single out the classical (log-free) case, for more general polyhomogeneous distributions, see for example \cite{Gri01}.
Polyhomogeneous conormal distributions form a special subclass of conormal distributions.
All the constructions and properties for conormal distributions, such as their global definition, principal symbol, and behaviors under coordinate changes, will extend naturally to the polyhomogeneous setting (see, for instance, \cite[Section 18.2]{Hormander_book_III}).
They can also be regarded as Lagrangian distributions associated to the conormal bundle $N^*K \setminus 0$.
Moreover, by \cite[Lemma 18.2.1]{Hormander_book_III}, one can allow the amplitude in the definition above to depend on $x'$ as well.
This modification does not alter the class of polyhomogeneous conormal distributions, since one can always convert a polyhomogeneous symbol $a(x, \xi')$ to another polyhomogeneous symbol $\tilde{a}(x'', \xi')$ using the asymptotic expansion in \cite[Lemma 18.2.1]{Hormander_book_III}.

\begin{remark}\label{rm_classical}
    Let $\mu\in\mathbb{R}$ (or even $\mu \in \mathbb{C}$).
    Recall that we say a symbol is \textit{classical of order $\mu$} if it is polyhomogeneous with index set
    $
    \mathcal{E}=\{\mu-j:\ j=0,1,2,\dots\}.
    $
    In this case, the polyhomogeneous symbol class is denoted by $\Scl^\mu(\mR^{n-k}; \mR^k)$.
Accordingly, the space $\mathcal{I}_{\mathrm{phg}}^{\,\mathcal{E}-\frac{n}{4}+\frac{k}{2}}(M,K)$ is referred to as the space of
    \emph{classical conormal distributions} of order $\mu-\frac{n}{4}+\frac{k}{2}$, denoted by
    \[
    \mathcal{I}_{\mathrm{cl}}^{\,\mu-\frac{n}{4}+\frac{k}{2}}(M,K).
    \]
\end{remark}
A geometric characterization of the classical Lagrangian distributions by using so-called radial operators of Lagrangian submanifolds is discussed in \cite{Joshi1997intrinsic}.

Recall the principal symbol we defined for Lagrangian distributions in \eqref{def_psv}. 
Using the local representation of
$u \in \Icl^{\mu - \frac{n}{4} + \frac{k}{2}}(M,K)$ in
Definition~\ref{def_Iphg}, the associated amplitude
$a(x'',\xi') \in \Scl^\mu(\R^{n-k};\R^k)$ admits an asymptotic expansion
\[
  a(x'',\xi') \sim \sum_{j=0}^\infty a_{\mu-j}(x'',\xi'),
\]
where each $a_{\mu-j}(x'',\xi')$ is smooth and positively homogeneous of
degree $\mu-j$ in $\xi'$ for $|\xi'|\ge1$.  We denote by $a_\mu$ the leading
homogeneous term.  Then the principal symbol of $u$ at $(x'',\xi')\in N^*K\setminus 0$ is given by
\begin{align}\label{eq_ps_conormal}
  \sigmp(u)(x'',\xi')
    = {(2\pi)^{\frac{n}{4}}} 
      a_\mu(x'',\xi')\,
      |\diff x''|^{\frac12}|\diff \xi'|^{\frac12}.
\end{align}

% \textcolor{red}{I think there is a misprint here: 
% \begin{align}\label{eq_ps_conormal}
% \sigmp(u) = (2\pi)^{-(n+2)/4} e^{i\pi/4} a_\mu(x'', \xi')|\diff x''|^{\frac{1}{2}}|\diff \xi'|^{\frac{1}{2}}.
% \end{align} Also, should it be $e^{i\pi/4}$?}

Next, we establish the following result concerning the product of polyhomogeneous conormal distributions, based on the lemmas in the previous subsection.

% \textcolor{red}{Assume that for all $(z,w)\in\mathcal{E}\times\mathcal{F}$,
% \[
% \Re z,\Re w< -k,
% \qquad
% z,w \notin \mathbb{Z}_{\le -k}.
% \]
% ?}

\begin{prop}\label{pp_product}
    Let $M$ be a smooth $n$-dimensional manifold, $n\ge 2$, and let $K \subset M$ be a smooth submanifold of codimension $k$, $1\le k\le n-1$.  Assume that  
\begin{equation}
\label{eq_10_2_index_set}
    z, w \in \mathbb{C}\setminus \mathbb{Z}, 
    \qquad \Re z< -k, \qquad \Re w < -k,
\end{equation}
for all $(z, w) \in \mathcal{E} \times \mathcal{F}$.
Then for polyhomogeneous conormal distributions
    \[
    u \in \Iphg^{\mathcal{E} - \frac{n}{4} + \frac{k}{2}}(M, K),
    \qquad
    v \in \Iphg^{\mathcal{F} - \frac{n}{4} + \frac{k}{2}}(M, K),
    \]
    the pointwise product $uv$ is well-defined as a distribution.
    Moreover, we can write
    \[
    uv = p_1 + p_2 + q,
    \]
    where
    \begin{align}\label{eq_product_uv}
    p_1 \in \Iphg^{\mathcal{E} - \frac{n}{4} + \frac{k}{2}}(M,K),
    \quad
    p_2 \in \Iphg^{\mathcal{F} - \frac{n}{4} + \frac{k}{2}}(M,K),
    \quad
    q \in \Iphg^{\mathcal{E} + \mathcal{F} - \frac{n}{4} + \frac{3k}{2}}(M,K).
    \end{align}
    In their local representations as in Definition \ref{def_Iphg}, suppose the full symbol of $u$ admits an asymptotic expansion $\sum_{z \in \mathcal{E}} a_z(x'', \xi')$, with each $a_z$ positively homogeneous of degree $z$ in the variable $\xi'$ for $|\xi'|\geq 1$, see (\ref{def_positivelyhomog}), and similarly for $v$, $\sum_{w \in \mathcal{F}} b_w(x'', \xi')$, with each $b_w$ positively homogeneous of degree $w$ in $\xi'$ for  $|\xi'|\geq 1$. Then the full symbol of $q$ has an expansion
    \[
    \sum_{t \in \mathcal{E} + \mathcal{F} + k} c_t(x'', \xi'),
    \]
    where each $c_t$ is positively homogeneous of degree $t=z + w + k$ for $|\xi'|\geq 1$.
    Moreover, for each $t \in (\mathcal{E} + \mathcal{F} + k) \setminus (\mathcal{E} \cup \mathcal{F})$ and $|\xi'|\geq 1$, the symbol $c_t(x'', \xi')$ is given by
    \[
    c_t =  {(2\pi)^{-\frac{n+2k}{4}}}
    \sum_{\substack{z + w = t - k \\ z \in \mathcal{E},\ w \in \mathcal{F}}}
    \ahom_z * \bhom_w
    \]
    where $\ahom_z$ and $\bhom_w$ are the positively homogeneous distributions uniquely determined by  $a_z$ and $b_w$, respectively, see  Lemma \ref{lm_homogeneous}.
    The \emph{fiberwise convolution} $\ahom_z * \bhom_w$ is well-defined as a tempered distribution but is actually smooth when $\xi' \neq 0$, see Lemma \ref{lm_conv_homog} and Lemma \ref{lm_conv_homog_smooth}.
\end{prop}

We emphasize that the choices of $p_1$, $p_2$, and $q$ in the decomposition
\eqref{eq_product_uv} may not be unique, as the intersections
$\mathcal{E} \cap \mathcal{F}$, $\mathcal{E} \cap (\mathcal{E} + \mathcal{F} + k)$,
or $\mathcal{F} \cap (\mathcal{E} + \mathcal{F} + k)$ may not be empty.
However, the conormal distribution $q_t$ given by the positively homogeneous
symbol $c_t$, for $t \in (\mathcal{E} + \mathcal{F} + k) \setminus (\mathcal{E} + \mathcal{F})$,
is always contained in $q$.

Moreover, we emphasize that the principal symbol of a conormal distribution
is well-defined and intrinsic, whereas a full symbol always depends on the
choices of the phase function and local coordinates, and therefore is not
canonically defined.  Here, if we fix the local representation as in
Definition~\ref{def_Iphg}, then the full symbol of a conormal distribution
is determined uniquely up to addition of a symbol in
$S^{-\infty}(\mathbb{R}^{n-k}; \mathbb{R}^k)$.
\begin{proof}[Proof of Proposition \ref{pp_product}]

Since the product of distributions is a local operation, we may insert a partition of unity and reduce to a single coordinate chart
$(x',x'')\in\R^k\times\R^{n-k}$ in which $K=\{x'=0\}$ near a fixed
$x_0\in K$.  We further arrange (shrinking the chart if necessary) that
its closure is compact in $M$, and from now on we assume that $u$ and $v$
are compactly supported inside this chart.

By the assumptions~\eqref{eq_10_2_index_set} and
Remark~\ref{rm_poly_order} we have
\[
u,v\in\Ical^{-n/4-k/2}(M,K),
\]
and therefore by \cite[Theorem~5.4.1]{FIO2}
\[
u,v\in H^s_{\mathrm{loc}}(M)\qquad\text{for all }s<k/2.
\]
Since $1\le k\le n-1$, choose $s$ with $0<s<k/2<n/2$.  On our relatively
compact coordinate patch, the Sobolev embedding theorem then implies
that $u,v\in L^p$ for some $p>2$, hence $uv\in L^{p/2}\subset L^1$.
In particular, the product $uv$ is well defined as a distribution.

We now invoke the oscillatory integral representation of conormal
distributions, so that there exist polyhomogeneous symbols
\[
a \in S_{\mathrm{phg}}^{\mathcal{E}}(\R^{n-k};\R^k), \qquad
b \in S_{\mathrm{phg}}^{\mathcal{F}}(\R^{n-k};\R^k),
\]
for which
\begin{align*}
u(x',x'') = (2\pi)^{\frac{2k-n}{4}}\,
\invFourier\big(a(x'',\cdot)\big)(x'),\\
v(x',x'') = (2\pi)^{\frac{2k-n}{4}}\,
\invFourier\big(b(x'',\cdot)\big)(x'),
\end{align*}
where $a(x'',\cdot)$ and $b(x'',\cdot)$ are viewed as tempered distributions
in $\xi'\in\R^k$, justified by Remark~\ref{rm_poly_order}.
Hence, we get
\[
uv=(2\pi)^{-\frac{n}{2}}(2\pi)^k\,
\invFourier(a)\cdot
\invFourier(b).
\]
Furthermore, by Remark~\ref{rm_poly_order} and the assumptions on the index
sets, there exist $\varepsilon_1, \varepsilon_2>0$ such that
\[
a \in S^{-k-\varepsilon_1}(\R^{n-k};\R^k),\quad
b \in S^{-k-\varepsilon_2}(\R^{n-k};\R^k),
\]
and therefore (for each fixed $x''$),
\[
a(x'',\cdot),\ b(x'',\cdot)\in L^1(\R^k),
\quad\text{locally uniformly in }x''.
\]
Their fiberwise convolution is thus well defined as
\begin{equation}\label{def_fiberwise_conv}
(a*b)(x'',\xi')=\int_{\R^k} a(x'',\eta')\,b(x'',\xi'-\eta')\,d\eta',
\end{equation}
and $a*b\in L^1(\R^k)$ locally uniformly in $x''$.

Since the inverse Fourier transform of an $L^1$-function is given by an
absolutely convergent integral, we may apply the convolution identity for
Fourier transforms \cite[Theorem~8.22]{Fol99} (fiberwise in~$\xi'$), which yields
\begin{equation}\label{eq_225_conv_ident}
(2\pi)^k\,
\invFourier(a)\cdot
\invFourier(b)
=
\invFourier(a*b).
\end{equation}
Consequently,
\[
uv=(2\pi)^{-\frac{n}{2}}\,
\invFourier(a*b),
\]
and therefore the full symbol of the product $uv$ in the above local
coordinates is
\[
{c = (2\pi)^{-\frac{n+2k}{4}}}\,(a*b)(x'',\xi').
\]
% \textcolor{red}{Dear Yang, I think the constant should be $(2\pi)^{-\frac{n+2k}{4}}$, because the inverse Fourier transform introduces a factor of $(2\pi)^{-k}$. Could you please check this again? Thank you very much!}

% \textcolor{blue}{Recall that by Definition~\ref{def_Iphg} we have
% \[
% u(x',x'')
% = (2\pi)^{-\frac{n+2k}{4}}
% \int_{\mathbb R^k} e^{i x'\cdot \xi'}\, a(x'',\xi')\, d\xi'
% = (2\pi)^{-\frac{n-2k}{4}}\, \invFourier a(x',x''),
% \]
% since
% \[
% (2\pi)^{-\frac{n+2k}{4}}
% = (2\pi)^{-\frac{n-2k}{4}} (2\pi)^{-k}.
% \]
% Thus in this normalization,
% \[
% u = (2\pi)^{-\frac{n-2k}{4}} \invFourier a.
% \]
% Now suppose
% \[
% uv = (2\pi)^{-\frac n2} \invFourier(a*b).
% \]
% To write $uv$ in the same form
% \[
% uv = (2\pi)^{-\frac{n-2k}{4}} \invFourier\!\bigl(\sigma(uv)\bigr),
% \]
% we equate
% \[
% (2\pi)^{-\frac{n-2k}{4}}\, \sigma(uv)
% = (2\pi)^{-\frac n2}\, (a*b).
% \]
% Solving for $\sigma(uv)$ gives
% \[
% \sigma(uv)
% = (2\pi)^{-\frac n2 + \frac{n-2k}{4}} (a*b)
% = (2\pi)^{-\frac{n+2k}{4}} (a*b).
% \]
% \[
% \sigma(uv)(x'',\xi') = (2\pi)^{-\frac{n+2k}{4}}\, (a*b)(x'',\xi').
% \]}

Our remaining task is to analyze the symbolic properties of this full symbol. 
% \textcolor{blue}{Since, up to a harmless Fourier–normalization
% constant, this symbol is given by the convolution $c=a*b$, it suffices to
% study the symbolic properties of $c$.}
More explicitly, with the asymptotic expansions of $a$ and $b$, for any $r_1, r_2 \in \mathbb{R}$, we have
        \[
        a = \sum_{z \in \mathcal{E}_0} a_z + a_{r_1}, \quad
        b = \sum_{w \in \mathcal{F}_0} b_w + b_{r_2},
        \]
        where $a_{r_1} \in S^{-r_1}(\mR^{n-k}; \mR^k)$, $b_{r_2} \in S^{-r_2}(\mR^{n-k}; \mR^k)$, and we define
        \[
        \mathcal{E}_0 = \{z \in \mathcal{E}: \Re z > -r_1\}, \quad
        \mathcal{F}_0 = \{w \in \mathcal{F}: \Re w > -r_2\}.
        \]
        As $\mathcal{E}$ and $\mathcal{F}$ are index sets, the sets $\mathcal{E}_0$ and $\mathcal{F}_0$ may be empty or contain only finitely many terms.
        Now, we can write
        \begin{equation}\label{eq_c}
            c =  {(2\pi)^{-\frac{n+2k}{4}}}
            \big(\sum_{z \in \mathcal{E}_0}\sum_{w \in \mathcal{F}_0} a_z * b_w + \sum_{z \in \mathcal{E}_0} a_z* b_{r_2} +
            \sum_{w \in \mathcal{F}_0} b_w * a_{r_1} +
            a_{r_1}*b_{r_2}\big).
        \end{equation}
        In the following, we would like to prove that
        for any fixed number $C_0 > k$, there exist $r_1, r_2 > 0$, such that
        the right-hand side  is given by a sum of finitely many homogeneous symbols, up to remainder terms contained in $S^{-C_0}(\mR^{n-k}; \mR^k)$.
        More precisely, the homogeneous symbols may come from the first three groups and they contribute to the polyhomogeneous symbols $p_1$, $p_2$, and $q$, as stated in this proposition.
        For this purpose, we use Lemma \ref{lm_remaindercontrol}, Lemma \ref{lm_homog_remainder}, and Lemma \ref{lm_conv_homog}.
        For convenience, in some cases below we denote $S^{-C_0}(\mR^{n-k}; \mR^k)$ simply by $S^{-C_0}$.
        Indeed, as we have proved in Lemma \ref{lm_homog_remainder},
        for any $C_0 > k$, the second group contains homogeneous symbols of degrees that are contained in $\lE$, up to a remainder term in $S^{-C_0}$, as long as we choose sufficiently large $r_2$ such that
        \[
        r_2 > \Re z + 2C_0 + 1, \quad r_2 > -\Re z, \quad \forall z \in \lE_0.
        \]
        Similarly, the third group contains homogeneous symbols of degrees that are contained in $\lF$,
        up to a remainder term in $S^{-C_0}$, as long as we choose sufficiently large $r_1$ such that
        \[
        r_1 > \Re w + 2C_0 + 1, \quad r_1 > -\Re w,
        \quad \forall w \in \lF_0.
        \]
         Recall that we assume for every $z \in \lE_0$ and $w\in \lF_0$ one has
         \[
         -r_1 < \Re z < -k, \quad -r_2 < \Re w < -k.
         \]
        Thus, it suffices to choose   $r_1 = r_2 = -k + 2C_0 +1 > C_0$.
        Then the last group is contained in $S^{k-2C_0} \subset S^{-C_0}$, as proved in Lemma \ref{lm_remaindercontrol}.

Thus, it remains to analyze the first group, that is, $a_z * b_w$, when both of them are positively homogeneous of degree $z$ and $w$ respectively, in the variable $\xi'$ for $|\xi'| \geq 1$. 
Here $z, w \in \mC\setminus \mathbb{Z}$ with $\Re z < -k$ and $\Re w < -k$.
By  Lemma \ref{lm_homogeneous}, there exist
 unique homogeneous extension for $a_z$ and $b_w$, given by 
\[
\ahom_z \in C^\infty(\mR^{n-k}; \mathcal{S}'(\mR^k)), \quad 
\bhom_w \in C^\infty(\mR^{n-k}; \mathcal{S}'(\mR^k)),
\] respectively. 
Recall we can write
\[
a_z = (1- \chi)\ahom_z \mod S^{-\infty},\quad 
b_w = (1- \chi)\bhom_w \mod S^{-\infty},
\]
where $\chi \in C_0^\infty(\mR^k)$ is a smooth cutoff such that $\chi(\xi') = 1$ for $|\xi'| \leq 1/2$ and $\chi(\xi')  = 0$ for $|\xi'| \geq 1$.
%%%%%%%%%%%
Note that $(1- \chi)\ahom_z$ and $(1- \chi)\bhom_w$ are positively homogeneous symbols of degree $z$ and $w$ in $\xi'$ for $|\xi'| \geq 1$, respectively.
Then by Lemma \ref{lm_remaindercontrol} and \ref{lm_homog_remainder}, in order to analyze $a_z*b_w$, it suffices to consider the convolution 
$((1- \chi)\ahom_z)* ((1- \chi)\bhom_w)$,
since the remaining terms in $a_z*b_w$ give us symbols in $\Scl^z$, $\Scl^w$, and $S^{-\infty}$.
Therefore, we may simply assume 
\[
a_z = (1- \chi)\ahom_z, \quad b_w = (1- \chi)\bhom_w. 
\]
%%%%%%%%%%%%
Then we write the corresponding classical conormal distributions as
\begin{align*}
&u_z \coloneqq (2\pi)^{-\frac{n-2k}{4}} \invFourier a_z =  (2\pi)^{-\frac{n-2k}{4}}\invFourier \ahom_z - u_R,\\ \quad
&v_w \coloneqq (2\pi)^{-\frac{n-2k}{4}}\invFourier b_w = (2\pi)^{-\frac{n-2k}{4}}\invFourier \bhom_w - v_R,
\end{align*}
where we denote by
\[
u_R:= (2\pi)^{-\frac{n-2k}{4}}\invFourier(\chi \ahom_z), \qquad v_R \coloneqq  (2\pi)^{-\frac{n-2k}{4}}\invFourier(\chi \bhom_w).
\]

Note that $u_R$ and $v_R$ are smooth functions, for example, see \cite[Theorem 7.1.14]{Hormander_book_I}.
Furthermore, we write
\begin{align*}  
u_z v_w 
= (2\pi)^{-\frac{n}{2} +k}(\invFourier \ahom_z)(\invFourier \bhom_w) - u_Rv_w- v_Ru_z - u_R v_R,
\end{align*}
where we used that
\begin{align*}
&   (2\pi)^{-\frac{n-2k}{4}}u_R(\invFourier \bhom_w) + (2\pi)^{-\frac{n-2k}{4}} v_R(\invFourier \ahom_z)\\
=& (2\pi)^{-\frac{n-2k}{4}} u_R(\invFourier( (1-\chi)\bhom_w)) + (2\pi)^{-\frac{n-2k}{4}} v_R(\invFourier ((1-\chi)\ahom_z)) + 2u_R v_R.
\end{align*}
Note that $u$ and $v$ are assumed to be compactly supported in a coordinate patch $(x', x'')$ near a fixed $x_0 \in K$.
But the distributions $u_z$ and $u_w$, as only parts of $u$ and $v$, need not to be compactly supported.
This does not affect the analysis below.

% \textcolor{red}{Dear Yang, Can we replace the part below with the text in blue that follows? 
% I think we do not need to take the Fourier transform or use Lemma~\ref{lm_Fourier_homog}. 
% Please note that suitable normalization constants will need to be added in the blue text.}

{By Lemma~\ref{lm_conv_homog}, we have 
\[
(2\pi)^{-\frac{n}{2} +k}(\invFourier \ahom_z)\cdot (\invFourier \bhom_w)
    = (2\pi)^{-\frac{n}{2}}\, \invFourier (\ahom_z * \bhom_w).
\]
Setting
\begin{align}\label{eq_czwk}
\chom_{z+w+k} :={(2\pi)^{-\frac{n+2k}{4}}} \ahom_z * \bhom_w,
\end{align}
we conclude from Lemma~\ref{lm_conv_homog_smooth} that 
\(
\chom_{z+w+k} \in C^\infty(\mR^{n-k} \times (\mR^k \setminus \{0\}))
\)
and that it is homogeneous of degree \(z+w+k\) in the variable $\xi'$.}

Now to find the symbol of the product $u_z v_w$,
by the analysis above, we can rewrite it as

% \textcolor{red}{Dear Yang, Could you please check the constants below?}
\begin{align*}
u_z v_w &=  (2\pi)^{-\frac{n-2k}{4}}
\big(\invFourier  \chom_{z + w + k}
+ u_R (\invFourier  b_w) + v_R (\invFourier  a_z)\big) \mod C^\infty\\
&=
(2\pi)^{-\frac{n+2k}{4}}
\big(\int_{\mR^k} e^{\iota x' \cdot \xi'}\chom_{z + w + k}(x'', \xi') \diff \xi'
+ \int_{\mR^k} e^{\iota x' \cdot \xi'}u_R(x', x'')b_w(x'', \xi') \diff \xi'\\
&\quad \quad \quad \quad \quad \quad \quad \quad \quad \quad
\quad \quad \quad
+ \int_{\mR^k} e^{\iota x' \cdot \xi'}v_R(x', x'')a_z(x'', \xi') \diff \xi'\big) \mod C^\infty,
\end{align*}
where the first term is a classical conormal distribution with a positively homogeneous symbol given by $\chom_{z+w+k}$ for $|\xi'|\geq 1$, see \eqref{eq_czwk};
the second term can be written as a conormal distribution with a symbol in $\Scl^{w}(\mR^{n-k}; \mR^k)$, by using \cite[Lemma 18.2.1]{Hormander_book_I}; similarly the third one can be written with a symbol in $\Scl^{z}(\mR^{n-k}; \mR^k)$.
When $t = z+w+k \notin (\mathcal{E} \cup \mathcal{F})$, we write the product $u_z v_w$ as
\[
u_z v_w = p_z + p_w + q_{t},
\]
where we have
\[
p_z \in \Icl^{z -\frac{n}{4} + \frac{k}{2}}(M,K), \quad
p_w \in \Icl^{w -\frac{n}{4} + \frac{k}{2}}(M,K), \quad
q_{t} \in \Icl^{t -\frac{n}{4} + \frac{k}{2}}(M,K).
\]
In this case, the symbol of $q_t$  is uniquely given by $c_t = c_{z+w+k}$, see \eqref{eq_czwk}, 
for $|\xi'| \geq 1$.
%where $p_z \in \Iphg^{\mathrm{Re} z -\frac{n}{4} + \frac{k}{2}}(M,K)$, $p_w \in \Iphg^{\mathrm{Re} w -\frac{n}{4} + \frac{k}{2}}(M,K)$, and $q_{z+w+k} \in \Iphg^{\mathrm{Re}(z+w+k) -\frac{n}{4} + \frac{k}{2}}(M,K)$

        To summarize, recall in \eqref{eq_c}, we have
        \[
        c = {(2\pi)^{-\frac{n+2k}{4}}}\big(\sum_{z \in \mathcal{E}_0}\sum_{w \in \mathcal{F}_0} a_z * b_w + \sum_{z \in \mathcal{E}_0} a_z* b_{r_2} +
        \sum_{w \in \mathcal{F}_0} b_w * a_{r_1} +
        a_{r_1}*b_{r_2}\big).
        \]
        For any $C_0 > k$, we have proved the first group contains homogeneous symbols of degrees that are contained in $\lE$, $\lF$, and $(\mathcal{E}_0 + \mathcal{F}_0 + k) \setminus (\mathcal{E} \cup \mathcal{F})$, up to $S^{-\infty}$,
        In particular, those of degrees in $(\mathcal{E}_0 + \mathcal{F}_0 + k) \setminus (\mathcal{E} \cup \mathcal{F})$ will contribute to $q$.
        Then by choosing $r_1 = r_2 > -k + 2C_0 +1> C_0$, the second and third terms contain homogeneous symbols of degrees in $\lE$ and $\lF$, up to remainder terms in $S^{-C_0}$.
        The last term is contained in $S^{-C_0}$ as well.
        As this works for any $C_0 > k$, we get the decomposition $uv= p_1+ p_2 + q$ as claimed.
\end{proof}
The proposition above leads to the following corollary about the powers of classical conormal distributions.
\begin{cor}\label{cor_classical}
    %Let $M$ be a smooth $n$-dimensional manifold and let $K \subset M$ be a smooth submanifold of codimension $k$.
    Let $\mu < -k$ be an irrational real number and $m \geq 2$ be an integer.
    Suppose $u \in \Icl^{\mu - \frac{n}{4} + \frac{k}{2}}(M,K)$.
    Then we can write
    \begin{equation}
    \label{eq_500_g_m}
    u^m = \sum_{j = 1}^m g_j, \quad \text{ with } g_j \in \Icl^{j\mu + (j-1)k-\frac{n}{4} + \frac{k}{2}} (M,K).
    \end{equation}
    Suppose in the local representation as in Definition \ref{def_Iphg}, the full symbol of $u$ is an asymptotic sum $\sum_{j = 0}^{\infty} a_{\mu - j}(x'', \xi')$, where $a_{\mu-j}$ is a positively homogeneous symbol of degree $\mu-j$ in the variable $\xi'$ for $|\xi'| \geq 1$.
    Then the term in the expansion of the full symbol of $u^m$ that has homogeneity $m\mu + (m-1)k$ is given by the $m$-fold fiberwise convolution
\begin{align}\label{def_convolution_amu}
         {(2\pi)^{-\frac{(n+2k)}{4}(m-1)}}\ahom_\mu * \ldots * \ahom_\mu,
    \end{align}
    for $|\xi'| \geq 1$,
    where $\ahom_\mu$ is the positively homogeneous distribution uniquely determined by  $a_\mu$, see  Lemma \ref{lm_homogeneous}.
    The $m$-fold fiberwise convolution is well-defined as a tempered distribution, but is actually smooth when $\xi' \neq 0$, see Lemma \ref{lm_conv_homog} and Lemma \ref{lm_conv_homog_smooth}.
\end{cor}

Thus, using \eqref{def_convolution_amu}, we are capturing the part of $u^m$ that contains the strongest interaction of the leading order singular piece of each of the $m$ factors of $u$.
% Note that for $\mu < -k$, one actually has
% \[
% u^m \in \Icl^{\mu - {n}/{4}+{k}/{2}}(M,K),
% \]
% which is much more singular than the desired term  in $\Icl^{m\mu+ (m-1)k - \frac{n}{4} + \frac{k}{2}}(M,K)$. If we compute the principal symbol of $u^m$, we cannot obtain this desired term.
% The assumption that $\mu$ is irrational is stronger than necessary, but has the benefit of being sufficient for all integer order powers $u^p$ simultaneously.

\begin{remark}\label{rem_product}
The term described in \eqref{def_convolution_amu} represents the
contribution obtained by taking the leading homogeneous symbol $a_\mu$
from each factor of $u$ and performing their iterated fiberwise
convolution.  This produces a positively homogeneous symbol of degree
\[
m\mu + (m-1)k,
\]
corresponding to the strongest interaction of the leading-order
singular pieces of the $m$ factors of $u$.

However, when $\mu < -k$, the power $u^m$ still belongs to
\[
\Ical^{\,\mu - \frac{n}{4} + \frac{k}{2}}(M,K),
\]
because the most singular behaviour of $u^m$ near $K$ is governed by
the original leading index $\mu$.  Consequently, the term of degree
$m\mu+(m-1)k$ is not detected by the principal symbol of $u^m$; it
appears only in the full polyhomogeneous expansion.

Finally, the assumption that $\mu$ is irrational guarantees that all
indices
\[
\mu,\qquad 2\mu + k,\qquad 3\mu + 2k,\quad \dots,\quad m\mu + (m-1)k
\]
are distinct. This
assumption is stronger than strictly necessary, but it is sufficient to
ensure uniqueness of all index contributions for every integer power
$u^m$ simultaneously.
\end{remark}

% We emphasize that later on we would like extract information from the term homogeneous in certain degree, if this term is invariantly defined, from the full symbol of a classical conormal distribution.
% Note that in the expansion of the full symbol, each term is homogeneous and has
% the degree depending on the number of phase variables, for example, the highest degree $ \mu + n/4 - N/2$ actually depends on $N$.
% However, if we always assume to choose a non-degenerate phase function in the local representation, then $N$ is invariantly defined. Especially when $\Lambda = N^*K$, we have $N = \mathrm{codim}(K)$.

\begin{proof}[Proof of Corollary \ref{cor_classical}]
    Let $\lE = \{\mu - l: l = 0, 1, 2, \ldots \}$ be the index set.
    One may prove the $m$-fold fiberwise convolution in \eqref{def_convolution_amu} is well-defined as a tempered distribution by an inductive procedure.
    Essentially, we consider a term in the full symbol expansion of \( u \) which has homogeneity
    \( z_i = \mu - l_i \), for \( i = 1, \ldots, m \) and \( l_i \in \mathbb{N}_0\).
    Then by Proposition \ref{pp_product},  the full symbol of \( u^m\) contains terms
    in $\lE$,  in $\lE + \lE + k$, $\ldots$, and in $\underbrace{\lE + \ldots +  \lE}_{m} + (m-1)k$.
    Thus, it contains terms with homogeneity
    \[
    \left( \sum_{i=1}^{m'} z_i \right) + (m' - 1)k = m' \mu + (m' - 1)k - L, \quad
    L = \sum_{i=1}^{m'} l_i
    \]
    for \( m' = 1, \ldots, m \).
    To find the term homogeneous of degree  \( m\mu + (m - 1)k \), we
    set the equation above equal to \( m\mu + (m - 1)k \).
    Then by the irrationality of \( \mu \), we must have
    \( m' = m \), and subsequently \( L = 0 \), which forces \( l_i = 0 \) for all \( i \).
    {Thus, the term in the expansion of the full symbol of \( u^m \) that has homogeneity
    \( m\mu + (m - 1)k \) comes from the convolution of the leading order amplitude $a_\mu$ of each of the \( m \) factors. More precisely, it is given by the convolution of $\ahom_\mu$ when $|\xi'| \ge 1$, as claimed.}   
\end{proof}
In the following lemma, we explain that the term with the desired homogeneity, see \eqref{def_convolution_amu}, has an invariant interpretation.
For this purpose, recall for a classical conormal distribution $u \in \Icl^{\mu - \frac{n}{4} + \frac{k}{2}}(M,K)$, we define its principal symbol as
\[
 \sigmp(u)(x, \xi)
={(2\pi)^{{n}/{4}}}(F^{-1})^*
\Big(
e^{i\pi N_\phi/4}\,
a_\mu(x, \theta)
\Big|\frac{D(\lambda, \partial_\theta\phi)}{D(x,\theta)}\Big|^{-1/2}
|\diff \lambda|^{1/2}
\Big),
\]
see \eqref{def_psv}, where we assume $\phi(x, \theta) \in C^\infty(\mR^n \times \mR^k)$ is a nondegenerate phase function locally parameterizing the Lagrangian manifold $\Lambda  = N^*K$, $a(x, \theta) \sim \sum_{j=0}^{\infty} a_{\mu - j}(x, \theta)$ is a classical symbol, and $F(x, \theta) = (x, \partial_x \phi)$ is a local diffeomorphism from $C_\phi$ to $\Lambda = N^*K$.
{Recall that we choose local coordinates $(x'', \xi')\in \mR^{n-k} \times \mR^{k}$ on $N^*K$ and
let $\lambda$ be the corresponding local coordinates on $C_\phi$, i.e., $\lambda$ is the pullback of $(x'', \xi')$ under $F$. 
%Here \(N_\phi\) is the Maslov index associated with the phase function. 
As usual, this symbol is invariantly defined after passing to the corresponding half-density; for \(u\) itself we use the coordinate-dependent notation introduced in \eqref{def_psv}.}

In this case, note that $a_\mu$ is positively homogeneous of degree $\mu$ in $\theta$ for $|\theta|\geq 1$.
Since the phase function $\phi$ is positively homogeneous of degree one in $\theta$,
{the factor $|\frac{D(\lambda, \partial_\theta\phi)}{D(x,\theta)}|^{-1/2}$ is positively homogeneous of degree zero.}
The pullback $(F^{-1})^*$, which intertwines the two scaling actions, preserves the positive homogeneity. 
The factor $|\diff \lambda|^{1/2}$ is positively homogeneous of degree $k/2$.
{Therefore, the principal symbol $\sigma_p(u)(x, \xi)$ is positively homogeneous of degree $\mu + k/2$.}

Now recall the analysis in \cite[Section 3.2]{hormander1971fourier}.
If we make a change of variables
\begin{equation}\label{eq_changevariable}
x = x(\tilde{x}), \quad \theta = \theta(\tilde{x}, \tilde{\theta})
\end{equation}
such that the new phase function is $\tilde{\phi} (\tilde{x}, \tilde{\theta}) = \phi(x, \theta)$ and the new leading amplitude is $\tilde{a}_\mu(\tilde{x}, \tilde{\theta})$,
then in the new coordinates one has
\[
u(\tilde{x}) = (2\pi)^{-(n+2k)/4} \int e^{\iota \tilde{\phi}(\tilde{x}, \tilde{\theta})} \tilde{a}_\mu(\tilde{x}, \tilde{\theta})\, \diff \tilde{\theta} + \text{ lower order terms.}
\]
{For the new phase function, the critical manifold is $C_{\tilde{\phi}}$ and 
the change of variables induces a local diffeomorphism from $C_{\tilde{\phi}}$ to $C_\phi$, given by 
\[
\psi: C_{\tilde{\phi}} \rightarrow C_\phi, \quad \psi(\tilde{x}, \tilde{\theta}) = (x(\tilde{x}), \theta(\tilde{x}, \tilde{\theta})).
\]
The new phase function also parameterizes the same Lagrangian submanifold, with the local diffeomorphism 
$
\tilde{F}: C_{\tilde{\phi}} \rightarrow N^*K
$
satisfying $\tilde{F} = F\circ  \psi$. 
%\[
%\begin{aligned}
%C_{\tilde{\phi}} &\rightarrow C_\phi\\
%(\tilde{x}, \tilde{\theta}) \mapsto (x(\tilde{x}), \theta(\tilde{x}, \tilde{\theta})).
%\end{aligned}
%\]}
Now we may use the local coordinates $\tilde{\lambda} = \lambda \circ \psi$ on $C_{\tilde{\phi}}$.}
On the critical manifolds, with \((x,\theta)=\psi(\tilde x,\tilde\theta)\), the transformation law in \cite[Section 3.2]{hormander1971fourier} gives
%Then in \cite[Section 3.2]{hormander1971fourier} it is proved that
\begin{align}\label{eq_amu}
a_\mu(x, \theta)
\Big|\frac{D(\lambda, \partial_\theta\phi)}{D(x,\theta)}\Big|^{-\frac{1}{2}}=  \tilde{a}_\mu(\tilde{x},\tilde{\theta})
\Big|\frac{D(\tilde{\lambda}, \partial_{\tilde{\theta}}\tilde{\phi})}{D(\tilde{x},\tilde{\theta})}\Big|^{-\frac{1}{2}}
\Big|\frac{D\tilde{x}}{Dx}\Big|^{-\frac{1}{2}}.
\end{align}
Indeed, to use the result in \cite[Section 3.2]{hormander1971fourier}, we need to consider the half-density valued distribution $\mathsf{u} = u |g|^{1/4}$, instead of the distribution $u$ itself.
Note that the amplitude in a local representation of $\mathsf{u}$ is given by the one for ${u}$ multiplied by $|\det(g_{jk}(x))|^{1/4}$, which satisfies
\[
|\det(g_{jk}(\tilde{x}))|^{1/4} = |\det(g_{jk}({x}))|^{1/4}\Big|\frac{D\tilde{x}}{Dx}\Big|^{-\frac{1}{2}}.
\]
Therefore, we have \eqref{eq_amu}.
{Furthermore, by identifying $C_{\tilde{\phi}}$ with $C_\phi$ by $\psi$ and using $\tilde{F} = F\circ\psi$, one may apply $(F^{-1})^*$ on both sides to conclude that 
\begin{align}\label{eq_Famu}
(F^{-1})^* \big(a_\mu(x, \theta)
\Big|\frac{D(\lambda, \partial_\theta\phi)}{D(x,\theta)}\Big|^{-\frac{1}{2}}\big)
= 
(\tilde{F}^{-1})^* \big(\tilde{a}_\mu(\tilde{x},\tilde{\theta})
\Big|\frac{D(\tilde{\lambda}, \partial_{\tilde{\theta}}\tilde{\phi})}{D(\tilde{x},\tilde{\theta})}\Big|^{-\frac{1}{2}} \big)
\Big|\frac{D\tilde{x}}{Dx}\Big|^{-\frac{1}{2}}
\end{align}}

The equation \eqref{eq_amu} implies that $a_\mu$ is positively homogeneous of degree $\mu$ in $\theta$ if and only if $\tilde{a}_\mu$ is positively homogeneous of degree $\mu$ in $\tilde{\theta}$, provided both {$a_\mu$ and $\tilde{a}_\mu$} are leading amplitudes using nondegenerate phase functions.
Thus, classical conormal distributions are invariantly defined under coordinate changes and the leading homogeneous amplitude, together with the standard Jacobian half-density factor and the Maslov factor, determines an invariant principal symbol.

Moreover, consider the homogeneous part of the leading amplitude as in Lemma \ref{lm_homogeneous}, i.e., $\ahom_\mu(x, \theta)$ for $a_\mu(x, \theta)$ and $\tilde{a}^{\mathrm{hom}}_\mu(\tilde{x}, \tilde{\theta})$ for $\tilde{a}(\tilde{x}, \tilde{\theta})$.
Then \eqref{eq_amu} 
holds with $a_\mu$ replaced by $\ahom_\mu$ and $\tilde{a}_\mu$ replaced by $\tilde{a}^{\mathrm{hom}}_\mu$, for large $|\theta|$.
This motivates us to define the following fiberwise convolution for the principal symbol.
We define
\begin{align}\label{def_fiberwise_conv_ps}
\sigmp(u) * \sigmp(u)
%\coloneqq {(2\pi)^{-(n+2N)/4}}(F^{-1})^* \big(e^{\iota\pi N/4} (b*b)(x, \theta) |\dif\lambda|^{\frac{1}{2}}\big),
\coloneqq {(2\pi)^{-(n+2k)/4}} (b*b)(x'', \xi') |\dif x''|^{\frac{1}{2}}|\dif \xi'|^{\frac{1}{2}},
\end{align}
{where we write 
\[b(x'', \xi') = (F^{-1})^* \big(e^{\iota\pi N_\phi/4}\ahom_\mu(x, \theta)
\Big|\frac{D(\lambda, \partial_\theta\phi)}{D(x,\theta)}\Big|^{-\frac{1}{2}} \big).\]
Note that $b(x'', \xi')$ is a homogeneous function of degree $\mu$ in $\xi'$ on the Lagrangian $N^*K$, which represents the scalar part of the principal symbol of $u$.
Moreover, $b*b$ is well-defined by Lemma \ref{lm_conv_homog}, {provided $\mu < -k$}.
When we change variables as in \eqref{eq_changevariable}, 
$b$ transforms according to \eqref{eq_Famu}.
Since the factor \(\left|{D\tilde{x}}/{Dx}\right|^{-1/2}\) appearing in \eqref{eq_Famu} depends only on the base variable, it factors out of the fiberwise convolution. 
Here both scalar representatives are expressed with respect to the same fixed local coordinates on \(N^*K\).
%Since \(\Big|\frac{D(\tilde{\lambda}, \partial_{\tilde{\theta}}\tilde{\phi})}{D(\tilde{x},\tilde{\theta})}\Big|\) depends only on the base variable and not on the fiber integration variable, it factors out of the fiberwise convolution. 
Now consider the induced change of coordinates on $N^*K$.
With the transformation laws of both the
half-density factor and the fiberwise integration measure,
the fiberwise convolution satisfies
\[
(\sigmp(u) * \sigmp(u))_x = (\sigmp(u) * \sigmp(u))_{\tilde{x}} \ \big|\frac{D\tilde{x}}{Dx}\big|^{-\frac{1}{2}}.
\]
Here the subscripts \(x\) and \(\tilde x\) denote the scalar coordinate representatives of the same geometric object in the \(x\)- and \(\tilde x\)-coordinate systems, respectively.
}

{Thus, the convolution (\ref{def_fiberwise_conv_ps}) multiplied by $|\det(g_{jk}(x))|^{{1}/{2}}$ is an invariant half-density on $N^*K\setminus 0$.
This is also the invariant symbol associated with the leading term of the homogeneous family of degree $2\mu + k$ in the product \(u^2\).}
Combining with Corollary \ref{cor_classical}, we have the following lemma.

%%%

\begin{lem}
Assume everything as in Corollary~\ref{cor_classical}.  
Recall that the term in the expansion of the full symbol of $u^m$ of homogeneity $m\mu + (m-1)k$ is given by the $m$-fold fiberwise convolution \eqref{def_convolution_amu}.
This term can be  expressed as
\begin{align}\label{def_convolution u}
    \sigma_{m\mu + (m-1)k}(u^m)
    \coloneqq {(2\pi)^{\frac{n}{4}}} \sigmp(u) * \cdots * \sigmp(u),
\end{align}
where the principal symbol $\sigmp(u)$, defined in \eqref{def_psv}, is given by \eqref{eq_ps_conormal} in the local representation of Definition~\ref{def_Iphg}.  
Here the convolution between principal symbols is understood in the scalar representative sense defined in \eqref{def_fiberwise_conv_ps}.

Thus, after multiplying the metric half-density factor,
%by the density factor coming from the
%\(m\)-fold product of \(\mathsf{u} = u |g|^{1/4}\), 
we can identify \eqref{def_convolution u} with
the invariantly defined half-density valued symbol
\[
    %\sigma_{m\mu+(m-1)k}(u^m)\,|\det(g_{jk}(x))|^{m/4} =
    %\sigma_p\bigl(g_m\,|\det(g_{jk}(x))|^{m/4}\bigr),
    \sigma_{m\mu+(m-1)k}(u^m)\,|\det(g_{jk}(x))|^{1/4} =
    \sigma_p\bigl(g_m\,|\det(g_{jk}(x))|^{1/4}\bigr),
\]
which is homogeneous of degree
\(
m\mu+(m-1)k+k/2,
\)
for $g_m$ defined in \eqref{eq_500_g_m}.
\iffalse
Equivalently, after multiplying by \(|\det(g_{jk}(x))|^{m/4}\), this term becomes the invariant homogeneous symbol associated with the product of \(m\) copies of the half-density valued distribution \(u|g|^{1/4}\).
Thus, we can identify \eqref{def_convolution u}—which also equals scalar representive of the principal symbol $\sigmp(g_m)$ of $g_m$ defined in \eqref{eq_500_g_m}, and which is homogeneous of degree $m\mu + (m-1)k + k/2$—with the invariantly defined term
\begin{align}\label{eq_conv_inv}
    \sigma_{m\mu + (m-1)k}(u^m)\, |\det(g_{jk}(x))|^{m/4}.
\end{align}
\fi
\end{lem}
\begin{proof}
    In the local coordinates $(x', x'')$ of $M$, with $K = \{x' = 0\}$, one has
\[
u(x) = (2\pi)^{-\frac{n+2k}{4}} \int_{\mR^k} e^{\iota x' \cdot \xi'} a(x'', \xi') \diff \xi',
\]
and by (\ref{def_psv}) the principal symbol is given by \eqref{eq_ps_conormal}, i.e.,
\[
\sigmp(u) = {(2\pi)^{\frac{n}{4}}}  a_\mu(x'', \xi')|\diff x''|^{\frac{1}{2}}|\diff \xi'|^{\frac{1}{2}}.
\]
Then we have
\[
    g_m = {(2\pi)^{-\frac{(n+2k)}{4}m}}
    \int e^{\iota x' \cdot \xi'}(\ahom_\mu * \ldots * \ahom_\mu)(x'', \xi')
    \diff \xi' + \text{ lower order terms.}
    \]

    Thus, its principal symbol is given by
    \[
    \sigmp(g_m) = {(2\pi)^{\frac{n}{4}}}{(2\pi)^{-\frac{(n+2k)}{4}(m-1)}}(\ahom_\mu * \ldots * \ahom_\mu)(x'', \xi')|\dif x''|^\frac{1}{2}|\dif \xi'|^\frac{1}{2}.
    \]
    Now if we make the same change of variables as in \eqref{eq_changevariable},
    such that the new phase function satisfies $\tilde{\phi} (\tilde{x}, \tilde{\theta}) = x' \cdot \xi'$, the new leading amplitude is $\tilde{a}_\mu(\tilde{x}, \tilde{\theta})$, and the parameterization $\tilde{\lambda}(\tilde{x}, \tilde{\theta}) = (x'', \xi')$ is the same on $C_{\tilde{\phi}}$,
    then on the characteristic manifolds we have
    \[
    a_\mu(x'', \xi') =  \tilde{a}_\mu(\tilde{x}, \tilde{\theta})
    \Big|\frac{D(\tilde{\lambda}, \partial_{\tilde{\theta}}\tilde{\phi})}{D(\tilde{x},\tilde{\theta})}\Big|^{-\frac{1}{2}}
    \Big|\frac{D\tilde{x}}{Dx}\Big|^{-\frac{1}{2}},
    \]
see also \eqref{eq_amu}.
    The same analysis implies the convolution (\ref{def_convolution u}) multiplied by the factor $|\det(g_{jk}(x))|^{{1}/{4}}$ is a half-density on $N^*K$, which is invariantly defined under a change of variables.
\end{proof}

%%%%%%%%%%%%%%%%%
%%%%%%%%%%%%%%%%
%%%%%%%%%%%%%%%%
%%%%%%%%%%%%%%%%
%%%%%%%%%%%%%%%%%%%%%%%%%%%%%%%%%%%%%
\subsection{Products of classical conormal distributions}\label{sec_product}
In the subsection,
let $M$ be a smooth manifold with dimension $n = 4$
and let $K_1, K_2, K_3, K_4$ be its smooth submanifolds  with codimension $k=1$.
We introduce the following definition on the intersection of three or four submanifolds as in \cite[Definition 3.1]{Lassas_Uhlmann_Wang_2018}.
\begin{definition}
    \label{df_intersect}
    We say four $1$-codimensional submanifolds $K_1, K_2, K_3, K_4$ \textit{intersect 4-transversally} if
    \begin{itemize}
        \item[(1)] $K_i, K_j$ intersect transversally at a $2$-codimensional manifold $K_{ij}$, for $i < j$;
        \item[(2)] $K_i, K_j, K_k$ intersect at a $3$-codimensional submanifold $K_{ijk}$, for $i < j < k$;
        \item[(3)] $K_1, K_2, K_3, K_4$ intersect at a point $q\in M$;
        \item[(4)] for any two disjoint index subsets $I_1, I_2 \subset \{1, 2, 3, 4\}$,
        the intersection of $\cap_{i \in I_1} K_i$ and $\cap_{j \in I_2} K_j$ is transversal if not empty.
    \end{itemize}
    If three submanifolds $K_1, K_2, K_3$ satisfy condition (1) and (2), then we say they \textit{intersect 3-transversally}.
\end{definition}
When four submanifolds $K_1, K_2, K_3, K_4$ intersect $4$-transversally at a point $q \in M$, by the definition, the normal covectors $\zeta^j \in N_q^*K_j$, $j = 1,2,3,4$, are linearly independent so that they span the cotangent space $T^*_q M$, see \cite[page 570]{Lassas_Uhlmann_Wang_2018}.
For convenience, we introduce the notations
\[
\Lambda_j=N^*K_j, \qquad \Lambda_{ij} = N^*K_{ij}, \qquad \Lambda_{ijk} =  N^*K_{ijk},
\]
for $i < j < k$,
with $K_{ij} = N^*(K_i \cap K_j)$
and $K_{ijk} = N^*(K_i \cap K_j \cap K_k)$ defined as in Definition \ref{df_intersect}.
We also write $\Lambda_q = T^*_q M \setminus 0$.
We observe that all $\Lambda_j$, $\Lambda_{ij}$, $\Lambda_{ijk}, \Lambda_q$ are smooth conic Lagrangian submanifolds of $T^*M\setminus 0$.
Moreover, for $J = 3$ or $4$, we write
\begin{align}\label{def_Lambdaonetwothree}
\Lambda^{(1)} = \cup_{j=1}^J \Lambda_j, \quad \Lambda^{(2)} = \cup_{1\leq i<j \leq J} \Lambda_{ij}, \quad
\Lambda^{(3)} =  \cup_{1 \leq i<j<k \leq J} \Lambda_{ijk}.
\end{align}
%%%%%%%%%%
We state Lemma \ref{lm_2w}, \ref{lm_3w}, \ref{lm_4w} below, based on \cite{Lassas_Uhlmann_Wang_2018}.
The key difference from the referenced work is that, by assuming $v_j$ are classical conormal distributions, we can show that the strongest interaction part of two, three, or four waves is a classical conormal distribution as well.
Throughout this work, we use $n$ to denote the dimension of $M$, and we focus on the case $n = 4$.

\begin{lem}{\cite[Lemma 3.3]{Lassas_Uhlmann_Wang_2018}}
    \label{lm_2w}
 Suppose $K_1$ and $K_2$ intersect transversally at a $2$-codimensional submanifold $K_{12}$.
    For $\mu_1, \mu_2 \in \mR$, let $v_1 \in \Icl^{\mu_1}(M, K_1)$ and $v_2 \in \Icl^{\mu_2}(M, K_2)$.
    Then
    \[
    v_1 v_2 \in \Icl^{\mu_1, \mu_2 + n/4}(\Lambda_{12}, \Lambda_1) + \Icl^{\mu_2, \mu_1 + n/4}(\Lambda_{12}, \Lambda_2),
    \]
    and microlocally away from $\Lambda_1 \cup \Lambda_2$, one has
    \[
    v_1 v_2 \in \Icl^{\mu_1 + \mu_2 + n/4}(M, \Lambda_{12}).
    \]
    Moreover, for $(q, \zeta) \in \Lambda_{12} \setminus (\Lambda_1 \cup \Lambda_2)$, the principal symbol of $uv$,  see (\ref{def_psv}),
    is homogeneous in $\zeta$ of degree %$(\mu_1 + \mu_2 + n/4) + n/4-1$
    $\mu_1 + \mu_2 + n/2$ and
    given by
    \[
    \sigmp(v_1v_2)(q, \zeta) = (2 \pi)^{-1}|\dif x|^{-1/2}\sigmp(v_1)(q, \zetaone)\sigmp(v_2)(q, \zetatwo),
    \]
    where $x$ is the local coordinates near $q$  in $M$ and the decomposition $\zeta = \zetaone + \zetatwo$ with $\zeta^j \in \Lambda_j$ is unique.

\end{lem}
%%%%%%%%% -change- %%%%%%%%%
For the convenience of the reader, we provide a proof of Lemma \ref{lm_2w} in the appendix, see Appendix \ref{app_proofs}.

Similarly, we can show the following lemma by \cite[Lemma 3.3 and Lemma 3.6]{Lassas_Uhlmann_Wang_2018}.
\begin{lem}
    \label{lm_3w}
    Suppose $K_1, K_2, K_3$ intersects $3$-transversally at $K_{123}$.
    Let $v_j \in \Icl^{\mu_j}(M, K_j)$ for $j = 1,2,3$. Let $\Xi_3 :=\Lambda^{(1)} \cup \Lambda^{(2)}$. Then microlocally away from $\Xi_3$,
    we have
    \[
    v_1 v_2 v_3 \in \Icl^{(\mu_1 + \mu_2 + \mu_3) + n/2}(M,\Lambda_{123}).
    \]
    Moreover, for $(q, \zeta) \in \Lambda_{123} \setminus \Xi_3$, the principal symbol of $v_1v_2v_3$, see (\ref{def_psv}), is homogeneous in $\zeta$ of degree %$(\mu_1 + \mu_2 + \mu_3 + n/2) + n/4 - 3/2$
    $\mu_1 + \mu_2 + \mu_3 + 3n/4$, given by
    \[
    \sigmp(v_1v_2v_3)(q, \zeta) = (2 \pi)^{-2}|\dif x|^{-1}\sigmp(v_1)(q, \zetaone)\sigmp(v_2)(q, \zetatwo)\sigmp(v_3)(q, \zetaone),
    \]
    where $x$ is the local coordinates near $q$ in $M$ and the decomposition $\zeta = \zetaone + \zetatwo + \zetathree$ with $\zeta^j \in \Lambda_j$  is unique.
\end{lem}

We can show the following lemma by \cite[Lemma 3.3 and Lemma 3.8]{Lassas_Uhlmann_Wang_2018}.
\begin{lem}
    \label{lm_4w}
    Suppose $K_1, K_2, K_3, K_4$ intersects $4$-transversally at $q \in M$.
    Let $v_j \in \Icl^{\mu_j}(M, K_j)$ for $j = 1,2,3,4$.  Let $\Xi_4 := \Lambda^{(1)} \cup \Lambda^{(2)} \cup \Lambda^{(3)}$.  Then microlocally away from $\Xi_4$, we have
    \[
    v_1 v_2 v_3 v_4\in \Icl^{\mu_1 + \mu_2 + \mu_3 + \mu_4 + 3n/4}(M,\Lambda_q).
    \]
    Moreover, for $(q, \zeta) \in \Lambda_q \setminus \Xi_4$, the principal symbol of $v_1v_2v_3v_3$ is homogeneous in $\zeta$ of degree %$(\mu_1 + \mu_2 + \mu_3 + \mu_4 + (3n)/4) + n/4 - 2$
    $\mu_1 + \mu_2 + \mu_3 + \mu_4 + n$, given by
    \[
    \sigmp(v_1v_2v_3v_4)(q, \zeta) = (2 \pi)^{-3} |\diff x|^{-3/2}\prod_{j=1}^{4}\sigmp(v_j)(q, \zeta^j),
    \]
    where $x$ is the local coordinates near $q$ in $M$ and the decomposition $\zeta = \sum_{j=1}^4 \zeta^j$ with $\zeta^j \in \Lambda_j$  is unique.
\end{lem}

In the following, suppose $K_1, K_2, K_3, K_4$ intersects $4$-transversally at $q \in M$.
For $w_j \in \Icl^{\mu_j}(M, K_j), j = 1,2,3,4$,
we analyze a model term
\[
U_{\alpha+\beta} = w_1^{\alpha}(\bar{w}_1)^{\beta} w_2 w_3 w_4,
\]
using Corollary \ref{cor_classical} and the lemmas above.
For convenience, we introduce the following notations, according to Corollary \ref{cor_classical}.
\begin{definition}\label{def_sigmau}
    Let $K \subset M$ be a smooth submanifold with codimension $k =1$.
    Let $\mu < -{k}/{2} -{n}/{4}$ be an irrational real number, where recall $n = \dim(M)$.
    Let $m \geq 2$ be an integer.
    For $u \in \Icl^{\mu}(M, K)$ and $(q, \zeta) \in N^*K$, we define
    \[\sigma_{(\mu + {n}/{4} - {k}/{2})m + (m-1)k}(u^m)(q, \zeta) \coloneqq  {(2\pi)^{\frac{n}{4}}}\sigmp(u) * \ldots * \sigmp(u)(q, \zeta),
    \]
    see (\ref{def_convolution u}) and (\ref{def_fiberwise_conv_ps}) for the definition of the fiberwise convolution.
    Note that the term $\sigma_{(\mu + {n}/{4} - {k}/{2})m + (m-1)k}(u^m)$ is homogeneous in $\zeta$ of degree
    \[
    (\mu + {n}/{4} - {k}/{2})m + (m-1)k + {k}/{2}
    \]
    and is invariantly defined in the sense of (\ref{def_convolution u}).
    %Suppose locally $u$ is written as an oscillatory integral with a non-degenerate phase function.
    %We use $\sigma_{m}(u^p)$ to denote the term (\ref{def_convolution u}), which is homogeneous of degree $m$ and is invariantly defined in the sense of (\ref{eq_conv_inv}).
    For given $\mu$ and an integer $N$, for convenience we define
    \[
    \mu(m, N) := (\mu + \frac{n}{4} - \frac{k}{2})m + (m-1) +  (N-1) (\mu +\frac{n}{4}),
    \]
    which gives the degree of homogeneity of the amplitude associated with the targeted term in the product of conormal distributions as below.

\end{definition}
%%%%%%%%%%%%%%%%%%%
\begin{lem}
    \label{cl_conv}
    Let $K \subset M$ be a smooth submanifold with codimension $k =1$.
    Let $\mu < -{k}/{2} -{n}/{4}$ be an irrational real number and $\alpha, \beta \in \mathbb{N}$ with $\alpha+ \beta \geq 2$.
    Let $v_1 \in \Icl^\mu(M, K)$.
    Then
    \[
    v_1^{\alpha}(\bar{v}_1)^{\beta} \in \sum_{j=1}^{\alpha + \beta} \Icl^{\mu(j, 1) - {n}/{4} + {k}/{2}}(M, K).
    \]
    Moreover, for $(q, \zetaone) \in N^*K$,
    the term homogeneous of degree $\mu(\alpha+\beta,1) + k/2$ in the full symbol (in any local presentation with a non-degenerate phase function) is corresponding to the $(\alpha+\beta)$-fold fiberwise convolution
    \begin{equation}
        \label{eq_pconv}
        \begin{aligned}
            &\sigma_{\mu(\alpha+\beta,1)}(v_1^{\alpha}(\bar{v}_1)^{\beta})(q, \zetaone)\\
            =& {(2\pi)^{\frac{n}{4}}} \underbrace{\sigmp(v_1) \ast \ldots \ast \sigmp(v_1) }_{\alpha} \ast
            \underbrace{\sigmp(\bar v_1) \ast \ldots \ast \sigmp(\bar v_1) }_{\beta}(q, \zetaone).
        \end{aligned}
    \end{equation}
\end{lem}

%%%%%%%%%%%%%%%%%%%%%%%
\begin{remark}
    \label{rm_v1pick}
    %{\teal (Put it somewhere later)}
    %%%%%%%%%%%%% 
    %By choosing $f_1$ to be real-valued, the {leading order term} of the microlocal solution $v_1$ to $\square_{g, A_0, h_0} (v_1) = f_1$ can be regarded as a real-valued distribution.  It follows that
    %\[
    %{\sigmp(\bar v_1)(q, \zetaone) =\overline{\sigmp(v_1)(q, -\zetaone)} = \sigmp(v_1)(q, \zetaone),}
    %\]
    %see also Lemma \ref{lm_pld}.
    %%%%%%%%%%%%
    One can choose a complex-valued classical conormal source \(f_1\) such that, in a local conormal symbol trivialization near \(q\),
    \[
    \sigma_p(\overline v_1)(q,\zetaone)= \overline{\sigmp(v_1)(q, -\zetaone)} = 
    \sigma_p(v_1)(q,\zetaone),
    \qquad
    \zetaone\in N_q^*K_1\setminus 0.
    \]
    Indeed, by Proposition \ref{pp_Qah} and Lemma \ref{lm_pld},  the propagation of the principal symbol along each of the two
    forward null bicharacteristics ending at $(q,\zetaone)$ and
    $(q,-\zetaone)$ is given by an invertible linear map between
    the corresponding principal symbol fibers.
    Since the source is allowed to be complex-valued, its principal
    symbols in the two opposite cotangent directions can be
    prescribed independently.
    Consequently, by choosing the source $f_1$ with suitable principal symbols in both
    directions, we can arrange that the leading homogeneous
    amplitude $a$ of $v_1$ in the local representation such that the equation above holds.

    Then (\ref{eq_pconv}) can be written as
    \begin{align*}
    \sigma_{\mu(\alpha+\beta,1)}(v_1^{\alpha}(\bar{v}_1)^{\beta})(q, \zetaone)
    =&(2\pi)^{-(\alpha+ \beta-1)}  \underbrace{\sigmp(v_1) \ast \ldots \ast \sigmp(v_1) }_{\alpha+\beta}(q, \zetaone)\\
    =&\sigma_{\mu(\alpha+\beta,1)}(v_1^{\alpha+\beta})(q, \zetaone).
    \end{align*}
    In particular, for fixed $(q, \zetaone) \in \Lambda_1$, we can choose $f_1$ such that
    \[
    \sigma_{\mu(\alpha+ \beta, 1)}(v_1^{\alpha}(\bar{v}_1)^{\beta})(q, \zetaone) \neq 0.
    \]
\end{remark}
%%%%%%%%%%%%%%%%%%%%%%%%

Next, combining Lemma \ref{cl_conv} and \ref{lm_4w}, we have the following lemma that describes the singularities of $U_{\alpha+\beta}$.

\begin{lem}
    \label{lm_psmodel}
    Let $K_j \subset M$, $j=1,2,3,4$, be smooth submanifolds with codimension $k=1$, such that they intersect $4$-transversally at $q \in M$.
    Let $\mu < -{k}/{2} -{n}/{4}$ be an irrational real number and $\alpha, \beta \in \mathbb{N}$ with $\alpha+ \beta \geq 2$.
    Suppose $w_j \in \Icl^{\mu} (M, K_j)$ and
    \[
    U_{\alpha+\beta} = {w}_1^{\alpha} \bar{w}_1^{\beta} w_2 w_3 w_4.
    \]
    Let $\Xi_4 :=\Lambda^{(1)} \cup \Lambda^{(2)} \cup \Lambda^{(3)}$.
    Then microlocally away from $\Xi_4$, we have
    \[
    U_{\alpha+\beta}\in \sum_{j=1}^{\alpha+\beta} \Icl^{\mu(j, 4) - n/4 + k/2}(M,\Lambda_q).
    \]
    Moreover, for $(q, \zeta) \in \Lambda_q \setminus \Xi_4$,
    the term homogeneous of degree  $\mu(\alpha+ \beta, 4) + k/2$ in the full symbol (in any local representation with a non-degenerate phase function) corresponds to
    \begin{equation}
        \label{eq_psmodel}
        \begin{aligned}
            &\sigma_{\mu(\alpha+ \beta, 4)}(U_{\alpha+\beta})(q, \zeta)\\
            = & (2\pi)^{-3}|\dif x|^{-3/2} \sigma_{\mu(\alpha+ \beta, 1)}(w_1^{\alpha}(\bar{w}_1)^{\beta})(q, \zetaone) \prod_{j=2}^{4} \sigmp(w_j)(q, \zeta^j),
        \end{aligned}
    \end{equation}
    where $x$ is the local coordinates near $q$ in $M$ and the decomposition $\zeta = \sum_{j=1}^4 \zeta^j$ with $\zeta^j \in \Lambda_j$ is unique. The term $\sigma_{\mu(\alpha+ \beta, 1)}(w_1^{\alpha}(\bar{w}_1)^{\beta})$ is given by  Lemma \ref{cl_conv}.
\end{lem}

\begin{proof}
    By Lemma \ref{cl_conv}, we can decompose ${w}_1^{\alpha} \bar{w}_1^{\beta}$ as
    \[
    {w}_1^{\alpha} \overline{w}_1^{\beta} = \sum_{j=1}^{\alpha + \beta} g_j, \quad \text{ where } g_j \in \Icl^{\mu(j,1) -n/4 + k/2}(M, K_1)
    \]
    with
    \[
    \sigma_{\mu(\alpha+ \beta, 1)}(w_1^{\alpha}(\bar{w}_1)^{\beta}) (q, \zetaone)= \sigma_{\mu(\alpha+ \beta, 1)}(g_{\alpha+\beta})(q, \zetaone)
    \]
    given by the $(\alpha+\beta)$-fold fiberwise convolution.
    For each $g_l$, we compute $g_l w_2 w_3 w_4$ by Lemma \ref{lm_4w} to have
    \[
    g_j w_2 w_3 w_4 \in \Icl^{\mu(j, 4) - n/4 + k/2}(M, \Lambda_q)
    \]
    microlocally away $\Xi_4$. This implies the first statement for $U_{\alpha+\beta}$.

    Now consider a local representation of $U_{\alpha+\beta}$ with a non-degenerate phase function. In general, the term homogeneous of degree $\mu(\alpha+ \beta, 4) $ in the full symbol of $U_{\alpha+\beta}$ could come from the homogeneous terms  in $g_j w_2 w_3 w_4$ for different $j = 1, \ldots, \alpha+ \beta$ and $i \in \mathbb{N}$,
    i.e.,
    \[
        \mu(\alpha+ \beta, 4) = (\mu + \frac{n}{4} - \frac{k}{2})j + (j-1) + 3(\mu + \frac{n}{4})-i.
    \]
    But since $\mu$ is irrational,  the only choice is $j = \alpha+ \beta$ and $i = 0$.  Therefore, this term comes from $g_{\alpha + \beta} w_2 w_3 w_4$ and by Lemma \ref{lm_4w}, we have
    \begin{align*}
    &\sigma_{\mu(\alpha+ \beta, 1)}(g_{\alpha+\beta})(q, \zeta) \\
    = &(2 \pi)^{-3} |\diff x|^{-3/2}\sigma_{\mu(\alpha+ \beta, 1)}(g_{\alpha+\beta})(q, \zetaone)\sigmp(w_2)(q, \zetatwo)\sigmp(w_3)(q, \zetathree)\sigmp(w_4)(q, \zetafour).
    \end{align*}
\end{proof}
%%%%%%%%%%%%%%%%
%\subsection{}\label{sec_classical_causal}
Recall the definitions in \eqref{def_Lambdaonetwothree}.
We denote the flowout of
$
\Lambda^{(3)} \cap \textrm{Char}(\Box_{g,A_0,h_0})
$
 under the null bicharacteristics of $\Box_{g,A_0,h_0}$ in $T^*M$
by
\begin{align*}
    \Lambda^{(3), g} = \{(z, \zeta) \in T^*M: \ \exists \ (y, \eta) \in \Lambda^{(3)}\cap & \textrm{Char}(\Box_{g,A_0,h_0}) \text{ and } s\in \mR\\ &\quad \quad \text{ such that } {(z, \zeta) \in \Theta^+_s({y, \eta})} \}.
\end{align*}
We define
\begin{equation}
    \label{def_Gammas0}
    \Gamma({\vec{x}, \vec{w}}, \kappa_0) =  \Lambda^{(1)} \cup \Lambda^{(2)} \cup \Lambda^{(3)} \cup \Lambda^{(3),g},
\end{equation}
which depends on the parameter $\kappa_0$ by definition.
This set containing all possible singularities produced by the interaction of at most three distorted plane waves.

Recall the microlocal construction of the solution $v$ to the linear problem \eqref{eq_linear} in Section \ref{subsec_causal}.
By \cite[page 497]{Melrose_Uhlmann_1979}, the principal symbol of $v$ satisfies the transport equation  (\ref{eq_transp}) with an initial condition, which admits a unique homogeneous solution, provided $f$ a classical conormal distribution.
One can proceed by induction to construct lower order terms of $v$ by solving inhomogeneous transport equations.
This implies that away from $\supp(f)$, the solution $v$ is a Lagrangian distribution with a classical symbol.
For more details, see \cite[Section 5]{Melrose_Uhlmann_1979}, we have the following lemma.
%%%%%%%%%%
\begin{lem}
    \label{lm_psmodel2}
    Assume everything in Lemma \ref{lm_psmodel}.
    Recall $n=4$ and $k=1$.
    Let $\Lambda_q^g$ be the flowout of $\Lambda_q$ the null bicharacteristics of $\Box_{g,A_0,h_0}$ in $T^*M$.
    Then microlocally away from $\Gamma({\vec{x}, \vec{\xi}},\kappa_0)$, see (\ref{def_Gammas0}), we have
    \[
    Q_{g,A_0, h_0}(U_{\alpha+\beta}) \in \sum_{l=1}^{\alpha+\beta} \Icl^{\mu(l, 4) -2}(\Lambda_q^g \setminus \Lambda_q).
    \]
    If $(y, \eta) = {\Theta^+_s(q, \zeta)}$ with $(q, \zeta) \in \Lambda_q$ is away from $\Gamma({\vec{x}, \vec{\xi}},\kappa_0)$, then
    \begin{equation}
        \label{eq_psmodel2}
        \begin{aligned}
            &\sigma_{\mu(\alpha+ \beta, 4)- 3/2}(\Qg(U_{\alpha+\beta}))(y, \eta)
            = (2\pi)^{-(\alpha+ \beta+2)} \mQ(y, \eta,q, \zeta) \\
            &  \quad \quad \quad  \times (\Theta_s^{-1})^*\big(|\dif x|^{-3/2}
            \sigma_{\mu(\alpha+ \beta,1)}(w_1^{\alpha}(\overline{w}_1)^{\beta})(q, \zetaone)
            \prod_{j=2}^{4} \sigmp(w_j)(q, \zeta^j)\big),
        \end{aligned}
    \end{equation}
    where $x$ is the local coordinates near $q \in M$ and the decomposition $\zeta = \sum_{j=1}^4\zeta^j$ with $\zeta^j \in \Lambda_j$ is unique.
    The symbol $\sigma_{\mu(\alpha+\beta, 1)}(w_1^{\alpha}(\overline{w}_1)^{\beta})$ is given by the $(\alpha+\beta)$-fold fiberwise convolution in Lemma \ref{cl_conv}.
\end{lem}

\begin{proof}
    By Lemma \ref{lm_psmodel}, away from $\Xi_4$ we can decompose $U_{\alpha+\beta}$ as
    \[
    U_{\alpha+\beta} = \sum_{l=1}^{\alpha + \beta} u_l, \quad \text{ where } u_l \in \Icl^{\mu(l, 4) - 1/2}(M, \Lambda_q),
    \]
    with $\sigma_{\mu(\alpha+ \beta, 4)-3/2}(U_{\alpha+\beta}) = \sigmp(u_{\alpha+ \beta})$ given by (\ref{eq_psmodel}).
    For each $u_l$, we compute $\Qg(u_l)$ by Proposition \ref{pp_Qah} to have
    \[
    \Qg(u_l) \in \Icl^{\mu(l, 4) - 2}(\Lambda_q^g \setminus \Lambda_q),
    \]
    microlocally away from $\Gamma({\vec{x}, \vec{\xi}},\kappa_0)$.

    Now consider a local representation of $\Qg(U_{\alpha+\beta})$ with non-degenerate phase function away from $\Gamma({\vec{x}, \vec{\xi}},\kappa_0)$ and $\Lambda_q$.  The term homogeneous of order $\mu(\alpha+ \beta, 4) - 1/2$ could come from
    the homogeneous terms in $\Qg(u_l)$ for different $l = 1, \ldots, \alpha+ \beta$ and $j \in \mathbb{N}$, i.e.,
    \[
    \mu(\alpha+ \beta, 4) -3/2 =  (\mu + 1/2)l +(l-1) + 3(\mu+ 1) - j - 3/2.
    \]
    But since $\mu$ is irrational, we must have $l = \alpha+ \beta$ and $j = 0$. Therefore, if $(y, \eta)$ is a lightlike covector lying along a forward null bicharacteristic of $\Box_{g,A_0,h_0}$ starting from $(q, \zeta) \in \Lambda_q$ and
    is away from $\Gamma({\vec{x}, \vec{\xi}},\kappa_0)$, then
    \begin{align*}
        &\sigma_{\mu(\alpha+ \beta, 4)-3/2}(\Qg(U_{\alpha+\beta}))(y, \eta)
        = \sigma_{\mu(\alpha+ \beta, 4)-3/2}(\Qg(u_{\alpha+\beta}))(y, \eta) \\
        = & \mQ(y, \eta, q, \zeta) (\Theta_s^{-1})^*\big(\sigmp(u_{\alpha+\beta})(q, \zeta)\big) = \mQ(y, \eta, q, \zeta) (\Theta_s^{-1})^*\big( \sigma_{\mu(\alpha+ \beta, 4)}(U_{\alpha+\beta})(q, \zeta)\big).
    \end{align*}
\end{proof}
%%%%%%%%%%%%%%%%

\section{Recovery for lower order nonlinearities}
In this section, we would like to reconstruct the lower order nonlinear coefficient $A_1$ and $h_1$, from the knowledge of the source-to-solution map, using the interaction of three waves.
For this purpose, we first derive the asymptotic expansion of the solution, analyze the singularities produced by the interaction of distorted plane waves, and then propose geometric constructions for the recovery.
\subsection{Asymptotic expansion}\label{sub_asymp}
Throughout the paper, we consider $J = 3$ or $4$.
{For $j = 1, \ldots J$, let $\varepsilon_j$ be small parameters and let
\begin{equation}\label{def_f_asymp}
f = \sum_{j=1}^J \varepsilon_j f_j
\end{equation}
be the source in \eqref{eq_source-problem}, where we write $\vec{\varepsilon} = (\varepsilon_1, \ldots, \varepsilon_J)$.
In the following, we choose the integer $k \geq 4$, in which case both $E^k([0,T]\times X)$ and $E^{k-1}([0,T]\times X)$, for the definition see (\ref{def_Ek}),
are algebras.
See \cite[Appendix III.3]{choquet2009general} and \cite{lassas2021stability}, also Lemma \ref{lm_normineq}.
By Section \ref{sec_well_source}, with sufficiently small $r>0$, for any $f \in \mathcal{H}^k(V, r)$, the nonlinear problem (\ref{eq_source-problem}) has a unique solution $u \in E^k([0,T]\times X)$, satisfying
\[
\|u\|_{E^k} \leq C \|f\|_{E^k},
\]
{where $C$ denotes a generic positive constant only depending on $k$, $T$, $(M ,g)$, and $A, h$.}
We derive the asymptotic expansion of $u$ below, as the small parameter $\varepsilon_j$ $j = 1, \ldots, J$, goes to zero.
Note that the linear problem
\begin{equation*}
    \begin{aligned}
        \square_{g,A_0, h_0} v &= f, & \  & \mbox{in } (0, T)\times X,\\
        v  = \partial_t v &= 0, & \ &\mbox{for } t = 0,\\
    \end{aligned}
\end{equation*}
 has a unique solution
\begin{equation}
    \label{eq_3_0}
    v =  \sum_{j=1}^J \varepsilon_j v_j
\end{equation}
with $v_j = {\invbox}(f_j)$, where $\invbox$ is the causal inverse.
Moreover, by Proposition \ref{pp_linear}, one has $\|v\|_{E^k} \leq C \|f\|_{E^k}$.
\begin{Dquote}
{\teal \textbf{Below are some comments and questions.} The updated version of this part is starting from page 52.}

\textcolor{blue}{Then \eqref{eq_source-problem} and \eqref{eq_sq} imply
\begin{equation}
    \label{eq_3_1}
        \Box_{g, A_0,h_0}(u-v) + F[u]=0,
\end{equation}
where the nonlinear term $F[u]$ is given by
\begin{equation}
\label{eq_3_2}
\begin{aligned}
F[u]
= {} & -\iota \,(\diff^* \tilde A(x,u))\,u
      + 2\iota\,\langle \tilde A(x,u), \diff u\rangle_g \\
&\quad + \langle \tilde A(x,u), \tilde A(x,u)\rangle_g\,u
      + 2\langle A_0(x), \tilde A(x,u)\rangle_g\,u
      + \tilde h(x,u)\,u.
\end{aligned}
\end{equation}}

\textcolor{blue}{Recall that we use the shorthand notation $\tilde A(x,u)=\tilde A(x,|u(x)|^2)$.
Since $\tilde A \colon M \times \mathbb{R} \to T^*M$ is such that the map
\[
\mathbb{R} \ni \tau \mapsto \tilde A(\cdot,\tau) \in C^\infty(M;T^*M)
\]
is $C^\infty$, and $\tilde A(x,0) = 0$, it admits the Taylor expansion
\[
\tilde{A}(x, \tau) = \sum_{m=1}^{\indexN} A_m(x)\, \tau^m + A_{R, \indexN}(x, \tau)\, \tau^{\indexN+1},
\]
where
\[
A_{R,\indexN}(x, \tau)
= \frac{1}{\indexN!} \int_0^1 (1-s)^{\indexN}\,\partial_\tau^{\indexN+1} \tilde{A}(x, s\tau)\, \diff s
\]
is the remainder term. Note that $A_{R,\indexN}(x, \tau)$ is smooth in $(x,\tau)$.
This implies
\begin{align}\label{eq_AR}
\tilde{A}(x, u)
= \sum_{m=1}^{\indexN} A_m(x)\, u^m \bar{u}^{\,m}
  + A_{R, \indexN}(x, u\bar{u})\, u^{\indexN+1} \bar{u}^{\,\indexN+1}.
\end{align}
Similarly, we can write
\begin{align}\label{eq_hR}
\tilde{h}(x, u)
= \sum_{m=1}^{\indexN} h_m(x)\, u^m \bar{u}^{\,m}
  + h_{R, \indexN}(x, u\bar{u})\, u^{\indexN+1} \bar{u}^{\,\indexN+1},
\end{align}
for some smooth function $h_{R,\indexN}(x, \tau)$.}

\textcolor{blue}{Substituting \eqref{eq_AR} and \eqref{eq_hR} into \eqref{eq_3_2}, and using \eqref{eq_formula_d},
we see that the nonlinearity $F[u]$ can be written as
\[
F[u]=\sum_{m=1}^N F_{2m+1}[u]+\sum_{m=1}^{2N} \tilde F_{2m+1}[u]+F_{R,N}[u],
\]
where for $m=1,\dots,N$,
\begin{align*}
F_{2m+1}[u]
={}& \iota \,\big\langle A_m, \diff (u^{m+1}\overline{u}^{\,m})+ u^m\overline{u}^{\,m}\diff u\big\rangle_g
+\big(-\iota (\diff^* A_m)+h_m\big)\,u^{m+1}\overline{u}^{\,m},
\\
\tilde F_{2m+1}[u]
={}& \sum_{\substack{j+l=m\\ 0\le j,l\le N}} \langle A_j, A_l\rangle_g\, u^{m+1}\overline{u}^{\,m},
\qquad m=1,\dots,2N,
\end{align*}
and the remainder term $F_{R,N}[u]$ is given by
\begin{align*}
F_{R,N}[u]
={}& -\iota\,\Big(\diff^*\!\big(A_{R,N}\,u^{N+1}\overline{u}^{\,N+1}\big)\Big)\,u
+2\iota\,\Big\langle A_{R,N}\,u^{N+1}\overline{u}^{\,N+1},\diff u\Big\rangle_g  +h_{R,N}\,u^{N+2}\overline{u}^{\,N+1} \\
&\quad +2\sum_{j=0}^N\langle A_{j}, A_{R,N}\rangle_g \,u^{j+N+2}\overline{u}^{\,j+N+1}
+\langle A_{R,N}, A_{R,N}\rangle_g\,u^{2N+3}\overline{u}^{\,2N+2}.
\end{align*}}

\textcolor{teal}{\textbf{My question:} Dear Katya, my intention in (4.11) was not to keep all finite polynomial terms generated by the first $N$-finite terms of $\tilde{A}$ and $\tilde{h}$. 
Rather, we wanted to isolate only the terms with the basic structures
\[
u^{m+1}\bar u^m,\qquad u^m\bar u^m\diff u, \qquad u^{m+1} \bar u^{m-1} \diff \bar u,
\qquad \text{when } 1\leq m\leq N,
\]
and to put every remaining term into a higher-order analytic remainder. Thus my previous \(\mathcal F_{R,N}\) includes not only the Taylor remainders involving \(A_{R,N}\) and \(h_{R,N}\), but also the higher finite products
\[
\langle A_\alpha,A_\beta\rangle_g u^{\alpha+\beta+1}\bar u^{\alpha+\beta},
\qquad \text{when }\alpha+\beta>N.
\]
This is more convenient for the $(2N+1)$-th order linearization that we consider later, since only the terms with the basic structures above contribute to the $(2N+1)$-th order linearization, while the remaining terms can be treated as higher-order remainders.
It might be not very clear from the previous wording. I revised this part below to make the structure of the remainder explicit, so that the later Sobolev/Moser estimates can be applied directly.
}

\textcolor{red}{I think the representation of the nonlinearity in \eqref{eq_FR}–\eqref{def_FRN} is problematic for the purposes of analysis.
Although it is formally correct to absorb all higher–order terms into a remainder $\mathcal{F}_{R,N}$, the notation $\mathcal{F}(x,u)$ suppresses the essential dependence of $F$ on $\bar u$, $\diff u$, and $\diff \bar u$. This dependence is crucial for the well–posedness argument, since the contraction estimates are carried out in Sobolev spaces and rely on Moser–type inequalities for products and compositions involving derivatives.}

\textcolor{teal}{
I understand your concern and I agree that the notation $\mathcal{F}(x,u)$ is not very explicit about the dependence on $\bar u$, $\diff u$, and $\diff \bar u$. In previous version, we emphasize that one should not forget the dependence of the nonlinearity on $\bar u$, $\diff u$, and $\diff \bar u$ by writing $\mathcal{F}(x,u)$.
Now we use $\mathcal{F}[u]$ to denote the nonlinearity as you suggested.
}

\textcolor{red}{Moreover, the decomposition in \eqref{eq_FR} does not distinguish terms by derivative order, which prevents one from verifying the required tame estimates and Lipschitz continuity of the nonlinear map in the energy space. For this reason I prefer to keep the explicit decomposition \eqref{eq_3_2}–\eqref{eq_AR}–\eqref{eq_hR}, where each term is written in a form that allows direct application of Moser estimates and energy bounds.}

\textcolor{teal}{
The decomposition in \eqref{eq_FR} only distinguishes terms by the order of nonlinearity, but not by the order of derivatives. 
This decomposition is used to prove the remainder estimates of the expansion of $u$, see \eqref{def_asymp_three}.
Later after we rewrite the nonlinearity in \eqref{def_Fterm}, we will see different terms distinguished by the order of derivatives, and we can apply Moser estimates to each term directly.}

For $N=1$, the nonlinearity $F[u]$ takes the form
\[
F[u]=F_{3}[u]+\tilde F_{3}[u]+\tilde F_{5}[u]+F_{R,1}[u],
\]
where
\begin{align*}
F_{3}[u]
={}& \iota \,\big\langle A_1,\diff (u^{2}\overline{u})+ u\overline{u}\,\diff u\big\rangle_g
+\big(-\iota (\diff^* A_1)+h_1\big)\,u^{2}\overline{u},
\end{align*}
and
\begin{align*}
\tilde F_{3}[u]
={}& \sum_{\substack{j+l=1\\ 0\le j,l\le 1}} \langle A_j, A_l\rangle_g\, u^{2}\overline{u}
= \big(\langle A_0,A_1\rangle_g+\langle A_1,A_0\rangle_g\big)\,u^{2}\overline{u}
= 2\langle A_0,A_1\rangle_g\,u^{2}\overline{u},
\\[0.5em]
\tilde F_{5}[u]
={}& \sum_{\substack{j+l=2\\ 0\le j,l\le 1}} \langle A_j, A_l\rangle_g\, u^{3}\overline{u}^{\,2}
= \langle A_1,A_1\rangle_g\,u^{3}\overline{u}^{\,2}.
\end{align*}
Moreover, the remainder term $F_{R,1}[u]$ is given by
\begin{align*}
F_{R,1}[u]
={}& -\iota\,\Big(\diff^*\!\big(A_{R,1}\,u^{2}\overline{u}^{\,2}\big)\Big)\,u
+2\iota\,\Big\langle A_{R,1}\,u^{2}\overline{u}^{\,2},\diff u\Big\rangle_g
+h_{R,1}\,u^{3}\overline{u}^{\,2}
\\
&\quad +2\sum_{j=0}^1\langle A_{j}, A_{R,1}\rangle_g \,u^{j+3}\overline{u}^{\,j+2}
+\langle A_{R,1}, A_{R,1}\rangle_g\,u^{5}\overline{u}^{\,4}
\\
={}& -\iota\,\Big(\diff^*\!\big(A_{R,1}\,u^{2}\overline{u}^{\,2}\big)\Big)\,u
+2\iota\,\Big\langle A_{R,1}\,u^{2}\overline{u}^{\,2},\diff u\Big\rangle_g
+h_{R,1}\,u^{3}\overline{u}^{\,2}
\\
&\quad +2\langle A_{0}, A_{R,1}\rangle_g \,u^{3}\overline{u}^{\,2}
+2\langle A_{1}, A_{R,1}\rangle_g \,u^{4}\overline{u}^{\,3}
+\langle A_{R,1}, A_{R,1}\rangle_g\,u^{5}\overline{u}^{\,4}.
\end{align*}

\textcolor{teal}{This example actually illustrates the initial notations. In the previous version, we would write
\[
F(x, u, \bar u, \diff u, \diff \bar u) = \mathcal{F}_3[u] + \mathcal{F}_{R,1}[u],\]
where \[\mathcal{F}_3[u] = F_3[u] + \tilde F_3[u], \qquad \mathcal{F}_{R,1}[u] = \tilde F_5[u] + F_{R,1}[u].\] 
From this example, one can see that \(\mathcal{F}_3[u]\) contains all the terms with the basic structure \(u^2 \bar u\), \(u \bar u \diff u\),  or \(u^2\diff \bar u\), which contribute to the third-order linearization, while \(\mathcal{F}_{R,1}[u]\) contains all the remaining terms, which are of higher order and can be treated as remainders.
Moreover, \(\mathcal{F}_{R,1}[u]\) can be written as a sum of 
\[
R_{1,0}(x, u, \bar{u})u^{3} \bar{u}^{2}, \quad \langle R_{1,1}(x, u, \bar{u}), \diff u \rangle u^2 \bar u^2 , \quad \langle R_{1,2}(x, u, \bar{u}), \diff \bar u \rangle u^3 \bar u ,
\]
where \(R_{1,j}(x, z_1, z_2)\) smoothly depends on their arguments, for $j = 0, 1, 2$.
This is our \eqref{def_FRN}.
Now combining the expansion of $\mathcal{F}_3[u]$ and $\mathcal{F}_{R,1}[u]$, we can write
\[
F(x, u, \bar u, \diff u, \diff \bar u) = F_{0,0}(x, u, \bar{u})  \bar{u}u^2
+ \langle F_{0,1}(x, u, \bar{u}), \diff u\rangle_g u \bar{u}  + \langle F_{0,2}(x, u, \bar{u}), \diff \bar{u}\rangle_g u^2.
\]
}

\textcolor{gray}{\textbf{The previous version: }
Then \eqref{eq_source-problem} and \eqref{eq_sq} imply
\begin{equation}
    \label{eq_3_1}
    \begin{aligned}
        \Box_{g, A_0,h_0}(u-v) + F(x, u, \bar{u}, \diff u, \diff \bar{u}) = 0,
%        {\teal - \iota } \diff^*(\tilde A(\cdot, u))u
%        {\teal + 2\iota }& \langle \tilde A(\cdot, u), \diff u\rangle_g
%        +\langle \tilde A(\cdot, u), \tilde A(\cdot, u)\rangle_g u \\
%        & + 2\langle A_0, \tilde A(\cdot, u)\rangle_g u +\tilde h(\cdot, u)u=0.
    \end{aligned}
\end{equation}
where $F$ denotes the nonlinear terms given by
\begin{equation}
    \label{eq_3_2}
    \begin{aligned}
        F(x, u, \bar{u}, \diff u, \diff \bar{u}) = & -\iota \diff^*(\tilde A(x, u))u + 2\iota\langle \tilde A(x, u), \diff u\rangle_g\\
        &+\langle \tilde A(x, u), \tilde A(x, u)\rangle_g u+ 2\langle A_0, \tilde A(x, u)\rangle_g u +\tilde h(x, u)u.
    \end{aligned}
\end{equation}
Recall $\tilde{A}: M \times \mathbb{C} \rightarrow T^*M$ is smooth and satisfies (\ref{eq_int_4_add}).
With $\tau = z \bar{z}$, we write its Taylor expansion
\begin{align*}
    \tilde{A}(x, \tau) = \sum_{m=1}^{\indexN} A_m(x) \tau^m + A_{R,\indexN}(x, \tau) \tau^{N+1},
\end{align*}
where
\[
A_{R,\indexN}(x, \tau) = \frac{1}{\indexN!} \int_0^1 (1-s)^\indexN\partial_\tau^{\indexN+1} \tilde{A}(x, s\tau) \diff s
\]
is the remainder term
and therefore is smooth in $x$ and $\tau$. This implies
\begin{align}\label{eq_AR}
    \tilde{A}(x, u) = \sum_{m=1}^{\indexN} A_m(x) u^m \bar{u}^m + A_{R, \indexN}(x, u \bar{u}) u^{\indexN+1} \bar{u}^{\indexN+1}.
\end{align}
Similarly, using \eqref{eq_int_6_add}, we can write
\begin{align}\label{eq_hR}
    \tilde{h}(x, u) = \sum_{m=1}^{\indexN} h_m(x) u^m \bar{u}^m + h_{R, \indexN}(x, u \bar{u}) u^{\indexN+1} \bar{u}^{\indexN+1}.
\end{align}
for some smooth function $h_{R, N}(x, \tau)$.
Plugging \eqref{eq_AR} and \eqref{eq_hR} into \eqref{eq_3_2},
a straightforward computation shows
\begin{align}\label{eq_FR}
F(x, u, \bar{u}, \diff u, \diff \bar{u})
= \sum_{m=1}^{\indexN} \mathcal{F}_{2m+1}(x, u) + \mathcal{F}_{R, \indexN}(x, u),
\end{align}
where
we abuse the notation
$\mathcal{F}_{2m+1}(x, u)$ to denote the terms involved with
$u^{m+1}\bar{u}^m$, $\diff(u^{m+1}\bar{u}^m)$, and
$u^{m}\bar{u}^m \diff u$ for $1 \leq m \leq \indexN$, i.e.,
\begin{equation}
    \label{def_R}
    \begin{aligned}
        \mathcal{F}_{2m+1}(x, u)
        =&{\iota}\langle A_m, \diff (u^{m+1}\overline{u}^m)+u^{m}\overline{u}^m \diff u\rangle_g
        +\\
        &({-\iota}\diff^*(A_m)+ \sum_{\alpha+ \beta =m, \ \alpha, \beta \geq 0}\langle A_\alpha, A_\beta \rangle_g  +h_m) u^{m+1}\overline{u}^m,
    \end{aligned}
\end{equation}
and we denote by $\mathcal{F}_{R, \indexN}(x, u)$ the remainder term.
Here for convenience, we may simply write $F$ as $\mathcal{F}(x, u)$.
We emphasize that for these notations one should not forget their dependence on $\bar{u}$ and the derivatives $\diff u, \diff \bar{u}$ as well.
Note that for the remainder term, we can write
\begin{align}\label{def_FRN}
\mathcal{F}_{R, \indexN}(x,u)
= &F_{\indexN,0}(x, u, \bar{u})  u^{\indexN+2}\bar{u}^{\indexN+1}\\
+ & \langle F_{\indexN,1}(x, u, \bar{u}), \diff u\rangle_g u^{\indexN+1} \bar{u}^{\indexN+1}  + \langle F_{\indexN,2}(x, u, \bar{u}), \diff \bar{u}\rangle_g u^{\indexN+2}\bar{u}^\indexN \nonumber
\end{align}
where $F_{\indexN,0}(x, z_1, z_2)\in C^\infty(M \times \mathbb{C} \times \mathbb{C}; \mathbb{C})$ and $F_{\indexN,j}(x, z_1, z_2) \in C^\infty(M \times \mathbb{C} \times \mathbb{C}; T^*M)$, for $j =1, 2$.
%%%%%%%%%%%%%%%%
In particular, if we choose $\indexN = 1$ in \eqref{eq_FR} and combines $\mathcal{F}_3$ and $\mathcal{F}_{R,1}$, then we can write
\begin{align}\label{def_Fterm}
\mathcal{F}(x,u) &= F_{0,0}(x, u, \bar{u})  \bar{u}u^2
+ \langle F_{0,1}(x, u, \bar{u}), \diff u\rangle_g u \bar{u}  + \langle F_{0,2}(x, u, \bar{u}), \diff \bar{u}\rangle_g u^2.
\end{align}}

\textcolor{red}{Could you please explain $F_{0,0}$, $F_{0,1} $, $F_{0,2} $}

\textcolor{red}{
I would like to point out a subtle issue with the representation \eqref{def_Fterm}. The problem is not algebraic, but analytic.  In \eqref{def_Fterm} the nonlinearity is written in the factorized form
\[
\mathcal{F}(x,u)
= F_{0,0}(x,u,\bar u)\,\bar u\,u^2
+ \langle F_{0,1}(x,u,\bar u), \diff u\rangle_g\,u\bar u
+ \langle F_{0,2}(x,u,\bar u), \diff \bar u\rangle_g\,u^2,
\]
where the coefficient functions $F_{0,j}(x,u,\bar u)$ are assumed to be smooth.
However, in the explicit expansion of the remainder term for $N=1$ we encounter terms such as
\[
-\mathrm{i}\,\Big(\diff^*\!\big(A_{R,1}(x,|u|^2)\,u^2\bar u^2\big)\Big)\,u,
\]
and when the codifferential $\diff^*$ hits the $|u|^2$--dependence of $A_{R,1}$, this produces terms involving $\diff u$ and $\diff\bar u$ whose coefficients are functions of $(x,u,\bar u)$ but are not manifestly divisible by $u$ or $\bar u$. In order to rewrite such terms in the factorized form
\[
\langle F_{0,1}(x,u,\bar u), \diff u\rangle_g\,u\bar u
\quad \text{or} \quad
\langle F_{0,2}(x,u,\bar u), \diff \bar u\rangle_g\,u^2,
\]
one would need to divide by $u$ or $\bar u$ to define $F_{0,1}$ and $F_{0,2}$.}

\textcolor{teal}{\textbf{My question:} Dear Katya, I don't understand why the division by $u$ or $\bar u$ is needed here. Take the example when $N = 1$, we encounter terms such as
\[
-\mathrm{i}\,\Big(\diff^*\!\big(A_{R,1}(x,|u|^2)\,u^2\bar u^2\big)\Big)\,u,
\]
which contains terms of the following types:
\[
u^3\bar u^2,\qquad
u^3\bar u^3\,\diff u,\qquad
u^4\bar u^2\, \diff \bar u,\qquad
u^2\bar u^2\, \diff u,\qquad
u^3\bar u\,\diff \bar u.
\]
Each of these does contain the desired factors so we can write them in the form of \eqref{def_Fterm} without any division by $u$ or $\bar u$.}

\textcolor{red}{This division is not justified unless one proves that the corresponding numerators vanish to sufficiently high order at $u=0$, so that the resulting quotients extend smoothly across $u=0$. Since this vanishing is not established, the existence of smooth coefficient functions $F_{0,j}(x,u,\bar u)$ in \eqref{def_Fterm} is not justified.  For this reason, the factorized form \eqref{def_Fterm} is potentially misleading near $u=0$. By contrast, the explicit decomposition into $F_3$, $\tilde F_3$, $\tilde F_5$, and $F_{R,1}$ keeps all terms and their derivative dependence explicit and does not rely on any division by $u$ or $\bar u$, and is therefore analytically safer.}
\end{Dquote}

\begin{Dquote}
{\teal \textbf{New revision of this part:}}
\end{Dquote}
{Then \eqref{eq_source-problem} and \eqref{eq_sq} imply
\begin{equation}
    \label{eq_3_1}
    \begin{aligned}
        %\Box_{g, A_0,h_0}(u-v) + F(x, u, \bar u, \diff u, \diff \bar u) = 0,
        \Box_{g, A_0,h_0}(u-v) + \opF{}{u} = 0,
    \end{aligned}
\end{equation}
where $\opF{}{u}$ denotes the nonlinear terms given by
\begin{equation}
    \label{eq_3_2}
    \begin{aligned}
        \opF{}{u} = & -\iota \diff^*(\tilde A(x, u))u + 2\iota\langle \tilde A(x, u), \diff u\rangle_g\\
        &+\langle \tilde A(x, u), \tilde A(x, u)\rangle_g u+ 2\langle A_0, \tilde A(x, u)\rangle_g u +\tilde h(x, u)u.
    \end{aligned}
\end{equation}
Recall that we use the shorthand notation $\tilde A(x,u)=\tilde A(x,|u(x)|^2)$, see \eqref{eq_int_4_add}.
Since $\tilde A \colon M \times \mathbb{R} \to T^*M$ is such that the map
\[
\mathbb{R} \ni \tau \mapsto \tilde A(\cdot,\tau) \in C^\infty(M;T^*M)
\]
is $C^\infty$ and $\tilde A(x,0) = 0$, it admits the Taylor expansion
\[
\tilde{A}(x, \tau) = \sum_{m=1}^{\indexN} A_m(x)\, \tau^m + A_{R, \indexN}(x, \tau)\, \tau^{\indexN+1},
\]
where
\[
A_{R,\indexN}(x, \tau)
= \frac{1}{\indexN!} \int_0^1 (1-s)^{\indexN}\,\partial_\tau^{\indexN+1} \tilde{A}(x, s\tau)\, \diff s
\]
is the remainder term. Note that $A_{R,\indexN}(x, \tau)$ is smooth in $(x,\tau)$.
This implies
\begin{align}\label{eq_AR}
\tilde{A}(x, u)
= \sum_{m=1}^{\indexN} A_m(x)\, u^m \bar{u}^{\,m}
  + A_{R, \indexN}(x, u\bar{u})\, u^{\indexN+1} \bar{u}^{\,\indexN+1}.
\end{align}
Similarly, we can write
\begin{align}\label{eq_hR}
\tilde{h}(x, u)
= \sum_{m=1}^{\indexN} h_m(x)\, u^m \bar{u}^{\,m}
  + h_{R, \indexN}(x, u\bar{u})\, u^{\indexN+1} \bar{u}^{\,\indexN+1},
\end{align}
for some smooth function $h_{R,\indexN}(x, \tau)$.
Plugging \eqref{eq_AR} and \eqref{eq_hR} into \eqref{eq_3_2}, we separate
the nonlinear term into its principal finite part and a higher order remainder. More precisely, we write
\begin{equation}
\label{eq_FR}
\opF{}{u}
= \sum_{m=1}^{N}\opF{2m+1}{u} +
\opF{R, \indexN}{u},
\end{equation}
where, for \(1\leq m\leq N\), we use \(\opF{2m+1}{u}\) to denote the terms
involving factors $u^{m+1}\bar u^m$,
$\diff (u^{m+1}\bar u^m)$,
or $u^m\bar u^m \diff u$, i.e., we write
\begin{equation}
    \label{def_R}
    \begin{aligned}
        \opF{2m+1}{u}
        =&{\iota}\langle A_m, \diff (u^{m+1}\overline{u}^m)+u^{m}\overline{u}^m \diff u\rangle_g
        +\\
        &({-\iota}\diff^*(A_m)+ \sum_{\alpha+ \beta =m, \ \alpha, \beta \geq 0}\langle A_\alpha, A_\beta \rangle_g  +h_m) u^{m+1}\overline{u}^m.
    \end{aligned}
\end{equation}
In the summation above, recall \(A_0\) denotes the background magnetic potential,
while \(A_m\) for \(m\geq 1\), are the Taylor coefficients of \(\widetilde A\).
The remainder \(\opF{R, \indexN}{u}\) consists of all terms in
\(F\) that are not included in the finite sum of
\(\opF{2m+1}{u}\) from $m=1$ to $N$. 
In particular, \(\opF{R, \indexN}{u}\)
contains the Taylor remainders involving \(A_{R,N}\) and \(h_{R,N}\), as well
as the higher finite products
\begin{equation}\label{eq_higherorderproduct}
\sum_{m=N+1}^{2N}
\sum_{\substack{\alpha+\beta=m\\1\leq \alpha,\beta\leq N}}
\langle A_\alpha,A_\beta\rangle_g u^{m+1}\bar u^m
\end{equation}
arising from the term \(\langle \widetilde A(x,u),\widetilde A(x,u)\rangle_g u\).
%%%
We emphasize that each term in \(\opF{R, \indexN}{u}\) contains at least the factor \(u^{N+2}\bar u^{N+1}\), \(u^{N+1}\bar u^{N+1} \diff u\), or \(u^{N+2}\bar u^{N} \diff \bar u\), and hence is of higher order with respect to the small parameters \(\vec{\varepsilon}\) than the terms in \(\sum_{m=1}^{N}\mathcal F_{2m+1}[u]\).

Further, we can write \(\opF{R, \indexN}{u}\) in the following explicit structure
\begin{align}\label{def_FRN}
\opF{R, \indexN}{u}
= &R_{\indexN,0}(x, u, \bar{u})  u^{\indexN+2}\bar{u}^{\indexN+1}\\
+ & \langle R_{\indexN,1}(x, u, \bar{u}), \diff u\rangle_g u^{\indexN+1} \bar{u}^{\indexN+1}  + \langle R_{\indexN,2}(x, u, \bar{u}), \diff \bar{u}\rangle_g u^{\indexN+2}\bar{u}^\indexN \nonumber
\end{align}
where the coefficients\[
R_{\indexN,0}(x, z_1, z_2)\in C^\infty(M \times \mathbb{C} \times \mathbb{C}; \mathbb{C}), \qquad R_{\indexN,j}(x, z_1, z_2) \in C^\infty(M \times \mathbb{C} \times \mathbb{C}; T^*M)
\] for $j =1, 2$.
Indeed, recall in \eqref{eq_AR} and \eqref{eq_hR}, the remainder terms are of the form \(A_{R,N}(x, u\bar u) u^{N+1} \bar u^{N+1}\) and \(h_{R,N}(x, u\bar u) u^{N+1} \bar u^{N+1}\), respectively. 
Plugging these into \eqref{eq_3_2}, one can see that these terms have higher order factors and hence do not contribute to the finite sum of \(\mathcal F_{2m+1}[u]\) from $m=1$ to $N$. 
Instead, they contribute to the remainder \(\opF{R, \indexN}{u}\) and can be written in the form of \eqref{def_FRN} with coefficients such as $R_{N,0}(x, u, \bar{u})$ that smoothly depend on their arguments. Moreover, the higher finite products \eqref{eq_higherorderproduct} also have higher order factors and hence can be included in \(\opF{R, \indexN}{u}\) and written in the form of \eqref{def_FRN} as well.

To sum up, we have the decomposition \eqref{eq_FR} of the nonlinearity \(\opF{}{u}\), with \(\opF{2m+1}{u}\) given by \eqref{def_R} and the remainder \(\opF{R, \indexN}{u}\) given by \eqref{def_FRN}.
In particular, if we choose $\indexN = 1$ in \eqref{eq_FR} and combines $\opF{3}{u}$ and $\opF{R,1}{u}$, then we can write
\begin{align}\label{def_Fterm}
\opFx{}{u} &= F_{0,0}(x, u, \bar{u})  \bar{u}u^2
+ \langle F_{0,1}(x, u, \bar{u}), \diff u\rangle_g u \bar{u}  + \langle F_{0,2}(x, u, \bar{u}), \diff \bar{u}\rangle_g u^2.
\end{align}
We emphasize that in the following, 
%to emphasize the dependence on \(x\) and \(u\) and for convenience, we will abuse the notation \(\opF{}{u}\) to denote the nonlinearity \(F[u]\), although 
we always denote the nonlinearity by \(\opF{}{u}\) and use the notations \(\opFx{2m+1}{u}\) and  \(\opF{R,N}{u}\), altough  one should not forget their dependence on $\bar{u}$ and the derivatives $\diff u, \diff \bar{u}$ as well.}
%Similarly, we will also write \(\opFx{2m+1}{u}\) to denote \(\opF{2m+1}{u}\) for \(1\leq m\leq N\), and \(\opFx{R,N}{u}\) to denote \(\opF{R,N}{u}\).}

Now with $u, \bar{u} \in E^k([0,T]\times X)$, in the same spirit of Lemma \ref{lm_normineq}, one has
\begin{align}\label{eq_Festimates_orginal}
    \|\mathcal{F}(x,u)\|_{E^{k-1}}
    &\leq  C\left(\sum_{j = 0}^2 \|F_{0,j}(x, u, \bar{u})\|_{E^{k-1}}\right) \|u\|_{E^{k}}^3 \nonumber\\
    \leq &  C\left(\sum_{j = 0}^2 \|F_{0,j}(x, u, \bar{u})\|_{C^k(M \times \mathbb{C} \times \mathbb{C})}(\sum_{l=0}^{k} \|u\|^l_{E^{k}})\right)\|u\|_{E^{k}}^3.
\end{align}
With sufficiently small $\vec{\varepsilon}$,
using \eqref{eq_source_u}, we conclude
\begin{align}\label{eq_Festimates}
\|\opFx{}{u}\|_{E^{k-1}} \leq C\|f\|^3_{E^{k}}.
\end{align}
Then we apply $\invbox$ to \eqref{eq_3_1} to have
\[
u = v - \invbox(\opFx{}{u}),
\]
where by Proposition \ref{pp_linear} one has $\|\invbox(\opFx{}{u})\|_{E^k} \leq C\|f\|^3_{E^{k}}$.

Now we derive the asymptotic expansion of $u$ with respect to small parameters $\vec{\varepsilon}$.
First, we consider $\indexN = 0$ and we write
\[
u = v + \mathcal{R}_0,
\] where $\mathcal{R}_0$ is the remainder term satisfying
\begin{equation*}
    \begin{aligned}
        \square_{g,A_0, h_0} \mathcal{R}_0 &= - \opFx{}{u}, & \  & \mbox{in } (0, T)\times X,\\
        \mathcal{R}_0 & = \partial_t\mathcal{R}_0 = 0, &  \ &\mbox{for } t  =  0.\\
    \end{aligned}
\end{equation*}
Applying Proposition \ref{pp_linear}, we conclude
\[
\|\mathcal{R}_0\|_{E^k} \leq C \|f\|^3_{E^k},
\]
where we also use \eqref{eq_Festimates} and the constant $C$ is independent of $f$.
This implies 
\[
u = v + O_{E^k}(|\vec{\varepsilon}|^3).
\]
Next, we  consider the third-order expansion.
The analysis above, especailly \eqref{eq_FR}, inspires us to look for the asymptotic expansion
    \begin{align}\label{eq_R1}
       u = v - \invbox(\opFx{3}{v})  + \mathcal{R}_{1},
    \end{align}
    where the remainder term $\mathcal{R}_{1}$ solves
    \begin{equation*}
        \begin{aligned}
            \square_{g,A_0, h_0} \mathcal{R}_1 & = -\opFx{}{u} + \opFx{3}{v}, & \  & \mbox{in } (0, T)\times X,\\
            \mathcal{R}_{1} &=\partial_t \mathcal{R}_{1} = 0, & \ &\mbox{for } t = 0.\\
        \end{aligned}
    \end{equation*}
    Note that the right-hand side can be written as
    \begin{align*}
       - \opFx{}{u} + \opFx{3}{v}
       = (- \opFx{}{u} + \opFx{3}{v})  +  (- \opFx{3}{u} + \opFx{3}{v}),
    \end{align*}
where the first group satisfies
\begin{align*}
    \|- \opFx{}{u} + \opFx{3}{u} \|_{E^{k-1}}  = \|\opFx{R, 1}{u}\|_{E^{k-1}} \leq C\|f\|^5_{E^k}.
%    = &
%    - (F_{1,0}(x, u, \bar{u})  u^3 \bar{u}^2
%    + \langle F_{1,1}(x, u, \bar{u}), d u\rangle_g u^2 \bar{u}^2  + \langle F_{1,2}(x, u, \bar{u}), d \bar{u}\rangle_g)u^3\bar{u}
\end{align*}
by \eqref{eq_FR}, \eqref{def_FRN}, and Lemma \ref{lm_normineq}.
For the second group, by \eqref{def_R}, each $\opFx{3}{\cdot}$ contains three terms.
Here we compute the first term in $-\opFx{3}{u} + \opFx{3}{v}$, i.e.,
    \begin{align*}
        - \iota \langle A_1, \diff(u^2 \bar{u}) \rangle + \iota \langle A_1, \diff(v^2 \bar{v}) \rangle
       =& -\iota \langle A_1, \diff((u^2 \bar{u} - u^2 \bar{v}) + (u^2 \bar{v} - v^2 \bar{v})) \rangle\\
       =& -\iota \langle A_1, \diff(u^2 \bar{\mathcal{R}}_0 - (u+v) \mathcal{R}_0 \bar{v}) \rangle,
    \end{align*}
    where recall $u - v = \mathcal{R}_0$.
    The same analysis as above implies that
    \begin{align*}
        \|- \opFx{3}{u} + \opFx{3}{v}\|_{E^{k-1}}
        \leq C (\|u\|^2_{E^k}\|\mathcal{R}_0\|_{E^k} + \|v\|^2_{E^k}\|\mathcal{R}_0\|_{E^k}) \leq C \|f\|^5_{E^k}.
    \end{align*}
Thus, by Proposition \ref{pp_linear} again, we conclude
\[
\|\mathcal{R}_1\|_{E^k} \leq C \|f\|^5_{E^k},
\]
and therefore
\begin{equation}\label{def_asymp_three}
    u = v - \invbox(\opFx{3}{v})  + O_{E^k}(|\vec{\varepsilon}|^5)
\end{equation}

\begin{Dquote}
\textcolor{teal}{\textbf{Question:} Do we still need to prove the smooth dependence on $\epsilon$? For example, we can define the map 
\[
P(u, f) = \square_{g, A_0, h_0} u + \opFx{}{u} - f,
\]
and then use the implicit function theorem to show that $u$ depends smoothly on $f$ and hence on $\vec{\varepsilon}$ as well.
For this purpose, we need to show that the linearized operator $\partial_u P(u, f)$ is invertible, which involves with the linearized term $\partial_u F[u]$. 
As $F[u]$ is complicated, the linearized term $\partial_u F[u]$ is also complicated and we need to analyze it carefully to show that $\partial_u P(u, f)$ is invertible.
On the other hand, with \eqref{def_asymp_three}, could we directly show the smooth dependence of $u$ on $\vec{\varepsilon}$ by using the smooth dependence of $v$ on $\vec{\varepsilon}$ and the smooth dependence of $\opFx{3}{v}$ on $v$ and hence on $\vec{\varepsilon}$ as well?
}
\end{Dquote}

Now let $J=3$.
We introduce the third-order linearization
\begin{align}\label{def_uthree}
\Uthree
= \partial_{\varepsilon_1}\partial_{\varepsilon_2}\partial_{\varepsilon_3} u |_{\varepsilon_1 = \varepsilon_2 = \varepsilon_3=0}.
\end{align}
Substituting $v$ given by \eqref{eq_3_0} into the right hand side of  \eqref{def_asymp_three}, we obtain that
%\[
%u =
%v -  \sum_{1 \leq i,j,k \leq 3}  \varepsilon_i \varepsilon_j \varepsilon_k\invbox(F^{ijk}_{3}{(v)}) + O_{E^k}(|\vec{\varepsilon}|^5),
%\]
%where  $F^{ijk}_{3}{(v)}$ is defined as
%\begin{align}
%    \label{def_R3}
%    F^{ijk}_3{(v)} =  3\iota \langle A_1, \diff v_i\rangle_g v_j\overline{v}_k  &+ \iota \langle A_1, \diff \overline{v}_i\rangle_g v_j v_k \nonumber \\
%    &+ (-\iota \diff^*(A_1)+2\langle A_0, A_1 \rangle_g  +h_1)\overline{v}_iv_jv_k.
%\end{align}
%If we introduce the third-order linearization
%\[
%\Uthree
%= \partial_{\varepsilon_1}\partial_{\varepsilon_2}\partial_{\varepsilon_3} u |_{\varepsilon_1 = \varepsilon_2 = \varepsilon_3=0},
%\]
%then we have
\begin{equation}\label{eq_uthree}
\Uthree = \sum_{(i,j,k) \in \Sigma(3)}  \invbox(F^{ijk}_{3}{(v)}),
\end{equation}
where
$\Sigma(3)$ denotes the set of all permutations of $\{1,2,3\}$
and $F^{ijk}_{3}{(v)}$ is defined as
\begin{align}
    \label{def_R3}
    F^{ijk}_3{(v)} =  3\iota \langle A_1, \diff v_i\rangle_g v_j\overline{v}_k  &+ \iota \langle A_1, \diff \overline{v}_i\rangle_g v_j v_k \nonumber \\
    &+ (-\iota \diff^*(A_1)+2\langle A_0, A_1 \rangle_g  +h_1)\overline{v}_iv_jv_k.
\end{align}
Recall the parametrix $\Qah$ agrees with the causal inverse $\invbox$ modulo a smoothing operator.
Thus, we may write
\[
\Uthree = \sum_{(i,j,k) \in \Sigma(3)}  \Qah(F^{ijk}_{3}{(v)}) \mod C^\infty.
\]

{After we have recovered $A_m$, the lower order term gives the information about $ 2 \langle A_0, A_m \rangle_g + h_m$, where both $A_0$ and $h_m$ are unknown.
    But since $ 2 \langle  A_0, A_m \rangle_g $ is always real-valued, we can at least recover the imaginary part of $h_m$. Moreover, if we assume $h_m$ is pure imaginary, then we can recover $\langle  A_0, A_m \rangle_g$ and $h_m$ at the same time. }
%%%%%%%%%%%%%%%%
\subsection{Distorted plane waves}
\label{subsec_planewaves}
In this subsection, we construct special solutions to the linear problem, see \eqref{eq_3_0}.
These solutions are conormal distributions in a prescribed microlocal region and allow us to analyze the singularities of the multi-fold linearization of the solution to the nonlinear problem, for instance the third order linearization in \eqref{def_uthree}.
To this end, we review the distorted plane waves constructed in \cite{Kurylev_Lassas_Uhlmann_2018}.
Roughly speaking, before the first cut point they are conormal distributions propagating near a fixed null geodesic.

In addition to the Lorentzian metric $g$, we consider a smooth auxiliary Riemannian metric $g^+$  on $M$,
which can be obtained by changing, in local coordinates, the sign of the negative eigenvalue of $g$.
%which can be obtained by using a smooth timelike vector field $v_t$ satisfying $g(v_t, v_t) = -1$ and by defining $g^+(v,w) = g(v,w) + 2g(v,v_t)g(w,v_t)$ for $v, w \in T_x M$.
Let $L^+M$ be the bundle of future-pointing lightlike vectors. For $(x_0, w_0) \in L^+ M$ and a small parameter $\kappa_0 >0$,
we define
\begin{align*}
    \mathcal{W}({x_0, w_0, \kappa_0}) &= \{w \in T_{x_0} M: \|w - w_0\|_{g^+} < \kappa_0 \text{ with } \|w \|_{g^+} = \|w_0\|_{g^+}\}
\end{align*}
as a neighborhood of $w_0$ on a sphere.
We define
\[
K({x_0, w_0, \kappa_0}) = \{\gamma_{x_0, w}(\varsigma) \in M: w \in \mathcal{W}({x_0, w_0, \kappa_0}) \cap L^+_{x_0} M,\  \varsigma> 0 \}
\]
as a subset of the light cone emanating from $x_0$, by lightlike vectors in $\mathcal{W}({x_0, w_0, \kappa_0})$.
As the width $\kappa_0$ goes to zero, the surface $K({x_0, w_0, \kappa_0})$ tends to the geodesic $\gamma_{x_0, w_0}$.

Consider the set
\[
\Sigma(x_0, w_0, \kappa_0) =\{(x_0, r \eta)\in T^*M: \eta^\sharp \in \mathcal{W}({x_0, w_0, \kappa_0}), \ r\neq 0 \},
\]
which is a subset of the conormal bundle $N^*\{x_0\}$.
We define
\begin{align*}
    \Lambda({x_0, w_0, \kappa_0})
    = &\{(\gamma_{x_0, w}(\varsigma), r(\dot{\gamma}_{x_0, w}(\varsigma))^\flat )\in T^*M: \\
    & \quad \quad \quad
    w \in \mathcal{W}({x_0, w_0, \kappa_0}) \cap L^+_{x_0} M, \ \varsigma >0, \ r\neq 0  \}
\end{align*}
as the flowout from $\text{Char}(\Box_{g,A_0,h_0}) \cap \Sigma(x_0, w_0, \kappa_0)$ by the Hamilton vector field in the forward direction.
{Note that the set $\Lambda({x_0, w_0, \kappa_0})$, as the flowout of an isotropic submanifoldby the Hamiltonian flow, is a conic Lagrangian submanifold of $T^*M$.
%Note that $\Lambda({x_0, \xi^0, s_0})$ is the conormal bundle of $K({x_0, \xi^0, s_0})$ near $\gamma_{x_0, \xi^0}$ before the first cut point of $x_0$.
%    We emphasize that before the first cut point of $x_0$ along $\gamma_{x_0, w_0}$, the exponential map $\exp_{x_0}: T_{x_0} M \rightarrow M$ is a local diffeomorphism near $w_0$, as there are no conjugate points.
%    Thus, with small enough $s_0 > 0$, the set $K({x_0, w_0, s_0})$ is a smooth hypersurface of $M$. and $\Lambda({x_0, w_0, s_0})$ is its conormal bundle.
%    Moreover, as a subset of the light cone, $K({x_0, w_0, s_0})$ is a null hypersurface with the Lorentzian metric $g$ degenerate there. This implies the following lemma.
In addition, one has the following lemma, which has been used in \cite{Kurylev_Lassas_Uhlmann_2018}. We omit the proof here. 
%%%%%%%%% -change- %%%%%%%%%
\iffalse
For completeness we present the proof below.
\fi
%%%%%%%%% -change- %%%%%%%%%
    \begin{lem}\label{lm_null_normal}
        Let $K = K(x_0, w_0, \kappa_0)$ be defined as above.
        Let $q = \gamma_{x_0, w_0}(s_q)$ for some $0 < s_q < \rho(x_0, w_0)$.
        With sufficiently small $\kappa_0>0$, the set $K$ is a smooth null hypersurface near $q$, with the normal vector given by  $\dot{\gamma}_{x_0, w_0}(s_q)$.
        Thus, the Lagrangian submanifold $\Lambda({x_0, w_0, \kappa_0})$ is the conormal bundle of $K$ near $q$.
    \end{lem}

Next, in the following lemma, we construct a conormal distribution singular near a covector $(y, \eta) \in L^*M$ and smooth near $(y, -\eta) \in L^*M$.

%%%%%%%%%%%%%%%%%%%%%%%%%
%%%%%%%%%%%%%%%%%%%%%%%%%
%Let $f_0 \in \mathcal{I}^{\mu + \frac{3}{2}}(\Sigma({x_0, \xi^0, s_0}))$, \textcolor{blue}{$\mu$?},  be a conormal distribution supported in $V$ with the principal symbol nonvanishing near $(x_0, \xi^0^\flat)$. We refer to Theorem \ref{thm_main_1} for the definition of $V$.  In particular, we can take $f_0 = \chi(D) \delta_{x_0}$,
%where $\delta_{x_0}$ is the Dirac delta distribution at $x_0$ and $\chi(D)$ is a cutoff pseudodifferential operator ($\Psi$DO) microlocally supported near $(x_0, \xi^0^\flat)$.
%
%\textcolor{blue}{Do we need in Lemma that $f_0$ is supported in $V$ with the principal symbol nonvanishing near $(x_0, \xi^0^\flat)$?  We refer to Theorem \ref{thm_main_1} for the definition of $V$.  Remove above statement?}
%%%%%%%%%%%%%%%%%%%%%%%%%
%%%%%%%%%%%%%%%%%%%%%%%%%
\begin{lem}
    \label{lm_f0}
    Let $(x_0, w_0) \in L^+V$  and suppose $(y, \eta) =(\gamma_{x_0, w_0}(s_q), (\dot{\gamma}_{x_0, w_0}(s_q))^\flat)$ for $ 0 < s_q < \rho(x_0, w_0)$.
    Then for every $\mu \in \mR$, there is a conormal distribution $f_0 \in \mathcal{I}^{\mu+{3}/{2}}(M, \Sigma({x_0, w_0, s_0}))$ %\textcolor{blue}{$\mu$?}
    such that  $v_0 = \Qg(f_0)$ satisfies
    \begin{itemize}
        \item[(1)] $\sigmp(v_0) \neq 0$ microlocally near $(y, \eta)$,
        \item[(2)] $\sigmp(v_0) = 0 $ microlocally near $(y, -\eta)$.
    \end{itemize}
        In particular, away from $\{x_0\}$, one has $v_0 \in \Ical^\mu(M,\Lambda(x_0, w_0, s_0))$.
\end{lem}
\begin{proof}
    For convenience, we write $\xi^0 = w_0^\flat$.
    We choose $f_0 = \chi(D) \delta_{x_0}$, where $\chi(D)$ is a properly supported pseudodifferential operator with full symbol satisfying
    \[
    \chi(\xi) = 1 \quad \text{near } (x_0, \xi^0),
    \quad \text{ and }\quad \chi(\xi) =0 \quad \text{near }(x_0, -\xi^0).
    \]
    Here $\delta_{x_0}$ is the Dirac delta distribution.
    Then $f_0$ is microlocally supported near $(x_0, {\xi^0})$ with
    $\sigmp(f_0)(x_0,{\xi^0}) \neq 0$.
    Moreover, it is smooth near $(x_0, -\xi^0)$.
    Given $\mu \in \mR$, we can always choose $\chi(D)$ with certain order such that $f_0 \in \mathcal{I}^{\mu+\frac{3}{2}}(M, \Sigma({x_0, w_0, \kappa_0}))$.

    Now for $(y, \eta)$ lying in the forward null bicharacteristic starting from $(x_0, \xi^0)$, on the one hand, we have $\sigmp(v_0) (y, \eta) \neq 0$.
    Indeed, away from $x_0$, one has $v_0 \in \Ical^\mu(M,\Lambda(x_0, w_0, \kappa_0))$ with nonvanishing principal symbol at $(y, \eta)$, according to Proposition \ref{pp_Qah}.
    In particular, this principal symbol, introduced in (\ref{def_psv}), is a smooth half-density on $\Lambda(x_0, \xi^0, s_0)$ with Maslov index.
    This implies $\sigmp(v_0) \neq 0$ microlocally near $(y, \eta)$.

    On the other hand, the covector $(y, -\eta)$ lies in the {forward} bicharacteristic starting from $(x_0, -\xi^0)$.
    Since $(x_0, -\xi^0) \notin \textrm{WF}(f_0)$,
    by the propagation of singularities (for example see \cite[Theorem 2.1, Chap 6]{Taylor_pseudo_book}),
    the bicharacteristic strip starting from $(x_0, -\xi^0)$ will not intersect with $\textrm{WF}(v_0)$.
    This implies $(y, -\eta) \notin \textrm{WF}(v_0)$. Then there is a small conic neighborhood of $(y, -\eta)$ such that $v_0$ is smooth, and therefore $\sigmp(v_0)$ vanishes in this neighborhood.
\end{proof}

\begin{remark}
    \label{rem_f0}
    Similarly, we can construct $f_0$ such that $\sigmp(v_0) = 0$ microlocally near $(y, \eta)$ and  $\sigmp(v_0)\neq 0 $ microlocally near $(y, -\eta)$, by choosing $\chi(\xi) = 0$ near $(x_0, \xi^0)$ and $\chi(\xi) =1$ near $(x_0, -\xi^0)$.
\end{remark}

%%%%%%%%%%%%%%
%%%%%%%%%%%%%%
%\textcolor{green}{
    %\begin{remark}
    %    Write more carefully, specifying which boundary problem is considered,  and check.
    %    The construction of $v_0$ from $f_0$ in Lemma \ref{lm_f0} and Remark \ref{rem_f0} also works for the boundary value problem. Indeed, in that case, we set $u_0 = \Qg(f_0)$ and let $v_0$ solve the boundary value problem with Dirichlet data $v_0|_{\partial M} = u_0|_{\partial M}$. Then $v_0 = u_0 \mod C^\infty(M)$ has the desired principal symbol at $(y, \eta)$.
    %\end{remark}
    %}
%%%%%%%%%%%%%%
%%%%%%%%%%%%%%

Now let $J = 3$ or $4$ and let $(x_j, w_j) \in L^+V$ be lightlike vectors, for $j=1,\ldots, J$.
We denote this triplet or quadruplet by $(\vec{x}, \vec{w})$ or  $(x_j, w_j)^J_{j=1}$.
For each $(x_j, w_j)$, we can construct
\[
\gamma_j= \gamma_{x_j, w_j}, \quad K_j = K({x_j, w_j, \kappa_0}), \quad \Sigma_j=\Sigma({x_j, w_j, \kappa_0}), \quad \Lambda_j = \Lambda({x_j, w_j, \kappa_0}),
\]
where we may omit the parameters $x_j, w_j, \kappa_0$, and use these notations in what follows,
if there is no confusion.
Then  we construct conormal distributions $f_j \in \mathcal{I}^{\mu +\frac{3}{2}} (M, \Sigma_j)$, using Lemma \ref{lm_f0}, for some fixed $\mu$,
and let $v_j = \Qg(f_j)$.
Note that we may choose $\mu$ negative enough such that
\begin{align}\label{eq_mu}
f_j \in \mathcal{I}^{\mu +\frac{3}{2}} (M, \Sigma_j) \subset  C_0^4(M),
\end{align}
by \cite[Theorem 5.4.1]{FIO2} and the Sobolev embedding theorem.
%Such $f$ with sufficiently small norm is contained in $\mathcal{H}$.
Then one has $v_j \in \mathcal{I}^{\mu }(M, \Lambda_j)$ are conormal distributions, before the first cut point, away from the set $\{x_j\}$ for $j = 1, \ldots, J$.
In what follows,  we will focus on  $(x_j, w_j)^J_{j=1}$  that are causally independent, i.e.,
\begin{equation}
    \label{assump_xj}
    x_j \notin J^+(x_k), \quad \text{ for } j \neq k.
\end{equation}
This allows us to choose the sources that have causally independent supports
\begin{equation}
    \label{assump_fj}
    \supp(f_j) \cap J^+(\supp(f_k)) = \emptyset, \quad \text{ for } j \neq k.
\end{equation}
With these concepts, we introduce the definition of the regular intersection of three or four null geodesics at a point $q \in M$, as in \cite[Definition 3.2]{Kurylev_Lassas_Uhlmann_2018}.
\begin{definition}
    \label{def_inter}
    %Let $J = 3$ or $4$, and let $(x_j, w_j) \in L^+V$ be lightlike vectors, $j=1,\dots, J$.
    Let $J=3$ or $4$ and let $(x_j, w_j)$, $j=1,\dots, J$, be as above.
    We say that the geodesics $\gamma_{x_j, w_j}$ intersect regularly at a point $q \in M$,  if the following holds:
    \begin{itemize}
        \item[(1)] there exist $0< s_j < \rho(x_j, w_j)$ such that $q = \gamma_{x_j, w_j}(s_j)$,
        \item[(2)] the vectors $\dot{\gamma}_{x_j, w_j}(s_j)\in T_qM$ are linearly independent at $q$.
    \end{itemize}
\end{definition}
    We emphasize that for fixed $q \in I(p^-, p^+)$,
    one can always construct $(x_j, w_j) \in L^+V$ such that the corresponding null geodesics will intersect regularly at $q$,  when $J = 3$ or $4$.
    Indeed, it is shown in \cite[Lemma 3.5]{Kurylev_Lassas_Uhlmann_2018} that for such $q$, there exist $(z, w) \in L^{+} \textcolor{blue}{V}$ and $0 < s_q< \rho(z, w)$ such that $q = \gamma_{z, w}(s_q)$, see also Lemma \ref{lm_3null} and its proof.
    First we consider the case when $J = 4$.
    \cite[Lemma 3.5]{Kurylev_Lassas_Uhlmann_2018} implies that, in any neighborhood of $(z, w)$ in $L^+V$,  we can find four lightlike vectors $(x_j, w_j), \ j = 1,\ldots, 4$,
    which are causally independent as in \eqref{assump_xj},
    and such that the corresponding null geodesics intersect regularly at $q$.
    For the case when $J = 3$, in Lemma \ref{lm_3null} we show the same conclusion holds, i.e., we can also choose three lightlike vectors $(x_j, w_j), \ j = 1,2,3$, that are causally independent and whose null geodesics intersect regularly at $q$.

    To determine the nonlinear coefficients at any $q \in I(p^-, p^+)$, in the following, we will focus on lightlike vectors $(x_j, w_j)_{j=1}^J$ that are causally independent and  the corresponding null geodesics $\gamma_{x_j, w_j}$, $j=1,\ldots, J$, intersect regularly at $q$.
    In particular, this allows us to construct smooth submanifolds $K_j$, with small enough $\kappa_0$, such that they intersect $3$-transversally or $4$-transversally at $q$, by Lemma \ref{lm_null_normal}, as the normal vectors of $K_j$ are linearly independent.
%%%%%%%%%%%%%%%%%%%%%%%%
%%%%%%%%%%%%

As in \cite{Kurylev_Lassas_Uhlmann_2018}, to deal with the complications caused by the cut points, we consider the interaction in the set
\begin{equation}
    \label{def_nxxi}
    \mathcal{N}(\vec{x}, \vec{w}) = M \setminus \bigcup_{j=1}^J J^+(\gamma_{x_j, w_j}(\rho(x_j, w_j))), \quad \text{ for } J= 3,4,
\end{equation}
which is the complement of the causal future of the first cut points.
In $\mathcal{N}(\vec{x}, \vec{w})$, any two of the null geodesics $\gamma_{x_j, w_j}$ intersect at most once, by \cite[Lemma 9.13]{Beem2017}.
Later we will focus the interaction of distorted plane waves only in this open set.

\subsection{Nonlinear interaction of three waves.}\label{sec_three}
In this subsection, we analyze the interaction of three distorted plane waves.
Recall the analysis in Section \ref{sub_asymp}.
Let $\varepsilon_j$, $j = 1,2,3$, be small parameters,  $f$ be the source, see \eqref{def_f_asymp}, and $v$ be the solution to the corresponding linear problem, see \eqref{eq_3_0}.
%Let $\varepsilon_j >0$ be small parameters and we consider the source
%\[
%f = \sum_{j=1}^3 \varepsilon_j f_j,
%\]
%where $f_j \in \mathcal{I}^{\mu+ \frac{3}{2}}(M, \Sigma_j)$ are conormal distributions.
%Then let $v_j = \Qg(f_j)$ and we have $v_j \in \mathcal{I}^{\mu}(M,\Lambda_j)$ in $M \setminus \{x_0\}$, for $j =1,2,3$, by Proposition \ref{pp_Qah}.
%\begin{remark}\label{rm_fj}
%    For such $(q,\zeta) \in N^*K_{123}$ with $\zeta = \zetaone + \zetatwo + \zetathree$,
%    by Lemma \ref{lm_f0}, we can construct $f_j = \chi_j(D) \delta_{x_j}$ such that $v_j$ satisfies
%    \[
%    \sigmp(v_j) \neq  0 \text{ near } (q, \zeta^j), \quad
%    \text{and} \quad  \sigmp(v_j)= 0 \text{ near } (q, -\zeta^j),
%    \]
%    or
%    \[
%    \sigmp(v_j) = 0 \text{ near } (q, \zeta^j), \quad
%    \text{and} \quad  \sigmp(v_j) \neq 0 \text{ near } (q, -\zeta^j),
%    \]
%    for $j  = 1, 2, 3$.
%\end{remark}
Recall the third-order linearization introduced in \eqref{def_uthree} and recall \eqref{eq_uthree}.
It follows that
\begin{align*}
    \Uthree
    =& -
    \sum_{(i,j,k) \in  \Sigma(3)}
    {\Qg}(F^{ijk}_3) \mod C^\infty\\
    = & -
    \sum_{(i,j,k) \in  \Sigma(3)}
    {\Qg}( 3 \iota \langle A_1, \diff v_i\rangle_g v_j\overline{v}_k  + \iota \langle A_1, \diff \overline{v}_i\rangle_g v_j v_k\\
    &\quad \quad \quad \quad \quad \quad \quad \quad
    + (- \iota\diff^*(A_1)+2\langle A_0, A_1 \rangle_g  +h_1)\overline{v}_iv_jv_k) \mod C^\infty.
\end{align*}

We decompose $\Uthree$ as
\begin{align*}
    &\Uthreezero
    = - \sum_{(i,j,k) \in  \Sigma(3)}
    {\Qg}( 3 \iota \langle A_1, \diff v_i\rangle_g v_j\overline{v}_k+ \iota \langle A_1, \diff \overline{v}_i\rangle_g v_j v_k) \mod C^\infty, \\
    &\Uthreeone
    = - \sum_{(i,j,k) \in \Sigma(3)}
    {\Qg}( ( - \iota \diff^*(A_1)+2\langle A_0, A_1 \rangle_g  + h_1)\overline{v}_iv_jv_k)\mod C^\infty.
\end{align*}

Now suppose $(x_j, w_j)_{j=1}^3$  are casually independent as in (\ref{assump_xj}) and the geodesics corresponding to the vectors  $(x_j, w_j)_{j=1}^3$ intersect regularly at $q \in M$ as in Definition \ref{def_inter}.
Let $K_j, \Sigma_j, \Lambda_j$ be constructed as in Section \ref{subsec_planewaves}, for $j = 1,2, 3$.
This enables us to choose $f_j \in \mathcal{I}^{\mu+ \frac{3}{2}}(M, \Sigma_j)$ as conormal distributions, for some $\mu < 0$ satisfying \eqref{eq_mu}.
Then one has $v_j \in \mathcal{I}^{\mu }(M, \Lambda_j)$ are conormal distributions as well, before the first cut point, away from the set $\{x_j\}$, for $j = 1, \ldots, 3$, by Proposition \ref{pp_Qah}.
Thus, $\Uthree$ involves product of conormal distributions and the task is to analyze its singularities.
%With $\kappa_0$ small enough, using Lemma \ref{lm_null_normal} we may assume $K_1, K_2, K_3$ intersect 3-transversally at a 1-dimensional submanifold $K_{123}$, see Definition \ref{df_intersect}.
%In particular, for each $(q,\zeta) \in N^*K_{123}$, there is a unique decomposition
%$\zeta = \zetaone + \zetatwo + \zetathree$
%with $\zeta^j \in N_q^*K_j$.
For this purpose, we need the following lemma.

\begin{lem}\label{lm_pld}
    Let $K$ be a $1$-codimensional submanifold of $M$.
    Let $v \in \mathcal{I}^\mu(M, K)$ and $\alpha$ be a smooth $1$-form.
    Then we have
    \begin{itemize}
        \item[(1)]  $\overline{v} \in \mathcal{I}^\mu(M, K)$ with the principal symbol
        \begin{align*}
            \sigmp(\overline{v})(x, \xi) = \overline{ \sigmp(v)(x, -\xi)}, \quad (x, \xi) \in N^*K,
        \end{align*}
        \item[(2)] $\langle \alpha, \diff v \rangle_g \in \mathcal{I}^{\mu+1}(M, K)$ with principal symbol
        \begin{align*}
            \sigmp(\langle \alpha, \diff  v \rangle_g)(x, \xi) = {\iota} { \langle \alpha, \xi \rangle_g \sigmp(v)(x, \xi)}, \quad (x, \xi) \in N^*K.
        \end{align*}
    \end{itemize}
\end{lem}
\begin{proof}
    We choose local coordinates $x = (x^1, x'')$ near $K$ and the dual variable $\xi=(\xi_1, \xi'')$ such that
    \[
    K = \{x^1 = 0 \}, \quad N^*K = \{(0, x'', \xi_1, 0)\}.
    \]
    We write $v \in \mathcal{I}^\mu(M, N^*K)$ in local coordinates as
    \[
    v(x) = \int_\mathbb{R} e^{\iota x^1 \xi_1} a(x, \xi_1) \diff \xi_1,
    \]
    where the amplitude $a \in S^{\mu + n/4 - 1/2}(\mR^4; \mathbb{R})$. Applying the complex conjugate, we have
    \begin{align*}
        \overline{v}(x) = \int_\mathbb{R} e^{-\iota x^1 \xi_1} \overline{a(x, \xi_1)} \diff \xi_1, %= \int_\mathbb{R} e^{\iota x^1 \xi_1}  \overline{a(x, -\xi_1)} \diff \xi_1,
    \end{align*}
    which implies the first statement, according to (\ref{def_psv}).
    Indeed, with the new phase function given by $\tilde{\phi} = -\phi$, using the notations in (\ref{def_psv}) one has
    \[
    N_{\tilde{\phi}} = -N_{\phi}, \qquad \tilde{\xi} = \partial_x \tilde{\phi} = -\partial_x \phi = -\xi,
    \]
    for more details see \cite[Theorem 25.1.10]{Hormander_book_IV}.
    Next, we write $\alpha =
    \alpha_j \diff y^j$ to have $\langle \alpha, \diff v\rangle_g =
    g^{ij} \alpha_j \partial_i v$.
    An application of \cite[Lemma 4.1]{Wang_Zhou_2019} and its proof show the second statement.
\end{proof}

Throughout the following analysis, principal symbols are understood at the prescribed Lagrangian orders, and are allowed to vanish. In particular, we do not assume that the nonlinear coefficients are nonvanishing at the interaction point. 
The absence of the corresponding interaction singularities also provides information about the nonlinear coefficients.
\begin{prop}\label{pp_three}
    Suppose $K_1, K_2, K_3$ intersect 3-transversally at $K_{123}$ as in Definition \ref{df_intersect}. %(order???)
    Let $\Lambda_{123}^g$ be the flowout of $\Lambda_{123} = N^*K_{123}$ under the null bicharacteristic of $\Box_{g,A_0,g_0}$.
    Let
    $
    \Xi_3  = \Lambda^{(1)} \cup \Lambda^{(2)}.
    %:=  (\cup_{j=1}^3 \Lambda_j) \cup (\cup_{1 \leq j < k \leq 3} \Lambda_{jk})
    $
    Away from $\Xi_3$, one has
    \[
    \Uthreezero \in \mathcal{I}^{3\mu + \frac{3}{2}, - \frac{1}{2}} (\Lambda_{123}, \Lambda_{123}^g), \quad
    \Uthreeone \in \mathcal{I}^{3\mu + \frac{1}{2}, - \frac{1}{2}} (\Lambda_{123}, \Lambda_{123}^g).
    \]
    Moreover,
    if $(y,\eta) = {\Theta_s^+ ({q, \zeta})}$ with $(q, \zeta) \in \Lambda_{123}$
    is away from $\cup_{j=1}^3 \Lambda_j$,
    then we have %the principal symbol of $\Uthree$ at $(y, \eta)$ is given by
    \begin{equation}
        \label{ps_u30}
        \begin{aligned}
            &\sigmp(\Uthree)(y, \eta) = \sigmp(\Uthreezero)(y, \eta)
            = {\teal -} (2\pi)^{-2} %\sigmp(\Qg)(y, \eta,q, \zeta) \\
            \mQ(y, \eta,q, \zeta) \\
            &\times
            \sum_{(i,j,k) \in  \Sigma(3)}
            \langle A_1(q), \zeta^i + 3\zeta^j \rangle_g
            (\Theta_s^{-1})^*
            \big( |\dif x|^{-1}\overline{\sigma_i(q, -\zeta^i)} \sigma_j(q, \zeta^j)\sigma_k(q, \zetak)\big),
        \end{aligned}
    \end{equation}
    \begin{equation}
        \label{ps_u31}
        \begin{aligned}
            \sigmp(\Uthreeone)&(y, \eta) =-(2\pi)^{-2}
            %\sigmp(\Qg)(y, \eta,q, \zeta)
            \mQ(y, \eta,q, \zeta)   \big( -\iota \diff^* (A_1)(q) + 2\langle A_0(q), A_1(q) \rangle_g  \\
            & + h_{1}(q)\big)
            \sum_{(i,j,k) \in  \Sigma(3)}
            (\Theta_s^{-1})^* \big(|\dif x|^{-1}
            \overline{\sigma_i(q, -\zeta^i)} \sigma_j(q, \zeta^j)\sigma_k(q, \zetak)
            \big),
        \end{aligned}
    \end{equation}
    where $x$ is the local coordinates near $q \in M$,  the decomposition $\zeta = \zetaone + \zetatwo + \zetathree$ with $\zeta^j \in \Lambda_j$ is unique, $\sigma_j(q, \zeta^j)$ denotes the principal symbol of $v_j$, and $\mQ(y, \eta,q, \zeta)$ is defined in (\ref{eq_psQ}). If $A_1$ vanishes near $q$ and $h_1(q) \neq 0$, then
    \[
    \Uthree = \Uthreeone \in \mathcal{I}^{3\mu + \frac{1}{2}, -\frac{1}{2}} (\Lambda_{123}, \Lambda_{123}^g)
    \]
    with principal symbol given by \eqref{ps_u31}.
\end{prop}

\begin{proof}
    We analyze $\Uthreezero$ first.
    Take the term $\Qg(3 \iota \langle A_1, \diff v_i\rangle_g \overline{v}_j v_k)$ for example.
    By Lemma \ref{lm_pld}, we have that $\langle A_1, \diff v_i\rangle_g \in \mathcal{I}^{\mu +1 }(M, \Lambda_i)$ with
    \[
    \sigmp(\langle A_1, \diff v_i \rangle_g)(q, \zeta^i) = \iota { \langle A_1, \zeta^i \rangle_g \sigma_i(q, \zeta^i)}, \quad (q, \zeta^i) \in \Lambda_i.
    \]
    Combining Lemma \ref{lm_3w} and Proposition \ref{pp_Qah}, we  have
    \[
    \Qg(3 \iota \langle A_1, \diff v_i\rangle \overline{v}_j v_k) \in \mathcal{I}^{3\mu + \frac{3}{2}, -\frac{1}{2}}(\Lambda_{123}, \Lambda_{123}^g).
    \]
    See \cite[Proposition 3.7]{Lassas_Uhlmann_Wang_2018} and its proof for more details.
    Note that each $\zeta \in N^*_q K_{123}$ has a unique decomposition $\zeta = \zetaone + \zetatwo + \zetathree$, with $\zeta^j \in N^*K_j$ by Lemma \ref{lm_null_normal}. If $(y,\eta)\in \Lambda_{123}^g$ satisfies the assumptions above, then we can compute the principal symbol of this term at $(y, \eta) $ as
        \begin{align*}
            -3(2\pi)^{-2}%\sigmp(\Qg)(y, \eta,q, \zeta)
            \mQ(y, \eta,q, \zeta)
            \langle A_1(q), \zeta^i \rangle_g
            (\Theta_s^{-1})^*\big(|\dif x|^{-1}\sigma_i(q, \zeta^i)\overline{\sigma_j(q, -\zeta^j)}\sigma_k(q, \zetak)\big).
    \end{align*}
    The same analysis applies to the term $\Qg(\iota \langle A_1, \diff \overline{v}_i \rangle_g v_jv_k))$. Thus, we have
    \begin{align*}
        &\sigmp(\Uthreezero)(y, \eta)\\
        =&{\teal -}(2\pi)^{-2} \mQ(y, \eta,q, \zeta)
        \sum_{(i,j,k) \in \Sigma(3)}
        3 \langle A_1(q), \zeta^i \rangle_g
        (\Theta_s^{-1})^*\big(|\dif x|^{-1}\sigma_i(q, \zeta^i) \overline{\sigma_j(q, -\zeta^j)}\sigma_k(q, \zetak)\big)\\
        &\quad \quad \quad \quad \quad \quad \quad \quad \quad \quad \quad
        +  \langle A_1(q), \zeta^i \rangle_g (\Theta_s^{-1})^*
        \big( |\dif x|^{-1}\overline{\sigma_i(q, -\zetai)} \sigma_j(q, \zeta^j)\sigma_k(q, \zetak)\big).
    \end{align*}
    We rewrite it to have (\ref{ps_u30}) and a similar argument shows (\ref{ps_u31}).
\end{proof}

\subsection{Recovery of $A_1$ and $h_1$}
\label{subsec_A1h1}
In this subsection, we reconstruct $A_1$ and $h_1$ from the third order linearization of the source to solution map.
For $k =1, 2$, let $u^{(k)}$ solve the semilinear wave equation (\ref{eq_source-problem}) with $A^{(k)}(x, u^{(k)})$ and $h^{(k)}(x,u^{(k)})$ satisfying \eqref{eq_int_4} and
\eqref{eq_int_6}.
Suppose the source-to-solution map satisfies
\[
L_{A^{(1)}, h^{(1)}}(f) = L_{A^{(2)}, h^{(2)}}(f)
\]
for all $f \in \mathcal{H}^k(V,r)$ with $k \geq 4$ and sufficiently small $r > 0$.

In the following, we denote by
\[
N^\pm(\zeta^0, \varsigma) = \{\zeta \in L_q^{*,\pm}M: \|\zeta-\zeta^0\| < \varsigma\}
\]
a conic $\varsigma$-neighborhood of a fixed covector $\zeta^0 \in L_q^{*,\pm}M$ with small parameter $\varsigma>0$.
Similarly, we denote the conic $\varsigma$-neighborhood of a fixed lightlike vector $w \in L^\pm_qM$ by $N^\pm(w, \varsigma)$.
\begin{definition}\label{def_Creg}
    For $(q, \zeta) \in L^{*,+}M$, we write
    \[
    (y,\eta) = \mathcal{C}^{\text{reg}}(q, \zeta, s_y),
    \]
    if there exists $0 < s_y < \rho(q,\zeta)$ such that
    $(y, \eta) = (\gamma_{q,\zeta^\sharp}(s_y), (\dot{\gamma}_{q,\zeta^\sharp}(s_y))^\flat)$.
\end{definition}

Here we introduce these notations to show that for any $q \in I(p^-, p^+)$,
one can find lightlike vectors ${(x_j, w_j)}_{j=1}^3 \subset L^+V$ corresponding to three null geodesics intersecting regularly at $q$,
and a lightlike covector $\zeta \in L_q^+M$, whose associated vector lies in the span of the tangent vectors of the three null geodesics.
Roughly speaking, the three null geodesics corresponds to incoming distorted plane waves interacting at $q$, and the lightlike covector $\zeta$ corresponds to the new singularity produced by this interaction.
When $\kappa_0$ is sufficiently small, the covector $\zeta$ can be chosen away from the singularities caused by the interaction of at most two waves and therefore corresponds to a new outgoing wave arriving in $V$ at some lightlike covector $(y, \eta)$.
For more details, see Lemma \ref{lm_3null}.
%
% and sufficiently small $s_0>0$, we can find \[
%{(x_j, w_j)}_{j=1}^3 \subset L^+V, \quad \zeta \in \Lambda_{123}\setminus \Xi_3, \quad (y, \eta) \in L^{*,+}V,
%\]
%where $\Xi_3 = \Lambda^{(1)} \cup \Lambda^{(2)}$,
%such that
%\begin{itemize}
%    \item[(a)] $(x_j, w_j)_{j=1}^3$ are causally independent as in (\ref{assump_xj}) and the null geodesics $\gamma_{x_j, w_j}(s), j=1,2,3$, intersect regularly at $q$ as in Definition \ref{def_inter};
%    \item[(b)] $(y, \eta) \in L^{*,+}V$ lies in the null bicharacteristic from $(q, \zeta)$, with no cut points along $\gamma_{q, \zeta^\sharp}$ from $q$ to $y$, i.e., $(y,\eta) = \mathcal{C}^{\text{reg}}(q, \zeta, s_y)$  for some $s_y > 0$;
%    \item[(c)] $\zeta^\sharp$ is in the span of $\dot{\gamma}_{x_j, w_j}(s)$ at $q$, for $j = 1,2,3$.
%\end{itemize}
Moreover, we show that if we perturb such $\zeta$ to obtain another lightlike covector $\hat{\zeta}$, then there exist $({x}_j, {w}_j)_{j=1}^3$ and $(y, \eta) \in L^{*,+}V$ satisfying the above conditions with $\hat{\zeta}$ replaced by $\zeta$.
For this purpose, we first formulate the lemma below based on the proof of  \cite[Lemma 3.5]{Kurylev_Lassas_Uhlmann_2018}.

\begin{lem}
    \label{lm_perturb_y}
    Let $q \in I(p^-, p^+)$ and $\zeta^0 \in L^{*,+}_q M$ be fixed.
    Suppose there exists $(y_0, \eta^0) \in L^{*,+} V$ and $s_0 > 0$ such that
    \[
    (y_0, \eta^0)=\mathcal{C}^{\text{reg}}(q, \zeta^0, s_0).
    \]
    Then we can find  $\varsigma >0$ such that for any $\zeta \in N^+(\zeta^0, \varsigma)$, there exists a covector
    $(y, \eta) \in L^{*,+} V$ and $s_y > 0$ satisfying
    \[
    (y, \eta) = \mathcal{C}^{\text{reg}}(q, \zeta, s_y).
    \]
\end{lem}

\begin{proof}
    For convenience, we write $w_0 = (\zeta^0)^\sharp$.
    By our assumptions, the geodesic segment $\gamma_{q, w_0}([0, s_0])$ have no cut points, i.e., $s_0 < \rho(q, w_0)$.
    Now we consider all the null geodesics $\gamma_{q, w}(s)$ that emanate from $q$ in the lightlike direction of $w = \zeta^\sharp$, where $\zeta \in N^+(\zeta^0, \varsigma)$ with $\varsigma$ to be specified later.
    By \cite[Theorem 9.33]{Beem2017}, the cut locus function $\rho(q, \zeta) =\rho(q, w)$ is lower semi-continuous on a globally hyperbolic Lorentzian manifold.
    Then there exists $\varsigma >0 $ such that $\rho(q, \zeta) > s_0$ for every $\zeta \in N^+(\zeta_o, \varsigma)$.
    In particular, we can find $\epsilon >0$ such that $\rho(q, \zeta) > s_0 + \epsilon $.

    Next, to find $(y, \eta) \in L^+V$ for such $\zeta \in N^+(\zeta_o, \varsigma)$,
    let $\gamma_{q, w}(s_y)$ be the intersection point of $\gamma_{q, w}(\mR_+)$ with the Cauchy surface
    \[\{x \in M: \textbf{t}(x) = \textbf{t}(y_0)\},\]
     where $\textbf{t}$ is the time function on $(M, g)$.
    Indeed, the first cut point comes at or before the first conjugate point along $\gamma_{q, w_0}(s)$, which implies the exponential map is a local diffeomorphism near $s_0 w_0 \in L^+_q M$, which maps a small neighborhood of $s_0 w_0$ to a small neighborhood of $y_0$.
    By choosing sufficiently small $\varsigma$,
    for each $\zeta \in N^+(\zeta_o, \varsigma)$,  there exist $0< s_y < s_0 + \epsilon$ and $y = \gamma_{q,w}(s_y) \in V$ such that $\textbf{t}(y) = \textbf{t}(y_0)$.
    Therefore, one has $s_y < \rho(q, \zeta)$. This proves the statement according to Definition \ref{def_Creg}.
\end{proof}
    \begin{definition}
       We say a covector $(q, \zeta^0) \in L^{*,+}M$ is \textit{regularly observable} if there exists $\varsigma >0$ such that for each $\zeta \in N^+(\zeta^0, \varsigma)$ we can find
        $(y, \eta) \in L^{*,+} V$ and $s_y > 0$ satisfying
        \[
        (y, \eta) = \mathcal{C}^{\text{reg}}(q, \zeta, s_y),
        \]
        see Definition \ref{def_Creg}.
\end{definition}
Lemma \ref{lm_perturb_y} proves that if $\zeta^0 \in L^{*,+}_q M$
satisfies
$(y_0, \eta^0)=\mathcal{C}^{\text{reg}}(q, \zeta^0, s_0)$
for some $(y_0, \eta^0) \in L^{*,+} V$ and $s_0 > 0$, then $(q, \zeta^0)$ is regularly observable.

Further, we prove the following lemma, inspired by \cite[Lemma 3.5]{Kurylev_Lassas_Uhlmann_2018}.
Its proof is presented in Appendix \ref{app_proofs}.
\begin{lem}
    \label{lm_3null}
    Let $q \in I(p^-, p^+)$. Then the following statements hold.
    \begin{itemize}
        \item[(1)] There exist $\zeta^0 \in L_q^{*,+} M$ and $(y_0, \eta^0) \in L^{*,+}V$
        such that
        \[
        (y_0,\eta^0) = \mathcal{C}^{\text{reg}}(q_0, \zeta^0, s_y)
        \]
        for some $s_y > 0$.  Moreover, such $(q, \zeta^0)$ is regularly observable.
        \item[(2)] For fixed $\zeta \in L_q^{*,+} M$, there exist  $(x_j, w_j) \in L^+V, \ j=1,2,3$ that are the casually independent, i.e., \eqref{assump_xj} holds, such that
        the corresponding null geodesics intersect regularly at $q$, see Definition \ref{def_inter}, and moreover
        \[
        \zeta^\sharp \in \mathrm{span}\{\dot{\gamma}_{x_1, w_1}(s_1), \dot{\gamma}_{x_2, w_2}(s_2), \dot{\gamma}_{x_3, w_3}(s_3)\}
        \]
        at $q = {\gamma}_{x_j, w_j}(s_j)$ for some $0 < s_j < \rho(x_j, w_j)$, $j = 1,2,3$.
    \end{itemize}
\end{lem}
The proof above actually implies the following corollary,
which assumes both $\zeta$ and $(x_1, w_1)$ are fixed.
    \begin{cor}
        \label{cor_3null}
        Let $\zeta \in L_q^{*,+} M$ and $(x_1, w_1) \in L^{+} V$ be such that $q = \gamma_{x_1, w_1}(s_1)$ for some $0 < s_1 < \rho(x_1, w_1)$.
        Then we can find $(x_j, w_j) \in L^+V$ for $j = 2,3$ that are  casually independent with $(x_1, \xi_1)$, such that
        the null geodesics corresponding to $(x_j, w_j)$ intersect regularly at $q$ and moreover \[
        \zeta^\sharp \in \mathrm{span}\{\dot{\gamma}_{x_1, w_1}(s_1), \dot{\gamma}_{x_2, w_2}(s_2), \dot{\gamma}_{x_3, w_3}(s_3)\}
        \]
        at $q = {\gamma}_{x_j, w_j}(s_j)$ for some $0 < s_j < \rho(x_j, w_j)$, $j = 1,2,3$.
    \end{cor}

To summarize, for each $q \in I(p^-, p^+)$, we can find a $\zeta \in L^{*,+}_qM$  such that $(q, \zeta)$ is regularly observable.
In addition, there exist $\{(x_j, w_j)\}_{j=1}^3 \subset L^+V$ and $(y, \eta) \in L^{*,+}V$ such that
the null geodesics corresponding to $(x_j, w_j), j = 1,2,3$ intersect regularly at $q$ and $(y,\eta) = \mathcal{C}^{\text{reg}}(q, \zeta, s_y)$, according to Lemma \ref{lm_3null}.
We emphasize that such $q$ must be contained in the open set $\mathcal{N}(\vec{x}, \vec{w})$, see \eqref{def_nxxi}, by a shortcut argument, for example see \cite{Kurylev_Lassas_Uhlmann_2018}.

Now for such $(x_j, w_j)$ with sufficiently small $\kappa_0>0$, we construct $K_j, \Sigma_j, \Lambda_j$ for $j =1, 2, 3$, so that $K_1, K_2, K_3$ intersect 3-transversally at $ K_{123} \ni q$.
For more details, see Section \ref{subsec_planewaves}.
In addition, we  must have $\zeta \in N^*_qK_1 + N^*_qK_2+ N^*_qK_3$ by Lemma \ref{lm_3null}, which implies $\zeta$ has a unique decomposition $\zeta = \zetaone + \zetatwo + \zetathree$, with $\zeta^j \in N^*_qK_j$, $j=1,2,3$.
According to Lemma \ref{lm_f0} and Remark \ref{rem_f0},  we choose $f_j$, $j=1,2,3$,  such that
\begin{itemize}
    \item[(1)] $\sigmp(v_1) =  0$ near $(q, \zeta^1)$ and
    $ \sigmp(v_1)\neq 0$ near $(q, -\zeta^1)$,
    \item[(2)] $\sigmp(v_j) \neq  0$ near $(q, \zeta^j)$ and
    $ \sigmp(v_j)= 0$ near $(q, -\zeta^j)$, for $j = 2,3$.
\end{itemize}
It follows that the term $\overline{\sigmp(v_j)(q, -\zeta^j)}$, see Lemma \ref{lm_pld},  does not vanish exactly when $j=1$.

Recall the third order linearization of the source-to-solution map
\begin{align*}
    \Uthree^{(k)}
    = \partial_{\epsilon_1}\partial_{\epsilon_2}\partial_{\epsilon_3} L_{A^{(k)}, h^{(k)}}(f) |_{\epsilon_1 = \epsilon_2 = \epsilon_3=0}, \quad k = 1,2.
\end{align*}
By Proposition \ref{pp_three}, in $\mathcal{N}(\vec{x}, \vec{w})$ and away from $\Xi_3$, it is a paired Lagrangian distribution.
In particular, for each $k = 1,2$, one has
    \begin{equation}
    \label{eq_U3special}
    \begin{aligned}
        &\sigmp(\Uthree^{(k)})(y, \eta)
        =-
        (2\pi)^{-2} \mQ(y, \eta,q, \zeta)\\
        & \quad \quad \quad \langle A^{(k)}_1(q), 3\zeta -\zetaone \rangle_g
        (\Theta_s^{-1})^*\big(|\dif x|^{-1}\overline{\sigma_1(q, -\zetaone)} \sigma_2(q, \zetatwo)\sigma_3(q, \zetathree)\big),
    \end{aligned}
\end{equation}
by our choices of $f_j$, $j = 1,2,3$, when $A_1^{(1)}(q)$ and $A_1^{(2)}(q)$ are nonvanishing.
{Indeed, with the assumption on $A_0^{(k)}$, the wave operators $\square_{g, A_0^{(k)}, h_0^{(k)}}$, $k = 1,2$, have the same principal symbol and the same sub-principal symbol in the chronological diamond set $I(p^-, p^+)$.
This implies the causal inverses $Q_{g, A_0^{(k)}, h_0^{(k)}}$, $k = 1,2$, have the same principal symbol, i.e., the same nonvanishing factor $\mQ(y, \eta,q, \zeta)$, see {\eqref{def_ps_Q}}; for more details, see Section \ref{subsec_causal}.
In addition, as the sources $f_j$ are the same for $k = 1,2$, the distorted plane waves $v_j^{(k)}$ have the same principal symbols denoted by $\sigma_j(q, \zeta^j)$, for $\zeta_j \in N_q^*K_j$, $j = 1,2,3$.}

%Note that $\mQ(y, \eta,q, \zeta)$ given by {\eqref{def_ps_Q}} is always nonzero.
Now if one of $A_1^{(k)}(q), k=1,2$, is nonzero, for example, $A_1^{(1)}(q) \neq 0$,
then by the proof of Lemma \ref{lm_3null}, we can always fix $\zeta$ and perturb $\zetaone$ a bit such that
\[\langle A^{(1)}_1(q), 3\zeta -\zetaone \rangle_g \neq 0\]
and therefore
$\sigmp(\Uthree^{(1)})(y, \eta) \neq 0$.
Since $\Uthree^{(1)} = \Uthree^{(2)}$, this implies $A_1^{(2)}(q) \neq 0$.
Thus, we may assume $A_1^{(k)}(q) \neq 0$ for $k=1,2$, otherwise one already has $A_1^{(1)}(q) = A_1^{(2)}(q) = 0$.
We compare the principal symbols of $\Uthree^{(1)}$ and $\Uthree^{(2)}$ at $(y, \eta)$ to have
\[
\langle A^{(1)}_1, 3\zeta -\zetaone \rangle_g = \langle A^{(2)}_1, 3\zeta -\zetaone \rangle_g.
\]
Then we can determine $\langle A^{(1)}_1, 3\zeta -\zetatwo \rangle_g$ and
$\langle A^{(1)}_1, 3\zeta -\zetathree \rangle_g$ in a similar way by choosing different $f_1, f_2, f_3$.
Adding these three quantities together, we have
\[
\langle A^{(1)}_1(q), 8\zeta \rangle_g = \langle A^{(2)}_1(q), 8\zeta \rangle_g.
\]
Since $(q, \zeta)$ is regularly observable, we can determine the quantity $\langle A^{(1)}_1, 8\hat{\zeta} \rangle_g$ for any lightlike $\hat{\zeta} \in N^+(\zeta, \varsigma)$,
for some sufficiently small $\varsigma >0$.
This implies $A_1^{(1)} = A_1^{(2)}$ at any $q \in I(p^-, p^+)$.

Next, with $A_1^{(k)}$ determined in $I(p^-, p^+)$,
we can subtract the contribution of $\Uthreezero^{(k)}$
from $\Uthree^{(k)}$ and
the contribution of the terms involved with $ \iota \div(A_1^{(1)}) + \langle A_0, A_1 \rangle_g$ from $\Uthreeone^{(k)}$,
{assuming $h_0^{(1)} = h_0^{(2)}$ in $I(p^-, p^+)$.
Indeed, with these assumptions, the wave operators are the same for $k =1,2$ in the chronological diamond set $I(p^-, p^+)$.
Thus, the distorted plane waves $v_j$, $j = 1,2,3$, which we constructed for the same sources $f_j$, are the same as well for $k = 1,2$.
One can subtract the contribution of these term entirely from $\Uthree^{(k)}$.}
Then, using the same argument as before, we can assume $h_1^{(k)}(q) \neq 0$ for $k=1,2$.
Otherwise we must have  $h_{1}^{(1)}(q) = h_{1}^{(2)}(q) = 0$.
Next, by comparing the principal symbols of $\Uthreeone^{(k)}$,
we have  $h_{1}^{(1)} = h_{1}^{(2)}$ at any $q \in I(p^-, p^+)$.

\section{Recovery for higher order nonlinearities}\label{sec_higher_nonlinear}
In this section, we would like to recover the higher order nonlinear coefficients in $A(x,u)$ and $h(x,u)$, using the interaction of four distorted plane waves.
Note that one could use the interaction of three waves for higher order nonlinearities as before, but here we would like to show how the interaction of four waves works.
For this purpose, we first derive the higher order asymptotic expansion of the solution and then use the calculus of classical conormal distributions that we developed in Section \ref{sec_classical} to analyze the singularities caused by interaction of waves.
%%%%%%%%%%%%%%%%%
%In the following, suppose $(x_j, w_j)_{j=1}^4$  are casually independent as in (\ref{assump_xj}) and intersect regularly at $q \in M$ as in Definition \ref{def_inter}.
%Let $K_j, \Sigma_j, \Lambda_j$ be constructed as in Section \ref{subsec_planewaves},  for $j=1,2, 3, 4$.
%With $\kappa_0$ small enough, using Lemma \ref{lm_null_normal}, we can assume $K_1, K_2, K_3, K_4$ intersect 4-transversally at the point $q$, see Definition \ref{df_intersect}.
%Now for each $\zeta \in \Lambda_q$, there is a unique decomposition
%$\zeta = \zetaone + \zetatwo + \zetathree + \zetafour$ with $\zeta^j \in N_q^*K_j$, $j = 1,2,3,4$.
%%%%%%%%%%%%%%%%%
\subsection{Higher order linearization}
\label{subsec_higherlin}
%In this subsection, for $j = 1, \ldots, 4$, let $\varepsilon_j >0$ be small parameters.
%In the following, we set $J = 4$ in \eqref{def_f_asymp}, i.e., we consider the source
%\[
%f = \sum_{j=1}^4 \varepsilon_j f_j,
%\]
%in \eqref{eq_source-problem}, where we write $\vec{\varepsilon} = (\varepsilon_1, \ldots, \varepsilon_4)$.
%Recall
%In this subsection, we would like to derive an iteration formula for $u$.
%Recall in \eqref{eq_u_assympexp} we write $u$ as
%\begin{align*}
%    u =
%    v - \sum_{m \geq 1}{\Qg}(R_{2m+1}(u)) \mod C^\infty(M),
%\end{align*}
%where $R_{2m+1}$ is given by \eqref{def_R}.
%We plug \eqref{eq_u_assympexp} in $R_{2m+1}(u)$ repetitively
%and consider terms whose order is no greater than $2N+1$ with respect to $(\varepsilon_1,\varepsilon_2,\varepsilon_3,\varepsilon_4)$.
In this subsection, as before, let $k \geq 4$ be an integer and $T> 0$ be fixed. 
Let $\varepsilon_j >0$, for $j =1, \ldots, J$, be small parameters and $f$ be the source, see \eqref{def_f_asymp}.
By Section \ref{sec_well_source},  with sufficiently small $r>0$, for every {$f \in \mathcal{H}^k(V, r)$}, the nonlinear problem (\ref{eq_source-problem}) has a unique solution $u \in E^k([0,T]\times X)$, satisfying
\[
\|u\|_{E^k} \leq C \|f\|_{E^k},
\]
{where $C$ denotes a generic positive constant only depending on $k$, $T$, $(M ,g)$, and $A, h$.}
Recall we write $\vec{\varepsilon} = (\varepsilon_1, \ldots, \varepsilon_J)$ and let $v$ be the solution to the corresponding linear problem, see \eqref{eq_3_0}. 
In the following, we would like to derive a higher-order asymptotic expansion formula for $u$, as the small parameter $\varepsilon_j$, $j = 1, \ldots, J$, goes to zero.

Recall the analysis in Section \ref{sub_asymp}.
By \eqref{eq_3_1} and \eqref{eq_FR},  we may write $u$ as
\begin{align}\label{eq_u_formal}
u = v - \sum_{m = 1}^{\index N} {\invbox}(\opFx{2m+1}{u}) +  \tilde{\mathcal{R}}_N,
\end{align}
where $\tilde{\mathcal{R}}_N$ solves
\begin{equation*}
    \begin{aligned}
        \square_{g,A_0, h_0} \tilde{\mathcal{R}}_N &= - \opFx{}{u} +
        \sum_{m = 1}^N \opFx{2m+1}{u}, & \  & \mbox{in } (0, T)\times X,\\
        \tilde{\mathcal{R}}_N &= \partial_t\tilde{\mathcal{R}}_N= 0, & \ &\mbox{for } t = 0.\\
    \end{aligned}
\end{equation*}
{We emphasize that even for $N = 1$, the remainder term $\tilde{\mathcal{R}}_N$ that we defined above is different from the remainder ${\mathcal{R}}_N$ in \eqref{eq_R1}, as for simplicity we consider $\opFx{2m+1}{u}$ in the equation above instead of $\opFx{2m+1}{v}$.}
Using \eqref{eq_FR}, the right-hand side equals to $\opFx{R, N}{u}$ and then using 
\eqref{def_FRN} together with Lemma \ref{lm_normineq}, one has 
\[
\|\tilde{\mathcal{R}}_N\|_{E^k} \leq C \|f\|^{2N+3}_{E^k}.
\]
This motivates use to formally plug (\ref{eq_u_formal}) in itself repetitively and consider terms whose order is no greater than $2N+1$ with respect to $\vec{\varepsilon}$.
%For convenience, we omit the variable $x$ and write $\mathcal{F}(x,u)$ simply as $\mathcal{F}(u)$.
We formally write
\begin{align*}
    &u = v - \sum_{\alpha_1=1}^{N} \invbox \Big(\opFx{2\alpha_1+1}{
    v- \sum_{\alpha_2 = 1}^{N-\alpha_1}{\invbox}\big(\opFx{2\alpha_2+1}{u}
    \big) } \Big) + \ldots\\
    %%%%%%%%% change %%%%%%%%%
    %&= v - \sum_{\alpha_1=1}^{N} \invbox \Big(	\opFx{2\alpha_1+1}{
    %v- \sum_{\alpha_2 = 1}^{N-\alpha_1}{\invbox}\big(\opFx{2\alpha_2+1}{    
    %    v- \sum_{\alpha_3 = 1}^{N-\alpha_2 - \alpha_3}{\invbox}(\opFx{2\alpha_3+1}{u})
    % }\big)} \Big) + \ldots\\
    %%%%%%%%% change %%%%%%%%%
    &= v -  \sum_{\alpha_1=1}^{N} \invbox \Big(	\opFx{2\alpha_1+1} {
    v- \sum_{\alpha_2 = 1}^{N-\alpha_1}{\invbox}\big(\opFx{2\alpha_2+1}{
    v- \sum_{\alpha_3 = 1}^{N-\alpha_2 - \alpha_3}{\invbox}(\opFx{2\alpha_3+1}{\ldots})
    }\big)}\Big) + \mathcal{R}_N,
\end{align*}
where $\mathcal{R}_N$ contains terms of order higher than $2N+1$ with respect to $\vec{\varepsilon}$ and we will omit the summation if $N- \alpha_1 =0$ and so on.
In particular, we can separate the term given by $\alpha_1 = N$ to formally have
\begin{align}\label{eq_u_higher}
    u = v - {\invbox}(\opFx{2N+1}{v}) + \mathcal{P}_{N} + \mathcal{R}_N,
\end{align}
where
\[
\mathcal{P}_{N} := -\sum_{\alpha_1=1}^{N-1} \invbox \Big(\opFx{2\alpha_1+1} {
v- \sum_{\alpha_2 = 1}^{N-\alpha_1}{\invbox}\big(\opFx{2\alpha_2+1}{
\ldots}\big) } \Big).
\]
Indeed, when $N=1$, one has $\mathcal{P}_N = 0$ and \eqref{eq_u_higher} is simply \eqref{eq_R1}.
We emphasize that \(\mathcal P_N\) may contain terms of degree lower or higher than \(2N+1\) with respect to \(\vec\varepsilon\). The essential property of \(\mathcal P_N\) is that it depends only on the background coefficients and the nonlinear coefficients \(A_j,h_j\) for \(j<N\).
When $N = 2$, the expansion \eqref{eq_u_higher} becomes
\begin{align*}
 u = v - {\invbox}(\opFx{5}{v}) + \mathcal{P}_{2} + \mathcal{R}_2,
\end{align*}
where we have
\[
\mathcal{P}_{2} =  - \invbox \big(\opFx{3}{v-{\invbox}(\opFx{3}{v})}\big).
\]
In particular, the remainder term $\mathcal{R}_2$ satisfies
\begin{equation*}
    \begin{aligned}
        \square_{g,A_0, h_0} {\mathcal{R}}_2 &= - \opF{}{u} +
         \opFx{3}{u - \mathcal{R}_1} + \opFx{5}{v}, & \  & \mbox{in } (0, T)\times X,\\
        {\mathcal{R}}_2 &= \partial_t {\mathcal{R}}_2= 0, & \ &\mbox{for } t = 0,\\
    \end{aligned}
\end{equation*}
where we use \eqref{eq_R1} to write $v - {\invbox}(\opFx{3}{v})$ as $u - \mathcal{R}_1$.
The same analysis as in Section \ref{sub_asymp} shows
\[
\|\mathcal{R}_2\|_{E^k} \leq C\|f\|_{E^k}^7,
\]
which versifies the expansion \eqref{eq_u_higher} when $N = 2$.
For $N >2$, one may use induction and similar arguments to conclude that
\[
u = v - {\invbox}(\opFx{2N+1}{v}) + \mathcal{P}_{N} + O_{E^k}(|\vec{\varepsilon}|^{2N+3}).
\]

Moreover, we observe that $\opFx{2m+1}{v}$ only involves the coefficients $A_k(x), h_k(x)$ for $k \leq m$,
which implies that all the coefficients $A_k(x), h_k(x)$ involved in
$\mathcal{P}_N$ have index $k < N$.
This inspires us to use the following inductive procedure to recover these coefficients, when $N \geq 2$.

First, we assume that we have recovered the coefficients $A_j$ and $h_j$ for $j < N$.
Indeed, Section \ref{subsec_A1h1} proves the case when $j < 2$.
Next, we would like to show that we can determine $A_N, h_N$ based on the knowledge of $A_j, h_j$ for $j < N$, using the $(2N+1)$th order linearization
\begin{equation}\label{eq_L_higher}
    %\label{eq_LfN}
    %\mathcal{U}^{(2N+1),k}
    %=
    \partial^{2N-2}_{\varepsilon_1}\partial_{\varepsilon_2}\partial_{\varepsilon_3}\partial_{\varepsilon_4} L_{A, h}(f) |_{\varepsilon_1 = \varepsilon_2 = \varepsilon_3 = \varepsilon_4=0}.
\end{equation}
Indeed, plugging (\ref{eq_u_higher}) in (\ref{eq_L_higher}), the assumption allows us to subtract the contribution of all terms in $\mathcal{P}_N$, while all terms in $\mathcal{R}_N$ vanish in the $(2N+1)$th order linearization.
Thus,
from the source-to-solution map, we can recover
\begin{equation}
    \label{eq_uNN}
    \UN  = \partial^{2N-2}_{\varepsilon_1}\partial_{\varepsilon_2}\partial_{\varepsilon_3}\partial_{\varepsilon_4} (- {\invbox}(\opFx{2N+1}{v})) |_{\varepsilon_1 = \varepsilon_2 = \varepsilon_3 = \varepsilon_4=0}.
\end{equation}
To analyze \eqref{eq_uNN}, using \eqref{def_R}), we write it as
\[
\opFx{2N+1}{v}  =  H_1 + H_2 + H_3,
\]
where we introduce the notations
\begin{align*}
    H_1 = \iota \langle A_N, \diff( v^{N+1} \bar{v}^N ) \rangle_g , \quad H_2 = \iota \langle A_N,  v^N \bar{v}^N \diff v \rangle_g, \\
    H_3 =  ( -\iota \diff^* (A_N) + \sum_{\alpha+ \beta=N}\langle  A_\alpha, A_\beta \rangle_g + h_{N})  v^{N +1 }\bar{v}^N.
\end{align*}
%In the following, we omit the index $k$ and
In the following, we decompose $\UN$ as
\begin{equation}
    \label{eq_uNNde}
    \UN =  \UNzero + \UNone,
\end{equation}
where the leading order term and lower order term are given by
\begin{align*}
    &\UNzero =-
    \invbox(\partial^{2N-2}_{\varepsilon_1}\partial_{\varepsilon_2}\partial_{\varepsilon_3}\partial_{\varepsilon_4} (H_1 + H_2 )|_{\varepsilon_1 = \varepsilon_2 = \varepsilon_3 = \varepsilon_4=0}), \\
    &\UNone = - \invbox(\partial^{2N-2}_{\varepsilon_1}\partial_{\varepsilon_2}\partial_{\varepsilon_3}\partial_{\varepsilon_4} (H_3 )|_{\varepsilon_1 = \varepsilon_2 = \varepsilon_3 = \varepsilon_4=0}).
\end{align*}
We compute the $(2N+1)$th order linearization for $H_1, H_2, H_3$ explicitly for $N \geq 3$.
The case when $N =2$ is computed in a slightly different way in Remark \ref{rm_N2} below.

First, with $H_1 = \iota \langle A_N, \diff( v^{N+1} \bar{v}^N ) \rangle_g$, we need to analyze
\begin{equation}
    \label{eq_h1}
    \begin{aligned}
        &\partial^{2N-2}_{\varepsilon_1}\partial_{\varepsilon_2}\partial_{\varepsilon_3}\partial_{\varepsilon_4} (H_1 )|_{\varepsilon_1 = \varepsilon_2 = \varepsilon_3 = \varepsilon_4=0} \\
        =
        &\iota  \sum_{(j, k,l) \in \Sigma{(2, 3, 4)}} \langle A_N, \diff \big(
        C_{3} \overline{v}_1^{N} v_1^{N - 2} v_j v_k v_l
        + C_{2} \overline{v}_1^{N-1} v_1^{N-1} v_j v_k  \overline{v}_l +\\
        &\quad \quad \quad \quad  \quad \quad \quad \quad  \quad \quad
        + C_1 \overline{v}_1^{N-2} v_1^{N} v_j \overline{v}_k  \overline{v}_l
        + C_0 \overline{v}_1^{N-3} v_1^{N+1} \overline{v}_j \overline{v}_k \overline{v}_l \big)
        \rangle_g,
    \end{aligned}
\end{equation}
where $\Sigma{(2, 3, 4)}$ denotes the set of all permutations of $\{2,3,4\}$ and
for convenience we use the notation
%\begin{equation}\label{def_Cm}
%C_{m} :=  {{N+1}\choose{m}} {{N}\choose{3-m}}. % m!(3-m)!
%\end{equation}
$C_{m} := (2N-2)! {{N+1}\choose{m}} {{N}\choose{3-m}}$. % m!(3-m)!

Second, with $H_2 = \iota \langle A_N,  v^N \bar{v}^N \diff v \rangle_g$, we need to analyze
\begin{align}\label{eq_h2}
    &\partial^{2N-2}_{\varepsilon_1}\partial_{\varepsilon_2}\partial_{\varepsilon_3}\partial_{\varepsilon_4} (H_2 )|_{\varepsilon_1 = \varepsilon_2 = \varepsilon_3 = \varepsilon_4=0} \\
    =
    &\iota  \sum_{(j, k,l) \in \Sigma{(2, 3, 4)}}
    \langle A_N, \diff  v_j \rangle_g \big(
    D_2\overline{v}_1^{N} v_1^{N - 2} v_k v_l
    + D_1  \overline{v}_1^{N-1} v_1^{N-1}  v_k  \overline{v}_l
    + D_0 \overline{v}_1^{N-2} v_1^{N}  \overline{v}_k  \overline{v}_l
    \big) \nonumber\\
    &+ \langle A_N, \diff v_1 \rangle_g \big(
    E_3 \overline{v}_1^{N} v_1^{N - 3} v_j v_k v_l
    + E_2 \overline{v}_1^{N-1} v_1^{N-2} v_j v_k  \overline{v}_l
    + E_1 \overline{v}_1^{N-2} v_1^{N-1} v_j \overline{v}_k  \overline{v}_l \nonumber\\
    &+E_0 \overline{v}_1^{N-3} v_1^{N} \overline{v}_j \overline{v}_k \overline{v}_l
    \big), \nonumber
\end{align}
where we use the notation
$D_m := (2N-2)!{{N}\choose{m}} {{N}\choose{2-m}}$ and $E_m:=(2N-2)!{{N}\choose{m}} {{N}\choose{3-m}}$.
%\begin{equation}
%D_m := {{N}\choose{m}} {{N}\choose{2-m}} \quad \text{ and } \quad
%E_m:={{N}\choose{m}} {{N}\choose{3-m}}.
%\end{equation}

Next, with $H_3$ involved with the term $v^{N +1 }\bar{v}^N$, we need to analyze
\begin{align}\label{eq_h3}
    &\partial^{2N-2}_{\varepsilon_1}\partial_{\varepsilon_2}\partial_{\varepsilon_3}\partial_{\varepsilon_4} (H_3 )|_{\varepsilon_1 = \varepsilon_2 = \varepsilon_3 = \varepsilon_4=0} \\
    = &
    (-\iota \diff^* (A_N) + \sum_{\alpha+ \beta=N,\  \alpha, \beta \geq 0}\langle  A_\alpha, A_\beta \rangle_g + h_{N})
    \sum_{(j, k,l) \in \Sigma{(2, 3, 4)}}
    \big(
    C_3 \overline{v}_1^{N} v_1^{N - 2} v_j v_k v_l + \nonumber\\
    &+ C_2  \overline{v}_1^{N-1} v_1^{N-1} v_j v_k  \overline{v}_l
    + C_1 \overline{v}_1^{N-2} v_1^{N} v_j \overline{v}_k  \overline{v}_l
    +C_0 \overline{v}_1^{N-3} v_1^{N+1} \overline{v}_j \overline{v}_k \overline{v}_l.
    \big), \nonumber
\end{align}

\begin{remark}
    \label{rm_N2}
    We emphasize that when $N=2$, some terms in \eqref{eq_h1}-\eqref{eq_h3} do not exist.
    In this case, we compute
    \begin{align*}
        &\partial^{2}_{\varepsilon_1}\partial_{\varepsilon_2}\partial_{\varepsilon_3}\partial_{\varepsilon_4} (H_1 )|_{\varepsilon_1 = \varepsilon_2 = \varepsilon_3 = \varepsilon_4=0} \\
        =&
        \iota  \sum_{(j, k,l) \in \Sigma{(2, 3, 4)}} \langle A_2, \diff \big(
        \overline{v}_1^{2}  v_j v_k v_l
        + 6 \overline{v}_1 v_1 v_j v_k  \overline{v}_l
        + 3 v_1^{2} v_j \overline{v}_k  \overline{v}_l \big)
        \rangle_g,
    \end{align*}
    \begin{align*}
        &\partial^{2N-2}_{\varepsilon_1}\partial_{\varepsilon_2}\partial_{\varepsilon_3}\partial_{\varepsilon_4} (H_2 )|_{\varepsilon_1 = \varepsilon_2 = \varepsilon_3 = \varepsilon_4=0} \\
        = &
        \iota  \sum_{(j, k,l) \in \Sigma{(2, 3, 4)}}
        \langle A_2, \diff v_j \rangle_g \big(
        \overline{v}_1^{2} v_k v_l
        + 4  \overline{v}_1 v_1  v_k   \overline{v}_l
        +  v_1^{2}   \overline{v}_k   \overline{v}_l
        \big) +
        \langle A_2, \diff v_1 \rangle_g \big(
        2 \overline{v}_1 v_j v_k   \overline{v}_l
        + 2 v_1 v_j  \overline{v}_k   \overline{v}_l
        \big),
    \end{align*}
    and
    \begin{align*}
        &\partial^{2N-2}_{\varepsilon_1}\partial_{\varepsilon_2}\partial_{\varepsilon_3}\partial_{\varepsilon_4} (H_3 )|_{\varepsilon_1 = \varepsilon_2 = \varepsilon_3 = \varepsilon_4=0} \\
        = &
        (-\iota \diff^* (A_2) + \langle  A_1, A_1 \rangle_g + 2\langle  A_1, A_0 \rangle_g  + h_{2})
        \sum_{(j, k,l) \in \Sigma{(2, 3, 4)}}
        \big(
        \overline{v}_1^{2} v_j v_k v_l
        + 6  \overline{v}_1 v_1 v_j v_k   \overline{v}_l
        + 3 v_1^{2} v_j  \overline{v}_k   \overline{v}_l
        \big).
    \end{align*}
\end{remark}

For this purpose, it is more convenient to first analyze a model term
\[
U_{\alpha+\beta} := {w}_1^{\alpha} \overline{w}_1^{\beta} w_2 w_3 w_4, \quad \text{ with } w_j \in \Icl^{\mu} (\Lambda_j),\  j = 1,2, 3, 4,
\]
where $\alpha, \beta \in \mathbb{N}$ with $\alpha + \beta \geq 2$.

In Section \ref{sec_product} and \ref{subsec_planewaves}, we have stated how to use classical conormal distributions
and the conclusions in Section \ref{sec_classical}, to analyze the model term $U_{\alpha+\beta}$ together with $\Qg(U_{\alpha+\beta})$, see Lemma \ref{lm_psmodel} and \ref{lm_psmodel2}.
Now the goal is to recover $A_N, q_N$ from the new singularities of $\UN$, see (\ref{eq_uNN}), based on the previous analysis.

%%%%%%%%%%%%%%%%%%%%%%%%%%%%%%%%%%%%%%
%%%%%%%%%%%%%%%%%%%%%%%%%%%%%%%%%%%%%%

\subsection{Recovery for higher order terms}
\label{subsec_ANhN}
In this subsection we use Lemma \ref{lm_psmodel}
to analyze each term in (\ref{eq_h1}), (\ref{eq_h2}), as well as (\ref{eq_h3}) and we apply $\Qg$ to them by Lemma \ref{lm_psmodel2}.

%For convenience, we assume $A_N \neq 0$, $h_N \neq 0$ for the moment.
\subsubsection{The analysis of (\ref{eq_h1})}
Recall in (\ref{eq_h1}) we have
\begin{align*}
    \partial^{2N-2}_{\epsilon_1}\partial_{\epsilon_2}\partial_{\epsilon_3}\partial_{\epsilon_4} (H_1 )|_{\epsilon_1 = \epsilon_2 = \epsilon_3 = \epsilon_4=0}
    =    \iota
    \sum_{(j, k,l) \in \Sigma{(2, 3, 4)}}
    \langle  A_N, \diff \big(W_1 + W_2 + W_3 +W_4\big)
    \rangle_g,
\end{align*}
where
\begin{align*}
    &W_1 := C_3\bar v_1^{N} v_1^{N - 2} v_j v_k v_l,
    &W_2 := C_2 \bar v_1^{N-1} v_1^{N-1} v_j v_k  \bar v_l, \\
    &W_3 := C_1\bar v_1^{N-2} v_1^{N} v_j \bar v_k  \bar v_l,
    &W_4 := C_0 \bar v_1^{N-3} v_1^{N+1} \bar v_j \bar v_k \bar v_l.
\end{align*}

Take the last term $ W_4$  for example.
We plug $w_1 = v_1$ and $w_j = \bar v_j$ for $j=2,3,4$ into Lemma \ref{lm_psmodel}.
Then microlocally away from $\Xi_4 = \Lambda^{(1)} \cap \Lambda^{(2)} \cap \Lambda^{(3)}$, we have
\begin{align*}
    W_4
    \in \sum_{l=1}^{2N-2} \Icl^{\mu(l, 4) - 1/2}(\Lambda_q)
\end{align*}
with the homogeneous term of degree $\mu(2N-2,4)$ (in any local representation with non-degenerate phase function)  corresponds to
\begin{align*}
    &\sigma_{\mu(2N-2,4)}(W_4)(q, \zeta)\\
    =& C_0(2\pi)^{-3} |\dif x|^{-\frac{3}{2}} \sigma_{\mu(2N-2,1)}(v_1^{N-3}(\bar v_1)^{N+1})(q, \zetaone)
    \prod_{m=j,k,l} \overline{\sigmp(v_m)(q, -\zeta^{m})},
\end{align*}
where $x$ is the local coordinates near $q \in M$ and $\sigma_{\mu(2N-2,4)}(W_4)$ is defined as in Definition \ref{def_sigmau}.

\begin{remark}
    \label{rm_N3N2}
    Recall the construction of distorted plane waves in Section \ref{subsec_planewaves}.
    For proper $(x_j, w_j)_{j=1}^4$,  we can construct $f_j$ as classical conormal distributions, and therefore $v_j = \invbox(f_j)$ are classical conormal distributions in certain microlocal region, see the remark before Lemma \ref{lm_psmodel2}.
    Moreover, we would like to choose special $v_j$ such that only a few terms in (\ref{eq_h1}) have nonvanishing homogeneous term of degree $\mu(2N-2, 4)$.
    Note that we have two cases, $N=2$ and $N \geq 3$.
    See Remark \ref{rm_N2} for the first case.
    These two cases have slightly different patterns.
    We cannot analyze them at the same time so we would like to use different schemes for them.
    When $N =2$, this can be achieved by choosing $f_2, f_3, f_4$ as in Lemma \ref{lm_f0} and Remark \ref{rem_f0}, such that
    \[
    \sigmp(v_j) \neq  0 \text{ near } (q, \zeta^j), \quad
    \sigmp(v_j) = 0 \text{ near } (q, -\zeta^j), \quad j = 2,3,4.
    \]
    When $N \geq 3$, we choose $f_2, f_3, f_4$ such that
    \[
    \sigmp(v_j) =  0 \text{ near } (q, \zeta^j), \quad
    \sigmp(v_j)\neq 0 \text{ near } (q, -\zeta^j), \quad j = 2,3,4.
    \]
\end{remark}

In the following, we consider $N \geq 3$ first. One can follow the similar arguments to analyze the case $N=2$ using Remark \ref{rm_N2} and Remark \ref{rm_N3N2}.

With the remarks above, we have $W_1, W_2, W_3 $ away from $\Xi_4$ are in the same polyhomogeneous conormal distribution class as $W_4$, but with
\[
\sigma_{\mu(2N-2,4)}(W_1)(q, \zeta)  = \sigma_{\mu(2N-2,4)}(W_2)(q, \zeta)  = \sigma_{\mu(2N-2,4)}(W_3)(q, \zeta)  = 0.
\]

Additionally, we choose the complex-valued source \(f_1\) as in Remark \ref{rm_v1pick} so that the leading homogeneous amplitudes of \(v_1\) and \(\overline{v_1}\) agree at \(q\) in the chosen local conormal symbol trivialization.
Then by Lemma \ref{lm_pld}, we have
\[
\langle A_N, \diff \big(W_1 + W_2 + W_3 +W_4\big) \rangle_g
\in \sum_{l=1}^{2N-2} \Icl^{\mu(l,4) + 1/2}(\Lambda_q)
\]
with
\begin{align*}
    &\sigma_{\mu(2N-2,4)+1}(\langle A_N,  \diff \big(W_1 + W_2 + W_3 +W_4\big) \rangle_g )(q, \zeta) \\
    = &\iota  C_0(2\pi)^{-3} \langle A_N, \zeta \rangle_g |\dif x|^{-\frac{3}{2}}
    \sigma_{\mu(2N-2,1)}(v_1^{N-3}(\bar v_1)^{N+1})(q, \zetaone)
    \prod_{m=j,k,l} \overline{\sigmp(v_m)(q, -\zeta^{m})}\\
    = & \iota C_0 (2\pi)^{-3} \langle A_N, \zeta \rangle_g
    |\dif x|^{-\frac{3}{2}}
    \sigma_{\mu(2N-2,1)}(v_1^{2N-2}) (q, \zetaone)
    \prod_{m=j,k,l} \overline{\sigmp(v_m)(q, -\zeta^{m})}.
\end{align*}
The last equality comes from Remark \ref{rm_v1pick}.

Then by Lemma \ref{lm_psmodel}, away from $\Xi_4$ we have
\[
\partial^{2N-2}_{\epsilon_1}\partial_{\epsilon_2}\partial_{\epsilon_3}\partial_{\epsilon_4} (H_1 )|_{\epsilon_1 = \epsilon_2 = \epsilon_3 = \epsilon_4=0} \in \sum_{l=1}^{2N-2} \Icl^{\mu(l, 4) + 1/2}(\Lambda_q).
\]
The homogeneous term $\sigma_{\mu(2N-2,4)+1}(\partial^{2N-2}_{\epsilon_1}\partial_{\epsilon_2}\partial_{\epsilon_3}\partial_{\epsilon_4} (H_1 )|_{\epsilon_1 = \epsilon_2 = \epsilon_3 = \epsilon_4=0})$ can be directly derived from the computation above.
Finally, we conclude by Lemma \ref{lm_psmodel2} that away from $\Gamma({\vec{x}, \vec{\xi}},s_0)$ one has
\begin{align*}
    \partial^{2N-2}_{\epsilon_1}\partial_{\epsilon_2}\partial_{\epsilon_3}\partial_{\epsilon_4} (\Qg(H_1) )|_{\epsilon_1 = \epsilon_2 = \epsilon_3 = \epsilon_4=0} \in \sum_{l=1}^{2N-2} \Icl^{\mu(l,4) - 1}(\Lambda_q^g \setminus \Lambda_q).
\end{align*}

If $(y, \eta) = {\blue \Theta_s^+({q, \zeta})}$ with $(q, \zeta) \in \Lambda_q$
is away from $\Gamma({\vec{x}, \vec{\xi}},s_0)$,
then
the homogeneous term of degree $\mu(2N-2,4)+1-3/2 = \mu(2N+1,4)-1/2$ in its full symbol is corresponding to
\begin{equation}
    \label{eq_H1ps}
    \begin{aligned}
        &\sigma_{\mu(2N-1,4)- 1/2}(\partial^{2N-2}_{\epsilon_1}\partial_{\epsilon_2}\partial_{\epsilon_3}\partial_{\epsilon_4} (\Qg(H_1) )|_{\epsilon_1 = \epsilon_2 = \epsilon_3 = \epsilon_4=0})(y,\eta)\\
        =&
        - 6C_0(2\pi)^{-2N}
        \mQ(y, \eta,q, \zeta) \langle A_N, \zeta \rangle_g\\
        &\quad \quad \quad \times (\Theta_s^{-1})^* \big(|\dif x|^{-\frac{3}{2}} \sigma_{\mu(2N-2, 1)}(v_1^{2N-2}) (q, \zetaone)
        \prod_{j=2}^{4} \overline{\sigmp(v_j)(q, -\zeta^j)}\big).
    \end{aligned}
\end{equation}

\subsubsection{The analysis of (\ref{eq_h2})}
Next, we analyze (\ref{eq_h2}) in a similar way. By choosing $v_1, v_2, v_3, v_4$ with special principal symbols as before, we observe that the only term in (\ref{eq_h2}) with nonvanishing desired homogeneous term is the last one
\[
W_5 := E_0\langle A_N, \diff v_1 \rangle_g (\bar v_1^{N-3} v_1^{N} \bar v_j \bar v_k \bar v_l).
\]
Note this time by Lemma \ref{lm_pld} we have
\[
\langle A_N, \diff v_1 \rangle_g \in \Icl^{\mu+1}(\Lambda_1), \text{ with } \sigmp(\langle A_N, \diff v_1 \rangle_g)(q, \zetaone) = \iota \langle A_N, \zetaone \rangle_g \sigmp(v_1)(q, \zetaone).
\]

We compute $\langle A_N, \diff v_1 \rangle_g \bar v_1^{N-3} v_1^{N}$ by Lemma \ref{cl_conv} to have
\begin{align*}
    \langle A_N, \diff v_1 \rangle_g \bar v_1^{N-3} v_1^{N}
    \in \sum_{l=1}^{2N-2} \Icl^{\mu(l,4) + 1/2}(\Lambda_1),
\end{align*}
and the desired homogeneous term  at $(q, \zetaone)\in \Lambda_1$  is
\begin{align*}
    &\sigma_{\mu(2N-2,1)+1}(\langle A_N, \diff  v_1 \rangle_g \bar v_1^{N-3} v_1^{N} ) \\
    =& \iota (2\pi)^{-(2N-3)}( \langle A_N, \zetaone \rangle_g \sigmp(v_1))\ast
    \underbrace{\sigmp(v_1) \ast \ldots \ast \sigmp(v_1) }_{N} \ast
    \underbrace{\sigmp(\bar v_1) \ast \ldots \ast \sigmp(\bar v_1) }_{N-3},
\end{align*}
see  \eqref{def_fiberwise_conv_ps} for the definition of the fiberwise convolution.

Applying Remark \ref{rm_v1pick}, one has
\begin{align*}
    &\sigma_{\mu(2N-2,1)+1}(\langle A_N, \diff v_1 \rangle_g \bar v_1^{N-3} v_1^{N} )
    =  \sigma_{\mu(2N-2,1)+1}(\langle A_N, \diff v_1 \rangle_g v_1^{2N-3} ) \\
    = & \frac{1}{2N-2}\sigma_{\mu(2N-2,1)+1}(\langle A_N, \diff v_1^{2N-2} \rangle_g )
    = \frac{1}{2N-2}\langle A_N, \zetaone \rangle_g \sigma_{\mu(2N-2,1)+1}( v_1^{2N-2} ).
\end{align*}
Thus, we apply Lemma \ref{lm_psmodel} and Lemma \ref{lm_psmodel2} to have the following description for the second part.
Away from $\Gamma({\vec{x}, \vec{\xi}},s_0)$, one has
\begin{align*}
    \partial^{2N-2}_{\epsilon_1}\partial_{\epsilon_2}\partial_{\epsilon_3}\partial_{\epsilon_4} (Q_{g,A_0,h_0}(H_2) )|_{\epsilon_1 = \epsilon_2 = \epsilon_3 = \epsilon_4=0} \in \sum_{l=1}^{2N-2} \Icl^{\mu(l,4)-1}(\Lambda_q^g \setminus \Lambda_q).
\end{align*}

If $(y, \eta) = {\Theta_s^{+}{(q, \zeta)}}$ with $(q, \zeta) \in \Lambda_q$
is away from $\Gamma({\vec{x}, \vec{\xi}},s_0)$,
then
the homogeneous term of degree $\mu(2N-2,4)+1 -3/2 = \mu(2N-2,4)-1/2$ in its full symbol is corresponding to
\begin{equation}
    \label{eq_H2ps}
    \begin{aligned}
        &\sigma_{\mu(2N-2,4)-1/2}(\partial^{2N-2}_{\epsilon_1}\partial_{\epsilon_2}\partial_{\epsilon_3}\partial_{\epsilon_4} (\Qg(H_2) )|_{\epsilon_1 = \epsilon_2 = \epsilon_3 = \epsilon_4=0}) (y, \eta) \\
        = &
        - \frac{6E_0}{2N-2}(2\pi)^{-2N} \mQ(y, \eta,q, \zeta) \langle A_N, \zetaone \rangle_g \\
        & \quad \quad \quad \quad \times  (\Theta_s^{-1})^*\big(|\dif x|^{-\frac{3}{2}}\sigma_{\mu(2N-2,1)}(v_1^{2N-2})
        \prod_{j=2}^{4} \overline{\sigmp(v_j)(q, -\zeta^j)}\big).
    \end{aligned}
\end{equation}

\subsubsection{The analysis of (\ref{eq_h3})} Third, we consider each term in (\ref{eq_h3}).
This time a direct application of Lemma \ref{lm_psmodel} and Lemma \ref{lm_psmodel2} imply that
\[
\partial^{2N-2}_{\epsilon_1}\partial_{\epsilon_2}\partial_{\epsilon_3}\partial_{\epsilon_4} (Q_{g,A_0,h_0}(H_3) )|_{\epsilon_1 = \epsilon_2 = \epsilon_3 = \epsilon_4=0} \in \sum_{l=1}^{2N-2} \Icl^{\mu(l,4)-2}(\Lambda_q^g \setminus \Lambda_q).
\]

If $(y, \eta) = {\Theta_s^{+}{(q, \zeta)}}$ with $(q, \zeta) \in \Lambda_q$
is away from $\Gamma({\vec{x}, \vec{\xi}},s_0)$,
then
the homogeneous term of degree $\mu(2N-2,4)-3/2$ in its full symbol is corresponding to
\begin{equation}
    \label{eq_H3ps}
    \begin{aligned}
        &\sigma_{\mu(2N-2,4)-3/2}(\partial^{2N-2}_{\epsilon_1}\partial_{\epsilon_2}\partial_{\epsilon_3}\partial_{\epsilon_4} (\Qg(H_3) )|_{\epsilon_1 = \epsilon_2 = \epsilon_3 = \epsilon_4=0}) (y, \eta)\\
        = & 6 C_0\mQ(y, \eta,q, \zeta)
        \big(  -\iota \diff^*(A_N) + \sum_{\alpha+ \beta=N, \ \alpha, \beta \geq 0}\langle  A_\alpha, A_\beta \rangle_g + h_{N}\big)
        \\
        &\quad \quad     \times (\Theta_s^{-1})^*\big(|\dif x|^{-\frac{3}{2}}\sigma_{\mu(2N-2,1)}(v_1^{2N-2}) (q, \zetaone)
        \prod_{j=2}^{4} \overline{\sigmp(v_j)(q, -\zeta^j)}\big).
    \end{aligned}
\end{equation}

\subsubsection{The analysis of $\mathcal{U}_{2N+1}$}
We summarize the analysis of (\ref{eq_h1})-(\ref{eq_h3}) and describe the singularities of (\ref{eq_uNN}) in the following proposition.

\begin{prop}
    \label{pp_uNN}
    Assume $K_1, K_2, K_3, K_4$ intersect 4-transversally at $q$, see Definition \ref{df_intersect}.
    Let $\mu <-{3}/{2}$ be an irrational real number.
    Recall the decomposition in (\ref{eq_uNNde}) with  $N \geq 2$.
    Let $f_1, \ldots, f_4$ be chosen in  Remark \ref{rm_v1pick} and \ref{rm_N3N2}.
    %Assume $A_N \neq 0, h_N \neq 0$ at $q$.
    Then
    away from $\Gamma({\vec{x}, \vec{\xi}},s_0)$, one has
    \[
    \mathcal{U}_{2N+1, 0} \in \sum_{l=1}^{2N-2} \Icl^{\mu(l,4)-1}(\Lambda_q^g \setminus \Lambda_q), \quad
    \mathcal{U}_{2N+1, 1} \in \sum_{l=1}^{2N-2} \Icl^{\mu(l,4)-2}(\Lambda_q^g \setminus \Lambda_q).
    \]
    Moreover, if $(y, \eta)= {\Theta_s^+({q, \zeta})}$ with $(q, \zeta) \in \Lambda_q$
    is away from $\Gamma({\vec{x}, \vec{\xi}},s_0)$ (see (\ref{def_Gammas0})),
    then
    for $N \geq 3$ we have
    \begin{equation}
        \label{ps_uNN0}
        \sigma_{\mu(2N-2,4)- 1/2}(\mathcal{U}_{2N+1, 0}) (y,\eta)
        = c_N
        \big(\langle A_N, \zeta
        +\frac{1}{2N-2}  \zetaone \rangle_g \big)\mathcal{S},
    \end{equation}
    \begin{equation}
        \label{ps_uNN1}
        \sigma_{\mu(2N-2,4)- 3/2}(\mathcal{U}_{2N+1, 1}) (y, \eta)
        = -c_N
        ( -\iota \diff^*(A_N) + \sum_{\alpha+ \beta=N, \alpha, \beta \geq 0}\langle  A_\alpha, A_\beta \rangle_g + h_{N})
        \mathcal{S},
    \end{equation}
    where $c_N =  6^2 {N \choose 3}(2\pi)^{-2N} $, the decomposition $\zeta = \sum_{j=1}^4\zeta^j$ with $\zeta^j \in \Lambda_j$ is unique, and $\mathcal{S}$ denotes
    \[
     \mathcal{S}(y, \eta, q, \zeta) = \mQ(y, \eta,q, \zeta) (\Theta_s^{-1})^*\big(|\dif x|^{-\frac{3}{2}}\sigma_{\mu(2N-2,1)}(v_1^{2N-2}) (q,  \zetaone)
    \prod_{j=2}^{4} \overline{\sigmp(v_j)(q, -\zeta^j)}\big).
    \]
    When $N=2$, we have
    \begin{equation}
        \label{ps_uNN0_N2}
        \sigma_{\mu(2,4)- 1/2}(\mathcal{U}_{5, 0}) (y,\eta)
        = 6(2\pi)^{-4}
        \big( \langle A_2, 8\zeta -2 \zetaone \rangle_g \big)\mathcal{S}_2,
    \end{equation}
    \begin{align}
        \label{ps_uNN1_N2}
        &\sigma_{\mu(2,4)- 3/2}(\mathcal{U}_{5, 1}) (y, \eta)\\ \nonumber
        =& - 6 (2\pi)^{-4}
        (  -\iota \diff^*(A_2) + \sum_{\alpha+ \beta=1, \alpha, \beta \geq 0}\langle  A_\alpha, A_\beta \rangle_g+ h_{2})
        \mathcal{S}_2,
    \end{align}
    where $\mathcal{S}_2$ denotes
    \[
    \mathcal{S}_2(y, \eta, q, \zeta) = \mQ(y, \eta,q, \zeta) (\Theta_s^{-1})^*\big(|\dif x|^{-\frac{3}{2}}\sigma_{\mu(2,1)}(\bar{v}_1^{2}) (q,  \zetaone)
    \prod_{j=2}^{4} \sigmp(v_j)(q, \zeta^j)\big).
    \]
\end{prop}

\subsection{Recovery of $A_N$ and $h_N$ for $N \geq 2$}\label{sec_AN}
In this subsection, we determine $A_N$ and $h_N$ from the $(2N+1)$th order linearization of the source to solution map, assuming that
\[
L_{A^{(1)}, h^{(1)}}(f) = L_{A^{(2)}, h^{(2)}}(f),
\]
and for $j < N$ we have
\[
A_j^{(1)} = A_j^{(2)}, \quad h_j^{(1)} = h_j^{(2)}, \text{ at any } q \in I(p^-, p^+).
\]
This is true for $N=1$ by Section \ref{subsec_planewaves}.

Recall for any $q \in I(p^-, p^+)$, by \cite[Lemma 3.5]{Kurylev_Lassas_Uhlmann_2018},
we can find four lightlike vectors $(x_j, w_j)_{j=1}^4$
such that they are causally independent
as in (\ref{assump_xj}) and the four null geodesics corresponding to $(x_j, w_j)$ intersect regularly at $q$.
Then we construct $K_j, \Sigma_j, \Lambda_j$ for such $(x_j, w_j)$ with sufficiently small $s_0$, so that $K_1, K_2, K_3, K_4$ intersect 4-transversally at $q$, see Definition \ref{df_intersect} and Lemma \ref{lm_null_normal}.

By Lemma \ref{lm_3null}, there exist $\zeta \in L_q^{*,+} M$ and $(y, \eta) \in L^{*,+}V$
satisfying
$(y,\eta) = \mathcal{C}^{\text{reg}}(q, \zeta, s_y)$.
Moreover, such $\zeta$ is regularly observable.
Note that
$\zeta$ has a unique decomposition $\zeta = \sum_{j=1}^4 \zeta^j$ with $\zeta^j \in \Lambda_j$.
Then according to Remark \ref{rm_v1pick} and \ref{rm_N3N2}, we choose special $f_1, \ldots, f_4$ and set $f = \sum_{j=1}^4 \epsilon_j f_j$.
Recall in (\ref{eq_u_higher}), (\ref{eq_L_higher}), and (\ref{eq_uNN}) we consider the $(2N+1)$th order linearization such that
\begin{align*}
    \partial^{2N-2}_{\epsilon_1}\partial_{\epsilon_2}\partial_{\epsilon_3}\partial_{\epsilon_4} L_{A^{(k)}, h^{(k)}}(f) |_{\epsilon_1 = \epsilon_2 = \epsilon_3 = \epsilon_4=0} = \mathcal{U}_{2N+1} + \mathcal{P}_N.
\end{align*}
Assuming $A_j, h_j$ has been determined for $j < N$,
we subtract the contribution of $\mathcal{P}_N$ to
obtain that
$\mathcal{U}^{(1)}_{2N+1} = \mathcal{U}^{(2)}_{2N+1}$.
Now we use Proposition \ref{pp_uNN} to get the information from the desired order of singularities at $(y, \eta) \in L^*V$, for $(y, \eta)$ in the forward bicharacteristic from $(q, \zeta)$ and away from $\Gamma({\vec{x}, \vec{\xi}},s_0)$.
Indeed, when $N=2$,
we compare the homogeneous term
in (\ref{ps_uNN0_N2})  at $(y, \eta)$, for $k=1,2$, to have
\begin{align*}
    \langle A_2^{(1)}, 8\zeta
    - 2\zetaone \rangle_g  = \langle A_2^{(2)}, 8\zeta
    - 2\zetaone \rangle_g.
\end{align*}
Here we assume $A^{(k)}_N(q) \neq 0, k = 1,2$.
If one of $A_N^{(k)}(q), k=1,2$ is  nonzero, for example, $A_N^{(1)}(q) \neq 0$,
then
we can always fix $\zeta$ and perturb $\zetaone$ a bit such that
$\sigmp(\mathcal{U}_{2N+1, 0}^{(1)})(y, \eta) \neq 0$.
Since $\mathcal{U}_{2N+1, 0}^{(1)} = \mathcal{U}_{2N+1, 0}^{(2)}$, we must have $A_N^{(2)}(q) \neq 0$.
Thus, we can assume $A_N^{(k)}(q) \neq 0$ for $k=1,2$, otherwise one already has $A_N^{(1)}(q) = A_N^{(2)}(q) = 0$.
When $N \geq 3$,
we compare the homogeneous term in (\ref{ps_uNN0})  at $(y, \eta)$ for $k=1,2$ to have
\begin{align*}
    \langle A_N^{(1)}, \zeta
    +\frac{1}{2N-2}   \zetaone \rangle_g  =
    \langle A_N^{(2)}, \zeta
    +\frac{1}{2N-2}  \zetaone \rangle_g.
\end{align*}

To determine $A_N^{(k)}$, we follow the same argument as before.
Symmetrically, we can consider the $(2N+1)$th linearization
\[
\partial_{\epsilon_1}\partial^{2N-2}_{\epsilon_2}\partial_{\epsilon_3}\partial_{\epsilon_4} L_{A^{(k)}, h^{(k)}}(f) |_{\epsilon_1 = \epsilon_2 = \epsilon_3 = \epsilon_4=0}
\]
and so on to have
\begin{align*}
    \langle A_2^{(1)}, 8\zeta
    - 2\zeta^j \rangle_g  = \langle A_2^{(2)}, 8\zeta
    - 2\zeta^j \rangle_g, \quad j = 2,3,4,
\end{align*}
and when $N \geq 3$ we have
\[
\langle A_N^{(1)}, \zeta
+\frac{1}{2N-2}   \zeta^j \rangle_g
= \langle A_N^{(2)}, \zeta
+\frac{1}{2N-2}  \zeta^j \rangle_g, \quad j = 2,3,4.
\]
A summation over $j=1,2,3,4$ shows that
\begin{align*}
    \langle  A_2^{(1)}, \zeta \rangle_g  = \langle A_2^{(2)}, \zeta  \rangle_g,
\end{align*}
and
\[
\langle A_N^{(1)}, \zeta \rangle_g =\langle A_N^{(2)}, \zeta \rangle_g, \quad N \geq 3.
\]
Note that $(q, \zeta)$ is regularly observable by Lemma \ref{lm_3null}.
We can determine $\langle A_N^{(1)}, \hat{\zeta }\rangle_g =\langle A_N^{(2)}, \hat{\zeta} \rangle_g$ for any $\hat{\zeta} \in N^+(\zeta, \varsigma)$ with some $\varsigma >0$.
This implies
\[
A_N^{(1)} = A_N^{(2)}, \quad \text{at } q \in I(p^-, p^+).
\]

Next, we can subtract the contribution of $\mathcal{U}^{(k)}_{2N+1, 0}$ from $\mathcal{U}^{(k)}_{2N+1}$
and the contribution of the terms involved with $A_N$ and $A_j, h_j$ for $j < N$ from $\mathcal{U}^{(k)}_{2N+1, 1}$.
Similarly, we can assume $h_N^{(k)}(q) \neq 0$, $k=1,2$.
Otherwise we must have  $h_{N}^{(1)}(q) = h_{N}^{(2)}(q) = 0$.
Then by comparing the principal symbols of $\mathcal{U}^{(k)}_{2N+1, 1}$,
we have
\[
h_N^{(1)} = h_N^{(2)}, \quad \text{at } q \in I(p^-, p^+).
\]
%%%%%%%%%%%%%%%%%%%%%%%%%%%%%%%%%%%%%%%%%%%%%%%%%%%%
%%%%%%%%%%%%%%%%%%%%%%%%%%%%%%%%%%%%%%%%%%%%%%%%%%%%
%%%%%%%%%%%%%%%%%%%%%%%%%%%%%%%%%%%%%%%%%%%%%%%%%%%%
%%%%%%%%%%%%%%%%%%%%%%%%%%%%%%%%%%%%%%%%%%%%%%%%%%%%
\section{Recovery from the DN map}\label{sec_DN}
\begin{Dquote}
{\teal I rewrote some parts of this section for completenss.}
\end{Dquote}
In this section, we return to the boundary value problem introduced in Section \ref{sec_intro} and prove the recovery result from the Dirichlet-to-Neumann map.
Let $(M,g)$ be a connected globally hyperbolic Lorentzian manifold of
dimension $1+3$ with timelike boundary $\partial M$. 
Reall that we assume that
$\partial M$ is null-convex in the sense of \eqref{def_nconvex}; see also
see \cite[Definition 1.1]{Hintz2017} for further details and basic properties. For the
definition of globally hyperbolic Lorentzian manifolds with timelike boundary,
we refer to \cite[Definition 2.15]{AFS21}.
We use the splitting $M \simeq \mathbb{R} \times X$,
where $X$ is a smooth three-dimensional manifold with boundary $\partial X$,
and write the metric in the product form, see \eqref{def_g_product}. 
Here $g$ has signature $(-,+,+,+)$.

Recall that, for sufficiently small $r>0$ and an integer $k\geq 4$, for every
Dirichlet data
$f \in \mathcal H^{k}(\partial M,r),$
for the definition see \eqref{def_H_partial},
the nonlinear boundary value problem \eqref{eq_bvp} admits a unique
solution
\[
    u \in E^k([0,T]\times X),
\]
satisfying the estimate
\[
    \|u\|_{E^k} \leq C \|f\|_{C^{k+1}([0,T] \times X)}.
\]
The corresponding DN map is denoted by $\Lambda_{A,h}$.
Our goal is to recover the nonlinear coefficients $A(x,u)$ and $h(x,u)$ on
the observable set $\mathbb W$ defined in \eqref{def_W} from the knowledge of
the DN map $\Lambda_{A,h}$.

The reconstruction is essentially the same as in the source-to-solution
setting treated in the previous sections. For completeness, we describe the
minor modifications needed in the boundary measurement setting and then prove
Theorem \ref{thm_main_2}.

%\subsection{Extension}
First, we extend the metric $g$ smoothly to a slightly larger open manifold $\tM  = \mathbb{R} \times \tN$ without boundary,
such that $X$ is contained in the interior of $\tN$.
We denote the exterior observation region by
\[
V  = (0, T) \times (\tN \setminus X).
\]
The metric on $\tM$ can be chosen such that it agress with the orginal metric on $M$ and is still globally hyperbolic. 
Recall $\nu$ is the outward-pointing unit normal of $\partial M$.
We denote by 
\begin{equation*}%\label{def_tbundle}
    \TMpm = \{(x, v) \in T_{\partial M}M: \ \pm g(v, \nu)>0 \},
\end{equation*}
the outward ($+$) and inward ($-$) pointing tangent bundles at the boundary.
Here we write $T_{\partial M}M=\{(x,v):x\in \partial M,\ v\in T_xM\}.$
Similarly, we define
\[
    L^*_{\partial M,\pm}M
    =
    \{(x,\xi)\in L^*M:\ (x,\xi^\sharp)\in T_{\partial M,\pm}M\},
\]
where $L^*M$ is the light cone in $T^*M$ and $\xi^\sharp$ denotes the corresponding vector (metric dual) of $\xi$.
\iffalse
For convenience, we introduce the notation
\begin{equation*}%\label{def_Lbundle}
    \LcMpm =\{(z, \zeta)\in L^* M \text{ such that } (z, \zeta^\sharp)\in \TMpm \}
\end{equation*}
to denote the lightlike covectors that are outward or inward-pointing on the boundary.
\fi
We next recall how transversal null covectors at the boundary can be parametrized by
timelike covectors on $\partial M$.
Indeed, for each timelike $(x, \xi') \in T^*\pM$, there are exactly two lightlike preimages $(x, \xi_\pm) \in T^*_{\pM}M$, whose restriction to $T_x\partial M$ equals $\xi'$.
More explicitly, 
if
\(\nu^\flat\) is the corresponding covector of $\nu$, then one has
\[
    \xi_\pm
    =
    \xi' \pm
    \sqrt{-(g|_{T\partial M})^{-1}(\xi',\xi')}\nu^\flat .
\]
With this convention, 
\iffalse
More explicitly, 
if
\(\nu^\flat\) is the corresponding covector of $\nu$, then
\[
    \xi_\pm
    =
    \xi' \pm
    \sqrt{-g|_{\partial M}^{-1}(\xi',\xi')}\nu^\flat .
\]
With this convention, 
\fi
\(\xi_+\) is outward-pointing and
\(\xi_-\) is inward-pointing. 
In addition, the null characteristics passing through $(x, \xi_+)$ (or $(x,\xi_-)$) might travel to the future or to the past, as the parameter increases.
Thus, this give us
four choices of the null-bicharacteristic, depending on whether it is contained in the interior
or exterior of $M$ and whether it is in the causal future or causal past of $x$.
As we consider outgoing microlocal solutions, we choose the null characteristic that travels to the interior of $M$ and to the causal future of $x$.
For example, when $(x, \xi')$ is future-pointing, we choose the future-pointing and inward-pointing lightlike covector $\xi_-$ and consider the forward null bicharacteristic $\Theta_s^+(x, \xi_-)$, where $s \geq 0$.
For more details, see \cite[Section 2]{Stefanov2018} and also \cite[Section 2.3]{Yuchao}.

%\subsection{Asymptotic expansion}
Second, we derive the asymptotic expansion of the solution $u$ to the boundary value problem (\ref{eq_bvp}). 
For this purpose, we consider distorted plane waves that are constructed from boundary sources.
Instead of prescribing
singular Dirichlet data directly on $\TpN$ (for example, see \cite[Section 3.3]{Yuchao}),
we first construct waves produced by exterior point sources in $\tM \setminus M$, and then restrict them on the boundary to have boundary sources.
This follows the stratgy of \cite{Hintz_Uhlmann_Zhai_2022},
see also \cite{Uhlmann2021a, UZ_acoustic}.
More precisely,
let
\[
(x_j, w_j)_{j=1}^J \subset L^+ V, \quad j=1, \ldots, J,
\]
be future-pointing lightlike covectors in the exterior observation set \(V\),
where $J = 3$ or $4$.
%%%%%%%%%%%%%%%%%%
%%%%%%%%%%%%%%%
As in Section \ref{subsec_planewaves},
we construct conormal distributions
\[
\tilde{f}_j \in \mathcal{I}^{\mu + 1}(\tM, \Sigma({x_j, w_j, \kappa_0}))
\]supported in $V$ %with the principal symbol nonvanishing near $(x_j, \xi_j^b)$, $j = 1, \ldots, J$.
and define $u_j =\invbox(\tilde{f}_j)$, for $j = 1, \ldots, J$, 
on the extended manifold \(\tM\).
We observe that the wave front set of $u_j \in \mathcal{D}'(\tM)$ do not intersect the conormal bundle $N^*\partial M$ and thus its restriction to the submanifold $\partial M$ is well-defined, see for example \cite[Corollary 8.2.7]{Hormander_book_I}.
We set $f_j = u_j|_{\partial M}$ and let $v_j$ solve the boundary value problem
\begin{equation}\label{eq_v1}
    \begin{aligned}
        \sq v_j &= 0, & \  & \mbox{in } (0, T) \times X,\\
        v_j &= f_j, & \ &\mbox{on } [0, T] \times \partial X,\\
        v_j = \partial_t v_j &= 0,  & \  &\mbox{for } t  = 0.
    \end{aligned}
\end{equation}
Then $v_j  = u_j$ in $(0, T) \times X$.
Indeed, both functions solve the same homogeneous linear
equation in \((0, T) \times X\), have the same Dirichlet trace on \([0, T] \times \partial X\), and satisfy
the same zero initial conditions. Thus the uniqueness of the linear boundary
value problem gives the claim. 
In particular, the exterior sources
\(\widetilde f_j\) can be chosen so that the corresponding waves \(v_j\)
satisfy  Lemma \ref{lm_f0} and Remark \ref{rem_f0}. % , or Remark \ref{rm_v1pick}.
Now let
$
f = \sum_{j=1}^J \ep_j f_j
$
be the Dirichlet boundary data for sufficiently small parameters $\ep_1, \ldots, \ep_J$.
For $N \geq 1$, we write the solution $u$ to (\ref{eq_bvp}) as an asymptotic expansion
\begin{align}\label{eq_u_assympexp_DN}
    u =
    v - \opFx{2N+1}{v} + \mathcal{P}_N + \mathcal{R}_N,
\end{align}
where $\opFx{2N+1}{\cdot}$ is defined in (\ref{def_R}) and $\mathcal{P}_N$ consists of lower-order correction
terms obtained recursively by plugging the expansion of $u$ into itself, i.e., 
\[
\mathcal{P}_{N} := -\sum_{\alpha_1=1}^{N-1} \invboxb \Big(\opFx{2\alpha_1+1} {
v- \sum_{\alpha_2 = 1}^{N-\alpha_1}{\invboxb}(\opFx{2\alpha_2+1}{
\ldots}
) }\Big).
\]
Moreover, one can show the remainder term $\mathcal{R}_N$ satisfies
\[
\|\mathcal{R}_N\|_{E^k} \leq C\|f\|_{E^k}^{2N+3},
\]
following the same analysis as in Section \ref{subsec_higherlin}.
Here we denote by $w  = \invboxb(h)$ if $w$ solves the boundary value problem
\begin{equation}\label{bvp_qg}
    \begin{aligned}
        \sq w &= h, & \  & \mbox{on } M ,\\
        w &= 0 , & \  & \mbox{on } \partial M,\\
        w = \partial_t w &= 0, & \  & \mbox{for } t  = 0.
    \end{aligned}
\end{equation}
The propagation of singularities of $\invboxb(\cdot)$ is summarized in \cite[Section 3.4]{Uhlmann2021a}.
We emphasize that before the singularities reach the boundary again,
this boundary value solution operator agrees microlocally with the causal solution operator, that is, one can identify $\invboxb$ by ${\invbox}$ up to smooth errors.

Recall to avoid difficulties caused by cut points and caustics,  we restrict
our analysis to the open set
$\nxxi$ defined in (\ref{def_nxxi}).
This set is chosen as the complement of the
causal future of the first cut points of the relevant null geodesics in \(M\).
In this region, the waves \(v_j\), \(j=1,\ldots,J\), remain conormal
distributions, and their products can be analyzed by the standard calculus of
conormal distributions without encountering caustics.

Third, we recover $A_1$ and $h_1$ from the third order linearization of the DN map, based on the analysis in Section \ref{subsec_A1h1}.
For any fixed $q \in \mathbb{W}$,
we claim that, with $\kappa_0 > 0$ sufficiently small,
there exist
\[
(x_j, w_j)_{j=1}^3 \subset L^+V, \quad \zeta \in \Lambda_{123}\setminus \Xi_3, \quad (y, \eta) \in L^{*,+} M \cap \LcMpo,
\]
%(\vec{x}, \vec{\xi})_{j=1}^3$, $\zeta \in \Lambda_{123}\setminus ((\cup_{j=1}^3 \Lambda_j) \cup (\cup_{i,j} \Lambda_{ij})$, and $(y, \eta) \in L^{*,+}V$
where $\Xi_3 =  \Lambda^{(1)} \cup \Lambda^{(2)}$, such that the following properties hold:
\begin{itemize}
    \item[(a)] $(x_j, w_j)_{j=1}^3$ are causally independent, see (\ref{assump_xj}), and the corresponding null geodesics $\gamma_{x_j, w_j}$, intersect regularly at $q$  in the sense of Definition \ref{def_inter};
    \vspace{0.1cm}
    \item[(b)] $(y, \eta)$ lies in the null bicharacteristic from $(q, \zeta)$, with no cut points along $\gamma_{q, \zeta^\sharp}$ from $q$ to $y$, i.e.,
    \[
    (y,\eta) = \mathcal{C}^{\text{reg}}(q, \zeta, s_y)\quad \text{ for some $s_y > 0$};
    \]
    \item[(c)] $\zeta^\sharp$ is in the span of $\dot{\gamma}_{x_j, w_j}$ at $q$, $j = 1,2,3$;
    \vspace{0.1cm}
    \item[(d)] each $\gamma_{x_j, \xi_j}$ hits $\partial M$ exactly once and transversally before reaching $q$.
    \vspace{0.1cm}
\end{itemize}
Indeed, although the exterior observation set \(V\) need not contain one single timelike curve whose endpoints are chronologically related to \(q\) as in Theorem \ref{thm_main_1} the geometric construction in Lemma \ref{lm_3null} still applies.
One can find such $(x_j, w_j)_{j=1}^3$ and
$\zeta$, together  with
$({y}_0, {\eta}^0) \in L^{*, +}V$ that properties (a), (b), and (c) hold, except that $({y}_0, {\eta}^0)$ needs not lie over the boundary.
Suppose $({y}_0, {\eta}^0)  = \mathcal{C}^{\text{reg}}(q, \zeta, s_0)$ for some $s_0 > 0$.
We define the first hitting time of the boundary along the
corresponding null geodesic by
\[
s_y = \inf \{ s> 0: \gamma_{q, \zeta^\sharp}(s) \in \partial M \},
\]
and set 
\[
(y, \eta) = (\gamma_{q, \zeta^\sharp}(s_y), (\dot{\gamma}_{q, \zeta^\sharp}(s_y))^\flat).
\]
Note that $s_y < s_0 < \rho(q, \zeta)$, where \(\rho(p,\zeta)\) denotes the first cut time along
\(\gamma_{p,\zeta^\sharp}\).
Moreover, by the null-convexity of \(\partial M\), and in
particular by \cite[Lemma 2.4]{Hintz2017}, the null geodesic $\gamma_{q, \zeta^\sharp}(\mR_+)$ always hit $\partial M$ transversally at $y \in \pM$.
Thus, $(y, \eta) \in \LcMpo$ and property (b) holds with this boundary covector $(y, \eta)$.
It remains to ensure property (d). If necessary, we replace each initial point $(x_j, w_j)$ by a nearby point on the same null geodesic, namely $(\gamma_{x_j, w_j}(s_j),\dot{\gamma}_{x_j, w_j}(s_j))$ for some $s_j > 0$.
Choosing these shifted points sufficiently close to the last
entry point into \(M\), we may assume that each geodesic meets
\(\partial M\) exactly once, and transversally, before reaching \(q\). Hence
(d) follows.

In addition, by Lemma \ref{lm_3null}, the construction above is stable under small perturbations.
More precisely,
we can show that for such $\zeta$, there is a small open neighborhood $N^+(\zeta, \varsigma)$ with $\varsigma > 0$, so that for any $\hat{\zeta} \in N^+(\zeta, \varsigma)$, there exist $(x_j, w_j)_{j=1}^3$ and $(y, \eta) \in \LcMpo$ satisfying properties (a)--(d), with
\(\zeta\) replaced by \(\widehat\zeta\).

%%%%%%%%%%%%%%%%%%%%%%%%%%%%%%%%%%%%
%%%%%%%%%%%%%%%%%%%%%%%%%%%%%%%%%%%%
%%%%%%%%%%%%%%%%%%%%%%%%%%%%%%%%%%%%
%%%%%%%%%%%%%%%%%%%%%%%%%%%%%%%%%%%%

Fourth, with the geometric construction above, for any fixed $q \in M$, choose $\zeta$ and 
\((x_j,\omega_j)_{j=1}^3\) satisfying properties (a) -- (d). 
We construct the corresponding submanifolds $\Sigma_j, K_j, \Lambda_j$ in $\tM$ such that $K_1, K_2, K_3$ intersect 3-transversally at $q$, see Definition \ref{df_intersect} and Lemma \ref{lm_null_normal}.
Note that 
$\zeta$ has a unique decomposition $\zeta = \sum_{j=1}^3 \zeta^j$ with $\zeta^j \in \Lambda_j$, since the three null geodesics intersect regularly at $q$.
According to Remark \ref{rm_v1pick} and the construction in Section \ref{subsec_A1h1}, we choose special $f_1, f_2, f_3$ and we set $f = \sum_{j=1}^3 \ep_j f_j$.
Then we construct linear waves $v_j$ with boundary soures $f_j$.
Let $u$ be the solution to the nonlinear boundary value problem \eqref{eq_bvp}.
%and consider the third order linearization of the asymptotic expansion (\ref{eq_u_assympexp_DN}).
We define
\begin{align*}%\label{eq_U3L}
    \Uthree %= \partial_{\epsilon_1}\partial_{\epsilon_2}\partial_{\epsilon_3} L_{A,h}(f) |_{\epsilon_1 = \epsilon_2 = \epsilon_3=0}
    = \partial_{\epsilon_1}\partial_{\epsilon_2}\partial_{\epsilon_3} u|_{\epsilon_1 = \epsilon_2 = \epsilon_3=0},
\end{align*}
as before.
Strictly speaking, \(\Uthree\) is not the third-order
linearization of the DN map $\Lambda_{A,h}$. 
Rather, the third order linearization of $\Lambda_{A,h}$ is obtained by applying the normal derivative
\(\langle \nu,(\diff-\iota A)\cdot\rangle\) to \(\Uthree\) and contains a contribution arising from the nonlinear boundary term 
\(-\iota A(x,|f|^2)(\nu)f\), see (\ref{eq_LambdaU3}).
 We observe, however, that this contribution is smooth near \(y\). Indeed, since the outgoing null geodesic from \(q\) to \(y\) has no cut points and its direction at \(q\) is distinct from those of the incoming null geodesics, 
 we have \(y\notin\gamma_{x_j,w_j}(\mathbb R_+)\) for every \(j\). Therefore, by taking \(\kappa_0>0\) sufficiently small and using propagation of singularities, we may assume that \(u_j\), and hence \(f_j=u_j|_{\partial M}\), are smooth in a neighborhood of \(y\). Consequently, modulo smooth terms, the third-order linearization of the DN map is given by the normal derivative of \(\Uthree\).

Then we can write $\Uthree$ in a more explicit form by replacing the causal inverse $\invbox$ on $\tM$ with the solution operator $\invboxb$ in \eqref{eq_uthree} and \eqref{def_R3},  to have
\begin{align*}
    \Uthree
    =& -
    \sum_{(i,j,k) \in  \Sigma(3)}
    {\invboxb}(3\iota \langle A_1, \diff v_i \rangle_g \cjv_j v_k\\
     &\quad \quad \quad \quad  +\iota \langle A_1, \diff \cjv_i \rangle_g v_jv_k
    +( -\iota \diff^*(A_1) + 2\langle A_0, A_1 \rangle_g + h_{1}) \cjv_i v_j v_k).
\end{align*}
As in the source-to-solution case, we decompose $\Uthree$ as
\begin{align*}
    &\Uthreezero
    = -\sum_{(i,j,k) \in  \Sigma(3)}{\invboxb}(3\iota \langle A_1, \diff v_i \rangle_g \cjv_j v_k
    + \iota \langle A_1, \diff \cjv_i \rangle_g v_jv_k), \\
    &\Uthreeone
    = -\sum_{(i,j,k) \in  \Sigma(3)} {\invboxb}((-\iota \diff^*(A_1) + 2\langle A_0, A_1 \rangle_g +  h_{1}) \cjv_i v_j v_k).
\end{align*}
We follow the analysis in \cite{Stefanov2018}, see also \cite{Hintz_Uhlmann_Zhai_2022, UZ_acoustic, Uhlmann2021a, Yuchao}.
Before the first reflection at $\partial M$, the solution operator $\invboxb$ can be identified with the causal inverse $\invbox$ on $\tM$ up to smooth errors.
Let $(y, \eta)$ be chosen as above.
Thus the singularities produced at the interaction
point \(q\) propagate first as an incident wave toward the boundary.
Then microlocally near $(y, \eta)$, we can write $\Uthree$ as the sum of the incident wave and the reflected one, i.e.,
\[
\Uthree = \Uthinc + \Uthref. %= \Uthinc_0 + \Uthref_0 + \Uthinc_1 + \Uthref_1.
\]
By Proposition \ref{pp_three},
away from $\Xi_3$, one has $\Uthinc = \Uthinczero + \Uthincone$ with
\begin{align}\label{eq_U3bvp}
    \Uthinczero \in \mathcal{I}^{3\mu + \frac{3}{2}, -\frac{1}{2}} (\Lambda_{123}, \Lambda_{123}^g), \quad
    \Uthincone \in \mathcal{I}^{3\mu + \frac{1}{2}, -\frac{1}{2}} (\Lambda_{123},\Lambda_{123}^g).
\end{align}
Their principal symbols are given as in (\ref{ps_u30}) and (\ref{ps_u31}).
The reflected wave $\Uthref$ satisfies, microlocally near $(y, \eta)$,
\[
\sq \Uthref= 0, \quad   (\Uthinc +   \Uthref)|_{\partial M} = 0,
\]
where the second condition follows from the Dirichlet boundary condition.
%%%%%%%%%
In a small conic neighborhood of $(y, \eta)$, we write
\[
\mathcal{U}^{\bullet}_3 = (2 \pi)^{-3} \int e^{i \phi^\bullet(x, \theta)} a^\bullet (x, \theta) \diff \theta,
\]
for $\bullet = \text{inc, ref}$, with the  amplitude $a^\bullet (x, \theta)$ satisfying the transport equation and the phase functions $\phi^\bullet(x, \theta)$ satisfying the eikonal equation, for more details, see \cite[Section 4]{Stefanov2018}.
Near the boundary, the incident wave is incoming and the reflected wave is
outgoing. Hence, near $(y, \eta)$ we have
\[
\partial_\nu \phi^\text{ref}|_{\pM} = - \partial_\nu \phi^\text{inc}|_{\pM}.
\]
On the other hand, the Dirichlet boundary condition implies
\[
a^{\text{inc}}|_{\pM} = -a^{\text{ref}}|_{\pM}
\]
near $(y, \eta)$.
In local coordinates, by (\ref{def_psv}), we have
\begin{align*}
    &\sigmp(\langle \nu, (\diff - \iota A) \mathcal{U}^{\bullet}_3 \rangle_g)(y, \eta) \\
    = &
    (2\pi)^{-(n+2N)/4}(F^{-1})^* \big(e^{\iota\pi N/4} \iota(\partial_\nu \phi^{\bullet}) a^{\bullet}\Big|\frac{D(\lambda, \partial_\theta\phi)}{D(x,\theta)}\Big|^{-\frac{1}{2}} |\dif\lambda|^{\frac{1}{2}}\big)
\end{align*}
where  $\bullet  = \text{inc, ref}$.

Now let $(y_|, \eta_|)$ be the projection of the lightlike covector $(y, \eta)$  to \(T^*\partial M\).
Note that the restriction operator on $\pM$ is an FIO mapping distributions in $\lE'(M)$, whose singularities are away from $N^*(\pM)$, to $\mathcal{E}'(\pM)$, see \cite[Section 5.1]{Duistermaat2010}.
More precisely, by \cite[Lemma 3.2]{Yuchao}, for a distribution $u \in \Ical^\mu(M,\Lambda)$, if $\Lambda$ intersects $\pM$ transversally, then for $(y, \eta) \in \Lambda \cap T^*_{\pM} M$, we have
\begin{equation}\label{eq_trace}
    \sigmp(u)(y,\eta) = e^{\iota \pi/4} \sigmp(u|_{\pM})(\yb, \etab)|\dif x^n|^\frac{1}{2},
\end{equation}
where $x = (x', x^n)$ are the semi-geodesic normal coordinates of $M$ near $y \in \pM$.
Thus, one has
\[
\sigmp(\langle \nu, (\diff - \iota A) \Uthinc \rangle_g|_{\pM})(\yb, \etab)= \sigmp(\langle \nu, (\diff - \iota A) \Uthref \rangle_g|_{\pM})(\yb, \etab),
\]
and therefore
\begin{align*}
    \sigmp(\langle \nu, (\diff - \iota A) \mathcal{U}^{(3)} \rangle_g|_{\partial M})(\yb, \etab)
    &= 2\sigmp(\langle \nu, (\diff - \iota A) \Uthinc \rangle_g|_{\partial M})(\yb, \etab).
    %& = 2 \iota  \sigmp (\mathcal{R})(y_|, \eta_|, y, \eta) \langle \nu, \eta \rangle_g \sigmp(\Uthinc)(y, \eta)
\end{align*}

Then by Lemma \ref{lm_pld}, we have
\begin{align}\label{eq_U3neumann}
    &\sigmp(\langle \nu, (\diff - \iota A) \mathcal{U}^{(3)} \rangle|_{\partial M})(\yb, \etab) \\
    =& 2 \iota \langle \nu, \eta \rangle_g \mathcal{T}(y_|, \eta_|, y, \eta)  \sigmp(\Uthinc)(y, \eta), \nonumber
\end{align}
where $\mathcal{T}(y_|, \eta_|, y, \eta)$ is nonvanishing and given by (\ref{eq_trace}).
Now consider the third-order linearization of the DN map.
Microlocally near
\((y_|, \eta_|)\), its principal singular part is given by
\begin{align}\label{eq_LambdaU3}
    \partial_{\epsilon_1}\partial_{\epsilon_2}\partial_{\epsilon_3} \Lambda_{A^{(k)}, h^{(k)}}(f) |_{\epsilon_1 = \epsilon_2 = \epsilon_3=0} = \langle \nu, (\diff - \iota A^{(k)}) \Uthreek \rangle_g|_{\partial M}, \ \mod C^\infty, \qquad k = 1,2.
\end{align}
From the analysis above, the assumption  $\Lambda_{A^{(1)}, h^{(1)}}(f)  = \Lambda_{A^{(2)}, h^{(2)}}(f)$ implies that
\[
\sigmp(\langle \nu, (\diff - \iota A^{(1)}) \Uthree^{(1)} \rangle_g|_{\partial M})(\yb, \etab)
=\sigmp(\langle \nu, (\diff - \iota A^{(2)}) \Uthree^{(2)} \rangle_g|_{\partial M})(\yb, \etab)
\]
and by (\ref{eq_U3neumann}) we have
\[
\sigmp( \Uthree^{(1),\mathrm{inc}})(y, \eta) =  \sigmp( \Uthree^{(2),\mathrm{inc}})(y, \eta).
\]
Comparing the principal symbols of $\Uthree^{(1),\mathrm{inc}}$ and $\Uthree^{(2),\mathrm{inc}}$ at $(y, \eta)$, we can finally derive that
$A_1^{(1)} = A_1^{(2)}$ at $q$, following the same argument as in Section \ref{subsec_A1h1}.
Since the \(A_1\)-dependent principal symbol is now known to agree, we subtract
the contribution of \(\mathcal U_{3,0}^{(k)}\) from
\(\mathcal U_3^{(k)}\). The equality of the remaining principal symbols, i.e., of $\Uthreeone^{(k),\mathrm{inc}}$ at $(y, \eta)$ are equal, for $k=1,2$.
It follows that $h_{1}^{(1)} = h_{1}^{(2)}$ at $q$.

Finally, we determine $A_N, h_N$ for $N \geq 2$, following the analysis in Section \ref{subsec_ANhN}.
For any fixed $q \in \mathbb{W}$, by \cite[Lemma 3.5]{Kurylev_Lassas_Uhlmann_2018}
together with the geometric
reduction described above, 
we can find four lightlike vectors $(x_j, w_j)_{j=1}^4$
such that they are causally independent
as in (\ref{assump_xj}) and the four null geodesics corresponding to $(x_j, w_j)$ intersect regularly at $q$ as in Definition \ref{def_inter}.
Moreover, by moving the exterior points \((x_j,\omega_j)\) slightly forward
along the same null geodesics if necessary, we may assume that
each \(\gamma_{x_j,\omega_j}\) meets \(\partial M\) exactly once before
reaching \(q\), and that this intersection is transverse, for $j = 1,2,3, 4$.
Then we construct $K_j, \Sigma_j, \Lambda_j$ for such $(x_j, w_j)$ with sufficiently small $\kappa_0>0$, so that $K_1, K_2, K_3, K_4$ intersect 4-transversally at $q$, see Definition \ref{df_intersect} and Lemma \ref{lm_null_normal}.
%Suppose $q = \gamma_{x_j, \xi_j}(t_j)$.

By Lemma \ref{lm_3null} and the analysis above, there exist $\zeta \in L_q^{*,+} M$ and $(y, \eta) \in L^{*,+} M \cap \LcMpo$
satisfying
$(y,\eta) = \mathcal{C}^{\text{reg}}(q, \zeta, s_y)$.
Note that %$\dot{\gamma}_{x_j, \xi_j}(t_j)$ are linearly independent so
$\zeta$ has a unique decomposition $\zeta = \sum_{j=1}^4 \zeta^j$ with $\zeta^j \in \Lambda_j$, since the four null geodesics intersect regularly at $q$.
According to Remark \ref{rm_v1pick} and \ref{rm_N3N2}, we choose special $f_1, \ldots, f_4$ and we set $f = \sum_{j=1}^4 \ep_j f_j$.
Then we construct linear waves $v_j$ with boundary soures $f_j$.
Let $u$ be the solution to the solution to the nonlinear boundary value problem \eqref{eq_bvp}.
As in Section \ref{subsec_higherlin}, %(\ref{eq_u_higher}), (\ref{eq_L_higher}), and (\ref{eq_uNN}),
based on the asymptotic expansion \eqref{eq_u_assympexp_DN}, we consider the $(2N+1)$th order linearization 
\begin{align*}
    \partial^{2N-2}_{\epsilon_1}\partial_{\epsilon_2}\partial_{\epsilon_3}\partial_{\epsilon_4} u|_{\epsilon_1 = \epsilon_2 = \epsilon_3 = \epsilon_4=0}, %= \UN^{(k)} + \mathcal{P}_N^{(k)}. %\Lambda_{A^{(k)}, h^{(k)}}(f)
\end{align*}
and we write 
\[
\UN = \partial^{2N-2}_{\epsilon_1}\partial_{\epsilon_2}\partial_{\epsilon_3}\partial_{\epsilon_4} (- {\invboxb}(\opFx{2N+1}{v})) |_{\epsilon_1 = \epsilon_2 = \epsilon_3 = \ep_4=0}.
\]
%and
%\[
%\mathcal{P}_{N} = -\sum_{\alpha_1=1}^{N-1} \Qb \Big(	R_{2\alpha_1+1} \big(
%v- \sum_{\alpha_2 = 1}^{N-\alpha_1}{\Qb}(R_{2\alpha_2+1}(
%\ldots
%)
%) \big) \Big).
%\]
Similarly, we use an induction procedure to determine $A_N, h_N$.
Assuming $A_j, h_j$ has been determined for $j < N$,
we subtract the contribution of $\mathcal{P}_N$ from the $(2N+1)$th order linearization, to
obtain that
\[
\langle \nu, (\diff - \iota A_0^{(k)}) \UN^{(1)} \rangle_g|_{\partial M} =
\langle \nu, (\diff - \iota A_0^{(k)}) \UN^{(2)} \rangle_g|_{\partial M}
\mod C^\infty.
\]
The analysis above shows that
\begin{align*}
    &\sigmp(\langle \nu, (\diff - \iota A_0) \UN^{(k)} \rangle|_{\partial M})(\yb, \etab)\\
    =& 2 \iota \langle \nu, \eta \rangle_g  \mathcal{T}(y_|, \eta_|, y, \eta) \sigmp(\mathcal{U}^{(k), \mathrm{inc}}_{2N+1})(y, \eta), \quad k=1,2.
\end{align*}
Then the same arguments in Section \ref{subsec_ANhN} show that
$A_N^{(1)} = A_N^{(2)}$ and $h_N^{(1)} = h_N^{(2)}$ at $q$.

%%%%%%%%%%%%%%%%%%%%%%%%%%%%%%%%%%%%%%%%%%%%%%%%%%%%
%%%%%%%%%%%%%%%%%%%%%%%%%%%%%%%%%%%%%%%%%%%%%%%%%%%%
%%%%%%%%%%%%%%%%%%%%%%%%%%%%%%%%%%%%%%%%%%%%%%%%%%%%
%%%%%%%%%%%%%%%%%%%%%%%%%%%%%%%%%%%%%%%%%%%%%%%%%%%%
\section{Appendix: the Direct Problem}\label{sec_well}
%%%%%%%%% -change- %%%%%%%%%
\subsection{Notation and conventions}\label{app_conventions}
In this subsection, we collect some notation, definitions, and conventions used throughout the paper.
First, we recall the following pairing conventions used throughout the paper.
{For compactly supported} $u,v \in C^\infty(M)$, {the $L^2$-pairing on $M$} is defined by
\[
(u,v)_{L^2(M)} = \int_M u\,\overline{v}\,\mathrm{dV}_g,
\]
where $\mathrm{dV}_g$ denotes the Lorentzian volume density associated with the metric $g$.
In local coordinates $x = (x^0, x^1, x^2, x^3) = (t, x')$, it is given by  $\mathrm{dV}_g = |\det(g_{jk})|^{1/2}\,\mathrm{d}x^0 \mathrm{d}x^1 \mathrm{d}x^2 \mathrm{d}x^3$. 
Similarly, {for compactly supported} $\alpha, \beta \in C^\infty(M; T^*M)$, we define {the $L^2$ pairing by
\[
(\alpha,\beta)_{L^2(M;T^*M)} = \int_M \langle \alpha, \overline{\beta} \rangle_g\, \mathrm{dV}_g,
\]
where $\langle \cdot, \cdot \rangle_g$ denotes the $\mathbb{C}$-bilinear extension of the pointwise pairing on one-forms induced by the metric $g$.}
In local coordinates $x = (x^0, x^1, x^2, x^3) = (t, x')$, this pairing is given by
\[
\langle \alpha, \beta \rangle_g = \sum_{j,k=0}^3 g^{jk}\, \alpha_j\,{\beta_k},
\]
where the one-forms $\alpha$ and $\beta$ are written as $\alpha = \sum_{j=0}^3 \alpha_j\, \mathrm{d}x^j$ and $\beta = \sum_{j=0}^3 \beta_j\, \mathrm{d}x^j$, respectively, and $(g^{jk})$ is the inverse matrix of $(g_{jk})$.

Throughout the paper, we use the following convention for the Fourier transform on $\mathbb{R}^n$.
For {$u \in \mathcal{S}(\mathbb{R}^n)$}, we define
\[
\mathscr{F}u(\xi)=\widehat u(\xi):=\int_{\mathbb{R}^n} e^{-\iota x\cdot \xi}\,u(x)\,dx,
\qquad \xi\in\mathbb{R}^n,
\]
and the inversion formula
\[
u(x)=(2\pi)^{-n}\int_{\mathbb{R}^n} e^{\iota x\cdot \xi}\,\widehat u(\xi)\,d\xi,
\qquad x\in\mathbb{R}^n.
\]
The Fourier transform extends to $L^2(\mathbb{R}^n)$ by density and Plancherel, and to tempered distributions $\mathcal{S}'(\mathbb{R}^n)$ by duality.
%%%%%%%%% -change- %%%%%%%%%
\subsection{The source problem.}\label{sec_well_source}
First, recall that $(M,g)$ is a smooth globally hyperbolic Lorentzian manifold without boundary of dimension $1+3$. Hence there exists a smooth spacelike Cauchy hypersurface $X$ such that $M$ is {diffeomorphic to} $\mathbb{R}\times X$, with the metric $g$ taking the form \eqref{def_g_product},
where $\beta$ is a smooth positive function and $\kappa$ is a smooth Riemannian metric on $X$ depending smoothly on $t$.
{For convenience, we assume that the $3$-dimensional manifold $X$ is compact, otherwise one may consider a sequence of compact submanifolds exhausting $X$ and apply the finite speed of propagation to obtain local well-posedness.}

The existence and uniqueness of solutions to \eqref{eq_source-problem} follow from standard results for quasilinear hyperbolic equations on manifolds without boundaries, which have been studied extensively in the literature.
For example, see the more general model in equation (161) of \cite{kurylev2014inverse}, whose local well-posedness is discussed in \cite[Section~3.1.2 and Appendix~B]{kurylev2014inverse}.

More explicitly, for a fixed $T>0$ and {an integer $m\ge 0$}, one defines the energy space
\begin{align}\label{def_Ek}
    E^m([0,T]\times X) := \bigcap_{k=0}^m C^k([0,T]; H^{m-k}(X)),
\end{align}
see \cite[Appendix~III, Definition~3.5]{choquet2009general}, and also \cite{kurylev2014inverse}, \cite{lassas2021stability}. Here $H^r(X)$, $r\in\mathbb{R}$, denotes the standard $L^2$-based Sobolev space on $X$ (with respect to the Riemannian metric $g_t$ induced by $g$ on $X$ {for each fixed $t$}).
{Note that with $t \in [0,T]$ in a compact region, we can choose a single Riemannian metric $g_0$ on $X$ such that $g_0$ is uniformly equivalent to $g_t$ on $X$ for all $t \in [0,T]$.
}}

For $u \in E^m([0,T]\times X)$, we define the norm
\begin{align}\label{def_Eknorm}
\|u\|_{E^m([0,T]\times X)}
:= \sum_{k=0}^m \sup_{s\in[0,T]} \|\partial_s^{k} u(s)\|_{H^{m-k}(X)} .
\end{align}
%\textcolor{red}{(Please note that I removed the square in the definition of the norm in the left hand side. I also updated the reference \cite{lassas2021stability}, including the title.)}
{For simplicity, we may denote \(\|u\|_{E^m([0,T]\times X)}\) simply by \(\|u\|_{E^m}\).}
The space $E^m([0,T]\times X)$ equipped with the norm \eqref{def_Eknorm} is a Banach space. Moreover, if $m>{3}/{2}$, then $E^m([0,T]\times X)$ is an algebra under pointwise multiplication, and there exists a constant $C=C(m,T,X)>0$ such that
\[
\|uv\|_{E^m} \le C\,\|u\|_{E^m}\,\|v\|_{E^m}
\quad \text{for all } u,v\in E^m([0,T]\times X),
\]
see \cite[Section~2]{lassas2021stability}.
{See also statement (3) in Lemma \ref{lm_normineq} and its proof. }

First, by \cite[Appendix III, Theorem 3.7]{choquet2009general}\footnote{Indeed, see \cite[Appendix III, equation (2.4)]{choquet2009general} and \cite[Definition 2.24]{choquet2009general} for assumptions on the metric $g$ and see \cite[Appendix III, equation (3.20)]{choquet2009general} for the equation.}, we have the following proposition about the existence and estimates for the linear problem.

\begin{Dquote}
\textcolor{blue}{\textbf{My remark:} instead of using this reference, one can also prove this proposition following the same idea as that for  \cite[Theorem 3.1]{Dafermos1985}, see also a modified version in \cite[Section 7.1]{zhang2023nonlinear}, by using the energy method.}
\end{Dquote}

\begin{prop}\label{pp_linear}
Let $m\in\mathbb{N}_0$ and $T>0$ be fixed. 
Let $(M,g)$ be defined as above and 
assume that the coefficients of
$\square_{g,A_0,h_0}$ are smooth on $(-\infty,T]\times X$.
Let $F\in E^m([0,T]\times X)$ satisfying the compatibility
conditions $\partial_t^j F(0,\cdot)=0$ for $j=0,1,\dots,m-1$.
Then the Cauchy problem
\begin{equation*}
            \begin{aligned}
                \square_{g,A_0, h_0} u &= F, & \  & \mbox{in } (0, T)\times X,\\
                u = {\partial_t u} &= 0, & \  & \mbox{for } t=0,
            \end{aligned}
        \end{equation*}
has a unique solution $u\in E^{m+1}([0,T]\times X)$ satisfying
\[
\|u\|_{E^{m+1}} \le C \|F\|_{E^m},
\]
where $C>0$ depends on $m$, $T$, $(M,g)$, and $A_0,h_0$ (through finitely many bounds on
$[0,T]\times X$).
\end{prop}

 %%%%%%%%%%%%%%%%   
 \iffalse
    \begin{prop}\label{pp_linear}
        Let $s \in \mathbb{N}$ and $T>0$ be fixed.
        %$A_0 \in C^\infty(M; T^*M)$, $h_0 \in C^\infty(M)$
        Let $F \in E^m([0,T]\times X)$ with $ \partial^{j}_t F = 0$ at $t = 0$ for $j = 0, 1, \ldots, m-1$.
        Then the Cauchy problem
        \begin{equation*}
            \begin{aligned}
                \square_{g,A_0, h_0} u &= F, & \  & \mbox{in } [0, T]\times X,\\
                u = {\partial_t u} &= 0, & \  & \mbox{on } \{t=0\},
            \end{aligned}
        \end{equation*}
        has a unique solution $u \in E^{m+1}$ satisfying
        \[
        \|u\|_{E^{m+1}} \leq C_T \|F\|_{E^m},
        \]
        where $C_T$ denotes a positive constant depending on $T, g, A_0, h_0$.

    \end{prop}
\fi
%%%%%%%%%%%%%%%%%%%%

Next, as is stated in \cite[Section 3.1.2 and Appendix B]{kurylev2014inverse}, for {integer $m \geq 4$} and any compact set $K \subset X$, there exists $r> 0$ such that if $f \in C^m_0((0, T) \times K)$ with $\|f \|_{C^m([0,T]\times K)} \leq r$, then the nonlinear problem (\ref{eq_source-problem}) has a unique solution
    \begin{align}\label{eq_source_u}
        u \in E^m([0,T]\times X) \quad \text{ with }\quad   \|u\|_{E^{m}} \leq C \|f\|_{E^{m}},
    \end{align}
    where $C > 0$ depends on $m$, $T$, $(M,g)$, and the coefficients of $A,h$.
    For more details, see equation (27) of \cite{kurylev2014inverse}.
    {Alternatively, the estimate can be obtained from Proposition \ref{pp_linear} by repeating the arguments used in the proof of Section \ref{sec_well_bvp}, and we therefore omit the details.}
    We observe that $E^m([0, T]\times X) \subset H^m([0, T]\times X)$ and therefore by the Sobolev Embedding Theorem, one has $u \in E^m([0, T]\times X) \subset C^{m-3}([0, T]\times X)$.

\subsection{The boundary value problem.}\label{sec_well_bvp}
In this subsection, recall $(M,g)$ is a globally hyperbolic Lorentzian manifold with a timelike and null-convex boundary.
By \cite{AFS21}, there exists a smooth $3$-dimensional manifold $X$ with smooth boundary $\partial X$ such that  $M$ is diffeomorphic to the product  $\mathbb{R}\times X$, with the metric $g$ taking the form \eqref{def_g_product}.
{As before, for convinience we assume $X$ is compact.
We define the energy space $E^m([0,T]\times X)$ as in \eqref{def_Ek}, equipped with the norm $\| \cdot\|_{\Em}$, see \eqref{def_Eknorm}, but now with $X$ being a compact manifold with smooth boundary}.
We show the boundary value problem (\ref{eq_bvp}), i.e.,
\begin{equation*}
    \begin{aligned}
        %\ptx
        (\Box_{g,A(\cdot,u)} + h(\cdot,u))  u &= 0, & \  & \mbox{in } (0,T)\times X,\\
        u &= f, & \ &\mbox{on } [0,T] \times \partial X,\\
        u = {\partial_t u} &= 0, & \  & \mbox{for } t=0,
    \end{aligned}
\end{equation*}
is locally well-posed for suitable $f$.
{For this purpose, we state the following proposition about the existence and estimates for the linear problem, as an anolog to Proposition \ref{pp_linear}, according to \cite[Theorem 3.1]{Dafermos1985} and a modified version in \cite[Section 7.1]{zhang2023nonlinear}.
We also refer the reader to \cite[Appendix B]{lassas2021stability} for details that how results in \cite[Theorem 3.1]{Dafermos1985} for classical wave equations can be used for linear problems in a globally hyperbolic Lorentzian manifold $(M, g)$.
\begin{prop}\label{pp_linear_BVP}
Let $m\in\mathbb{N}_0$ and $T>0$ be fixed. 
Let $(M,g)$ be defined as above and
assume that the coefficients of
$\square_{g,A_0,h_0}$ are smooth on $(-\infty,T]\times X$. 
Let $F\in E^m([0,T]\times X)$ satisfying the compatibility
conditions $\partial_t^j F(0,\cdot)=0$ for $j=0,1,\dots,m-1$.
Then the boundary value problem
\begin{equation*}
            \begin{aligned}
                \square_{g,A_0, h_0} u &= F, & \  & \mbox{in } (0, T)\times X,\\
                    u &= 0, & \ &\mbox{on } [0,T] \times \partial X,\\
                u = {\partial_t u} &= 0, & \  & \mbox{on } \{t=0\},
            \end{aligned}
        \end{equation*}
has a unique solution $u\in E^{m+1}([0,T]\times X)$ satisfying
\[
\|u\|_{E^{m+1}} \le C \|F\|_{E^m},
\]
where $C>0$ depends on $m$, $T$, $(M, g)$, and $A_0,h_0$ (through finitely many bounds on $[0,T]\times X$).
\end{prop}}

Now for the nonlinear problem, we prove the following proposition.
%{\teal
    %We remark that the order $m$ can actually be lowered by a more detailed analysis using inequalities such as H\"older's inequality.}
\begin{prop}\label{pp_nl}
    {Let $m \geq 4$ be an integer and $T>0$ be fixed.}
    There exists small $\epsilon_0 >0$ such that for any $f\in C^{m+1} ([0,T] \times \partial X)$ satisfying
    \[
    \|f\|_{C^{m+1} ([0,T] \times \partial X)} \leq \epsilon_0
    \]
     and the compatibility conditions {$\partial_t^{j} f(0, \cdot) = 0$} for $j = 0, 1, \ldots, m$,
    we can find a unique solution
    $
    u \in \Em([0, T] \times X)%= \bigcap_{k=0}^m C^k([0, T]; H^{m-k}(N))
    $
    to the boundary value problem (\ref{eq_bvp})
    with
    $A(x, z) \in C^\infty(M \times \mathbb{C}; T^*M)$ satisfying (\ref{eq_int_4}) and $h(x, z) \in C^\infty(M \times \mathbb{C})$ satisfying (\ref{eq_int_6}).
    %{\rv with the nonlinear term in Theorem \ref{thm}},
    Moreover, we have
    \[
    %\sum_{k=0}^m \sup_{s \in [0, T]}   \|\partial_s^{k} u(s)\|^2_{{H^{m-k}(N)}}
    \|u\|_{\Em}
    \leq C \|f\|_{C^{m+1}([0,T]\times \partial X)}
    \]
    {for some $C>0$ depends on $m$, $T$, $(M,g)$, and $A,h$ (through finitely many bounds on $[0,T]\times X$).}
\end{prop}
\begin{proof}
    %%%%%%%%%%%%%
    %%%%%%%%%%%%%
    %%%%%%%%%%%%%
    First, we note that for $f \in C^{m + 1}([0,T] \times \partial X)$, there exists a function $u_f \in C^{m+1}([0, T]\times X)$ such that
    \[
    {
        u_f|_{\partial M} = f
        \quad \text{with} \quad
        \| u_f\|_{C^{m+1}([0,T]\times X)} \leq
        C \|f \|_{C^{m + 1}([0,T] \times \partial X)}}
    \]
    and moreover with the compatibility conditions $\partial_t^{j} u_f(0, \cdot) = 0$ for $j = 0, 1, \ldots, m$.
    {Indeed, one can use a collar neighborhood of $\partial X$ in $X$ and a smooth cutoff function to extend $f$ to a function defined on $[0,T]\times X$ to satisfy the desired properties.
    For example, see the construction in \cite[Lemma 6.38]{GTG77}.}

    Now suppose $\|f\|_{C^{m + 1}([0,T]\times \partial X)} \leq \epsilon_0$
    for some small $\epsilon_0>0$ to be specified later.
    We rewrite the operator as
    \begin{align*}
        (\Box_{g,A(\cdot,u)} + q(\cdot,u)) u
        = \Box_{g, A_0,h_0}u  + \opF{}{u},
        %+ 2\iota \langle \tilde A(\cdot, w + u_f), d w \rangle_g + h(\cdot, w + u_f)(w + u_f),
    \end{align*}
    where $\Box_{g, A_0, h_0}$ is defined in (\ref{def_box0}) and $F$ denotes the nonlinear terms given in \eqref{eq_3_2}.
    %    \begin{align*}
        %        F  =  - \iota d^*(\tilde A(\cdot, u))u + 2\iota \langle \tilde A(\cdot, u), du\rangle_g
        %        +\langle \tilde A(\cdot, u), \tilde A(\cdot, u)\rangle_g u+ 2\langle A_0, \tilde A(\cdot, u)\rangle_g u +\tilde q(\cdot, u)u.
        %    \end{align*}
    %    With (\ref{eq_int_4}) and (\ref{eq_int_6}),
    %    a straightforward computation shows
    %    \begin{align}\label{def_Fterm}
        %        F &= F_0(x, u, \bar{u}) u^2
        %        + \langle F_1(x, u, \bar{u}), d u\rangle_g u^2 \nonumber\\
        %        &\quad \quad \quad \quad \quad + \langle F_2(x, u, \bar{u}), d \bar{u}\rangle_g u^2
        %        + \langle F_3(x, u, \bar{u}), d u\rangle_g u,
        %    \end{align}
    %    where $F_0 \in C^\infty(M \times \mathbb{C} \times \mathbb{C})$ and $F_j \in C^\infty(M \times \mathbb{C} \times \mathbb{C}; T^*M)$ are some smooth function or one-forms.
    %For convenience, in the following, we denote $F[u]$ by $\mathcal{F}(x, u)$, although it depends on $\bar{u}$ and their first order derivatives.
    Recall in \eqref{def_Fterm}, we write
    \begin{align*}
        \opFx{}{u}&= F_{0,0}(x, u, \bar{u})  \bar{u}u^2
        + \langle F_{0,1}(x, u, \bar{u}), \diff u\rangle_g u \bar{u}  + \langle F_{0,2}(x, u, \bar{u}), \diff \bar{u}\rangle_g u^2
    \end{align*}
    with $F_{0,0}(x, z_1, z_2)\in C^\infty(M \times \mathbb{C} \times \mathbb{C}; \mathbb{C})$ and $F_{0,j}(x, z_1, z_2) \in C^\infty(M \times \mathbb{C} \times \mathbb{C}; T^*M)$, for $j =1, 2$.

    To find the solution $u$,  we consider $\tw = u - u_f$, which solves
    \begin{equation}\label{eq_w}
        \begin{aligned}
            \Box_{g, A_0,h_0}\tw + \opF{}{ \tw + u_f}&=- \Box_{g, A_0,h_0} u_f, & \  & \mbox{in } (0,T)\times X,\\
            %            + F(x, w + u_f, \overline{w + u_f}, d(w + u_f), \overline{d(w + u_f)}),
            \tw &= 0, & \ &\mbox{on  } [0, T] \times \partial X,\\
            \tw = \partial_t \tw &= 0, & \ &\mbox{for  } t=0.
        \end{aligned}
    \end{equation}
    For {$m \geq 5$} and $\rho>0$, we use the notation 
    %$E^m(\rho,T)$ to denote the set containing all functions $v$ such that
    \[
    E^m(\rho,T):=
    \left\{
    v\in E^m([0,T]\times X):
    \|v\|_{E^m}\leq\rho
    \right\}.
    \]
    For the fixed-point argument below, we consider
    \[
    \begin{aligned}
    E_0^m(\rho, T):=
    \big\{v\in E^m(\rho, T):\;
    \partial_t^jv(0,\cdot)=0,\quad
    j=0,\ldots,m\big\},
    \end{aligned}
    \]
    In the following, we abuse the notation $C$ to denote different constants that depends on $m, T, (M,g), A, h$.
    One can prove the following lemma by the Sobolev Embedding Theorem, for example, see \cite[Theorem 6.2.2]{Rau12}, see also \cite[Claim 3]{Uhlmann2021a} and its proof.
    {For completeness, we present the proof of this lemma at the end of this section.
    \begin{lem}\label{lm_normineq}
        \iffalse
        Let $\rho>0$ and the integer $m \geq 3$.
        Suppose $u \in \Em(\rho, T)$.
        Then
        \[
        \|u\|_\Emm \leq \|u\|_\Em, \quad \text{ and } \quad  (\nabla_g u)^j \in \Emm(\rho, T), \text{ for }j = 1, \dots, 4.
        \]
        Moreover, we have the following estimates.
        \begin{enumerate}[(1)]
            \item If $v \in E^m(\rho', T)$ for some $\rho' >0$, then $\|uv\|_\Em \leq C \|u\|_\Em \|v\|_\Em$.
            \item If $v \in \Emm(\rho', T)$ for some $\rho' >0$, then $\|uv\|_\Emm \leq C \|u\|_\Em \|v\|_\Emm$.
            \item If $q(x,u,\bar{u}) \in C^m(M \times \mathbb{C} \times \mathbb{C})$,
            then
            \[
            \|q(x, u, \bar{u})\|_\Em \leq C \|q\|_{C^m(M \times \mathbb{C}\times \mathbb{C})} (\sum_{l=0}^{m} \|u\|^l_\Em).
            \]
                \end{enumerate}
            \fi
Let \(m\geq 2\) be an integer and \(T > 0\) be fixed. 
Let \(u\in E^m(\rho,T)\) for some \(\rho>0\).
Then the following statements hold.

\begin{enumerate}
\item 
%If \(u\in E^m(\rho,T)\), then
%\[
\(
\|u\|_{E^{m-1}}\leq \|u\|_{E^m}\leq \rho
\)
and moreover  one has
\(
\|u\|_{C^0([0,T]\times X)}
\leq C\rho .
\)
\medskip
\item %If \(u\in E^m(\rho,T)\), then 
Each scalar component of $\nabla_g u$ satisfies
\[
\nabla_g^\alpha u\in E^{m-1}(C\rho, T), \quad \text{ for any multi-index $\alpha$ with } |\alpha|=1.
%\|\nabla_g u\|_{E^{m-1}}\leq \rho.
\]
%\qquad
%\medskip
\item %If \(u\in E^m(\rho,T)\) and 
For \(v\in E^m(\rho',T)\), we have
\[
uv\in E^m([0,T]\times X),
\quad \text{with }
\|uv\|_{E^m}
\leq C\rho\rho'.
\]
Equivalently,
\[
uv\in E^m(C\rho\rho',T).
\]
%\medskip
\item Assume $m \geq 3$. Let \(
q\in C^m(M\times\mathbb C\times\mathbb C;\mathbb C).
\)
For \(u\in E^m(\rho,T)\), if we denote by 
\[
Q(x) = q(x,u(x),\overline{u(x)}),
\]
then \(Q(x)\in E^m([0,T]\times X)\). 
More precisely, let \(C_0\) be the constant such that
\[
\|u\|_{C^0([0,T]\times X)}
\leq C_0\|u\|_{E^m}.
\]
We set \(
R_\rho:=C_0\rho
\)
and define the localized \(C^m\)-norm
\[
\|q\|_{C^m_\rho}
:=
\max_{|\gamma|\leq m}
\sup_{\substack{x\in M,\\ |z_1|\leq R_\rho,\ |z_2|\leq R_\rho}}
|\partial^\gamma q(x,z_1,z_2)|,
\]
where \(\partial^\gamma\) denotes derivatives in \(x, z_1, z_2\) of total order at most \(m\). Then
\[
\|Q(x)\|_{E^m}
\leq
C\|q\|_{C^m_\rho}
\sum_{\ell=0}^m \rho^\ell .
\]
For convenience, we may abuse the notation $q(x,u,\overline u)$ to denote $Q(x)$ if no confusion arises. 
\end{enumerate}
    \end{lem}}
    %We can use similar arguments as that for (3) in Claim \ref{normineq} to
    %The proof for (3) of this lemma implies a similar statement for  $q(x,u,\bar{u}) \in C^m(M \times \mathbb{C} \times \mathbb{C})$.
    Then using (\ref{def_Fterm}) and these estimates, for $u \in \Em(\rho, T)$ with small $\rho > 0$, recall by \eqref{eq_Festimates_orginal}, we have
    \begin{align}
        \|\opF{}{u}\|_\Emm \leq C\|u\|^3_{E^{m}}.
        %&\leq  C\left(\sum_{j = 0}^3 \|F_{0, j}(x, u, \bar{u})\|_\Emm\right) \|u\|_\Em^2 \nonumber\\
        %\leq &  C\left(\sum_{j = 0}^3 \|F_{0,j}(x, u, \bar{u})\|_{C^m(M \times \mathbb{C} \times \mathbb{C})}(\sum_{l=0}^{m} \|u\|^l_\Em)\right)\|u\|_\Em^2.
    \end{align}
    Now for fixed $v \in \Emzero(\rho_0, T)$ with $\rho_0>0$ to be specified later, we consider the linearized problem
    \begin{equation}\label{eq_linear_w}
        \begin{aligned}
            \Box_{g, A_0,h_0}w &= - (\Box_{g, A_0,h_0} u_f + \opF{}{v + u_f}), & \  & \mbox{in } (0,T)\times X,\\
            w(t,x) &= 0, & \ &\mbox{on } [0,T]\times \partial X,\\
            w = \partial_t w & = 0, & \ &\mbox{for  } t=0.
        \end{aligned}
    \end{equation}
    %    {\teal A detailed analysis of this linearized problem is studied in the appendix, see Section \ref{sec_linear}.}
    Let ${J}$ be the operator that maps $v$ to the solution $w$.
    Indeed,
    %with $u_f \in C^{m+1}([0, T]\times X)$ with $\|u_f\|_{} \leq C \epsilon_0$ and $v \in \Em(r,T)$ for some $r>0$,
    by (\ref{eq_Festimates_orginal}) and Lemma \ref{lm_normineq}, we have
    \begin{align}\label{eq_right_v}
        &\|\Box_{g, A_0,h_0} u_f  + \opF{}{v + u_f}\|_\Emm \nonumber\\
        \leq &  C(\|u_f\|_{C^{m+1}([0,T] \times X)} + (\sum_{l=0}^{m} \|v + u_f\|^l_\Em)\|v + u_f\|_\Em^3).
    \end{align}
    {We emphasize that to apply Lemma \ref{lm_normineq} to $\|\opF{}{v + u_f}\|_\Emm$, one needs $m-1 \geq 3$, i.e., $m \geq 4$.}
    Moreover, since \(v\in E_0^m(\rho_0,T)\), the right-hand side of \ref{eq_right_v} satisfies the compatibility conditions of Proposition \ref{pp_linear_BVP}.
    Thus,
    there exists a unique solution
    $
    %w \in \bigcap_{k=0}^{m} C^{k}([0,T]; H^{m-k}(N))
    w \in \Em([0,T]\times X)
    $
    to (\ref{eq_linear_w}) such that
    \begin{align}\label{eq_fandu}
        \| w \|_{\Em}
        \leq C(\epsilon_0 + (1 + (\rho_0 + \epsilon_0) + \ldots + (\rho_0 + \epsilon_0)^m)(\rho_0 + \epsilon_0)^3).
    \end{align}
    %where $C, K$ are positive constants.
    %We refer the reader to \cite[Appendix B]{lassas2021stability} for details that how results in \cite[Theorem 3.1]{Dafermos1985} for classical wave equations can be used for linear problems in a globally hyperbolic Lorentzian manifold $(M, g)$.
    With sufficiently small $\epsilon_0$ and $\rho_0$, this leads to
    \[
    \| w \|_{\Em}
    \leq   C(\epsilon_0 + (\epsilon_0 + \rho_0)^2).
    \]
    For any $\rho_0$ satisfying $\rho_0 < \min\{1, 1/({5C})\}$,
    we can choose $\epsilon_0 = \rho_0^2$  such that
    \begin{equation}\label{eps}
        \| w \|_{\Em} \leq  C(\epsilon_0 + (\rho_0 + \epsilon_0)^2 ) < C (\rho_0^2 + \rho_0^2(1 + \rho_0)^2) < \rho_0.
    \end{equation}
    In addition, the vanishing initial data for \(w\), together with the compatibility conditions implies that $w \in \Emzero(\rho_0, T)$.
    Thus, the operator  ${J}$ maps $\Emzero(\rho_0, T)$ to itself.

    In the following, we prove ${J}$ is a contraction for sufficiently small $\rho_0$.
    Then this shows the nonlinear problem has a unique solution $\tilde{w} \in E^m(\rho_0, T)$ as a fixed point of ${J}$.
    Indeed, for $w_j = {J}(v_j)$ with $v_j \in \Em(\rho_0, T)$, $j = 1,2$, the difference $w_2 - w_1$  satisfies
    \begin{align*}
        \Box_{g, A_0,h_0}  (w_2 - w_1)
        =&  \opF{}{v_2 + u_f} - \opF{}{v_1 + u_f}.
    \end{align*}
    We denote the right-hand side by ${I}$ and compute $\|{I}\|_{\Emm}$ in the following.
    Recall that each $\opF{}{v_j + u_f}$, for $j = 1,2$, contains three terms in (\ref{def_Fterm}).
    For the first term, 
    we may rewrite it as
    \[
    F_{0,0}(x, u, \bar u) \bar{u} u^2 = F_{0}(x, u, \bar{u}) u^2,
    \]
    by setting  $F_0(x, z_1,z_2) = F_{0,0}(x, z_1, z_2)z_2$. 
    Now we compute the difference between $\opF{}{v_j + u_f}$, $j = 1,2$, for the first term
    \begin{align*}
        \|I_1\|_\Em = &\|F_{0}(x, v_2 + u_f, \overline{v_2 + u_f})(v_2 + u_f)^2 - F_{0}(x, v_1 + u_f, \overline{v_1 + u_f})(v_1 + u_f)^2 \|_\Em \\
        \leq &\|F_0(x, v_2 + u_f, \overline{v_2 + u_f}) (v_1 + v_2 + 2u_f)(v_2 - v_1)\|_\Em \\
        & +\|(F_{0}(x, v_2 + u_f, \overline{v_2 + u_f})-
        F_{0}(x, v_1 + u_f, \overline{v_1 + u_f}))(v_1 + u_f)^2 \|_\Em.
    \end{align*}
    With $F_{0}(x, z_1,z_2) \in C^\infty(M \times \mathbb{C} \times \mathbb{C})$, we write
    \begin{align*}
        &F_{0}(x, v_2 + u_f, \overline{v_2 + u_f})-
        F_{0}(x, v_1 + u_f, \overline{v_1 + u_f}) \\
        = &(v_2-v_1)(\int_0^1 \partial_{z_1} F_{0} (x,  s(v_2-v_1) + u_f, \overline{v_2 + u_f})\diff s)\\
        &+ (\overline{v_2 -v_1})(\int_0^1 \partial_{z_2} F_{0} (x, v_1 + u_f, \overline{s(v_2-v_1) + u_f})\diff s).
    \end{align*}
    By Lemma \ref{lm_normineq} again, it follows that
    \[
    \|I_1 \|_\Emm \leq C(\rho_0 + \epsilon_0)\|v_2-v_1\|_\Em.
    \]
    We analyze the other terms in a similar way to have
    \begin{align*}
        \|{I}\|_{\Emm} &\leq C'(\rho_0 + \epsilon_0)\|v_2-v_1\|_\Em
    \end{align*}
    for some positive constant $C'$ independent of $\rho_0$ and $\epsilon_0$.
    By Proposition \ref{pp_linear_BVP} and {the choice $\epsilon_0 = \rho_0^2$ in (\ref{eps})},
    one obtains
    \begin{align*}
        \| w_2 - w_1 \|_\Em
        \leq & CC'  (\rho_0 + \epsilon_0)\|v_2 - v_1\|_\Em  \\
        < & CC' \rho_0(1 + \rho_0) \|v_2 - v_1\|_\Em.
    \end{align*}
    Thus, if we choose $\rho_0 \leq  \min\{1, 1/({5C}), 1/(2CC')\}$, then
    \[
    \|{J}(v_2 -v_1)\|_\Em < \|v_2 - v_1\|_\Em,
    \]
    which proves that ${J}$ is a contraction.
    Thus, there exists a unique solution $\widetilde{w}$ as the fixed point of $J$ in $\Em(\rho_0, T)$, which is the solution to the nonlinear problem (\ref{eq_w}).
    Furthermore, by (\ref{eq_right_v} - \ref{eps}), this solution
    satisfies the estimates
    \[
    \|\tilde{w}\|_\Em \leq C  (\|u_f\|_{C^{m+1}([0, T] \times {N})} + \|\tw\|^2_\Emm) \leq  C \|u_f\|_{C^{m+1}([0, T] \times {N})} + \frac{1}{2}\|\tw\|_\Emm,
    \]
    with $\tw = J(\tw)$ and our choice of $\rho_0$.
    This implies $\|\tilde{w}\|_\Em  \leq C \|f\|_{C^{m+1}([0, T] \times {\partial X})}$ as the desired result.

\end{proof}
{
\begin{proof}[The proof of Lemma \ref{lm_normineq}]
We omit the proof for the first statement of (1) and for (2).
The \(C^0\) estimate in (1) follows from the Sobolev Embedding Theorem. 
Indeed, for fixed $t \in [0,T]$, one has 
\[
\|u(t)\|_{C^0(X)}
\leq
C\|u(t)\|_{H^2(X)}
\leq
C\|u(t)\|_{H^m(X)},
\]
for integer \(m\geq 2\) and each fixed \(t \in [0,T]\). 
Taking the supremum in \(t\) gives the desired estimate.

To prove the algebra estimate in (3), we use the following standard algebra estimate on Sobolev spaces.
Let \(s_1,s_2,r\geq 0\) be integers satisfying
\(
s_1\geq r,\  s_2\geq r,\ s_1+s_2-r>3/2.
\)
Then for $f\in H^{s_1}(X)$ and \(g\in H^{s_2}(X)\), one has
\[
\|fg\|_{H^r(X)}
\leq
C\|f\|_{H^{s_1}(X)}\|g\|_{H^{s_2}(X)}.
\]
Now let \(u, v\in E^m([0,T] \times X)\). 
The Leibniz rule implies
\[
\partial_t^k(uv) =
\sum_{j=0}^k
\binom{k}{j}
(\partial_t^j u)(\partial_t^{k-j}v), \quad \text{for } 0\leq k\leq m
\]
Then we choose
\[
r= m-k,\qquad
s_1=m-j,\qquad
s_2=m-k+j
\]
for $0 \leq j \leq k \leq m$. We verify that
\(
s_1\geq r\),
\(s_2\geq r\),
and
\(
s_1+s_2-r=m>3/2.
\)
Therefore, we have
\[
\|(\partial_t^j u)(\partial_t^{k-j}v)\|_{H^{m-k}}
\leq
C
\|\partial_t^j u\|_{H^{m-j}}
\|\partial_t^{k-j}v\|_{H^{m-k+j}}.
\]
Taking the supremum over \(t\in[0,T]\) and summing over \(j\) and \(k\), one has
\[
\|uv\|_{E^m}
\leq
C\|u\|_{E^m}\|v\|_{E^m}.
\]
Hence, if \(u\in E^m(\rho,T)\) and \(v\in E^m(\rho',T)\), then
\[
\|uv\|_{E^m}\leq C\rho\rho'.
\]

It remains to prove the composition estimate in (4). 
Recall
\(
Q(x)=q(x,u(x),\overline{u(x)})
\)
and we have 
\[
|u(x)|\leq C_0\rho=R_\rho \quad \text{for any } x = (t, x') \in [0,T] \times X.
\]
Thus all derivatives of \(q\) that occur below are evaluated on the compact set
\[
\{(x,z_1,z_2):x\in M,\ |z_1|\leq R_\rho,\ |z_2|\leq R_\rho\}.
\]
{We first assume \(u\) is smooth.} 
Let \(0\leq k\leq m\) and let \(\alpha\) be
a spatial multi-index with
\(
|\alpha|\leq m-k.
\)
It suffices to estimate \(
\partial_t^k \partial_{x'}^\alpha Q 
\) for $k + |\alpha| = m$.
By the chain rule, \(
\partial_t^k \partial_{x'}^\alpha Q 
\)
is a finite sum of
\(\partial_t^{k}\partial_{x'}^{\alpha} q\) and terms of the form
\[
\left(\partial_t^{k_0}\partial_{x'}^{\alpha_0}
\partial_{z_1}^{l}\partial_{z_2}^{L-l}q\right)
\prod_{j = 1}^{L}\partial_t^{k_j}\partial_{x'}^{\alpha_j}u_j, \quad \text{when } L \geq 1,
\]
where $u_j$ is either \(u\) or \(\bar u\) and the indexes satisfy
\begin{align*}
0 \leq k_0 \leq m, \quad 0 \leq |\alpha_0| \leq |\alpha|, \quad 0 \leq l \leq L \leq m - k_0 - |\alpha_0|, \quad \sum_{j=1}^L (k_j + |\alpha_j|) = m - k_0 - |\alpha_0|.
\end{align*}
When $L \geq 1$, for each fixed set of indexes
$(k_0,\ldots,k_N,\alpha_0,\ldots,\alpha_N, l)$, 
note that
\[\sum_{j=1}^L (k_j + |\alpha_j|) \leq m.\] 
Then with {\color{blue} $m \geq 3$}, 
one has 
at most one of
$k_j+|\alpha_j|$ is larger than $m-2$. 
Every other factor has total derivative order at most $m-2$. 
Then by putting that factor in $L^2(X)$ and other factors using Sobolev Embedding Theorem,
we have
\[
\begin{aligned}
\|\left(\partial_t^{k_0}\partial_{x'}^{\alpha_0}
\partial_{z_1}^l \partial_{z^2}^{L - l}q\right)
\prod_{j = 1}^{L}\partial_t^{k_j}\partial_{x'}^{\alpha_j}u_j \|_{L^2(X)}
&\leq
C\|q\|_{C_\rho^m}
\prod_{j = 1}^{L} \|\partial_t^{k_j}u\|_{H^{m-k_j}(X)}.
\end{aligned}
\]
This leads to
\[
\|Q(x)\|_{E^m}
\leq
C\|q\|_{C_\rho^m}
\left(\sum_{l=0}^{m}\|u\|_{E^m}^l\right).
\]

Next, for general \(u\in E^m([0,T] \times X)\), 
we can choose smooth functions \(u^{(n)}\) such that \(u^{(n)}\to u\) in \(E^m\). 
The embedding of \(E^m\) in \(C^0([0,T]\times X)\) implies \(u^{(n)}\) converges to \(u\) uniformly. 
Hence, for all sufficiently large \(n\), the functions \(u^{(n)}\) have values in a slightly larger compact set \(|z_1|,|z_2|\leq R_\rho+ \epsilon\) for some $\epsilon > 0$. 
Then by scaling \(u^{(n)}\) slightly if necessary, we may assume
\[
\|u^{(n)}\|_{E^m}\leq \rho
\qquad \text{for all } n,
\]
while still having \(u^{(n)}\) converging to \(u\) in \(E^m\). 
%%%%%%%%%%%%
Now all the functions \(u^{(n)}\) and \(u\) take values in the compact set on
which \(\|q\|_{C^m_\rho}\) is defined.
In the following, we would like to prove 
\[
Q^{(n)}(x) \coloneqq q(x,u^{(n)},\overline{u^{(n)}})
\rightarrow
Q(x) = q(x,u,\bar u)
\quad \text{in } E^m .
\]
It suffices to prove 
\[
\sup_{t \in [0,T]} \| \partial_t^k \partial_{x'}^\alpha Q^{(n)}  - \partial_t^k \partial_{x'}^\alpha Q\|_{L^2(X)} \rightarrow 0  
\]
for $k + |\alpha| = m$.
Recall \(
\partial_t^k \partial_{x'}^\alpha Q 
\)
is a finite sum of
\(\partial_t^{k}\partial_{x'}^{\alpha} q\) and terms of the form
\[
\left(\partial_t^{k_0}\partial_{x'}^{\alpha_0}
\partial_{z_1}^{l}\partial_{z_2}^{L-l}q(x, u, \bar u)\right)
\prod_{j = 1}^{L}\partial_t^{k_j}\partial_{x'}^{\alpha_j}u_j, \quad \text{when } L \geq 1,
\]
where $u_j$ is either \(u\) or \(\bar u\), and for \(
\partial_t^k \partial_{x'}^\alpha Q^{(n)}, 
\)
we have the same pattern but with $u$ replaced by $u^{(n)}$, $\bar u$ replaced by $\overline{u^{(n)}}$, and $u_j^{(n)}$ equal to either \(u^{(n)}\) or \(\overline{u^{(n)}}\).
When $L \geq 1$, for each fixed set of indexes
$(k_0,\ldots,k_N,\alpha_0,\ldots,\alpha_N, l)$, we need to compute
\[
\begin{aligned}
&\sup_{t \in [0,T]}\|A
\prod_{j = 1}^{L}\partial_t^{k_j}\partial_{x'}^{\alpha_j}u_j - 
A^{(n)}
\prod_{j = 1}^{L}\partial_t^{k_j}\partial_{x'}^{\alpha_j}u_j^{(n)}
\|_{L^2(X)}
\end{aligned}
\]
where we write 
\[
A
=
\left(
\partial_t^{k_0}\partial_{x'}^{\alpha_0}
\partial_{z_1}^{l}\partial_{z_2}^{L-l}q
\right)
(x,u,\overline u)
\]
and 
\[
A^{(n)}
=
\left(
\partial_t^{k_0}\partial_{x'}^{\alpha_0}
\partial_{z_1}^{l}\partial_{z_2}^{L-l}q
\right)
(x,u^{(n)},\overline{u^{(n)}}).
\]
We split
\[
\begin{aligned}
&A
\prod_{j = 1}^{L}\partial_t^{k_j}\partial_{x'}^{\alpha_j}u_j - 
A_n
\prod_{j = 1}^{L}\partial_t^{k_j}\partial_{x'}^{\alpha_j}u_j^{(n)}\\
= & 
(A - A_n)
\prod_{j = 1}^{L}\partial_t^{k_j}\partial_{x'}^{\alpha_j}u_j + 
A_n (\prod_{j = 1}^{L}\partial_t^{k_j}\partial_{x'}^{\alpha_j}u_j - 
\prod_{j = 1}^{L}\partial_t^{k_j}\partial_{x'}^{\alpha_j}u_j^{(n)})
\end{aligned}
\]
Recall the uniform convergence \(u^{(n)}\to u\) and the
continuity of \(\partial_t^k\partial_{x'}^\alpha q\) on the same compact set.
By using same arguments as before and using the telescoping identity for products, 
the term above converges to zero in
\(C^0([0,T];L^2(X))\).

Thus, we have $Q^{(n)}(x)$ converges to $Q(x)$ in $E^m([0, T] \times X)$. 
For each smooth \(u^{(n)}\), the estimate already proved gives
\[
\|q(x,u^{(n)},\overline{u^{(n)}})\|_{E^m}
\leq
C\|q\|_{C^m_\rho}
\sum_{\ell=0}^m \|u^{(n)}\|_{E^m}^{\ell}.
\]
Passing to the limit \(n\to\infty\), we obtain
the desired estimate for general \(u\in E^m([0, T] \times X)\).
\end{proof}
}
%%%%%%%%%%%%%%%%%%%%%%%%%%%%%%%%%%%%%%%%%%%%%%%%%%%%
%%%%%%%%% -change- %%%%%%%%%
\subsection{Proofs of auxiliary lemmas}\label{app_proofs}
In this subsection, for completeness, we provide the proofs of several auxiliary lemmas stated in the main text.
\begin{proof}[The proof of Lemma \ref{lm_2w}]
    By \cite[Lemma 1.1]{Greenleaf_Uhlmann_1993} and \cite[Lemma 3.3]{Lassas_Uhlmann_Wang_2018}, we only need to show that
    microlocally away from $\Lambda_1 \cup \Lambda_2$, the product has a classical symbol in local coordinates.
    Indeed, for any $q \in K_{12}$, we can choose local coordinates $x =  (x^1, x^2, x'')$ and its dual variable $\xi= (\xi_1, \xi_2, \xi'')$ such that
    \[
    K_1 = \{x^1 = 0\}, \quad K_2 = \{x^2 = 0\}.
    \]
    By Definition \ref{def_Iphg} and Remark \ref{rm_classical}, we write $v_1, v_2$ as oscillatory integrals
    \begin{align*}
        &v_1 = (2\pi)^{-(n/4 + k/2)}\int_{\mathbb{R}} e^{\iota x^1 \xi_1} a(x^2, x'', \xi_1) d \xi_1, \\
        &v_2 =(2\pi)^{-(n/4 + k/2)} \int_{\mathbb{R}} e^{\iota x^2 \xi_2} b(x^1, x'', \xi_2) d \xi_2,
    \end{align*}
    where $a(x^2, x'',\xi_1) \in S_{\text{cl}}^{m_1}(\mathbb{R}^{n-1};\mathbb{R})$ and $ b(x^1, x'', \xi_2) \in S_{\text{cl}}^{m_2}(\mathbb{R}^{n-1};\mathbb{R})$, with $m_1 = \mu_1+n/4-k/2$ and $m_2 = \mu_2+n/4-k/2$, where recall $n = \dim(M) =4$ and $k  = \mathrm{codim}(K_1) = \mathrm{codim}(K_2) = 1$.

    For convenience, in the following, we write $a(x, \xi_1) = a(x^2, x'',\xi_1)$ and regard it as a symbol in $S_{\text{cl}}^{m_1}(\mathbb{R}^{n};\mathbb{R})$.
    Similarly, we write $b(x, \xi_2) = b(x^1,x'',\xi_2)$ and regard it as a symbol in $S_{\text{cl}}^{m_1}(\mathbb{R}^{n-1};\mathbb{R})$.
    Suppose $a \sim \sum_{j \geq 0} a_j$ and  $b \sim \sum_{j \geq 0} b_j$, with $a_j$ positively homogeneous in $\xi_1$ of degree $m_1 - j$ and $b_j$ positively homogeneous in $\xi_2$ of degree $m_2 - j$.
    It follows that
    \[
    v_1 v_2 = (2\pi)^{-(n/4 + k)}\int_{\mathbb{R}^2} e^{\iota(x^1 \xi_1 + x^2 \xi_2)} (2\pi)^{-n/4}  a(x, \xi_1) b(x, \xi_2) d\xi_1 d \xi_2.
    \]
    We would like to show away from $\Lambda_1 \cup \Lambda_2$, one has
    \[
    a(x, \xi_1) b(x, \xi_2) \sim \sum_{j \geq 0} c_j(x, \xi_1, \xi_2)
    \]
    with some $c_j$ positively homogeneous in $(\xi_1, \xi_2)$ of degree
    $m_1 + m_2 -j$. This is equivalent to say
    \[
    a(x, \xi_1) b(x, \xi_2) - \sum_{j=0}^N c_j(x, \xi_1, \xi_2) \in S^{m_1 + m_2 - N -1}(\mathbb{R}^n; \mathbb{R}^2)
    \]
    for any $N \in \mathbb{N}$.
    Indeed, we can write $a,b$ respectively as a finite sum with remainder as lower order terms, i.e.,
    \[
    a = \sum_{j=0}^N a_j + a^{(N)}, \quad
    b = \sum_{j=0}^N b_j + b^{(N)},
    \]
    where $a^{(N)} \in S^{m_1-N-1}(\mathbb{R}^n;\mathbb{R})$ and
    $b^{(N)} \in S^{m_2-N-1}(\mathbb{R}^n;\mathbb{R})$.
    Microlocally away from $\Lambda_1 \cup \Lambda_2$, we may assume $\xi_1, \xi_2 \neq 0$.
    More specifically, we consider a conic neighborhood away from  $\Lambda_1 \cup \Lambda_2$
    and assume $M_1 |\xi_1| \leq |\xi_2| \leq M_2 |\xi_1|$ for some constant $M_1, M_2$ in this conic neighborhood.
    Then for any symbols $A(x, \xi_1) \in S^{n_1}(\mathbb{R}^n;\mathbb{R})$ and $B(x, \xi_1) \in S^{n_2}(\mathbb{R}^n;\mathbb{R})$, we can show that $AB \in S^{n_1+n_2}(\mathbb{R}^n;\mathbb{R}^2)$ away from $\Lambda_1 \cup \Lambda_2$.
    Thus, we write
    \[
    a(x, \xi_1) b(x, \xi_2) = (\sum_{j=0}^N a_j )(\sum_{j=0}^N b_j ) + (\sum_{j=0}^N a_j) b^{(N)}
    + (\sum_{j=0}^N b_j) a^{(N)} + a^{(N)}b^{(N)},
    \]
    where the last three terms are contained in $S^{m_1+m_2-N-1}(\mathbb{R}^n;\mathbb{R}^2)$.

    For the first term, we have
    \[
    (\sum_{j=0}^N a_j )(\sum_{j=0}^N b_j ) = \sum_{l \geq 0}^{N} \sum_{l = j + i} a_j(x, \xi_1) b_i(x, \xi_2) \mod S^{m_1+m_2-N-1}(\mathbb{R}^n;\mathbb{R}^2),
    \]
    where $c_l(x, \xi_1, \xi_2) = \sum_{l = j + i} a_j(x, \xi_1) b_i(x, \xi_2)$ is positively homogeneous in $(\xi_1, \xi_2)$ of degree $m_1 + m_2 -l$.
    This proves that $a(x, \xi_1) b(x, \xi_2)$ is a symbol in $S_{\text{cl}}^{m_1 + m_2}(\mathbb{R}^n;\mathbb{R}^2)$.
    Note that
    \[
    m_1 + m_2 = (\mu_1+n/4-k/2) + (\mu_2+n/4-k/2)
    = (\mu_1 + \mu_2 + n/4) + n/4 - k.
    \]
    Therefore, we have $v_1 v_2 \in \Icl^{\mu_1 + \mu_2 + n/4}(M, \Lambda_{12})$ with the principal symbol, see (\ref{def_psv}), given by
    \[
    \sigmp(v_1v_2)= (2\pi)^{-\frac{n}{4}}e^{i\pi/2} a_0(x, \xi_1)b_0(x, \xi_2)
    |\dif x''|^{\frac{1}{2}}|\dif \xi'|^{\frac{1}{2}},
    \]
    where we write $\xi' = (\xi_1, \xi_2)$.
    It is homogeneous of degree $\mu_1 + \mu_2 + n/2$ and belongs to
    $S^{\mu_1 + \mu_2 + n/2}(\Lambda_{12}; \Omega^{1/2}\otimes L)$.
\end{proof}
%%%%%%%%% -change- %%%%%%%%%
%%%%%%%%% -change- %%%%%%%%%
\begin{proof}[The proof of Lemma \ref{lm_3null}]
    For (1),  we may consider $y_0 = {\mu}(f_{{\mu}}^+(q)) \in V$,
    where recall $\mu([-1, 1])$ is the smooth future pointing timelike path in $V$ defined in Theorem \ref{thm_main_1}  and
    \[
    f_\mu^+: I(p^-, p^+) \rightarrow [-1,1]
    \] is the earliest time observation function defined in \cite[Definition 2.1]{Kurylev_Lassas_Uhlmann_2018}.
    By \cite[Lemma 2.3]{Kurylev_Lassas_Uhlmann_2018}, it is equivalent to the fact that $y_0$ lies in a null geodesic starting from $q$ at or before the first cut point.
    Thus, for $q \in I(p^-, p^+)$, there exists $w_0 \in L_q^{+} V$ and $0 < s_y < \rho(q, w_0)$ such that $ y_0= \gamma_{q, w_0}(s_y)$.
    With $V$ being an open set, we can replace $y_0$ by another point $\tilde{y}_0 = \gamma_{q, w_0}(\tilde{s}_y)$ such that $\tilde{s}_y < \rho(q, w_0)$ and $\tilde{y}_0 \in V$.
    Then we set $\zeta^0 = w_0^\flat$ and $\eta^0 = (\dot{\gamma}_{q, w_0}(\tilde{s}_y))^\flat$.
    By Lemma \ref{lm_perturb_y}, we have $(q, \zeta^0)$ is regularly observable.

    For (2),  recall \cite[Lemma 3.5]{Kurylev_Lassas_Uhlmann_2018} and its proof.
    By \cite[Lemma 3.5]{Kurylev_Lassas_Uhlmann_2018}, there exists $(z, \nu) \in L^{+} V$ such that $q = \gamma_{z, \nu}(s_q)$ with $0 < s_q< \rho(z, \nu)$.
    Let $\theta = -\dot{\gamma}_{z, \nu}(s_q)$ be the past lightlike vector at $q$. We follow the same idea as in the proof of Lemma \ref{lm_perturb_y}.
    By reversing the direction and considering $\theta \in L^-_qM$, one can show that
    there exists small $\varsigma >0$ such that for any $\vartheta \in N^-(\theta, \varsigma)$,
    there is $(x, w) \in L^{+} V$ with $\textbf{t}(x) = \textbf{t}(z)$
    satisfying
    \[
    (x, w) = (\gamma_{q, \vartheta}(s_x), -\dot{\gamma}_{q, \vartheta}(s_x)) \quad \text{ with } 0 < s_x < \rho(q, \vartheta).
    \]
    In the following, we would like to choose three linearly independent $\vartheta_j \in N^-(\theta, \varsigma)$ such that $w_q = \zeta^\sharp$ is in their span, following the proof of \cite{Hintz_Uhlmann_Zhai_2022}.
    For this purpose, we choose local coordinates $x = ( x^0, x^1, x^2, x^3)$ near $q$ such that $g$ coincides with the Minkowski metric. Then one can rotate the coordinate system in the spatial variables such that $\theta$ and $w_q$ lie in the same plane $x^3 = 0$.
    This indicates without loss of generality, we can assume
    \[
    w_q = (1, \sqrt{1-r_0^2}, -r_0, 0), \quad \theta = (-1, 1, 0, 0),
    \]
    where $r_0 \in [-1, 1]$ is a parameter.
    We set $\vartheta_1 = \theta$ and choose
    \[
    \vartheta_2 = (-1, \sqrt{1-s^2}, s, 0), \quad \vartheta_3 = (-1, \sqrt{1-s^2}, -s, 0),
    \]
    with a  sufficiently small parameter $s$ such that $\vartheta_2, \vartheta_3 \in N^-(\theta, \varsigma)$.
    This is the construction proposed in  \cite{Hintz_Uhlmann_Zhai_2022} and one can see that $\vartheta_j$ are linearly independent with $w$ in the span of $\vartheta_j$, for $j = 1, 2, 3$.
    From the analysis above, for each $\vartheta_j$, we can find a vector $(x_j, w_j) \in L^+V$
    before the first cut point along $\gamma_{q, \vartheta_j}$,
    by setting $(x_1, w_1) = (z, \nu)$ and choosing
    \[
    (x_j, w_j) = (\gamma_{q, \vartheta_j}(s_j), -\dot{\gamma}_{q, \vartheta_j}(s_j))
    \quad \text{ with } 0 < s_j < \rho(q, \vartheta_j)
    \] to satisfy $\textbf{t}(x_j) = \textbf{t}(z)$ for $j=2,3$.
    Thus, the points $x_1, x_2, x_3$ are causally independent.
    In addition, one has $q = \gamma_{x_j, w_j}(s_j)$ and $ 0 < s_j < \rho(x_j, w_j)$ for $j = 1, 2, 3$, due to our choice of $(x_j, w_j)$.
    This proves the second statement.
\end{proof}
%%%%%%%%% -change- %%%%%%%%%
%%%%%%%%%%%%%%%%%%%%%%%%%%%%%%%%%%%%%%%%%%%%%%%%%%%%
%%%%%%%%%%%%%%%%%%%%%%%%%%%%%%%%%%%%%%%%%%%%%%%%%%%%
%%%%%%%%%%%%%%%%%%%%%%%%%%%%%%%%%%%%%%%%%%%%%%%%%%%%

\begin{footnotesize}
    \bibliographystyle{abbrv}
    \bibliography{ref}
\end{footnotesize}

\end{document}